\pdfoutput=1

\documentclass[a4paper,11pt]{article}
\usepackage[margin=1.05in]{geometry}
\usepackage[full]{textcomp}
\usepackage[osf]{newtxtext}
\usepackage{mathalfa}
\usepackage{microtype}

\usepackage{booktabs}
\usepackage{amsmath}
\usepackage{amsfonts}
\usepackage{amssymb}
\usepackage{orcidlink}
\usepackage{enumitem}
\usepackage{xcolor}
\usepackage{mathrsfs}
\usepackage{mathtools}
\usepackage{tikz}
\usepackage{amsthm}
\usepackage{mhequ} 
\usepackage{cprotect}
\usepackage[utf8]{inputenc}
\usepackage[T1]{fontenc}
\usepackage[english]{babel}
\usepackage{hyperref}

\usepackage{datetime}
\newdateformat{ukdate}{\THEDAY\ \monthname[\THEMONTH]\ \THEYEAR}

\hypersetup{pdfstartview=}

\addtocontents{toc}{\protect\hypersetup{hidelinks}}
\usepackage{ifthen}

\DeclareSymbolFont{sfoperators}{OT1}{ptm}{m}{n}
\DeclareSymbolFontAlphabet{\mathsf}{sfoperators}

\newcommand{\iu}{\mathrm{i}}
\newcommand{\rTs}{\mathfrak{t}_s}
\newcommand{\Pchaos}{\Pi_{1}}
\newcommand{\br}[1]{\langle #1\rangle}
\newcommand{\eqdef}{\stackrel{\mbox{\tiny def}}{=}}
\newcommand{\dbr}[1]{[\![#1]\!]}
\newcommand{\Dom}{\mathsf{D}}
\newcommand{\Lat}{\mathbb{L}_\eps}
\newcommand{\cU}{\widetilde{U}}
\newcommand{\vmass}{m}
\newcommand{\fMs}{\mathfrak{M}^{\ast}}
\newcommand{\fb}{\mathfrak{b}}

\numberwithin{equation}{section}

\usetikzlibrary{external}
\tikzsetexternalprefix{tikz/}
\tikzexternaldisable

\newtheorem{thm}{Theorem}[section]
\newtheorem{defn}[thm]{Definition}
\newtheorem{lem}[thm]{Lemma}
\newtheorem{prop}[thm]{Proposition}

\newtheorem{cor}[thm]{Corollary}

\newtheorem{assumption}[thm]{Assumption}
\theoremstyle{remark}
\newtheorem{remark}[thm]{Remark}

\DeclareMathOperator{\id}{id}
\def\Wick#1{\mathopen{:}#1\mathclose{:}}

\makeatletter

\newcommand\bdi@mond[2]{%
	\vcenter{\hbox{\m@th
	\scalebox{\ifx#1\displaystyle 2.6\else1.8\fi}{$#1\diamond$}%
	}}%
}

\newcommand\bDi@mond[2]{%
	\vcenter{\hbox{\m@th
	\scalebox{\ifx#1\displaystyle 2.6\else1.2\fi}{$#1\Diamond$}%
	}}%
}
\makeatother

\definecolor{darkgreen}{rgb}{0.1,0.7,0.1}
\definecolor{darkred}{rgb}{0.7,0.1,0.1}
\definecolor{darkblue}{rgb}{0,0,0.7}
\newcommand{\CC}{\mathbb{C}}     
\newcommand{\EE}{\mathbb{E}}     
\newcommand{\NN}{\mathbb{N}}
\newcommand{\PP}{\mathbb{P}}     
\newcommand{\RR}{\mathbb{R}}      
\newcommand{\TT}{\mathbb{T}}
\newcommand{\ZZ}{\mathbb{Z}}      

\newcommand{\bB}{\mathcal{B}}
\newcommand{\cC}{\mathcal{C}}
\newcommand{\fF}{\mathcal{F}}
\newcommand{\lL}{\mathcal{L}}
\newcommand{\pP}{\mathcal{P}}
\newcommand{\tT}{\mathcal{T}}
\newcommand{\xX}{\mathcal{X}}

\newcommand{\fB}{\mathfrak{B}}
\newcommand{\NL}{\mathsf{L}}
\newcommand{\fX}{\mathfrak{X}}
\newcommand{\fg}{\mathfrak{g}}
\newcommand{\fh}{\mathfrak{h}}
\newcommand{\fL}{\mathfrak{L}}
\newcommand{\fM}{\mathfrak{M}}
\newcommand{\fR}{\mathfrak{R}}
\newcommand{\fY}{\mathfrak{Y}}
\newcommand{\fT}{\mathfrak{T}}


\newcommand{\one}{\mathbf{1}}
\newcommand{\m}{\mathbf{m}}
\newcommand{\p}{\mathbf{p}}
\newcommand{\s}{\mathbf{a}}
\newcommand{\w}{\mathbf{w}}
\newcommand{\x}{\mathbf{x}}
\newcommand{\y}{\mathbf{y}}
\newcommand{\sJ}{\mathscr{J}}

\newcommand{\hP}{\widehat{P}}

\newcommand{\eps}{\varepsilon}

\colorlet{symbols}{blue!90!black}
\colorlet{testcolor}{green!60!black}

\def\dash{\leavevmode\unskip\kern0.18em--\penalty\exhyphenpenalty\kern0.18em}

\usetikzlibrary{shapes.misc}
\usetikzlibrary{shapes.symbols}
\usetikzlibrary{decorations}
\usetikzlibrary{decorations.markings}
\usetikzlibrary{decorations.pathmorphing}

\def\drawx{\draw[-,solid] (-3pt,-3pt) -- (3pt,3pt);\draw[-,solid] (-3pt,3pt) -- (3pt,-3pt);}
\tikzset{
	root/.style={circle,fill=testcolor,inner sep=0pt, minimum size=2mm},
	dot/.style={circle,fill=black,inner sep=0pt, minimum size=1mm},
	edot/.style={circle,fill=black,inner sep=0pt, minimum size=1mm},
	odot/.style={circle,draw=black,inner sep=0pt, minimum size=1mm},
	var/.style={circle,fill=black!10,draw=black,inner sep=0pt, minimum size=
	2mm},
	svar/.style={circle,fill=black!10,draw=black,inner sep=0pt, minimum size=
	1.5mm},
    noise0/.style={rectangle,draw=symbols,fill=white,inner sep=0pt, minimum size=2.5mm},
    noise1/.style={circle,draw=symbols,fill=white,inner sep=0pt, minimum size=2.2mm},
    noise2/.style={circle,draw=symbols,fill=symbols,inner sep=0pt, minimum size=2.2mm},
    noise3/.style={circle,draw=black,fill=black,inner sep=0pt, minimum size=2.2mm},
	dotred/.style={circle,fill=symbols!50,inner sep=0pt, minimum size=2mm},
	generic/.style={semithick,shorten >=1pt,shorten <=1pt},
	ageneric/.style={semithick},
	dist/.style={ultra thick,draw=testcolor,shorten >=1pt,shorten <=1pt},
	testfcn/.style={ultra thick,testcolor,shorten >=1pt,shorten <=1pt,<-},
	testfcnx/.style={ultra thick,testcolor,shorten >=1pt,shorten <=1pt,<-,
	postaction={decorate,decoration={markings,mark=at position 0.6 with {\drawx}}}},
	kepsilon/.style={semithick,shorten >=1pt,shorten <=1pt,densely dashed,->},
	kprimex/.style={semithick,shorten >=1pt,shorten <=1pt,densely dashed,->,
	postaction={decorate,decoration={markings,mark=at position 0.4 with {\drawx}}}},
	kernel/.style={ultra thick,postaction={decorate,decoration={markings,mark=at position 0.45 with {\draw[thick] (0,0.1) -- (0.1,0) -- (0,-0.1); }}}},
	akernel/.style={semithick,->},
	multx/.style={shorten >=1pt,shorten <=1pt,
	postaction={decorate,decoration={markings,mark=at position 0.5 with {\drawx}}}},
	kernelx/.style={semithick,shorten >=1pt,shorten <=1pt,->,
	postaction={decorate,decoration={markings,mark=at position 0.4 with {\drawx}}}},
	kernel1/.style={postaction={decorate,decoration={markings,mark=at position 0.45 with {\draw[fill=symbols] (0,-0.08) -- (0,0.08) -- (0.1,0) -- cycle;}}}},
    kernel2/.style={postaction={decorate,decoration={markings,mark=at position 0.45 with {\draw[fill=symbols] (0,-0.08) -- (0.1,0) -- (0.09,0) -- cycle; \draw[fill=symbols] (0,0.08) -- (0.09,0) -- (0.1,0) -- cycle;}}}},
	kernelBig/.style={semithick,shorten >=1pt,shorten <=1pt,decorate, decoration={zigzag,amplitude=1.5pt,segment length = 3pt,pre length=2pt,post length=2pt}},
	gepsilon/.style={dotted,semithick,shorten >=1pt,shorten <=1pt},
	renorm/.style={shape=circle,fill=white,inner sep=1pt},
	labl/.style={shape=rectangle,fill=white,inner sep=1pt},
	xi/.style={circle,fill=symbols!10,draw=symbols,inner sep=0pt,minimum size=1.2mm},
	xix/.style={crosscircle,fill=symbols!10,draw=symbols,inner sep=0pt,minimum size=1.2mm},
	xib/.style={circle,fill=symbols!10,draw=symbols,inner sep=0pt,minimum size=1.6mm},
	xibx/.style={crosscircle,fill=symbols!10,draw=symbols,inner sep=0pt,minimum size=1.6mm},
	not/.style={circle,fill=symbols,draw=symbols,inner sep=0pt,minimum size=0.5mm},
	>=stealth,
	highlight/.style={line width=7pt,blue,draw opacity=0.2,line cap=round,line join=round},
	cover/.style={line width=7pt,blue,line cap=round,line join=round},
	smalldot/.style={circle,fill=symbols,draw=symbols, solid,inner sep=0pt,minimum size=0.5mm},
	tinydot/.style={circle,fill=symbols,draw=symbols, solid,inner sep=0pt,minimum size=0.1mm},
    whitedot/.style={circle,fill=white,draw=testcolor, solid,inner sep=0pt,minimum size=1mm},
}

\def\scal#1{\langle#1\rangle}

\makeatletter
\def\DeclareSymbol#1#2#3{%
	\expandafter\gdef\csname MH@symb@#1r\endcsname{{\tikzsetnextfilename{symbol#1r}\colorlet{symbols}{darkred}%
	\tikz[baseline=#2,scale=0.15,draw=symbols,line join=round,line cap=round]{#3}}}%
	\expandafter\gdef\csname MH@symb@#1rs\endcsname{\scalebox{0.75}{\tikzsetnextfilename{symbol#1r}\colorlet{symbols}{darkred}%
	\tikz[baseline=#2,scale=0.15,draw=symbols,line join=round,line cap=round]{#3}}}%
	\expandafter\gdef\csname MH@symb@#1rss\endcsname{\scalebox{0.65}{\tikzsetnextfilename{symbol#1r}\colorlet{symbols}{darkred}%
	\tikz[baseline=#2,scale=0.15,draw=symbols,line join=round,line cap=round]{#3}}}%
	\expandafter\gdef\csname MH@symb@#1\endcsname{\tikzsetnextfilename{symbol#1}%
	\tikz[baseline=#2,scale=0.15,draw=symbols,line join=round,line cap=round]{#3}}%
	\expandafter\gdef\csname MH@symb@#1s\endcsname{\scalebox{0.75}{\tikzsetnextfilename{symbol#1}%
	\tikz[baseline=#2,scale=0.15,draw=symbols,line join=round,line cap=round]{#3}}}%
	\expandafter\gdef\csname MH@symb@#1ss\endcsname{\scalebox{0.65}{\tikzsetnextfilename{symbol#1}%
	\tikz[baseline=#2,scale=0.15,draw=symbols,line join=round,line cap=round]{#3}}}%
	}
\def\<#1>{\ifthenelse{\boolean{mmode}}{\mathchoice{\csname MH@symb@#1\endcsname}{\csname MH@symb@#1\endcsname}{\csname MH@symb@#1s\endcsname}{\csname MH@symb@#1ss\endcsname}}{\csname MH@symb@#1\endcsname}}
\makeatother

\DeclareSymbol{0}{0}{\draw[white] (-.4,0) -- (.4,0); \draw (0,0)  -- (0,1.8) node[smalldot] {};}
\DeclareSymbol{1}{-1}{\draw[white] (-.4,0) -- (.4,0); \draw (0,-0.5)  -- (0,1.3) node[smalldot] {};}
\DeclareSymbol{h}{-1}{\draw[white] (-.4,0) -- (.4,0); \draw (0,-0.5)  -- (0,1.3) node[above, yshift=-3pt] {\tiny $h$};}
\DeclareSymbol{2}{-1}{\draw (-0.7,1.3) node[smalldot] {} -- (0,-0.5) -- (0.7,1.3) node[smalldot] {};}
\DeclareSymbol{1h}{-1}{\draw (-0.7,1.3) node[smalldot] {} -- (0,-0.5) -- (0.7,1.3) node[above, yshift=-3pt] {\tiny $h$};}
\DeclareSymbol{hh}{-1}{\draw (-0.7,1.3) node[above, yshift=-3pt] {\tiny $h$} -- (0,-0.5) -- (0.7,1.3) node[above, yshift=-3pt] {\tiny $h$};}
\DeclareSymbol{3}{1}{\draw (-1,1.5) node[smalldot] {} -- (0,0) -- (1,1.5) node[smalldot] {}; \draw (0,2) node[smalldot] {} -- (0,0);}
\DeclareSymbol{2h}{1}{\draw (-1,1.5) node[smalldot] {} -- (0,0) -- (1,1.5) node[smalldot] {}; \draw (0,2) node[above, yshift=-3pt] {\tiny $h$} -- (0,0);}
\DeclareSymbol{1hh}{1}{\draw (-1,1.5) node[smalldot] {} -- (0,0) -- (1,1.5) node[above, yshift=-3pt] {\tiny $h$}; \draw (0,2) node[above, yshift=-3pt] {\tiny $h$} -- (0,0);}
\DeclareSymbol{hhh}{1}{\draw (-1,1.5) node[above, yshift=-3pt] {\tiny $h$} -- (0,0) -- (1,1.5) node[above, yshift=-3pt] {\tiny $h$}; \draw (0,2) node[above, yshift=-3pt] {\tiny $h$} -- (0,0);}
\DeclareSymbol{20}{-.2}{\draw (-0.7,1.5) node[smalldot] {} -- (0,0.5); \draw (0.7,1.5) node[smalldot] {} -- (0,0.5) -- (0,-0.5);}
\DeclareSymbol{21}{0}{\draw (-0.7,1.5) node[smalldot] {} -- (0,0.5) -- (0.7,1.5) node[smalldot] {}; \draw (0,0.5) -- (0,-.5) -- (1,0.5) node[smalldot] {};}
\DeclareSymbol{22}{0}{\draw (-0.7,1.5) node[smalldot] {} -- (0,0.5) -- (0.7,1.5) node[smalldot] {}; \draw (0,0.5) -- (0,-.5) -- (1,0.5) node[smalldot] {}; \draw (0,-.5) -- (-1,0.5) node[smalldot] {};}
\DeclareSymbol{30}{0}{\draw (-1,1.5) node[smalldot] {} -- (0,0.5) -- (1,1.5) node[smalldot] {}; \draw (0,2) node[smalldot] {} -- (0,0.5) -- (0,-.5);}
\DeclareSymbol{2h0}{0}{\draw (-1,1.5) node[smalldot] {} -- (0,0.5) -- (1,1.5) node[smalldot] {}; \draw (0,2) node[above, yshift=-3pt] {\tiny $h$} -- (0,0.5) -- (0,-.5);}
\DeclareSymbol{1hh0}{0}{\draw (-1,1.5) node[smalldot] {} -- (0,0.5) -- (1,1.5) node[above, yshift=-3pt] {\tiny $h$}; \draw (0,2) node[above, yshift=-3pt] {\tiny $h$} -- (0,0.5) -- (0,-.5);}
\DeclareSymbol{hhh0}{0}{\draw (-1,1.5) node[above, yshift=-3pt] {\tiny $h$} -- (0,0.5) -- (1,1.5) node[above, yshift=-3pt] {\tiny $h$}; \draw (0,2) node[above, yshift=-3pt] {\tiny $h$} -- (0,0.5) -- (0,-.5);}
\DeclareSymbol{31}{0}{\draw (-1,1.5) node[smalldot] {} -- (0,0.5) -- (1,1.5) node[smalldot] {}; \draw (0,2) node[smalldot] {} -- (0,0.5) -- (0,-.5) -- (1,0.5) node[smalldot] {} ;}
\DeclareSymbol{31res}{0}{\draw (-1,1.5) node[smalldot] {} -- (0,0.5) -- (1,1.5) node[smalldot] {}; \draw (0,2) node[smalldot] {} -- (0,0.5) -- (0,-.5); \draw[dash pattern=on 1pt off 1pt] (1,0.5) node[smalldot] {} -- (0,-.5) node[] {\scalebox{0.5}{$\parasim$}};}
\DeclareSymbol{31para}{0}{\draw (-1,1.5) node[smalldot] {} -- (0,0.5) -- (1,1.5) node[smalldot] {}; \draw (0,2) node[smalldot] {} -- (0,0.5) -- (0,-.5); \draw[dash pattern=on 1pt off 1pt] (1,0.5) node[smalldot] {} -- (0,-.5) node[] {\scalebox{0.5}{$\parall$}};}
\DeclareSymbol{32}{0}{\draw (-1,1.5) node[smalldot] {} -- (0,0.5) -- (1,1.5) node[smalldot] {}; \draw (0,2) node[smalldot] {} -- (0,0.5) -- (0,-.5) -- (1,0.5) node[smalldot] {} ; \draw (0,-.5) -- (-1,0.5) node[smalldot] {};}
\DeclareSymbol{32res}{0}{\draw (-1,1.5) node[smalldot] {} -- (0,0.5) -- (1,1.5) node[smalldot] {}; \draw (0,2) node[smalldot] {} -- (0,0.5) -- (0,-.5);\draw[dash pattern=on 1pt off 1pt] (0,-.5) -- (1,0.5) node[smalldot] {} ; \draw[dash pattern=on 1pt off 1pt] (0,-.5) -- (-1,0.5) node[smalldot] {}; \draw (0,-.5) node[] {\scalebox{0.5}{$\parasim$}} ;}
\DeclareSymbol{211}{0}{\draw (-0.7,1.5) node[smalldot] {} -- (0,0.7);\draw (0.7,1.5) node[smalldot] {} -- (0,0.7); \draw (0.9,0.1) node[tinydot] {} -- (0,0.7) -- (0,-0.5) -- (0.9,0.1);}
\DeclareSymbol{212res}{0}{\draw (-0.7,1.5) node[smalldot] {} -- (0,0.7);\draw (0.7,1.5) node[smalldot] {} -- (0,0.7); \draw (0.9,0.1) node[smalldot] {} -- (0,0.7) -- (0,-0.5); \draw[dash pattern=on 1pt off 1pt] (0,-0.5) -- (0.9,0.1); \draw[dash pattern=on 1pt off 1pt] (0,-0.5) node[] {\scalebox{0.5}{$\parasim$}} -- (-0.9,0.1) node[smalldot] {};}
\DeclareSymbol{122res}{0}{\draw (0,2.5) node[smalldot] {} -- (0,1.5) -- (0,-.5); \draw[dash pattern=on 1pt off 1pt] (0,-.5) -- (1,0.5) node[smalldot] {} ; \draw[dash pattern=on 1pt off 1pt] (0,-.5) -- (-1,0.5) node[smalldot] {}; \draw (0,1.5) -- (1,0.5); \draw (0,1.5) -- (-1,0.5); \draw (0,-.5) node[] {\scalebox{0.5}{$\parasim$}} ;}
\DeclareSymbol{022res}{0}{\draw (0,1.5) node[smalldot] {} -- (0,-.5); \draw[dash pattern=on 1pt off 1pt] (0,-.5) -- (1,0.5) node[smalldot] {} ; \draw[dash pattern=on 1pt off 1pt] (0,-.5) -- (-1,0.5) node[smalldot] {}; \draw (0,1.5) -- (1,0.5); \draw (0,1.5) -- (-1,0.5); \draw (0,-.5) node[] {\scalebox{0.5}{$\parasim$}} ;}

\newcommand{\parall}{\mathbin{\vcenter{\hbox{\tikzsetnextfilename{parallnew}\tikz[black,line width=0.35pt,line cap=round,line join=round]{ \draw (0,0) circle [radius=0.7ex];\draw (0.4ex,0.4ex) -- (-0.5ex,0) -- (0.4ex,-0.4ex);}}}}}
\newcommand{\parasim}{\mathbin{\vcenter{\hbox{\tikzsetnextfilename{parasimnew}\tikz[black,line width=0.35pt,line cap=round,line join=round]{ \draw (0,0) circle [radius=0.7ex];\draw (-0.4ex,0) sin (-0.2ex,0.15ex) cos (0,0) sin (0.2ex,-0.15ex) cos (0.4ex,0);}}}}}

\makeatletter
\DeclareRobustCommand{\TitleEquation}[2]{\texorpdfstring{\StrLeft{\f@series}{1}[\@firstchar]$\if%
b\@firstchar\boldsymbol{#1}\else#1\fi$}{#2}}
\makeatother

\setlist[itemize]{topsep=3pt,itemsep=1.5pt,parsep=0pt}

\def\d{\partial}
\newcommand*{\dif}{\mathop{}\!\mathrm{d}}
\newcommand{\Law}[1]{\text{Law}(#1)}

\DeclareMathOperator{\supp}{supp}
\DeclareMathOperator{\Ent}{Ent}

\newcommand{\vfl}{\mathsf{v}}
\newcommand{\LatL}{\mathbb{L}_{\eps,L}}
\newcommand{\HsL}{\mathbb{H}_{\eps,L}}
\newcommand{\Xe}{X_\eps}
\newcommand{\Je}{J^\eps}
\newcommand{\Pe}{P^\eps}
\newcommand{\hPe}{\widehat P^{\eps}}
\newcommand{\rodot}{\mathbin{\diamond}}
\newcommand{\Meshes}{2^{-\NN}}
\newcommand{\fq}{\mathfrak{q}}

\begin{document}

\title{\vspace{-2.5em}Ergodicity of the infinite-volume $\Phi^4_3$ dynamics up to the critical temperature}
\author{Jacopo Peroni\thanks{University of M\"unster, Germany.\ \
\texttt{jacopo.peroni@uni-muenster.de}, \texttt{hendrik.weber@uni-muenster.de}.}\orcidlink{0009-0002-0557-206X}
\and
Hendrik Weber\footnotemark[1]\,\orcidlink{0009-0007-4803-9202}}
\date{22 December 2026}

\maketitle

\begin{abstract}
\noindent
We study the dynamical $\Phi^4_3$ model in infinite volume up to the critical temperature. At fixed coupling
$\lambda>0$ we define the critical mass $\mu_c(\lambda)$ through the susceptibility of the lattice measures, and
we consider every mass $\mu>\mu_c(\lambda)$, without any smallness condition on $\lambda$. In this regime we prove
that the dynamics on $\RR^3$ is ergodic and has a unique invariant measure, to which the law of the solution
converges exponentially fast, uniformly in the initial condition. The proof follows the Holley-Stroock method, as
used in two dimensions in \cite{BDW25}, and combines the log-Sobolev inequality of \cite{BD24} with a bound on the
relative entropy at time one and a propagation speed estimate. As a consequence, the invariant measure satisfies
the Osterwalder-Schrader axioms of Euclidean invariance and clustering, and the reconstructed quantum field theory
has a mass gap. The whole argument is carried out on the lattice, and we derive the coming down from infinity for
the lattice dynamics uniformly in the mesh and in the volume.
\end{abstract}

\setcounter{tocdepth}{2}
\microtypesetup{protrusion=false}
\tableofcontents
\microtypesetup{protrusion=true}

\section{Introduction}\label{s:intro}

The simplest interacting Euclidean field theory is the $\Phi^4$ measure, formally defined as
\begin{equation}\label{e:formal}
	\nu(\dif\Phi)\ \propto\ \exp\Bigl(-\int_{\RR^d}\Bigl(\tfrac12|\nabla\Phi|^2+\tfrac\mu2\,\Phi^2
	+\tfrac\lambda4\,\Phi^4\Bigr)\dif x\Bigr)\dif\Phi
\end{equation}
on fields $\Phi\colon\RR^d\to\RR$, with coupling constant $\lambda>0$ and mass $\mu\in\RR$.
Giving a meaning to \eqref{e:formal} has been one of the central problems of constructive field
theory.

Whether, and in what sense, \eqref{e:formal} defines a measure depends on the dimension $d$.
The field $\Phi$ is a distribution a priori, so it is not possible to define $\Phi^4$ pointwise, and
\eqref{e:formal} must be understood as a limit of measures with an ultraviolet cutoff (for instance a lattice of mesh $\varepsilon\to0$),
in which the mass and an additive constant are $\varepsilon$-dependent counterterms.
In $d=2$ the only divergence is removed by Wick ordering, and in finite volume the limit is absolutely continuous with respect to the Gaussian free field,
with density proportional to $\exp(-\frac\lambda4\int{:}\Phi^4{:}\,\dif x)$, as shown by Nelson \cite{Nel66}.
In $d\ge4$ the theory is trivial. Indeed, the continuum limit is Gaussian, that is, the interaction
disappears and only a free field survives, because the renormalised coupling is forced to vanish
(\cite{Aizenman,Frohlich} for $d>4$, \cite{ADC21} for $d=4$). The dimension $d=3$ lies
between these two regimes. There the limit is a non-Gaussian measure, which is singular with respect to the free field.
This work concerns the theory in $d=3$.

The first rigorous progress on $\Phi^4_3$ was made in the Hamiltonian formulation of the theory.
The renormalised Hamiltonian was studied by Glimm \cite{Glimm} and shown to be bounded
below by Glimm and Jaffe \cite{GJ}. In the Euclidean formulation, in which the theory is
the measure \eqref{e:formal}, Feldman removed the ultraviolet cutoff in finite volume
\cite{Feldman}. At weak coupling, Feldman and Osterwalder \cite{FO} and Magnen and S\'en\'eor \cite{MS76}
constructed, by cluster and phase-cell expansions, the infinite-volume measure, whose
correlation functions satisfy the Osterwalder-Schrader axioms \cite{OS73,OS75} and which has a
mass gap. Brydges, Fr\"ohlich and Sokal \cite{BFS83} gave
a different construction of $\nu$, from lattice approximations and the skeleton inequalities, which
are correlation inequalities rather than expansions, and showed that the limit is not Gaussian.

Parisi and Wu \cite{PW81} proposed the approach of stochastic quantisation, where 
\eqref{e:formal} is realised as the invariant measure of a Markov process, the Langevin dynamics
\begin{equation}\label{e:SQ0}
	\d_t\Phi=\Delta\Phi-\lambda\Phi^3-\mu\Phi+\sqrt2\,\xi ,
\end{equation}
with $\xi$ a space-time white noise.
This is the gradient flow of the action
\[
	H = \int_{\RR^d}\Bigl(\tfrac12|\nabla\Phi|^2+\tfrac\mu2\,\Phi^2+\tfrac\lambda4\,\Phi^4\Bigr)\dif x, 
\]
in the exponent of \eqref{e:formal}, perturbed by the noise for which $e^{-H}$ is invariant.

In all of these descriptions the fundamental issue that makes the problem hard is that the non-linearity cannot be defined given the distributional nature of the field.
Already at $\lambda=0$ the field is a distribution of regularity $-\frac12-\kappa$ for every $\kappa>0$, so that $\Phi^4$
has no meaning and $\int\Phi^2$ is infinite.
A regularisation at scale $\eps$ (mollification, lattice approximation, etc.) has to be compensated by counterterms which diverge as $\eps\downarrow0$.

The equation \eqref{e:SQ0} is as singular as the measure, and it is given a meaning by regularising and renormalising it as well,
which gives the system of stochastic differential equations \eqref{e:SQlat} below.
The equation \eqref{e:SQ0} has been studied extensively in recent years. Indeed, \cite{Hai14, GIP15, CC18, phi4down, MW20, GH19, Duch25}
constructed local and global solutions, in finite and in infinite volume.
The lattice approximation of the dynamics, which connects it with the lattice measures of constructive field theory, is due to Hairer and Matetski \cite{HaiMat18} and to
Zhu and Zhu \cite{ZZ15}.

To complete the constructive field theory agenda via the stochastic quantisation approach, one needs to prove the Osterwalder-Schrader axioms and the mass gap; 
these have been proved in the recent work \cite{DHYZ25} at small coupling $\lambda \le \lambda_\star$ (high-temperature regime), which recovers the results of the classical literature cited above.
In the stochastic approach, the method used by \cite{DHYZ25} to prove both the axioms and the mass gap is to prove the ergodicity and uniqueness of the invariant measure
of \eqref{e:SQ0} with an exponential contraction rate.
The fact that a phase transition occurs at low temperature is known from \cite{CGW22}.
Our aim in this work is to derive the same conclusion as \cite{DHYZ25}, namely ergodicity in the full high-temperature regime, but up to the critical temperature.
Dropping the condition of small coupling rules out the use of a purely PDE technique. Indeed, a strong property of the measure has to be taken from the literature, namely the log-Sobolev inequality of \cite{BD24}.
This work follows the general strategy implemented in \cite{BDW25} for $d=2$, but major technical difficulties had to be addressed to extend the strategy to $d=3$.

\subsection{The result}\label{ss:result}

Throughout this work we regularise on the lattice $\Lat \eqdef \eps\ZZ^3$, where the measures are probability measures on $\RR^{\Lat}$ with the correlation inequalities of
ferromagnetic systems, and for which \cite{BD24} proved a log-Sobolev inequality uniform in the mesh.
The proof runs on the lattice $\Lat$ at a fixed mesh, where Proposition~\ref{p:mainlattice} gives the same
statement with constants independent of $\eps$, and the continuum limit is taken at the end (\S\ref{ss:mainproof}).
Fix $\lambda>0$ and $\mu\in\RR$. For a dyadic mesh $\eps\in\Meshes=\{2^{-n}:n\ge1\}$ and $L\in2\NN$,
the lattice $\Phi^4_3$ dynamics on the discrete torus $\LatL \eqdef \eps\ZZ^3/L\ZZ^3$ is the system of
stochastic differential equations
\begin{equation}\label{e:SQlat}
	\dif\Phi(z)=\bigl[\Delta_\eps\Phi(z)-\lambda\Phi(z)^3-\mu\Phi(z)+3C_\eps\Phi(z)\bigr]\dif t+\sqrt2\,\dif B^{\eps}(t,z),
	\qquad C_\eps=\lambda a_\eps-3\lambda^2b_\eps ,
\end{equation}
indexed by the sites $z\in\LatL$, with $\Delta_\eps$ the nearest-neighbour Laplacian and $B^\eps$ the white noise of the lattice, 
defined as independent Brownian motion on $\LatL$, normalised so that
\[
    \EE\bigl[B^\eps(t,x)B^\eps(s,y)\bigr]
    = \eps^{-3}(t\wedge s)\one_{\{x=y\}},
    \qquad x,y\in\LatL,\quad s,t\geq 0.
\]
Here $a_\eps\asymp\eps^{-1}$ and $0\le b_\eps\lesssim1+\log\frac1\eps$ as defined in \eqref{e:Ceps}.
On the infinite lattice $\Lat=\eps\ZZ^3$ the same equation, defines a Markov process on $\RR^{\eps\ZZ^3}$ with semigroup $(\hPe_t)$ (Theorem~\ref{t:latfullspace}).

The definition of critical temperature follows directly from the setting of \cite{BD24}.
Indeed, their hypothesis is that the susceptibility of the lattice measures is bounded uniformly in the volume and in the small meshes,
\begin{equation}\label{e:LScond}
	\sup_{\eps\le\eps_0,\,L}\ \chi_\eps(\lambda,\mu)\ <\ \infty\quad\text{for some }\eps_0\in\Meshes,
	\qquad
	\chi_\eps(\lambda,\mu)\ \eqdef\ \eps^{3}\!\!\sum_{z\in\LatL}\!
	\bigl|\mathrm{Cov}_{\nu^\eps_L}\bigl(\phi(0),\phi(z)\bigr)\bigr| ,
\end{equation}
and we set
\begin{equation}\label{e:muc}
	\mu_c(\lambda)\ \eqdef\ \inf\bigl\{\mu\in\RR:\ \mu\text{ satisfies \eqref{e:LScond}}\bigr\} .
\end{equation}
We call $\mu_c(\lambda)$ the critical mass.
This is the usual definition of the critical temperature in statistical mechanics, and it is the threshold of the hypothesis of \cite{BD24}. Only small meshes enter, since the continuum limit is taken at the end. Whether $\mu_c(\lambda)$ is the critical point of the continuum theory is not addressed here.
The set in \eqref{e:muc} is an up-set. 
The covariances are non-negative by the first Griffiths inequality and non-increasing in $\mu$ by the
second, both inequalities holding for the $\varphi^4$ single-site measure \cite{Simon}, so that
$\chi_\eps(\lambda,\cdot)$ is non-increasing. The set is non-empty for every $\lambda>0$: as
recalled in \cite{BD24}, the skeleton inequalities of \cite{BFS83} bound the susceptibility
uniformly in $\eps$ and $L$ once the mass is large enough, $\delta_L$ being bounded by \eqref{e:deltaL}.
Hence $\mu_c(\lambda)<\infty$, and \eqref{e:LScond} holds for every $\mu>\mu_c(\lambda)$, with $\eps_0$ depending on $\mu$.
The high-temperature phase is therefore described at fixed $\lambda$, as the set $\{\mu>\mu_c(\lambda)\}$.

In order to pass to the limit (Theorem~\ref{t:fullspace}) we define the corresponding continuous spaces.
We write $\br x\eqdef(1+|x|^2)^{1/2}$, let $(\delta_j)_{j\ge-1}$ be the Littlewood-Paley blocks of a dyadic
partition of unity on $\RR^3$, and set, for a positive weight $\wp$ on $\RR^3$ and a distribution $f$
on $\RR^3$,
\begin{equation}\label{e:wbesov}
	\|f\|_{\bB^\alpha_p(\wp)}\ \eqdef\ \sup_{j\ge-1}2^{j\alpha}\bigl\|\wp\,\delta_jf\bigr\|_{L^p(\RR^3)},
	\qquad \cC^\alpha(\wp)\eqdef\bB^\alpha_\infty(\wp),\qquad
	\|f\|_{L^p(\wp)}\eqdef\|\wp f\|_{L^p} ,
\end{equation}
all spaces having third index $\infty$. The lattice versions of these spaces, formed with the
discrete blocks of \cite{MP19} up to the scale of the mesh, are defined in \eqref{e:besov} and carry
the same notation. With
\begin{equation}\label{e:w0}
	\mathsf w_0(x)\ \eqdef\ \br x^{-\kappa} ,
\end{equation}
the state space of the dynamics on $\Lat$ is the closure $\cC^{-\frac12-\kappa}_0(\mathsf w_0)$ of the
finitely supported fields in the lattice space $\cC^{-\frac12-\kappa}(\mathsf w_0)$, \eqref{e:statespace}, and
the state space of the continuum dynamics of \cite{DHYZ25}, recalled in Theorem~\ref{t:fullspace}, is the
closure of $C^\infty_c(\RR^3)$ in $\cC^{-\frac12-\kappa}(\mathsf w_0)$ \cite[Definition~3.5]{DHYZ25}, which we
denote by the same symbol $\cC^{-\frac12-\kappa}_0(\mathsf w_0)$.

We can now state our main result.
\begin{thm}\label{t:main}
	Fix $\lambda>0$ and $\kappa=10^{-4}$, and let $\mu>\mu_c(\lambda)$. The $\Phi^4_3$ dynamics on $\RR^3$ at mass $\mu$, that is the Markov
	process $(\hP_t)$ of Theorem~\ref{t:fullspace}, has exactly one invariant probability measure $\nu_\infty$ on the
	weighted space $\cC^{-\frac12-\kappa}_0(\mathsf w_0)$, and the measures $(\iota_\eps)_*\nu^\eps_L$ converge weakly to
	$\nu_\infty$ as $\eps\downarrow0$ and $L\to\infty$. Let $\varrho_{\mathrm{LS}}=\varrho_{\mathrm{LS}}(\lambda,\mu)$
	be the constant of Theorem~\ref{t:lsiintro}, let $f\in C^\infty_c(\RR^3)$, and let $\mathsf n>1$, which may be taken as close
	to $1$ as one likes. There are $C=C(f,\mathsf n)$, $c=c(\mathsf n)>0$ and $T_0(f),L_1(f)<\infty$, also depending on $\mathsf n$, such that, with
	$p\eqdef\frac32\mathsf n$, for every $x\in\cC^{-\frac12-\kappa}_0(\mathsf w_0)$ and every $T\ge T_0(f)$,
	\begin{equation}\label{e:main}
		\Bigl|\EE\bigl[e^{\iu\scal{f,\Phi(x;T)}}\bigr]-\int e^{\iu\scal{f,\phi}}\,\nu_\infty(\dif\phi)\Bigr|
		\ \le\ C\,(1+T)^{p}\,e^{-\varrho_{\mathrm{LS}}T} ,
	\end{equation}
	and the torus measures $\nu_L$ of Theorem~\ref{t:fullspace}\ref{i:fstorus} satisfy
	$|\nu_L(e^{\iu\scal{f,\cdot}})-\nu_\infty(e^{\iu\scal{f,\cdot}})|\le C\exp(-cL^{1/\mathsf n})$ for $L\in2^{\NN}$, $L\ge L_1(f)$.
	In particular the rate is $e^{-\varrho T}$ for every $\varrho<\varrho_{\mathrm{LS}}$.
\end{thm}

The proof uses $\mu>\mu_c(\lambda)$ only through \eqref{e:LScond}.
\cite{BD24} convert \eqref{e:LScond} into a log-Sobolev inequality for $\nu^\eps_L$ with a constant
$\varrho_{\mathrm{LS}}=\varrho_{\mathrm{LS}}(\lambda,\mu)>0$ uniform in the meshes $\eps\le\eps_0$ and in the volume $L\ge L_{\mathrm{LS}}$ (provided $L_{\mathrm{LS}}$ is large enough).
The condition constrains the measure rather than the dynamics and
involves no smallness of $\lambda$.

\subsection{Conventions for the mass and the coupling}\label{ss:conventions}
The high-temperature regime can be described either as large mass or as small coupling. The dilation
$\Phi\mapsto s^{1/2}\Phi(s\,\cdot)$, $s>0$, maps \eqref{e:formal} with parameters $(\lambda,\mu)$ to \eqref{e:formal}
with $(s\lambda,s^2\mu)$, and it maps \eqref{e:SQ0} likewise once time is dilated by $s^2$. It also multiplies the
reference mass of the counterterm by $s$, and returning to reference mass $1$ shifts the mass by a finite amount,
\eqref{e:chart} below. Only $\lambda$ relative to the mass is therefore meaningful, and small coupling at fixed mass and
large mass at fixed coupling are the same regime, up to a logarithmic correction \cite[\S1.2]{DHYZ25}. The uniqueness
theorem of \cite{DHYZ25}, proved for $\lambda\le\lambda_\star$ at a fixed mass, is thus at fixed $\lambda$ a statement for
$\mu\ge\mu_\star(\lambda)$, while Theorem~\ref{t:main} covers every $\mu>\mu_c(\lambda)$.

Given that we are interested in the finite part of the mass we have to be precise about the conventions used in the literature.
We call $C_\eps$ and $C_\eps^L$ the renormalisation constants built from the operator $\lL=\d_t-\Delta_\eps+1$ applied to the noise on $\Lat$ and $\LatL$ respectively.
This $+1$ is called the reference mass, there is no need for it to be exactly $1$, any positive value would work and would just shift $\mu$ by a finite amount.
In the notation of \cite{BD24} the reference mass is denoted by $m^2$.
The invariant measure of \eqref{e:SQlat} is the lattice $\Phi^4_3$ measure $\nu^\eps_L=\nu^\eps_L(\lambda,\mu)$ of
\eqref{e:latticeV}, which is the measure \cite[(1.1)]{BD24} at the mass $\mu+\delta_L$, 
where $\delta_L = 3(C_\eps^L - C_\eps)$, and $|\delta_L|\le Ce^{-\mathsf c_0L}$ by \eqref{e:deltaL}.

The need for a $\delta_L$ comes from the fact that the natural renormalisation constants on the space $\LatL$ would be the ones coming from the
trees built from the noise on $\LatL$, and the difference between these constants and the ones we use is exactly $\delta_L$.
This choice is made for the sake of consistency throughout the paper and it is not an issue given that their difference decays exponentially fast in $L$. 

With the counterterm $a^\eps(\lambda,m^2)$ of \cite[(1.3)]{BD24}, the mass $\mu$ at
reference mass $m$ and the mass $\mu'$ at reference mass $m'$ give the same lattice measure when
$\mu'=\mu+a^\eps(\lambda,m^2)-a^\eps(\lambda,m'^2)$, which as $\eps\downarrow0$ and $L\to\infty$ becomes
\begin{equation}\label{e:chart}
	\mu'\ =\ \mu+\frac{3\lambda}{4\pi}\,(m-m')+\frac{3\lambda^2}{8\pi^2}\,\log\frac{m'}{m} .
\end{equation}
Two regularisations renormalised by the exact Wick constants of their own trees also differ by a finite shift of the
mass (Remark~\ref{r:scheme}), and a different normalisation of the noise is a rescaling of the field: \cite{HaiMat18}
and \cite{DHYZ25} work with unit noise, and their equation is ours after $\phi\mapsto2^{-1/2}\phi$, which replaces
$\lambda$ by $2\lambda$. A result proved in any of these conventions therefore transfers to ours by an explicit change
of parameters. Only the distance $\mu-\mu_c(\lambda)$ to the critical point does not depend on conventions, since
\eqref{e:LScond} is a property of the measures $\nu^\eps_L$.

\subsection{The Holley-Stroock method}\label{ss:scheme}

Before proving Theorem~\ref{t:main} we need to introduce three main inequalities, one of which comes directly from \cite{BD24}.
The method we use to combine these inequalities into the statement of Theorem~\ref{t:main} is the one of Holley and Stroock \cite{HS87}.
The three inequalities are the following:
\begin{enumerate}[label=\textup{(\Alph*)},leftmargin=2.6em,itemsep=2pt]
	\item\label{i:A} a log-Sobolev inequality for $\nu^\eps_L$ with a constant uniform in $L$,
	\item\label{i:B} a bound on $\Ent(\Pe_1(x,\cdot)\|\nu^\eps_L)$ uniform in $x$ and growing at most subexponentially in $L$, and
	\item\label{i:C} a comparison of the torus dynamics with the dynamics on $\eps\ZZ^3$ over a horizon allowed to grow with $L$.
\end{enumerate}
In our setting all three have to hold uniformly in the mesh. From this point of view our work is a direct transport of \cite{BDW25} to $d=3$.
The log-Sobolev inequality is the following.
\begin{thm}[\cite{BD24}]\label{t:lsiintro}
	Let $\mu>\mu_c(\lambda)$, let $\mu_-\in(\mu_c(\lambda),\mu)$ and $m_-\eqdef\frac12(\mu_-+\mu)$, let $\eps_0\in\Meshes$ be such
	that $\bar\chi_-\eqdef\sup_{\eps\le\eps_0,L}\chi_\eps(\lambda,\mu_-)$ is finite, which exists by \eqref{e:muc} and the monotonicity
	of $\chi_\eps$ in $\mu$, let $\bar\gamma$ be the constant of
	\cite[Theorem~1.1(i)]{BD24}, let $L_{\mathrm{LS}}\in2\NN$ be such that $|\delta_L|\le\frac12(\mu-\mu_-)$ in
	\eqref{e:deltaL} for every $L\ge L_{\mathrm{LS}}$, and set
	\begin{equation*}
		\varrho_{\mathrm{LS}}\ =\ \varrho_{\mathrm{LS}}(\lambda,\mu)\ \eqdef\ \bar\gamma\bigl(\lambda,\,m_-,\,\bar\chi_-\bigr)\ >\ 0 .
	\end{equation*}
	Then for every $L\in2\NN$ with $L\ge L_{\mathrm{LS}}$, every $\eps\in\Meshes$ with $\eps\le\eps_0$ and every $G\in C^1(\HsL)$,
	\begin{equation}\label{e:lsi}
		\Ent_{\nu^\eps_L}\bigl(G^2\bigr)\ \le\ \frac2{\varrho_{\mathrm{LS}}}
		\int\bigl\|DG\bigr\|^2_{\eps}\dif\nu^\eps_L ,
	\end{equation}
	with $D$ the gradient in $(\HsL,\scal{\cdot,\cdot}_\eps)$, so that
	$\|DG\|^2_\eps=\eps^{-3}\sum_z|\d_{\phi(z)}G|^2$.
\end{thm}

The reason for this perhaps mysterious definition of the mass in the theorem above is that 
by \eqref{e:deltaL}, $\nu^\eps_L$ is the measure \cite[(1.1)]{BD24} at the mass $\mu+\delta_L\ge m_-$ for
$L\ge L_{\mathrm{LS}}$, and the measure \cite[(1.1)]{BD24} at the mass $m_-$ is $\nu^\eps_L$ at our mass
$m_--\delta_L\ge\mu_-$, whose susceptibility is at most $\bar\chi_-$ by the second Griffiths inequality.
By \cite[Theorem~2.6]{BD24}, the inverse log-Sobolev constant of the measure \cite[(1.1)]{BD24} at the mass $m$ is at most
\begin{equation*}
	I(m)\ \eqdef\ \int_0^\infty\exp\Bigl(-2\int_0^t\dot\kappa_r\dif r\Bigr)\dif t,
	\qquad
	\dot\kappa_t\ =\ \frac1t-\frac{\chi_t}{t^2},
\end{equation*}
with $\chi_t$ the susceptibility at the mass $m+1/t$, and the proof of \cite[Theorem~1.1(i)]{BD24} shows that
$I(m)\le\bar\gamma(\lambda,m,\bar\chi)^{-1}$ if the susceptibility at the mass $m$ is at most $\bar\chi$. By the second Griffiths
inequality $\chi_t$ is non-increasing in the mass, and so is $I$. Hence $I(\mu+\delta_L)\le I(m_-)\le\varrho_{\mathrm{LS}}^{-1}$,
which gives \eqref{e:lsi}. This is no restriction on the range of masses: every $\mu>\mu_c(\lambda)$ is covered, only the
thresholds $\eps_0$ and $L_{\mathrm{LS}}$ depending on $\mu$.

The second inequality, derived in Section~\ref{s:entropy}, holds at arbitrary $(\lambda,\mu)$.

\begin{thm}\label{t:entropy}
	Fix $\lambda>0$, $\mu\in\RR$, $\kappa=10^{-4}$ and $\theta\in(0,\kappa/4]$. There is
	$C<\infty$, depending on $\theta$, $\lambda$ and $\mu$, and locally bounded in $\mu$, such that the following hold for every
	$\eps\in\Meshes$ and every $L\in2\NN$.
	\begin{enumerate}[label=\textup{(\roman*)},leftmargin=2.6em,itemsep=3pt]
		\item\label{i:pair} For all $x,y\in\HsL$,
		\ $\Ent\bigl(\Pe_1(x,\cdot)\|\Pe_1(y,\cdot)\bigr)\le CL^3$.
		\item\label{i:nu} For every $x\in\HsL$,
		\ $\Ent\bigl(\Pe_1(x,\cdot)\|\nu^\eps_L\bigr)\le CL^3$.
	\end{enumerate}
\end{thm}

The bound of Theorem~\ref{t:entropy} is uniform over the state space and in the mesh.
The factor $L^3$ is the number of unit blocks of $\TT^3_L$, on each of which the difference of two solutions at a positive time is
bounded by the coming down from infinity, uniformly in the two initial conditions and in the mesh.

The third inequality, proved in Section~\ref{s:speed}, is the propagation speed estimate and it too holds at arbitrary $(\lambda,\mu)$.
Here $\Xe$ and $\Xe^L$ denote the solutions on $\Lat$ and on $\LatL$ driven by the same noise: reading
the torus noise as an $L$-periodic field, $B^{\eps,L}(t,z)=B^\eps(t,z)$ for $z\in Q_L\cap\Lat$, where
$Q_L=[-\frac L2,\frac L2)^3$.
The comparison does not start at time $0$ but at time $1$: one of the two processes runs alone on $[0,1]$,
which makes it forget its initial condition by the coming down from infinity, and the
other is restarted at time $1$ from a configuration which agrees with it on $Q_{L/2}$.

\begin{thm}\label{t:speedintro}
	Let $\lambda>0$, $\mu\in\RR$, $\kappa=10^{-4}$, $\theta\in(0,\tfrac\kappa4]$ and
	$\mathsf n>1$. There are $C,C_0,\mathsf r<\infty$ and $\mathsf c>0$, depending only on
	$\theta$, $\mathsf n$, $\lambda$, and locally uniform in $\mu$, such that for every
	$\eps\in\Meshes$, every $T\ge1$, every $L\in2\NN$ with $L\ge C_0(1+T)$ and every
	$f\in C^\infty_c(\RR^3)$ with $\supp f\subset B_{L/32}$ the following holds.
	\begin{enumerate}[label=\textup{(\roman*)},leftmargin=2.6em,itemsep=2pt]
		\item\label{i:speedintroA} Let $x\in\cC^{-\frac12-\kappa}_0(\mathsf w_0)$,
		let $\Xe=\Xe(x;\cdot)$ start from $x$ at time $0$, and
		let $\Xe^L$ start at time $1$ from the periodisation $\Xe(1)^L$ of \eqref{e:periodise}.
		Then
		\begin{equation}\label{e:speedintro}
			\EE\bigl|\scal{f,\Xe(1+T)-\Xe^L(1+T)}_\eps\bigr|
			\ \le\ C\,\|f\|_{\bB^{1}_{2}}\,e^{\mathsf r\,T^{\mathsf n}}\,e^{-\mathsf cL} .
		\end{equation}
		\item\label{i:speedintroB} Let $y\in\HsL$, let $\Xe^L=\Xe^L(y;\cdot)$ start from $y$
		at time $0$, and let $\Xe$ start at time $1$ from $\Xe^L(1)$, read as a periodic field on $\Lat$.
		Then \eqref{e:speedintro} holds as well.
	\end{enumerate}
	Here $\|f\|_{\bB^1_2}$ is the lattice norm of the restriction of $f$ to $\Lat$, bounded uniformly in $\eps$.
\end{thm}

The two results are used in different places: the first for the convergence to equilibrium, conditionally on $\fF_1$, and the second,
with $y$ distributed according to $\nu^\eps_L$, in the stationary form
\begin{equation}\label{e:speedstatintro}
	\bigl|\nu^\eps_L\bigl(\hPe_TF\bigr)-\nu^\eps_L(F)\bigr|\ \le\ C\,\|f\|_{\bB^1_2}\,e^{\mathsf rT^{\mathsf n}}\,e^{-\mathsf cL},
	\qquad F=e^{\iu\scal{f,\cdot}_\eps} .
\end{equation}

\subsection{Proof of Theorem~\ref{t:main}}\label{ss:mainproof}

By \ref{i:A} and \ref{i:B}, entropy contracts along $(\Pe_t)$ at the volume-free rate
$2\varrho_{\mathrm{LS}}$ from the volume-dependent initial value $CL^3$.
Pinsker's inequality then gives
\begin{equation}\label{e:triangle}
	\bigl\|\Pe_T(x,\cdot)-\nu^\eps_L\bigr\|_{\mathrm{TV}}\ \le\ C\,L^{\frac32}\,e^{-\varrho_{\mathrm{LS}}(T-1)} ,
\end{equation}
which tends to $0$ (at fixed $L$, for $T\to\infty$).
It is then enough that the comparison \ref{i:C} have error $e^{\mathsf rT^{\mathsf n}}e^{-\mathsf cL}$
with $\mathsf n<\infty$. Indeed, \ref{i:C} bounds $L$ from below by $\asymp T^{\mathsf n}$ and
\eqref{e:triangle} bounds it from above.

To make the proof of Theorem~\ref{t:main} more readable we split it into intermediate results.
We first state the result at fixed mesh $\eps>0$.

\begin{prop}\label{p:mainlattice}
	Fix $\lambda>0$ and let $\mu>\mu_c(\lambda)$. 
	For every $f\in C^\infty_c(\RR^3)$ and
	every $\mathsf n>1$ there are $C,c>0$ and $T_0(f),L_1(f)<\infty$, independent of $\eps$, such that, with $p\eqdef\frac32\mathsf n$, for every
	$\eps\in\Meshes$, with $\eps\le\eps_0$ ($\eps_0$ of Theorem~\ref{t:lsiintro}), every $x\in\cC^{-\frac12-\kappa}_0(\mathsf w_0)$, every $T\ge T_0(f)$ and every $L\in2\NN$ with
	$L\ge L_1(f)$,
	\begin{equation}\label{e:mainlattice}
		\Bigl|\EE\bigl[e^{\iu\scal{f,\Xe(x;T)}_\eps}\bigr]-\int e^{\iu\scal{f,\phi}_\eps}\,\nu^\eps_\infty(\dif\phi)\Bigr|
		\ \le\ C\,(1+T)^{p}\,e^{-\varrho_{\mathrm{LS}}T} ,
	\end{equation}
	\begin{equation}\label{e:nurate}
		\Bigl|\int e^{\iu\scal{f,\phi}_\eps}\nu^\eps_L(\dif\phi)-\int e^{\iu\scal{f,\phi}_\eps}\nu^\eps_\infty(\dif\phi)\Bigr|
		\ \le\ C\,\exp\bigl(-c\,L^{1/\mathsf n}\bigr) .
	\end{equation}
	As a consequence the lattice $\Phi^4_3$ dynamics on $\eps\ZZ^3$ has exactly one invariant
	probability measure $\nu^\eps_\infty$ on $\cC^{-\frac12-\kappa}_0(\mathsf w_0)$, and the torus measures $\nu^\eps_L$ converge weakly to $\nu^\eps_\infty$.
\end{prop}
\begin{proof}
	Fix $\eps\in\Meshes$ and $f\in C^\infty_c(\RR^3)$, and let $F(\phi)\eqdef e^{\iu\scal{f,\phi}_\eps}$.
	Let $T\ge2$, $x\in\cC^{-\frac12-\kappa}_0(\mathsf w_0)$ and $L\in2\NN$. 
	
	We first bound $|\hPe_TF(x)-\nu^\eps_L(F)|$ with $L$ growing in $T$ at a specific rate.
	First of all, let $\Xe(x;\cdot)$ and $\Xe^L$ be as in Theorem~\ref{t:speedintro}\ref{i:speedintroA},
	the torus one starting at time $1$ from $x'^L \eqdef \Xe(x;1)^L$. By the Markov property this allows us to compare the two dynamics at time $T$
	by seeing them as started at time $1$ from the same initial condition (given that for $L$ large enough $\supp f \subset Q_{L/2}$).
	Indeed, with $C_0$, $\mathsf r$, $\mathsf n>1$ and $\mathsf c$ the constants of Theorem~\ref{t:speedintro}, set
	\begin{equation*}
		\mathsf A\ \eqdef\ \frac{\mathsf r+\varrho_{\mathrm{LS}}}{\mathsf c}\ \vee\ C_0\ \vee\ L_{\mathrm{LS}} ,
		\qquad
		L=L(T)\ \eqdef\ 2\bigl\lceil\tfrac12\,\mathsf A\,T^{\mathsf n}\bigr\rceil\ \in\ 2\NN ,
	\end{equation*}
	and for $T$ larger than a constant depending on $\mathsf n$, one has $L(T)\ge\mathsf AT^{\mathsf n}\ge C_0(1+T)\vee L_{\mathrm{LS}}$ because
	$\mathsf n>1$, and $\supp f\subset B_{L(T)/32}$ for $T\ge T_0(f)$, so that Theorem~\ref{t:speedintro}\ref{i:speedintroA} applies, and we get
	\begin{equ}
		\bigl|\hPe_TF(x)-\EE[F(\Xe^L(T))]\bigr|
		\ \le\ C\|f\|_{\bB^1_2}\,e^{\mathsf r(T-1)^{\mathsf n}}e^{-\mathsf cL(T)}
		\ \le\ C_f\,e^{-\varrho_{\mathrm{LS}}T} .
	\end{equ}
	Then by Theorem~\ref{t:lsiintro}, Theorem~\ref{t:entropy} and Pinsker's inequality we get
	\begin{equation*}
		\bigl|\EE[F(\Xe^L(T))\mid\fF_1]-\nu^\eps_L(F)\bigr|
		\ \le\ C\,L^{\frac32}e^{-\varrho_{\mathrm{LS}}(T-2)} .
	\end{equation*}
	Putting these two results together we get
	\begin{equation}\label{e:sandwich}
		\bigl|\hPe_TF(x)-\nu^\eps_{L(T)}(F)\bigr|
		\ \le\ C_f\,(1+T)^{\frac32\mathsf n}\,e^{-\varrho_{\mathrm{LS}}T}.
	\end{equation}

	Now, knowing that the family $(\nu^\eps_L)_{L\in2\NN}$ is tight on $\cC^{-\frac12-\kappa}_0(\mathsf w_0)$ by Lemma~\ref{l:numoments}\ref{i:nutight},
	let $\nu'$ be a limit point along $L(T_k)$ with $T_k\to\infty$.
	By \eqref{e:sandwich},
	\begin{equation}\label{e:ptwise}
		\lim_{k\to\infty}\ \hPe_{T_k}F(x)\ =\ \nu'(F)\qquad\text{for every }x .
	\end{equation}

	Fix $t\ge1$. The map $x\mapsto\hPe_tF(x)$ is bounded and continuous by
	Theorem~\ref{t:latfullspace}, so $\nu^\eps_{L(T_k)}(\hPe_tF)\to\nu'(\hPe_tF)$ and
	$\nu^\eps_{L(T_k)}(F)\to\nu'(F)$.
	By Theorem~\ref{t:speedintro}\ref{i:speedintroB}, we have
	\begin{equ}
		\bigl|\nu^\eps_L(\hPe_tF)-\nu^\eps_L(F)\bigr|
		\ \le\ C\,\|f\|_{\bB^1_2}e^{\mathsf rt^{\mathsf n}}\,e^{-\mathsf cL}\ \xrightarrow[L\to\infty]{}\ 0 .
	\end{equ}
	Hence $\nu'(\hPe_tF)=\nu'(F)$, so $\nu'\hPe_t=\nu'$ for every $t\ge1$, and for $t\in(0,1)$ we have
	$\nu'\hPe_t=(\nu'\hPe_1)\hPe_t=\nu'\hPe_{1+t}=\nu'$. The measure $\nu'$ is therefore invariant for $(\hPe_t)$.

	We can now prove the uniqueness of the invariant measure.
	Let $\tilde\nu$ be any invariant probability measure of $(\hPe_t)$.
	By invariance $\tilde\nu(F)=\tilde\nu(\hPe_{T_k}F)$, and by \eqref{e:ptwise} the integrand converges pointwise to the constant $\nu'(F)$ and is bounded by $1$.
	Dominated convergence gives $\tilde\nu(F)=\nu'(F)$ for every $f$, whence $\tilde\nu=\nu'$. Every limit
	point of $(\nu^\eps_L)_{L\in2\NN}$ is therefore the same measure, which we call $\nu^\eps_\infty$, and
	tightness forces $\nu^\eps_L\Rightarrow\nu^\eps_\infty$. 

	We can now derive the rates.
	Fix $T\ge T_0(f)$ and let $T_k\ge T$. Since $\hPe_{T_k}=\hPe_{T_k-T}\hPe_T$ and $\hPe_{T_k-T}(\nu^\eps_{L(T)}(F))=\nu^\eps_{L(T)}(F)$,
	we have $|\hPe_{T_k}F(0)-\nu^\eps_{L(T)}(F)|=|\hPe_{T_k-T}(\hPe_TF-\nu^\eps_{L(T)}(F))(0)|$. Letting
	$k\to\infty$ and using \eqref{e:ptwise}, we get
	\begin{align*}
		\bigl|\nu^\eps_{L(T)}(F)-\nu^\eps_\infty(F)\bigr| &= \lim_{k\to \infty}\bigl|\nu^\eps_{L(T)}(F)-\hPe_{T_k}F(0)\bigr|\\
		&=\lim_{k\to \infty}\bigl|\hPe_{T_k-T}(\hPe_TF-\nu^\eps_{L(T)}(F))(0)\bigr|\\
		&\le \sup_x\bigl|\hPe_TF(x)-\nu^\eps_{L(T)}(F)\bigr|,
	\end{align*}
	thus
	\begin{equation}\label{e:nurateT}
		\bigl|\nu^\eps_{L(T)}(F)-\nu^\eps_\infty(F)\bigr|
		\ \le\ C_f\,(1+T)^{\frac32\mathsf n}e^{-\varrho_{\mathrm{LS}}T}
		\qquad(T\ge T_0(f)) ,
	\end{equation}
	and adding \eqref{e:nurateT} to \eqref{e:sandwich} gives \eqref{e:mainlattice} with
	$p=\frac32\mathsf n$. Finally, inserting $T\ge((L-2)/\mathsf A)^{1/\mathsf n}$ into \eqref{e:nurateT} and absorbing the
	prefactor into the exponential gives \eqref{e:nurate} with $c=\tfrac12\varrho_{\mathrm{LS}}(2\mathsf A)^{-1/\mathsf n}$.
\end{proof}

\label{ss:continuum}The proposition just proved states exactly the result of Theorem~\ref{t:main}, but at a fixed mesh $\eps$.
The rates in \eqref{e:mainlattice} and \eqref{e:nurate} are uniform in $\eps$. It remains to add
two facts about the continuum: the convergence of the lattice dynamics to the continuum dynamics on a fixed torus by \cite{HaiMat18},
and the construction of the continuum dynamics on $\RR^3$ as the limit of the torus dynamics by \cite{DHYZ25}.

We compare lattice fields with distributions through the extension of
\cite[\S2.4]{MP19}. Let $\psi$ be the smear function constructed there: $\psi$ is smooth, even,
compactly supported, equal to $1$ near the origin, and its translates by $2\pi\ZZ^3$ form a partition
of unity. Let $w\eqdef(2\pi)^{-3}\int\psi(k)e^{\iu k\cdot}\dif k$, an even Schwartz function with
$\int w=1$ and with all moments of order between $1$ and any fixed $r$ vanishing, because $\psi\equiv1$
near $0$. Set $w^\eps\eqdef\eps^{-3}w(\cdot/\eps)$ and
\begin{equation*}
	(\iota_\eps\phi)(x)\ \eqdef\ \eps^3\sum_{z\in\Lat}\phi(z)\,w^\eps(x-z),
	\qquad \phi\colon\Lat\to\RR,\ x\in\RR^3 .
\end{equation*}

\begin{lem}[\cite{MP19}]\label{l:ext}
	The map $\iota_\eps$ satisfies $(\iota_\eps\phi)(z)=\phi(z)$ for $z\in\Lat$.
	For $\alpha\in(-1,0)$ and an admissible polynomial weight $\wp$ there is $C$, independent of $\eps$,
	with $\|\iota_\eps\phi\|_{\cC^\alpha(\wp)}\le C\|\phi\|_{\cC^\alpha(\wp)}$.
	Moreover, for every $f\in C^\infty_c(\RR^3)$ there is $C_f$, independent of $\eps$, with
	\begin{equation}\label{e:pairing}
		\bigl|\scal{f,\iota_\eps\phi}-\scal{f,\phi}_\eps\bigr|\ \le\ C_f\,\eps^{1+\alpha}\,\|\phi\|_{\cC^\alpha(\mathsf w_0)} .
	\end{equation}
\end{lem}
\begin{proof}
	The first two statements are \cite[Lemma~2.24]{MP19}. Since $w$ is even, $\scal{f,\iota_\eps\phi}=\scal{w^\eps*f,\phi}_\eps$,
	so the left-hand side of \eqref{e:pairing} is $|\scal{g_\eps,\phi}_\eps|$ with $g_\eps\eqdef w^\eps*f-f$. As $\int w=1$ and
	the moments of $w$ of order $1,\dots,r$ vanish, Taylor's formula gives $|\d^kg_\eps(x)|\le C\eps^{r+1}\br x^{-N}$ for all
	$k$ and $N$, with $C$ depending on $f$, $k$, $r$ and $N$. Hence $\|\delta_jg_\eps\|_{L^1(\mathsf w_0^{-1})}\le C_f\eps^{r+1}$
	for every $j\le j_\eps$, and by duality
	\begin{equation*}
		\bigl|\scal{g_\eps,\phi}_\eps\bigr|\ \le\ C\sum_{j\le j_\eps}2^{-j\alpha}\bigl\|\delta_jg_\eps\bigr\|_{L^1(\mathsf w_0^{-1})}\,\|\phi\|_{\cC^\alpha(\mathsf w_0)}
		\ \le\ C_f\,\eps^{r+1+\alpha}\,\|\phi\|_{\cC^\alpha(\mathsf w_0)} ,
	\end{equation*}
	which implies \eqref{e:pairing}.
\end{proof}

We now recall the results of \cite{HaiMat18} and \cite{DHYZ25}.

\begin{thm}[{\cite[Theorem~2.5]{DHYZ25}, item~\ref{i:fstorus} from \cite[Theorem~1.1]{HaiMat18}}]\label{t:fullspace}
	Let $\lambda>0$ and $\mu\in\RR$ be arbitrary, let $\kappa=10^{-4}$, and let $\cC^{-\frac12-\kappa}_0(\mathsf w_0)$ be the closure of $C^\infty_c(\RR^3)$ under the norm $\cC^{-\frac12-\kappa}(\mathsf w_0)$.
	Then:
	\begin{enumerate}[label=\textup{(\roman*)},leftmargin=2.6em,itemsep=2pt]
		\item\label{i:fsmarkov} There is a random field $\Phi=\Phi(x;\cdot)$, defined for every
		$x\in\cC^{-\frac12-\kappa}_0(\mathsf w_0)$ and continuous in $x$, such that
		$\hP_tG(x)\eqdef\EE[G(\Phi(x;t))]$ is a Feller Markov semigroup on that space.
		\item\label{i:fstorus} For every $L\in2^{\NN}$ the lattice dynamics on $\LatL$ converges to a
		Markov process $\Phi^L$ on $\cC^{-\frac12-\kappa}(\TT^3_L)$, the solution of \eqref{e:SQ0} on
		$\TT^3_L$ at the mass of Remark~\ref{r:scheme}, whose semigroup has the unique invariant measure $\nu_L$ by \cite{HM18,HSch22}.
		\item\label{i:fsvolume} For every $x\in\cC^{-\frac12-\kappa}_0(\mathsf w_0)$ and $t>0$,
		$\Phi^L(x^L;t)\to\Phi(x;t)$ in probability in $\cC^{-\frac12-\kappa}(\mathsf w_0^{1/2})$ as
		$2^{\NN}\ni L\to\infty$, with $x^L$ the periodisation \eqref{e:periodise}.
		\item\label{i:fseuc} For every $R\in\mathrm O(3)$ and $b\in\RR^3$ the map
		$x\mapsto x(R\,\cdot+b)$ is a bounded bijection of $\cC^{-\frac12-\kappa}_0(\mathsf w_0)$, and
		$\Phi(x(R\,\cdot+b);t)$ has the law of $\Phi(x;t)(R\,\cdot+b)$ for every
		$x\in\cC^{-\frac12-\kappa}_0(\mathsf w_0)$ and $t>0$.
	\end{enumerate}
\end{thm}

By Remark~\ref{r:scheme}, the limit of our torus dynamics has a mass which depends on $L$ through a shift $\delta^0_L$
vanishing as $L\to\infty$, while \ref{i:fsvolume} compares torus and full-space dynamics at the same mass. The following
lemma removes this difference.

\begin{lem}\label{l:massshift}
	Let $(m_L)_{L\in2^{\NN}}\subset\RR$ with $m_L\to0$. Then Theorem~\ref{t:fullspace}\ref{i:fsvolume} holds with $\Phi^L$ the
	torus dynamics at the mass shifted by $m_L$.
\end{lem}

\begin{proof}
	The proof of \cite[Theorem~2.5]{DHYZ25} applies without change. The additional term $-m_L\Phi$ is linear with a
	coefficient bounded uniformly in $L$, so it does not affect the a priori bound \cite[Theorem~A.2]{DHYZ25}, which allows
	linear terms with bounded coefficients. In the fixed point problem \cite[(4.13)]{DHYZ25} it adds the integral of $m_L$
	times the solution, which vanishes as $L\to\infty$. The limit therefore solves \cite[(4.22)]{DHYZ25}, whose solution is
	unique by \cite[(4.23)]{DHYZ25} and \cite[Lemma~4.41]{DHYZ25}.
\end{proof}

\begin{lem}[{\cite[Theorem~1.1]{HaiMat18}}]\label{l:latcont}
	Let $L\in2^{\NN}$, $t>0$ and $f\in C^\infty(\TT^3_L)$. For every $x\in C^\infty(\TT^3_L)$, writing
	$x_\eps$ for its restriction to $\LatL$,
	\begin{equation*}
		\lim_{\eps\downarrow0}\ \EE\bigl[e^{\iu\scal{f,\Xe^L(x_\eps;t)}_\eps}\bigr]\ =\ \EE\bigl[e^{\iu\scal{f,\Phi^L(x;t)}}\bigr].
	\end{equation*}
\end{lem}

The convergence in \cite[Theorem~1.1]{HaiMat18} holds up to the explosion time of the limit, which is infinite
because the solution of \eqref{e:SQ0} on $\TT^3_L$ is global \cite{phi4down}.

We can now prove Theorem~\ref{t:main}.
\begin{proof}[Proof of Theorem~\ref{t:main}]
	Fix $f\in C^\infty_c(\RR^3)$ and write $F_\eps(\phi)\eqdef e^{\iu\scal{f,\phi}_\eps}$ for lattice fields and
	$F(\phi)\eqdef e^{\iu\scal{f,\phi}}$ for distributions. All meshes below are at most the $\eps_0$ of Theorem~\ref{t:lsiintro}. 

	By Lemma~\ref{l:numoments}\ref{i:onestep}--\ref{i:numom}, and for $\nu^\eps_\infty$ by its invariance and Lemma~\ref{l:numoments}\ref{i:onestep} on $\Lat$, the moments of $\|\cdot\|_{\cC^{-\frac12-\frac\kappa2}(\mathsf w_0^{1/2})}$
	under $\nu^\eps_L$, $\nu^\eps_\infty$ and $\Law{\Xe^L(y;t)}$, $t\ge1$, are bounded uniformly in $\eps$, in $L$, in $t$ and in the
	initial condition, and by Lemma~\ref{l:ext} so are those of their images under $\iota_\eps$ in the continuum norm.
	Hence all these families are tight by Lemma~\ref{l:numoments}\ref{i:nutight}, and by \eqref{e:pairing},
	$\EE|F_\eps(\phi)-F(\iota_\eps\phi)|\le C_f\eps^{\frac12-\kappa}$ under each of them, so that limits are indifferent to $F_\eps$ or $F\circ\iota_\eps$.
	We now identify the continuum torus measures. Let $L\in2^{\NN}$ with $L\ge L_{\mathrm{LS}}$, let $g\in C^\infty(\TT^3_L)$, and
	write $G_\eps(\phi)\eqdef e^{\iu\scal{g,\phi}_\eps}$ and $G(\phi)\eqdef e^{\iu\scal{g,\phi}}$. We claim that
	\begin{equation}\label{e:nuLid}
		\nu_L(G)\ =\ \lim_{\eps\downarrow0}\nu^\eps_L(G_\eps) .
	\end{equation}
	Let $x\in C^\infty(\TT^3_L)$, let $x_\eps$ be its restriction to $\LatL$, and let $T\ge1$. By Corollary~\ref{c:entdecay} and
	Pinsker's inequality, $|\Pe_TG_\eps(x_\eps)-\nu^\eps_L(G_\eps)|\le CL^{\frac32}e^{-\varrho_{\mathrm{LS}}(T-1)}$, and
	$\Pe_TG_\eps(x_\eps)\to P^L_TG(x)$ by Lemma~\ref{l:latcont}, with $(P^L_t)$ the semigroup of $\Phi^L$. Hence
	\begin{equation*}
		\limsup_{\eps\downarrow0}\bigl|P^L_TG(x)-\nu^\eps_L(G_\eps)\bigr|\ \le\ C\,L^{\frac32}e^{-\varrho_{\mathrm{LS}}(T-1)} .
	\end{equation*}
	The right-hand side does not depend on $x$ and vanishes as $T\to\infty$, so the limit $\ell\eqdef\lim_{\eps\downarrow0}\nu^\eps_L(G_\eps)$
	exists and $|P^L_TG(x)-\ell|\le CL^{\frac32}e^{-\varrho_{\mathrm{LS}}(T-1)}$ for every smooth $x$. The map $x\mapsto P^L_TG(x)$ is
	continuous on $\cC^{-\frac12-\kappa}(\TT^3_L)$ \cite[Theorem~2.2]{DHYZ25}, so the bound extends to the closure of $C^\infty(\TT^3_L)$
	in that space. This closure carries $\nu_L=\nu_LP^L_1$, since the solution at a positive time takes values in
	$\cC^{-\frac12-\frac\kappa2}(\TT^3_L)$. Integrating against $\nu_L$ and letting $T\to\infty$ gives $\ell=\nu_L(G)$, which is \eqref{e:nuLid}.

	By \eqref{e:nuLid} and the tightness above, $(\iota_\eps)_*\nu^\eps_L\Rightarrow\nu_L$ as $\eps\downarrow0$ for $L\ge L_{\mathrm{LS}}$.
	The moment bounds therefore pass to $\nu_L$, by the lower semicontinuity of the norm, so that $(\nu_L)_{L\ge L_{\mathrm{LS}}}$ is
	tight on $\cC^{-\frac12-\kappa}_0(\mathsf w_0)$, by the compact embedding of
	$\cC^{-\frac12-\frac\kappa2}(\mathsf w_0^{1/2})$ into $\cC^{-\frac12-\kappa}_0(\mathsf w_0)$.

	We can now prove the rate of convergence.
	Let $L,L'\in2^{\NN}$ with $L,L'\ge L_1(f)$.
	By \eqref{e:nuLid}, $\nu_L(F)=\lim_{\eps\downarrow0}\nu^\eps_L(F_\eps)$, and by \eqref{e:nurate}, uniform in $\eps$,
	\begin{equ}
		\bigl|\nu_L(F)-\nu_{L'}(F)\bigr|\ \le\ \sup_\eps\Bigl(\bigl|\nu^\eps_L(F_\eps)-\nu^\eps_\infty(F_\eps)\bigr|+\bigl|\nu^\eps_\infty(F_\eps)-\nu^\eps_{L'}(F_\eps)\bigr|\Bigr)
		\ \le\ 2C\exp\bigl(-c\,(L\wedge L')^{1/\mathsf n}\bigr) .
	\end{equ}
	So $\nu_L(F)$ is Cauchy, hence $\nu_L\Rightarrow\nu_\infty$ for a probability measure $\nu_\infty$, with $|\nu_L(F)-\nu_\infty(F)|\le2C\exp(-cL^{1/\mathsf n})$.
	Moreover, for every $L\in2^{\NN}$,
	\begin{equ}
		\limsup_{\eps\downarrow0}\bigl|\nu^\eps_\infty(F_\eps)-\nu_\infty(F)\bigr|
		\ \le\ \sup_\eps\bigl|\nu^\eps_\infty(F_\eps)-\nu^\eps_L(F_\eps)\bigr|+\lim_{\eps\downarrow0}\bigl|\nu^\eps_L(F_\eps)-\nu_L(F)\bigr|+\bigl|\nu_L(F)-\nu_\infty(F)\bigr| ,
	\end{equ}
	which is at most $3C\exp(-cL^{1/\mathsf n})$, so that, letting $L\to\infty$ and using the tightness of $((\iota_\eps)_*\nu^\eps_\infty)_\eps$,
	$(\iota_\eps)_*\nu^\eps_\infty\Rightarrow\nu_\infty$. The same computation
	gives $(\iota_\eps)_*\nu^\eps_L\Rightarrow\nu_\infty$ as $\eps\downarrow0$ and $L\to\infty$ in any manner.

	What we have just proven can be visualised with the following diagram:
	
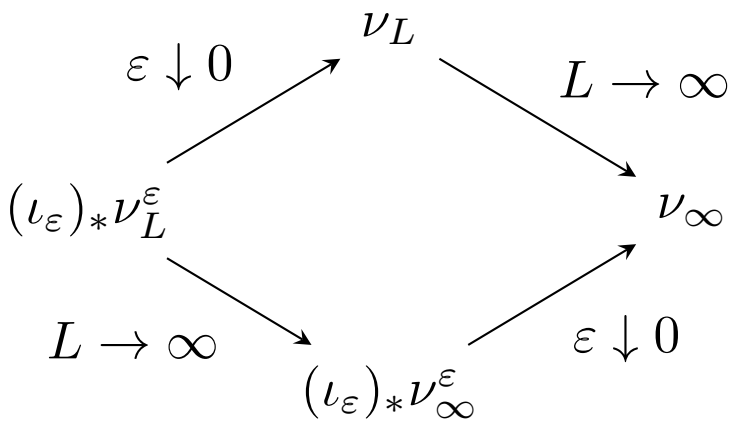
\begin{equ}
		\begin{tikzpicture}[>=stealth,every node/.style={font=\small},baseline=(c.base)]
			\node (a) at (0,0) {$(\iota_\eps)_*\nu^\eps_L$};
			\node (b) at (2,1.2) {$\nu_L$};
			\node (c) at (4,0) {$\nu_\infty$};
			\node (d) at (2,-1.2) {$(\iota_\eps)_*\nu^\eps_\infty$};
			\draw[->] (a) -- node[above left] {$\eps\downarrow0$} (b);
			\draw[->] (b) -- node[above right] {$L\to\infty$} (c);
			\draw[->] (a) -- node[below left] {$L\to\infty$} (d);
			\draw[->] (d) -- node[below right] {$\eps\downarrow0$} (c);
		\end{tikzpicture}
	\end{equ}

	Now the mesh is sent to zero first, at fixed side $L$, where \cite{HaiMat18} applies, then $L\to\infty$, where \cite{DHYZ25} applies.
	Let $x\in C^\infty_c(\RR^3)$, $T\ge T_0(f)$,
	and let $L\in2^{\NN}$ be so large that $L\ge C_0(1+T)$, $\supp f\subset B_{L/32}$ and $\supp x\subset B_{9L/20}$,
	so that the periodisation $x^L$ of \eqref{e:periodise} is the $L$-periodic extension of $x$. Let $y_\eps$ be the
	restriction of $x^L$ to $\LatL$. By Theorem~\ref{t:speedintro}\ref{i:speedintroB} with $y=y_\eps$, and by the
	Markov property of the dynamics on $\Lat$ at time $1$,
	\begin{equ}
		\Bigl|\EE F_\eps\bigl(\Xe^L(y_\eps;1+T)\bigr)-\EE\bigl[\hPe_TF_\eps\bigl(\Xe^L(y_\eps;1)\bigr)\bigr]\Bigr|
		\ \le\ C\,\|f\|_{\bB^1_2}\,e^{\mathsf rT^{\mathsf n}}e^{-\mathsf cL} ,
	\end{equ}
	and by \eqref{e:mainlattice}, which is uniform in the initial condition,
	$|\hPe_TF_\eps(z)-\nu^\eps_\infty(F_\eps)|\le C(1+T)^pe^{-\varrho_{\mathrm{LS}}T}$ for every $z$. Hence
	\begin{equ}
		\bigl|\Pe_{1+T}F_\eps(y_\eps)-\nu^\eps_\infty(F_\eps)\bigr|
		\ \le\ C\,\|f\|_{\bB^1_2}\,e^{\mathsf rT^{\mathsf n}}e^{-\mathsf cL}+C\,(1+T)^pe^{-\varrho_{\mathrm{LS}}T} ,
	\end{equ}
	with constants independent of $\eps$ and of $L$, $\Pe$ being the semigroup on $\LatL$.
	We now let $\eps\downarrow0$ at fixed $L$ and then take the limit $L \to \infty$. By Lemma~\ref{l:latcont}, Theorem~\ref{t:fullspace}\ref{i:fsvolume} and Lemma~\ref{l:massshift} we get
	\begin{equation}\label{e:mainsmooth}
		\bigl|\hP_{1+T}F(x)-\nu_\infty(F)\bigr|\ \le\ C\,(1+T)^pe^{-\varrho_{\mathrm{LS}}T}\qquad(x\in C^\infty_c(\RR^3),\ T\ge T_0(f)),
	\end{equation}
	which is \eqref{e:main} up to the shift of the time by $1$, absorbed in the constants.
	By the continuity of $x\mapsto\hP_TF(x)$ (Theorem~\ref{t:fullspace}\ref{i:fsmarkov}) and the density of $C^\infty_c(\RR^3)$ in $\cC^{-\frac12-\kappa}_0(\mathsf w_0)$,
	we have that \eqref{e:mainsmooth} holds for every $x \in \cC^{-\frac12-\kappa}_0(\mathsf w_0)$.
	
	We still need to prove that $\nu_\infty$ is invariant for $(\hP_t)$.
	We first prove that $\{\Law{\Phi(0;t)}\}_{t\ge1}$ is tight.
	To this end, we note that the moment bounds above for $\Xe^L(0;t)$, uniform in $t\ge1$, pass to $\Phi^L(0;t)$ by Lemma~\ref{l:latcont}, and to $\Phi(0;t)$ by
	Theorem~\ref{t:fullspace}\ref{i:fsvolume}, Lemma~\ref{l:massshift} and Fatou's lemma, the norm being lower semicontinuous along these
	convergences. As for $\nu_L$ above, \eqref{e:mainsmooth} at
	$x=0$ then gives $\Phi(0;T)\Rightarrow\nu_\infty$ as $T\to\infty$.
	For $G$ bounded and continuous and $s>0$, $\hP_sG$ is bounded and continuous by Theorem~\ref{t:fullspace}\ref{i:fsmarkov},
	so using \eqref{e:mainsmooth} we have
	\begin{equ}
		\nu_\infty(\hP_sG)=\lim_T\EE[\hP_sG(\Phi(0;T))]=\lim_T\EE[G(\Phi(0;T+s))]=\nu_\infty(G) ,
	\end{equ}
	thus $\nu_\infty$ is invariant. 
	
	We conclude by proving that $\nu_\infty$ is the unique invariant measure.
	If $\tilde\nu$ is any invariant probability measure, then $\tilde\nu(F)=\tilde\nu(\hP_TF)\to\nu_\infty(F)$ as $T\to\infty$, by \eqref{e:mainsmooth}, so $\tilde\nu=\nu_\infty$.
\end{proof}

\subsection{The Osterwalder-Schrader axioms}\label{ss:OS}

In the spirit of stochastic quantisation, to conclude the construction of the quantum field theory we need to prove that
the measure \eqref{e:formal}, which we have just constructed as invariant measure of $(\hP_t)$, satisfies the axioms of Osterwalder and Schrader \cite{OS73,OS75}.
These axioms are conditions on the Schwinger functions of a Euclidean field theory, the moments of the measure, under which a relativistic quantum field theory can be reconstructed from them.
These are a regularity bound, invariance under the Euclidean group, reflection positivity, symmetry and clustering.
For $\Phi^4_3$ they were first established at weak coupling, by the expansions of \cite{FO,MS76}.
Hairer and Steele in \cite{HS22} proved the quartic exponential tails suggested by \eqref{e:formal}.
Albeverio and Kusuoka in \cite{AK25} constructed a rotation invariant and reflection positive limit from rotation invariant cut-offs, with translation invariance left open.
Duch, Hairer, Yi and Zhao obtained all the axioms for $\lambda\le\lambda_\star$ from the contraction of their dynamics (\cite[Theorem~2.18]{DHYZ25}).
Theorem~\ref{t:main} supplies rotation invariance and clustering in the whole high-temperature phase.
We follow the same proofs as in \cite{DHYZ25} to prove rotation invariance and clustering; the main difference is that the decay of entropy given by \ref{i:A}
and the propagation estimates of Section~\ref{s:speed} replace the contraction of the linearised flow of \cite{DHYZ25}.
The clustering is exponential, because the propagation estimate for the tilted dynamics has a linear light cone (Lemma~\ref{l:tiltspeed}),
and the clustering gives a mass gap for the reconstructed quantum field theory.
We can now state the result.

\begin{thm}\label{t:OS}
	Fix $\lambda>0$ and $\mu>\mu_c(\lambda)$, and let $\nu_\infty$ be the measure of Theorem~\ref{t:main}. Then:
	\begin{enumerate}[label=\textup{(\roman*)},leftmargin=2.6em,itemsep=2pt]
		\item\label{i:OSeuc} $\nu_\infty$ is invariant under $\phi\mapsto\phi(R\,\cdot+b)$ for all
		$R\in\mathrm O(3)$ and $b\in\RR^3$.
		\item\label{i:OSclus} For every $F_0\ge1$ there is $c(F_0)>0$ such that for all
		$f,g\in C^\infty_c(\RR^3)$ with $\|f\|_{L^\infty}\le F_0$ there is $C<\infty$ such that, with
		$g_a\eqdef g(\cdot-a)$, for every $a\in\RR^3$
		\begin{equation}\label{e:cluster}
			\Bigl|\nu_\infty\bigl(e^{\iu\scal{f+g_a,\cdot}}\bigr)
			-\nu_\infty\bigl(e^{\iu\scal{f,\cdot}}\bigr)\,\nu_\infty\bigl(e^{\iu\scal{g,\cdot}}\bigr)\Bigr|
			\ \le\ C\,e^{-c(F_0)|a|} .
		\end{equation}
	\end{enumerate}
\end{thm}

Item \ref{i:OSclus} is the cluster property of \cite{OS73}, at an exponential rate which depends on
$f$ only through $\|f\|_{L^\infty}$ and not on $g$ or on the supports. Through the reconstruction of
Osterwalder and Schrader it gives a mass gap, Corollary~\ref{c:gap}.

Item \ref{i:OSeuc} follows from the uniqueness in Theorem~\ref{t:main} and the Euclidean covariance of the dynamics.
For \ref{i:OSclus} we reduce the left-hand side of \eqref{e:cluster} to covariances $\mathrm{Cov}(e^H,V_a)$, with $e^H$
a positive bounded function of $\scal{f,\cdot}$ and $V_a$ a bounded function of $\scal{g_a,\cdot}$, and we write such a
covariance as the difference between the expectations of $V_a$ under $\nu^\eps_L$ tilted by $e^H$ and under
$\nu^\eps_L$. Running the dynamics tilted by $H$ and the untilted one from the tilted measure up to a time $T$
splits this difference into two terms. The first compares the two dynamics near $a$: the tilt acts near $\supp f$,
and by the linear light cone of Lemma~\ref{l:tiltspeed} its effect at distance $|a|$ is at most
$e^{\mathsf rT-\gamma|a|/2}$. The second is the distance at time $T$ from $\nu^\eps_L$ of the untilted dynamics
started from the tilted measure, at most $e^{-\varrho_{\mathrm{LS}}T}$ by \ref{i:A}, the tilted measure having
relative entropy at most $\log3$. Both bounds are uniform in $\eps$ and $L$, so they pass to $\nu_\infty$ by
Theorem~\ref{t:main}, and $T$ proportional to $|a|$ gives \eqref{e:cluster}.

\begin{proof}
	We first prove \ref{i:OSeuc}. Write $\phi_{R,b}\eqdef\phi(R\,\cdot+b)$. By
	Theorem~\ref{t:fullspace}\ref{i:fseuc} the image of $\nu_\infty$ under $\phi\mapsto\phi_{R,b}$ is invariant for
	$(\hP_t)$, so it is $\nu_\infty$ by Theorem~\ref{t:main}, which is \ref{i:OSeuc}.

	We now prove \ref{i:OSclus}, following the proof of \cite[Theorem~2.18]{DHYZ25}. We first reduce
	\eqref{e:cluster} to the covariance of a tilt and a bounded function. Fix
	$F_0\ge1$ and $f,g\in C^\infty_c(\RR^3)$ with $\|f\|_{L^\infty}\le F_0$, and fix $R\ge1$ with
	$\supp f\cup\supp g\subset B_R$.
	By \ref{i:OSeuc}, $\nu_\infty(e^{\iu\scal{g_a,\cdot}})=\nu_\infty(e^{\iu\scal{g,\cdot}})$, so that
	the left-hand side of \eqref{e:cluster} is
	$|\mathrm{Cov}_{\nu_\infty}(e^{\iu\scal{f,\cdot}},e^{\iu\scal{g_a,\cdot}})|$. Expanding
	$e^{\iu x}=\cos x+\iu\sin x$ in both arguments, it is at most the sum of the four quantities
	$|\mathrm{Cov}_{\nu_\infty}(u(\scal{f,\cdot}),v(\scal{g_a,\cdot}))|$ with $u,v\in\{\cos,\sin\}$.
	We fix $u$ and $v$ and define, on lattice fields,
	\begin{equation}\label{e:OStilt}
		h\eqdef\log(2+u),
		\qquad
		H(\phi)\eqdef h\bigl(\scal{f,\phi}_\eps\bigr),
		\qquad
		V_a(\phi)\eqdef v\bigl(\scal{g_a,\phi}_\eps\bigr),
	\end{equation}
	so that $e^H=2+u(\scal{f,\cdot}_\eps)$ takes values in $[1,3]$ and $|h'|=|u'|/(2+u)\le1$. For
	$\eps\in\Meshes$ and $L\in2\NN$ let $\nu^{H}_{L}\eqdef e^H\nu^\eps_L/\nu^\eps_L(e^H)$, the mesh being
	fixed until the limit $\eps\downarrow0$ below. Then
	\begin{equation}\label{e:OScov}
		\mathrm{Cov}_{\nu^\eps_L}\bigl(e^H,V_a\bigr)
		\ =\ \nu^\eps_L\bigl(e^HV_a\bigr)-\nu^\eps_L\bigl(e^H\bigr)\,\nu^\eps_L(V_a)
		\ =\ \nu^\eps_L\bigl(e^H\bigr)\bigl(\nu^H_L(V_a)-\nu^\eps_L(V_a)\bigr),
		\qquad
		\nu^\eps_L\bigl(e^H\bigr)\le3 .
	\end{equation}

	We now introduce the tilted dynamics and split the covariance. Let $\Xe^{L,H}$ be the solution of \eqref{e:SQ} with the drift
	$DH(\Xe)\dif t$ of \eqref{e:Hdrift} added, $DH(\phi)=h'(\scal{f,\phi}_\eps)f$ being the gradient of $H$ in
	$(\HsL,\scal{\cdot,\cdot}_\eps)$, and let $(P^{\eps,H}_t)$ be its semigroup. The tilted equation is again a
	finite-dimensional gradient system, with potential $V_{\eps,L}-H$ and it is reversible with respect to $\nu^H_L$, which is therefore invariant for $(P^{\eps,H}_t)$. 

	Let $z$ be independent of the noise with law $\nu^H_L$, and let $\Xe^L(z;\cdot)$ and $\Xe^{L,H}(z;\cdot)$ be
	driven by the same noise. By the invariance of $\nu^H_L$ under $(P^{\eps,H}_t)$, for every $T\ge1$,
	\begin{equation}\label{e:OSsplit}
		\nu^H_L(V_a)-\nu^\eps_L(V_a)
		\ =\ \EE\bigl[V_a\bigl(\Xe^{L,H}(z;T)\bigr)-V_a\bigl(\Xe^L(z;T)\bigr)\bigr]
		+\bigl(\nu^H_L\Pe_T(V_a)-\nu^\eps_L(V_a)\bigr) .
	\end{equation}
	The second term is where \ref{i:A} enters. Since $1\le e^H\le3$,
	\[
		\Ent\bigl(\nu^H_L\,\big\|\,\nu^\eps_L\bigr)
		\ =\ \int\log\frac{e^H}{\nu^\eps_L(e^H)}\,\dif\nu^H_L\ \le\ \log3 ,
	\]
	so that by Theorem~\ref{t:entropy} and Theorem~\ref{t:lsiintro}, uniformly in $L\ge L_{\mathrm{LS}}$ and $\eps$,
	\[
		\bigl|\nu^H_L\Pe_T(V_a)-\nu^\eps_L(V_a)\bigr|
		\ \le\ \bigl\|\nu^H_L\Pe_T-\nu^\eps_L\bigr\|_{\mathrm{TV}}
		\ \le\ \sqrt{2\log3}\;e^{-\varrho_{\mathrm{LS}}T} .
	\]
	For the first term let $L\ge8R\vee4|a|_\infty$. Conditionally on $z$,
	Lemma~\ref{l:tiltspeed} bounds $\EE|\scal{g_a,\Xe^{L,H}(T)-\Xe^L(T)}_\eps|$ uniformly in $\eps$, and
	$|V_a(\phi)-V_a(\phi')|\le2\wedge|\scal{g_a,\phi-\phi'}_\eps|$, so that
	\[
		\bigl|\EE\bigl[V_a\bigl(\Xe^{L,H}(z;T)\bigr)-V_a\bigl(\Xe^L(z;T)\bigr)\bigr]\bigr|
		\ \le\ C\,\|g\|_{L^\infty}\,e^{\mathsf rT}\,e^{-\gamma|a|/2} ,
	\]
	with $C$ and $\mathsf r$ those of Lemma~\ref{l:tiltspeed} at $F_0$. Inserting the two bounds into
	\eqref{e:OSsplit} and \eqref{e:OScov},
	\begin{equation}\label{e:OSvol}
		\bigl|\mathrm{Cov}_{\nu^\eps_L}\bigl(e^H,V_a\bigr)\bigr|
		\ \le\ 3C\,\|g\|_{L^\infty}\,e^{\mathsf rT}\,e^{-\gamma|a|/2}
		+3\sqrt{2\log3}\;e^{-\varrho_{\mathrm{LS}}T} .
	\end{equation}

	It remains to remove the regularisation and to choose $T$. The right-hand side of \eqref{e:OSvol}
	depends neither on $L$ nor on $\eps$. By Theorem~\ref{t:main}, $(\iota_\eps)_*\nu^\eps_L\Rightarrow\nu_\infty$ as
	$\eps\downarrow0$ and $L\to\infty$, $e^H$ and $V_a$ are bounded and continuous, and by \eqref{e:pairing} and
	the moment bounds at the beginning of its proof the lattice pairings in \eqref{e:OStilt} may be replaced by the continuum ones up to
	an error which vanishes as $\eps\downarrow0$, uniformly in $L$, so that \eqref{e:OSvol} holds for $\nu_\infty$, with
	$H(\phi)=h(\scal{f,\phi})$ and $V_a(\phi)=v(\scal{g_a,\phi})$. For $|a|\ge4\mathsf r/\gamma$ we choose
	$T\eqdef\gamma|a|/(4\mathsf r)\ge1$, for which $\mathsf rT-\gamma|a|/2=-\gamma|a|/4$, and \eqref{e:OSvol}
	becomes
	\[
		\bigl|\mathrm{Cov}_{\nu_\infty}\bigl(e^H,V_a\bigr)\bigr|
		\ \le\ C\Bigl(e^{-\gamma|a|/4}+e^{-\varrho_{\mathrm{LS}}\gamma|a|/(4\mathsf r)}\Bigr)
		\ \le\ C\,e^{-c(F_0)|a|},
		\qquad
		c(F_0)\eqdef\frac\gamma4\Bigl(1\wedge\frac{\varrho_{\mathrm{LS}}}{\mathsf r}\Bigr) .
	\]
	For $|a|<4\mathsf r/\gamma$ the covariance is at most $2\le2e^{4c(F_0)\mathsf r/\gamma}e^{-c(F_0)|a|}$.
	Summing over $u,v\in\{\cos,\sin\}$ gives \eqref{e:cluster}.
\end{proof}
The density argument in the proof of Corollary~\ref{c:gap} below needs exponential moments of $\nu_\infty$. A linear tilt of
the measure is a bounded forcing of the dynamics, so they follow from the coming down from infinity.

\begin{lem}\label{l:expmom}
	Let $f\in C^\infty_c(\RR^3)$. There is $C_f<\infty$ such that for every $\vartheta\in\RR$, every $\eps\in\Meshes$ and every
	$L\in2\NN$ with $\supp f\subset Q_L$,
	\begin{equation}\label{e:expmom}
		\log\nu^\eps_L\bigl(e^{\vartheta\scal{f,\cdot}_\eps}\bigr)\ \le\ C_f\bigl(|\vartheta|+|\vartheta|^{1+\mathsf p/3}\bigr) ,
	\end{equation}
	with $\mathsf p\le4$ the exponent \eqref{e:pcdi}. If $\mu>\mu_c(\lambda)$, the same bound holds for $\nu_\infty$ and $\scal{f,\cdot}$.
\end{lem}

\begin{proof}
	At fixed $\eps$ and $L$ the function $Z(\vartheta)\eqdef\nu^\eps_L(e^{\vartheta\scal{f,\cdot}_\eps})$ is finite and smooth, $Z(0)=1$, and
	\begin{equation*}
		(\log Z)'(\vartheta)\ =\ \nu^\vartheta\bigl(\scal{f,\cdot}_\eps\bigr),
		\qquad
		\nu^\vartheta\ \eqdef\ \frac{e^{\vartheta\scal{f,\cdot}_\eps}}{Z(\vartheta)}\,\nu^\eps_L .
	\end{equation*}
	As for the tilted dynamics in the proof of Theorem~\ref{t:OS}, $\nu^\vartheta$ is reversible for \eqref{e:SQ} with the drift
	$\vartheta f\dif t$ added, the gradient of $\vartheta\scal{f,\cdot}_\eps$ in $(\HsL,\scal{\cdot,\cdot}_\eps)$. Let $X^\vartheta$ be this
	dynamics started from $\nu^\vartheta$, so that $X^\vartheta(1)$ has law $\nu^\vartheta$. This is the setting of Lemma~\ref{l:cdieq} with
	$\mathsf f=\vartheta f$ and $\mathsf F=|\vartheta|\|f\|_{L^\infty}$, so by \eqref{e:DPD} at $s=0$ and Proposition~\ref{p:cdiforce} at
	$t=1$ and $c=0$,
	\begin{equation*}
		\bigl|\scal{f,X^\vartheta(1)}_\eps\bigr|\ \le\ \bigl|\scal{f,\<1>_0(1)}_\eps\bigr|+\lambda\bigl|\scal{f,\<30>_0(1)}_\eps\bigr|
		+C\,\bigl\|f\,\mathsf w^{-\mathsf p}\bigr\|_{L^1}\bigl(1\vee\fM^{L}_{0,1}\vee\mathsf F^{\frac13}\bigr)^{\mathsf p} .
	\end{equation*}
	The trees do not depend on $\vartheta$, and by duality and Proposition~\ref{p:Mtorus} the expectation of the right-hand side
	is at most $C_f(1+|\vartheta|^{\mathsf p/3})$. Hence $|(\log Z)'(\vartheta)|\le C_f(1+|\vartheta|^{\mathsf p/3})$, and integrating
	from $0$ gives \eqref{e:expmom}.

	For $\nu_\infty$ let $N<\infty$. The functional $\phi\mapsto e^{\vartheta\scal{f,\phi}}\wedge N$ is bounded and continuous, so by
	Theorem~\ref{t:main} its integral against $\nu_\infty$ is the limit of its integrals against $(\iota_\eps)_*\nu^\eps_L$. By
	\eqref{e:pairing} and Lemma~\ref{l:numoments} we can replace $\scal{f,\iota_\eps\cdot}$ by $\scal{f,\cdot}_\eps$ in these
	integrals, which are then at most the bound \eqref{e:expmom}, and we conclude by monotone convergence in $N$.
\end{proof}

We can now state and prove the mass gap property.
The torus measures $\nu_L$ are reflection positive for every $\lambda>0$ \cite[Lemma~2.19]{DHYZ25}: the mass is fixed
there, but a change of $\mu$ multiplies the lattice measures by $\exp(-c\,\eps^3\sum_z\phi(z)^2)$, which preserves
reflection positivity. Hence so is their
limit $\nu_\infty$, which therefore admits the reconstruction of Osterwalder and Schrader. The gap needs a decay rate
uniform on a dense subspace of the reconstructed Hilbert space, whereas the rate $c(F_0)$ in \eqref{e:cluster}
depends on $\|f\|_{L^\infty}$.
\begin{cor}\label{c:gap}
	Let $\mathbb H\ge0$ be the Hamiltonian of the Osterwalder-Schrader reconstruction of $\nu_\infty$ with respect to
	the reflection $x\mapsto(-x_1,x_2,x_3)$, recalled in the proof, acting on the Hilbert space $\mathscr H$ with vacuum
	$\Omega$. Then the spectrum of $\mathbb H$ on $\Omega^\perp$ is contained in $[c(1),\infty)$, with $c(1)$ the rate
	of Theorem~\ref{t:OS}\ref{i:OSclus} at $F_0=1$. In particular the kernel of $\mathbb H$ is spanned by $\Omega$.
\end{cor}

Reflection positivity makes
$(F,G)\mapsto\nu_\infty(\overline{F(\check\phi)}G(\phi))$ a scalar product on functionals of the field in $\{x_1>0\}$,
the Euclidean time translations become a semigroup $e^{-t\mathbb H}$, and its matrix elements are covariances of
$\nu_\infty$, which decay at the rate $c(1)$ by \eqref{e:cluster} when $\|f\|_{L^\infty}\le1$. The spectral theorem turns
this decay into the gap once the corresponding vectors are dense, which follows from the exponential moments of Lemma~\ref{l:expmom}.

\begin{proof}
	We first recall the reflection positivity of $\nu_\infty$. Let $f_1,\dots,f_m\in C^\infty_c(\RR^3)$ be real and
	supported in $\{x_1>0\}$, and $c_1,\dots,c_m\in\CC$. For $L$ large the integral of
	$\overline{F(\check\phi)}F(\phi)$, $F=\sum_jc_je^{\iu\scal{f_j,\cdot}}$, against $\nu_L$ is non-negative by
	\cite[Lemma~2.19]{DHYZ25}. It is a finite linear combination of characteristic functionals of $\nu_L$, which converge
	to those of $\nu_\infty$ by Theorem~\ref{t:main}, so that
	\begin{equation}\label{e:OSrp}
		\int\overline{F(\check\phi)}\,F(\phi)\,\nu_\infty(\dif\phi)\ \ge\ 0 ,
		\qquad F=\sum_jc_je^{\iu\scal{f_j,\cdot}} ,
	\end{equation}
	where $\check f(x)\eqdef f(-x_1,x_2,x_3)$ and $\scal{f,\check\phi}\eqdef\scal{\check f,\phi}$.

	We now recall the reconstruction. Let $\mathcal E_+$ be the span of the $e^{\iu\scal{f,\cdot}}$ with $f\in C^\infty_c(\RR^3)$ real and supported in
	$\{x_1>0\}$, and $F^\vee(\phi)\eqdef\overline{F(\check\phi)}$. By \eqref{e:OSrp},
	$\scal{F,G}_{\mathscr H}\eqdef\nu_\infty(F^\vee G)$ is positive semi-definite on $\mathcal E_+$; $\mathscr H$ is the
	completion of $\mathcal E_+$ modulo null vectors and $\Omega\eqdef[1]$. By the reconstruction of
	\cite[\S6.1]{GJbook} and Theorem~\ref{t:OS}\ref{i:OSeuc}, the Euclidean time translation
	$[G]\mapsto[G_t]$, $G_t(\phi)\eqdef G(\phi(\cdot+te_1))$, $t\ge0$, extends to a strongly continuous contraction semigroup
	$e^{-t\mathbb H}$, with $\mathbb H\ge0$ self-adjoint and $\mathbb H\Omega=0$, and for $F,G\in\mathcal E_+$
	\begin{equation*}
		\scal{[F],e^{-t\mathbb H}[G]}_{\mathscr H}-\scal{[F],\Omega}_{\mathscr H}\scal{\Omega,[G]}_{\mathscr H}
		\ =\ \mathrm{Cov}_{\nu_\infty}\bigl(F^\vee,G_t\bigr) .
	\end{equation*}
	For $F=e^{\iu\scal{f,\cdot}}$ and $G=e^{\iu\scal{g,\cdot}}$ with $\|f\|_{L^\infty}\le1$ this is the left-hand
	side of \eqref{e:cluster} with $f$ replaced by $-\check f$ and $a=te_1$, hence at most $C_{f,g}e^{-c(1)t}$. The
	passage from such a bound to a gap is standard: if $\scal{\psi,e^{-t\mathbb H}\psi}_{\mathscr H}\le C_\psi e^{-c(1)t}$
	on a dense subset of $\Omega^\perp$, the spectral theorem gives $\one_{[0,c(1))}(\mathbb H)=0$ on $\Omega^\perp$. Since
	the rate in Theorem~\ref{t:OS}\ref{i:OSclus} depends on $\|f\|_{L^\infty}$, it remains to show that the
	$e^{\iu\scal{f,\cdot}}\in\mathcal E_+$ with $\|f\|_{L^\infty}\le1$ span a dense subspace of $\mathscr H$. Since
	$\|[F]\|_{\mathscr H}\le\|F\|_{L^2(\nu_\infty)}$, it suffices to approximate $e^{\iu X}$, $X\eqdef\scal{f,\cdot}$, in
	$L^2(\nu_\infty)$. By Lemma~\ref{l:expmom}, $e^{K|X|}\in L^2(\nu_\infty)$ for every $K$, so $\zeta\mapsto e^{\iu\zeta X}$ is entire with
	values in $L^2(\nu_\infty)$. A vector orthogonal to $e^{\iu\zeta X}$ for real $|\zeta|\le1/\|f\|_{L^\infty}$ is
	then orthogonal to it for every $\zeta$, in particular to $e^{\iu X}$.
\end{proof}

\subsection{Main technical differences from \texorpdfstring{\cite{BDW25}}{[BDW25]}}\label{ss:ideas}
As we said above, our method is the one used in \cite{BDW25}. We now explain the main technical difference from their paper,
which is also the reason why their argument cannot be applied directly in $d=3$.
The result of Theorem~\ref{t:entropy} is needed to obtain a finite relative entropy, from which the log-Sobolev inequality contracts the transition probabilities to the invariant measure.
Its analogue in $d=2$ is \cite[Theorem~3.3]{BDW25}, and it is based on the time-shifted Girsanov method of \cite{MS05}.
This method consists in building a process whose path law on $[0,T]$ is $\tilde Q_T$, such that its marginal at time $T$ coincides with the one of the $\Phi_2^4$ dynamics,
but keeping the path law absolutely continuous with respect to the underlying Ornstein-Uhlenbeck process (call $Q_T^0$ the path law of the latter and $m_t^0$ its marginal at time $t$), getting the following bound
\[
	\Ent\bigl(\Law{\Phi^4_2(T)}\,\big\|\,m_T^0\bigr) \le \Ent\bigl(\tilde Q_T\,\big\|\,Q_T^0\bigr) < \infty.
\]
Given this bound, the bound on $\Ent\bigl(\Law{\Phi^4_2(T)}\,\big\|\,\nu_L\bigr)$ follows from
\[
	\frac{d\Law{\Phi^4_2(T)}}{d\nu_L} = \frac{d\Law{\Phi^4_2(T)}}{dm^0_T}\frac{dm^0_T}{dm^0_\infty}\frac{dm^0_\infty}{d\nu_L},
\]
where $m^0_\infty$ is the GFF with covariance $(1-\Delta)^{-1}$.
This route is ruled out in $d=3$. Indeed, by \cite{BG21} we know that $\nu_L \perp m_\infty^0$.
A method to bound the entropy cannot be based on the mutual absolute continuity of the $\Phi^4$ measure and the underlying GFF.
The method developed in \S\ref{s:entropy} is based on the log-Harnack inequality, which is not new but,
to the best of our knowledge, has not been used to bound relative entropies for singular SPDEs.

The goal of Section~\ref{s:entropy} is to derive a bound of the type
\begin{equation*}
	\Pe_T(\log\varphi)(x)-\log\bigl(\Pe_T\varphi\bigr)(y)\ \le\ F(T),
\end{equation*}
where the right-hand side is uniform in $\varphi$ and in the initial conditions $x,y$.
Together with the variational characterisation of the relative entropy, this implies
\[
	\Ent\bigl(\Pe_T(x)\,\big\|\,\Pe_T(y)\bigr) \le F(T).
\]
The result obtained is
\begin{equation*}
	\Ent\bigl(\Pe_T(x)\,\big\|\,\Pe_T(y)\bigr)\ \le\ \frac1{4T^2}\int_0^T\gamma^\eps_{x-y}(t)\,\dif t,
	\quad
	\gamma^\eps_h(t)\ \eqdef\ \sup_{u\in[x,y]}\EE\Bigl[\bigl\|\Je_{0,t}h\bigr\|_\eps^2\Bigm|\Xe(0)=u\Bigr],
\end{equation*}
where $J_{0,t}^\eps h$ is the solution of the linearised dynamics started at $h$. This bound depends on $x-y$. The restart at time $\frac12$ and the coming down from infinity make it at most $CL^3$ at $T=1$, uniformly in $x$ and $y$.
The equation for $J_{0,t}^\eps h$ is a parabolic Anderson model with a potential of regularity $-1-\kappa$, making it a singular equation.
We develop the solution theory in \S\ref{s:prop} following the one of \cite{DHYZ25}, with the main, but not unique,
difference in the way we treat the singularity: we use paracontrolled calculus while they use a trick from \cite{HairerLabbePAM2}.

For their propagation speed estimate, \cite[\S4.2]{BDW25} study the linearised dynamics via a Feynman-Kac representation,
applying It\^o's formula to a backward heat equation solution to rewrite the integral of the mollified potential along Brownian paths as smoother terms and a martingale, which they absorb by a Girsanov change of measure.
This approach comes from \cite{KPvZ22}.

The other technical difference from \cite{BDW25} is that we develop the whole argument on the lattice, while they work in the continuum with the use of a mollification.
At fixed mesh and volume, the dynamics is a finite-dimensional SDE. This setting lets us apply the log-Sobolev inequality of
\cite{BD24} and carry out the log-Harnack calculation directly. The price we pay is that we must prove coming down from
infinity for the lattice dynamics, with bounds uniform in both the mesh and the volume (\S\ref{s:cdi}).

\subsection*{Notation}\phantomsection\label{ss:notation}

Throughout, $C$ denotes a constant that may change from line to line, depends only on $\theta$,
$\lambda$ and $\mu$, and never on the mesh $\eps$, on $L$, on the starting time, on the initial condition or on
the model; $a\lesssim b$ means $a\le Cb$ and $a\asymp b$ means $a\lesssim b\lesssim a$. Besides $\mathsf w_0$ we
use the weights and the rate
\begin{equation}\label{e:sfweights}
	\varrho_a(x)\ \eqdef\ e^{-a\br x}\ \ (a\ge0),\qquad
	\mathsf w(x)\ \eqdef\ \br x^{-\varsigma},\qquad
	\gamma\ \eqdef\ \tfrac{3}{256},
\end{equation}
with $\varsigma\in(0,\kappa]$ a parameter, read on the lattice. The weighted norms of a field on $\LatL$ are those of
its $L$-periodic extension to $\Lat$.

\subsection*{Acknowledgements}

{\small
HW was partially funded by the European Research Council (ERC) under the European Union's Horizon 2020 research and innovation programme (Grant agreement No. 101045082).
HW and JP were partially funded by the Research Training Group “Rigorous Analysis of Complex Random Systems” (RTG 3027) funded by the Deutsche
Forschungsgemeinschaft (DFG, German Research Foundation \dash Project Number 524444762) and partially funded by the Deutsche Forschungsgemeinschaft (DFG, German Research Foundation) 
under Germany's Excellence Strategy EXC 2044/2-390685587, Mathematics Münster: Dynamics-Geometry-Structure.
HW thanks Roland Bauerschmidt and Benoit Dagallier for introducing him to the method and for the many discussions on the topic.
JP thanks Wenhao Zhao and Pawe\l{} Duch for the long and extremely useful discussions about \cite{DHYZ25} and beyond
and thanks Salvador Esquivel and Sophie Mildenberger for the long discussions about the parabolic Anderson model.
}

\subsection*{AI declaration}

{\small
The authors started to work on this paper in October 2025 as part of the PhD project of the first author.
For the first 6 months no AI was used attempting to solve the relative entropy bound at finite time with a method from the first author's master's thesis.
In July conversations with Claude revealed the approach via the log-Harnack inequality.
The first draft was generated in close collaboration with Claude over the next four weeks and then details were carefully checked and improved (in both mathematical content and presentation)
in many parts over the months between August and December. 
}

\section{The lattice dynamics and the model}\label{s:setup}

The goal of this section is to fix the setting of the whole paper. The regularisation is the lattice itself: the
equation is a system of stochastic differential equations indexed by the sites of $\eps\ZZ^3$, whose
invariant measure is the measure of \cite{BD24}. At positive times the solution is the sum of explicit
stochastic trees and of a remainder, the Da Prato-Debussche decomposition \eqref{e:DPD}. The trees are not
bounded uniformly in the mesh, but their weighted negative norms, collected in the model, have moments of every
order (Proposition~\ref{p:Mtorus}, proved in Appendix~\ref{s:stoch}). The remainder is bounded by a power of the
model (Theorem~\ref{t:cdiw}, proved in Appendix~\ref{s:cdi}).

There are several reasons to work with the lattice approximation. First, the log-Sobolev inequality of \cite{BD24}
is stated on the lattice. Working in the continuum, as \cite{BDW25} do, would require the analogue of
\cite[Theorem~2.8]{BDW25}, which identifies the Markov process of the Dirichlet form of the measure with the solution of
the equation, and in three dimensions this is still an open problem \cite[Remark~1.7]{ZZdf}. Second, the log-Harnack
computation of \S\ref{ss:LH} relies on the fact that the carr\'e du champ is flat, in the sense that the noise is white in
space. Any mollification would colour the noise and break the clean cancellation there. A first version of that
argument was carried out with a mollification of the type $(1-\delta^2\Delta)^{-m}$, but it brought further, solvable,
technical issues, which made the result harder to read.

\subsection{Lattices and function spaces}\label{ss:latt}

The meshes are dyadic, $\eps\in\Meshes\eqdef\{2^{-n}:n\ge1\}$, and the sides of the tori are
even integers, $L\in2\NN$. Unless stated otherwise, statements hold for every such $\eps$ and $L$. We write
\begin{equation*}
	\Lat\ \eqdef\ \eps\ZZ^3,
	\qquad
	\LatL\ \eqdef\ \eps\ZZ^3/L\ZZ^3,
\end{equation*}
for the infinite lattice and for the discrete torus of side $L$. The latter has $(L/\eps)^3$
sites, and a field on $\LatL$ is always identified with an $L$-periodic field on $\Lat$. For
$r>0$ we write $Q_r\eqdef[-\tfrac r2,\tfrac r2)^3$, so that $Q_L\cap\Lat$ is a set of
representatives of $\LatL$. The two lattices carry the counting measure multiplied by $\eps^3$:
we set
\begin{equ}
	\scal{f,g}_\eps\ \eqdef\ \eps^3\sum_{z}f(z)g(z),
	\qquad
	\|f\|_\eps\ \eqdef\ \scal{f,f}_\eps^{1/2},
	\qquad
	\|f\|_{L^p}\ \eqdef\ \Bigl(\eps^3\sum_z|f(z)|^p\Bigr)^{1/p},
\end{equ}
the sums running over $\LatL$ or over $\Lat$, and we drop the index $\eps$ from the $L^p$ norms,
since no other $L^p$ norm appears in the paper. The state space of the dynamics on the torus is the
Euclidean space
\begin{equ}
	\HsL\ \eqdef\ \RR^{\LatL},\qquad\text{with the inner product }\scal{\cdot,\cdot}_\eps,
	\qquad\dim\HsL=(L/\eps)^3 .
\end{equ}
The discrete Laplacian is the nearest-neighbour one,
\begin{equ}
	\Delta_\eps f(x)\ \eqdef\ \eps^{-2}\sum_{i=1}^3\bigl(f(x+\eps e_i)+f(x-\eps e_i)-2f(x)\bigr),
\end{equ}
where $e_i$ is the unit vector in the $i$-th direction. The operator $\Delta_\eps$ is symmetric and non-positive on $\HsL$, and $\nabla^\pm_\eps$ are the forward and backward
discrete gradients. Throughout,
\begin{equ}
	\lL\ \eqdef\ \d_t-\Delta_\eps+1,
	\qquad
	\pP_t\ \eqdef\ e^{t(\Delta_\eps-1)} .
\end{equ}

Let $\mathbb B_\eps\eqdef[-\tfrac\pi\eps,\tfrac\pi\eps)^3$. The dual group of $\LatL$ is
$\widehat{\LatL}\eqdef\tfrac{2\pi}L\ZZ^3\cap\mathbb B_\eps$, and the functions
$e_k(x)\eqdef L^{-3/2}e^{\iu k\cdot x}$, $k\in\widehat{\LatL}$, form an orthonormal basis of the complex-valued fields on $\LatL$ for $\scal{\cdot,\cdot}_\eps$, with $|e_k(x)|^2=L^{-3}$ at every site. On $\Lat$ the Fourier transform is
$\hat f(k)\eqdef\eps^3\sum_{x\in\Lat}f(x)e^{-\iu k\cdot x}$, with $k\in\mathbb B_\eps$. In both cases $-\Delta_\eps$ is the Fourier multiplier with
symbol
\begin{equation}\label{e:symbol}
	|k|_\eps^2\ \eqdef\ 4\eps^{-2}\sum_{i=1}^3\sin^2\bigl(\tfrac{\eps k_i}2\bigr),
	\qquad
	\tfrac4{\pi^2}\,|k|^2\ \le\ |k|^2_\eps\ \le\ |k|^2\quad\text{on }\mathbb B_\eps ,
\end{equation}
and we define
$\omega_k\eqdef1+|k|_\eps^2$, the symbol of $1-\Delta_\eps$, so that $\omega_k\asymp1+|k|^2$ on $\mathbb B_\eps$
by \eqref{e:symbol}.

We use the discrete Littlewood-Paley decomposition of
Martin and Perkowski \cite[\S2]{MP19}. Fix a dyadic partition of unity $(\varphi_j)_{j\ge-1}$ on
$\RR^3$: radial functions $\varphi_{-1},\varphi_0\in C^\infty_c(\RR^3)$ with values in $[0,1]$,
supported in $B_{4/3}$ and in $B_{8/3}\setminus B_{3/4}$ respectively, with
$\varphi_j\eqdef\varphi_0(2^{-j}\cdot)$ for $j\ge0$, $\sum_{j\ge-1}\varphi_j\equiv1$ and
$\varphi_i\varphi_j\equiv0$ for $|i-j|\ge2$. Let $j_\eps$ be the smallest $j$ for which the
support of $\varphi_j$, contained in the ball of radius $\frac832^j$, is not contained in the interior of
$\mathbb B_\eps$. For dyadic $\eps$ this is $j_\eps=\log_2\eps^{-1}+1$.
The discrete blocks $\delta_j$,
$-1\le j\le j_\eps$, are the Fourier multipliers whose symbols are the $\varphi_j$ for
$j<j_\eps$, periodised with respect to $\tfrac{2\pi}\eps\ZZ^3$, and
$1-\sum_{j<j_\eps}\varphi_j$ for the top block $j=j_\eps$. For a positive weight $\wp$ on
$\RR^3$, read on the lattice, we set
\begin{equation}\label{e:besov}
	\|f\|_{\bB^{\alpha}_{p}(\wp)}\ \eqdef\ \sup_{-1\le j\le j_\eps}2^{j\alpha}\bigl\|\wp\,\delta_jf\bigr\|_{L^p},
	\qquad
	\cC^\alpha(\wp)\ \eqdef\ \bB^\alpha_\infty(\wp),
	\qquad
	\|f\|_{L^p(\wp)}\ \eqdef\ \|\wp f\|_{L^p},
\end{equation}
and we drop $\wp$ when $\wp\equiv1$. We use the notation of the continuum spaces \eqref{e:wbesov}
without decorating it with $\eps$: in the body of the paper every function space is a discrete one.
On $\Lat$ the state space of the dynamics is
\begin{equation}\label{e:statespace}
	\cC^{-\frac12-\kappa}_0(\mathsf w_0)\ \eqdef\ \text{the closure of the finitely supported fields in }\cC^{-\frac12-\kappa}(\mathsf w_0) ,
\end{equation}
a separable Banach space, with $\mathsf w_0$ the weight \eqref{e:w0}. At fixed $\eps$ it consists
of the fields $f$ with $\mathsf w_0(x)f(x)\to0$ as $|x|\to\infty$. The paraproducts and the resonant product are
\begin{equ}
	f\prec g\ \eqdef\ \sum_{j\le j_\eps}\Bigl(\sum_{i\le j-2}\delta_if\Bigr)\delta_jg,
	\qquad
	f\succ g\ \eqdef\ g\prec f,
	\qquad
	f\odot g\ \eqdef\ \sum_{|i-j|\le1}\delta_if\,\delta_jg,
\end{equ}
so that $fg=f\prec g+f\odot g+f\succ g$.

We use throughout the following estimates, with constants depending only on the indicated exponents and
independent of $\eps$ and of $L$. On the lattice they are \cite[Proposition~3.6, Lemmas~3.10 and~4.2, and (62)]{MP19},
whose proofs allow any H\"older pair of integrability exponents.
\begin{enumerate}[label=\textup{(T\arabic*)},leftmargin=2.6em]
	\item\label{t:schauder} \emph{Schauder.} For $\alpha\ge\beta$ and $t>0$,
	$\|\pP_tf\|_{\bB^\alpha_{p}}\lesssim t^{-\frac{\alpha-\beta}{2}}\|f\|_{\bB^\beta_{p}}$, and
	$\|\pP_tf\|_{L^p}\le\|f\|_{L^p}$.
	\item\label{t:bony} \emph{Bony.} With $\tfrac1p=\tfrac1{p_1}+\tfrac1{p_2}$:
	$\|f\prec g\|_{\bB^{\beta}_{p}}\lesssim\|f\|_{L^{p_1}}\|g\|_{\bB^\beta_{p_2}}$,
	$\|f\prec g\|_{\bB^{\alpha+\beta}_{p}}\lesssim\|f\|_{\bB^\alpha_{p_1}}\|g\|_{\bB^\beta_{p_2}}$
	if $\alpha<0$, and
	$\|f\odot g\|_{\bB^{\alpha+\beta}_{p}}\lesssim\|f\|_{\bB^\alpha_{p_1}}\|g\|_{\bB^\beta_{p_2}}$
	if $\alpha+\beta>0$.
	\item\label{t:prod} \emph{Two-sided product.} For $\alpha>0$ and
	$\tfrac1p=\tfrac1{p_1}+\tfrac1{p_2}=\tfrac1{p_3}+\tfrac1{p_4}$,
	$\|fg\|_{\bB^\alpha_{p}}\lesssim\|f\|_{L^{p_1}}\|g\|_{\bB^\alpha_{p_2}}+\|f\|_{\bB^\alpha_{p_3}}\|g\|_{L^{p_4}}$.
	\item\label{t:prodneg} \emph{Product with a negative factor.} For $\alpha>0>\beta$ with
	$\alpha+\beta>0$, $\|fg\|_{\bB^{\beta}_{p}}\lesssim\|f\|_{\bB^\alpha_{p_1}}\|g\|_{\bB^\beta_{p_2}}$.
	\item\label{t:grad} \emph{Differentiation.} $\|\nabla^\pm_\eps f\|_{\bB^{\alpha-1}_{p}}\lesssim\|f\|_{\bB^\alpha_{p}}$.
\end{enumerate}
We shall also use that $\|f\|_\eps\le C_\alpha\|f\|_{\bB^{\alpha}_{2}}$ for every $\alpha>0$, with
$C_\alpha$ independent of $\eps$ and of $L$, together with $\|f\|_{\bB^{0}_{2}}\le C\|f\|_\eps$.
The same estimates hold in the weighted spaces \eqref{e:besov}, provided each product is measured in the
product of the weights of its factors. This is Lemma~\ref{l:wtoolbox}. Besides the fixed-time
spaces we use, for $\alpha\in(0,1)$, the parabolic H\"older seminorm on $[s,t]$,
\begin{equation}\label{e:parholder}
	\dbr{\tau}^{\wp}_{\alpha;[s,t]}\ \eqdef\ \sup_{(r,x)}\wp(x)|\tau(r,x)|
	+\sup_{(r,x)\neq(r',x')}\wp(x)\frac{|\tau(r,x)-\tau(r',x')|}{(|x-x'|+|r-r'|^{1/2})^{\alpha}},
\end{equation}
the suprema running over $[s,t]$ times the lattice, and we drop $\wp$ when $\wp\equiv1$.

The remaining two parameters are fixed once and for all.
\begin{assumption}\label{a:param}
	From now on
	\begin{equation}\label{e:window}
		\kappa\ =\ 10^{-4},\qquad
		\theta\in\bigl(0,\tfrac\kappa4\bigr] .
	\end{equation}
\end{assumption}

\subsection{The lattice dynamics}\label{ss:dyn}

Let $\xi$ be a space-time white noise on $\RR\times\RR^3$ over a filtered probability space
$(\Omega,\fF,(\fF_t),\PP)$. The lattice noise is obtained from it by averaging over the cells of
the lattice: for $z\in\Lat$ and $t\ge0$ let
\begin{equation}\label{e:sitebm}
	B^\eps(t,z)\ \eqdef\ \eps^{-3}\bigl\langle\xi,\one_{[0,t]}\otimes\one_{z+[-\frac\eps2,\frac\eps2)^3}\bigr\rangle .
\end{equation}
The cells are disjoint, so the $B^\eps(\cdot,z)$ are independent Brownian motions of variance
$\eps^{-3}t$, and $\dot B^\eps$ is the white noise of $\ell^2(\Lat)$ with the inner product
$\scal{\cdot,\cdot}_\eps$. For $s\le t$ let $\fF_{s,t}\eqdef\sigma(B^\eps(u,z)-B^\eps(s,z):u\in[s,t],\,z\in\Lat)$, so that
$\fF_{s,t}$ and $\fF_{s',t'}$ are independent for $t\le s'$. On the torus we let
\begin{equation}\label{e:sitebmL}
	B^{\eps,L}(t,z)\ \eqdef\ B^\eps(t,\bar z),\qquad\bar z\ \text{the representative of }z\in\LatL\text{ in }Q_L\cap\Lat ,
\end{equation}
so that, reading $B^{\eps,L}$ as an $L$-periodic field on $\Lat$, $B^{\eps,L}(t,z)=B^\eps(t,z)$ for every
$z\in Q_L\cap\Lat$. The dynamics on $\LatL$ and on $\Lat$ of Section~\ref{s:speed} are driven by these two
noises.

Let $G$ be the Green's function of $1-\Delta_\eps$, that is the kernel
of $(1-\Delta_\eps)^{-1}$ with respect to $\eps^3$ times the counting measure, on $\LatL$ or on
$\Lat$. We set
\begin{equation}\label{e:Ceps}
	a_\eps\ \eqdef\ G(0),
	\qquad
	b_\eps\ \eqdef\ \tfrac23\,\eps^3\sum_{z}G(z)^3 ,
	\qquad
	C_\eps\ \eqdef\ \lambda a_\eps-3\lambda^2b_\eps ,
\end{equation}
the sum running over the lattice on which $G$ lives. The first two are the two lattice mass
counterterms of \cite[(4.4)--(4.5)]{BFS83}, and they satisfy
\begin{equation*}
	a_\eps\ \asymp\ \eps^{-1},
	\qquad
	0\ \le\ b_\eps\ \le\ C\bigl(1+\log\tfrac1\eps\bigr),
\end{equation*}
(\S\ref{ss:cov}). On $\LatL$ we write $a^L_\eps,b^L_\eps,C^L_\eps$ for the constants \eqref{e:Ceps} of the
torus, the Wick constants of the torus trees, and $a_\eps,b_\eps,C_\eps$ for those of $\Lat$. By
Lemma~\ref{l:kernel}\ref{i:Lclose}, with absolute constants $C$ and $\mathsf c_0>0$,
\begin{equation}\label{e:deltaL}
	\delta_L\ \eqdef\ 3\bigl(C^L_\eps-C_\eps\bigr),
	\qquad
	|\delta_L|\ \le\ C\lambda(1+\lambda)\,e^{-\mathsf c_0L} .
\end{equation}
As we said in \S\ref{ss:result}, both dynamics carry the counterterm $C_\eps$ of $\Lat$, so that on $\LatL$ the equation is the one with the
counterterm $C^L_\eps$ of the torus trees at the mass $\mu+\delta_L$. Outside Section~\ref{s:speed} we write it in
this second form, dropping the superscript $L$ and writing $\mu$ for $\mu+\delta_L$, which is allowed since the
constants are locally bounded in $\mu$ and $|\delta_L|\le C$. In Section~\ref{s:speed}, where the two lattices are
compared, the torus constants carry the superscript $L$. The probabilistic meaning of $a_\eps$ and $b_\eps$ is
\eqref{e:aeps}--\eqref{e:beps}.

The lattice $\Phi^4_3$ dynamics on the torus is the system of stochastic
differential equations
\begin{equation}\label{e:SQ}
	\dif\Xe(t)\ =\ \bigl[\Delta_\eps\Xe(t)-F_\eps(\Xe(t))\bigr]\dif t+\sqrt2\,\dif B^{\eps,L}(t),
	\qquad \Xe(0)=x\in\HsL,
\end{equation}
with
\begin{equation*}
	F_\eps(X)\ \eqdef\ \lambda\,X^3+\bigl(\mu-3C_\eps\bigr)X ,
\end{equation*}
acting site by site. Since $C_\eps=\lambda a_\eps-3\lambda^2b_\eps$, relative to the operator
$\lL$ of mass $1$ the equation reads
\begin{equation}\label{e:SQL}
	\lL\Xe\ =\ -\lambda\bigl(\Xe^3-3a_\eps\Xe\bigr)-9\lambda^2b_\eps\Xe-(\mu-1)\Xe+\sqrt2\,\dot B^{\eps,L} .
\end{equation}
Let
\begin{equation}\label{e:latticeV}
	V_{\eps,L}(\phi)\ \eqdef\ \tfrac12\bigl\|\nabla^+_\eps\phi\bigr\|^2_{\eps}
	+\eps^3\!\!\sum_{z\in\LatL}\!\Bigl(\tfrac\lambda4\phi(z)^4+\tfrac12\bigl(\mu-3C_\eps\bigr)\phi(z)^2\Bigr),
	\qquad
	\nu^\eps_L(\dif\phi)\ \eqdef\ \frac{e^{-V_{\eps,L}(\phi)}\,\dif\phi}{\int e^{-V_{\eps,L}}\dif\phi},
\end{equation}
with $\dif\phi$ the Lebesgue measure on $\HsL\cong\RR^{(L/\eps)^3}$. Write $D$ for the gradient
in $(\HsL,\scal{\cdot,\cdot}_\eps)$, so that $(DG)(z)=\eps^{-3}\d_{\phi(z)}G$ and
$\|DG\|^2_\eps=\eps^{-3}\sum_z|\d_{\phi(z)}G|^2$. Then the drift of \eqref{e:SQ} is
$\Delta_\eps\phi-F_\eps(\phi)=-DV_{\eps,L}(\phi)$, and the generator of \eqref{e:SQ} is
\begin{equation}\label{e:generator}
	\fL_\eps G(\phi)\ =\ \eps^{-3}\sum_{z\in\LatL}\d^2_{\phi(z)}G(\phi)+\bigl\langle\Delta_\eps\phi-F_\eps(\phi),DG(\phi)\bigr\rangle_\eps
	\ =\ \mathrm{tr}_\eps\bigl(D^2G\bigr)-\scal{DV_{\eps,L},DG}_\eps ,
\end{equation}
which is symmetric in $L^2(\nu^\eps_L)$, with Dirichlet form $\int\|DG\|^2_\eps\dif\nu^\eps_L$. The factor
$\sqrt2$ in front of the noise is the one which makes the reversible density $e^{-V_{\eps,L}}$.

By \eqref{e:Ceps} the counterterm $a^\eps(\lambda,1)$ of \cite[(1.3)]{BD24} is $-3C_\eps$, so that $\nu^\eps_L$ is
the measure \cite[(1.1)]{BD24} with $m^2=1$ at the mass $\mu+\delta_L$ of \eqref{e:deltaL}, written $\mu$ by the convention above, at every mesh and in every volume.

\begin{remark}\label{r:scheme}
	The convergence of \cite{HaiMat18}, used in \S\ref{ss:continuum}, is \cite[Theorem~1.1]{HaiMat18}. It is proved on the unit
	torus, with unit noise, at a fixed mass, and with the counterterm \cite[(7.6)]{HaiMat18}, built from the truncation of the
	lattice heat kernel of \cite[Lemma~5.4]{HaiMat18}. The rescaling
	\begin{equation*}
		\tilde\phi(\tau,y)\ \eqdef\ 2^{-1/2}L^{1/2}\Xe(L^2\tau,Ly)
	\end{equation*}
	turns \eqref{e:SQ} into the same equation on the unit torus with unit noise, mesh $\eps/L$ (dyadic for
	$L\in2^{\NN}$), coupling $2L\lambda$, mass $L^2\mu$, counterterm $3L^2C_\eps$, and trees built with
	$\d_t-\Delta_{\eps/L}+L^2$. Let $C'_\eps=\lambda a'_\eps-3\lambda^2b'_\eps$ be the counterterm of
	\cite{HaiMat18} read back on \eqref{e:SQ}. The constants $a'_\eps,b'_\eps$ and $a_\eps,b_\eps$ are the same integrals of
	products of kernels, built with the truncated kernel and with the kernel of $\lL^{-1}$ respectively. The difference of the
	two kernels is less singular at the origin, uniformly in $\eps$ \cite[Lemma~5.4]{HaiMat18}, so by dominated convergence
	$a'_\eps-a_\eps$ and $b'_\eps-b_\eps$ converge as $\eps\downarrow0$. Hence $\Xe$ solves the equation of \cite{HaiMat18} at the
	mass $\mu+3(C'_\eps-C_\eps)$, which converges, and the proof of \cite[Theorem~1.1]{HaiMat18} in \cite[\S7.3]{HaiMat18}
	applies without change to a convergent mass. The limit is the solution of \eqref{e:SQ0} at the mass $\mu+c$ for some
	$c\in\RR$, and, with the counterterm $C_\eps$ of $\Lat$, at the mass $\mu+c+\delta^0_L$, where
	$\delta^0_L\eqdef\lim_{\eps\downarrow0}\delta_L$ exists and satisfies the bound \eqref{e:deltaL} by Lemma~\ref{l:kernel}.
	The shift $\mu\mapsto\mu+c$ moves the critical mass \eqref{e:muc} by the same $c$.
\end{remark}

\subsection{The trees and the model}\label{ss:model}

Fix $s\ge0$ and let, with all trees started from zero initial conditions at time $s$,
\begin{equation}\label{e:trees}
	\lL\<1>_s=\sqrt2\,\dot B^{\eps,L},\qquad
	\lL\<20>_s=\<2>_s,\qquad
	\lL\<30>_s=\<3>_s,
\end{equation}
the Wick powers being formed with the \emph{time-dependent} constant $\EE[\<1>_s(t)^2]$,
\begin{equ}
	\<2>_s\ \eqdef\ \<1>_s^2-\EE\bigl[\<1>_s(t)^2\bigr],
	\qquad
	\<3>_s\ \eqdef\ \<1>_s^3-3\,\EE\bigl[\<1>_s(t)^2\bigr]\<1>_s ,
\end{equ}
so that all three are pure Wiener-chaos objects. The constant $\EE[\<1>_s(t)^2]$ does not depend
on the site, by translation invariance of the lattice noise, and it increases to the stationary
value
\begin{equation}\label{e:aeps}
	a_\eps\ =\ \EE\bigl[\<1>_{\mathrm{stat}}(t,z)^2\bigr]\ =\ L^{-3}\!\!\sum_{k\in\widehat{\LatL}}\!\frac1{\omega_k} ,
\end{equation}
where the subscript denotes the stationary solution of the first equation of \eqref{e:trees}. The
second equality is \eqref{e:Ceps}, where $G(0)$ is the Fourier sum on the right. Similarly
\begin{equation}\label{e:beps}
	b_\eps\ =\ \EE\bigl[\<2>_{\mathrm{stat}}\,\<20>_{\mathrm{stat}}\bigr]\ =\ \EE\bigl[\<2>_{\mathrm{stat}}\odot\<20>_{\mathrm{stat}}\bigr] .
\end{equation}
The first equality is the closed form \eqref{e:Ceps} (\S\ref{ss:cov}), and the second is the fact
that for jointly stationary fields the paraproducts have zero mean, since the frequency supports of the
blocks they pair are disjoint. Hence the resonant product contains the whole expectation of
the product (Lemma~\ref{l:theta}). The difference between the constants of the trees started at time $s$ and the stationary
constants produces the two scalars
\begin{equation}\label{e:Theta1def}
	\Theta^{(1)}_s(t)\ \eqdef\ a_\eps-\EE\bigl[\<1>_s(t)^2\bigr],
	\qquad
	\beta_s(t)\ \eqdef\ \EE\bigl[\<2>_s(t)\odot\<20>_s(t)\bigr],
	\qquad
	\Theta^{(2)}_s(t)\ \eqdef\ 9\lambda^2\bigl(b_\eps-\beta_s(t)\bigr),
\end{equation}
which depend on time alone. Both $\Theta^{(1)}_s$ and $\Theta^{(2)}_s$ are non-negative, $\Theta^{(1)}_s$ is integrable in time
(Lemma~\ref{l:Theta1}), and $\Theta^{(2)}_s$ enters the linearised equations as a damping
(Lemma~\ref{l:theta}). Writing $Y_s\eqdef\Xe-\<1>_s$, the Da Prato-Debussche decomposition with
time origin $s$ is
\begin{equation}\label{e:DPD}
	\Xe\ =\ \<1>_s-\lambda\<30>_s+\zeta_s,\qquad Y_s=-\lambda\<30>_s+\zeta_s .
\end{equation}
The trees are functionals of the noise only, independent of $\lambda$. The remainder $\zeta_s$ is bounded (Theorem~\ref{t:cdiw}), while the trees are not bounded uniformly
in $\eps$ but are controlled in negative norms by the model.

Inserting \eqref{e:DPD} into \eqref{e:SQL}, expanding $\Xe^3-3a_\eps\Xe=(\<1>_s+Y_s)^3-3a_\eps(\<1>_s+Y_s)$
with $\<1>_s^2=\<2>_s+a_\eps-\Theta^{(1)}_s$ and $\<1>_s^3=\<3>_s+3(a_\eps-\Theta^{(1)}_s)\<1>_s$, and
absorbing $-\lambda\<3>_s$ into $\lL(-\lambda\<30>_s)$, the remainder solves
\begin{equation}\label{e:remeq}
\begin{gathered}
	\lL\zeta_s\ =\ -\lambda Y_s^3-3\lambda\,\<1>_sY_s^2-3\lambda\,\<2>_sY_s
	+\bigl(3\lambda\Theta^{(1)}_s-9\lambda^2b_\eps\bigr)\bigl(Y_s+\<1>_s\bigr)
	-(\mu-1)\bigl(\<1>_s-\lambda\<30>_s+\zeta_s\bigr),\\
	\zeta_s(s)\ =\ \Xe(s) .
\end{gathered}
\end{equation}
The model collects the stochastic objects which give a meaning to the products in
\eqref{e:remeq} and in the linearised equation of \S\ref{ss:iter}. For the most part, they are the classical $\Phi^4_3$ diagrams. Among them, the term $-3\lambda\<2>_sY_s$ contains
$3\lambda^2\<2>_s\<30>_s$, whose resonant part is renormalised by its first-chaos projection together with the
term $-9\lambda^2b_\eps\<1>_s$, which produces $\rTs$ and $\mathsf r_s$ below. The additional object
$\<2>_s\rodot\<20>_s$ comes from the linearised equation: the derivative flow is paracontrolled by $\<20>_s$
(\S\ref{ss:para}), its product with the potential $3\lambda\<2>_s$ contains $\<2>_s\odot\<20>_s$, and the mean
$\beta_s$ of the latter is matched against the counterterm $9\lambda^2b_\eps$, leaving the scalar
$\Theta^{(2)}_s\ge0$.

\begin{defn}\label{d:model}
	For $\alpha\in\RR$, a weight $\wp$ and $s\le t$ let
	\begin{equation}\label{e:seminorm}
		[\tau]^{\wp}_{\alpha;[s,t]}\ \eqdef\ \sup_{r\in[s,t]}\|\tau(r)\|_{\cC^{\alpha}(\wp)} ,
	\end{equation}
	and recall the parabolic seminorm \eqref{e:parholder}. Let $\fT$ consist of the eight trees
	\begin{equation*}
		\begin{aligned}
			&\<1>_s\ \bigl(-\tfrac12-\kappa,\,1\bigr), &&
			\<2>_s\ \bigl(-1-\kappa,\,2\bigr), &&
			\<20>_s\ \bigl(1-2\kappa,\,2\bigr), &&
			\<30>_s\ \bigl(\tfrac12-3\kappa,\,3\bigr), \\
			&\<1>_s\odot\<30>_s\ \bigl(-4\kappa,\,4\bigr), &&
			\rTs\ \bigl(-\tfrac12-4\kappa,\,5\bigr), &&
			\<2>_s\rodot\<20>_s\ \bigl(-3\kappa,\,4\bigr), &&
			\mathsf r_s\ \bigl(-\tfrac12-\kappa,\,1\bigr),
		\end{aligned}
	\end{equation*}
	where the two numbers are the homogeneity $\alpha_\tau$ and the Wiener-chaos order $k_\tau$, and
	\begin{equation}\label{e:T6}
		\rTs\eqdef\<2>_s\odot\<30>_s-\Pchaos\bigl[\<2>_s\odot\<30>_s\bigr],
		\quad
		\mathsf r_s\eqdef\Pchaos\bigl[\<2>_s\odot\<30>_s\bigr]-3\,b_\eps\,\<1>_s,
		\quad
		\<2>_s\rodot\<20>_s\eqdef\<2>_s\odot\<20>_s-\beta_s ,
	\end{equation}
	$\Pchaos$ being the projection onto the first Wiener chaos. Let $\bar k\eqdef\max_\tau k_\tau=5$, and set
	\begin{equation}\label{e:model}
		\fX^{\wp}_{s,t}\ \eqdef\ \Bigl(\max_{\tau\in\fT}\,[\tau]^{\wp}_{\alpha_\tau-4\theta;[s,t]}\Bigr)
		\ \vee\ \dbr{\<30>_s}^{\wp}_{\frac12-3\kappa-4\theta;[s,t]}
		\ \vee\ \fq^{\wp}_{s,t},
		\qquad
		\fq^{\wp}_{s,t}\ \eqdef\ \eps^{\frac32+4\kappa}\sup_{r\in[s,t]}\bigl\|\<3>_s(r)\bigr\|_{L^\infty(\wp)} .
	\end{equation}
	We write $\fX^\eps_{s,t}$ for $\fX^{\wp}_{s,t}$ with $\wp\equiv1$ on the torus.
\end{defn}

The seminorms are taken at the index $\alpha_\tau-4\theta$, which gives the short-time gain
$(t-s)^\theta$ in \eqref{e:Mtorusmom}, the trees vanishing at the starting time.

The cubic tree $\<3>_s$ is not an element of $\fT$: no fixed-time negative norm of it is bounded uniformly
in the mesh. We measure instead $\<30>_s$ in the parabolic H\"older seminorm, together with the auxiliary
entry $\fq_{s,t}$, a pointwise bound on $\<3>_s$ at the scale of the mesh, both used only in
Appendix~\ref{s:cdi}. Every other parabolic norm used below is recovered from \eqref{e:model}: at negative index the parabolic
seminorm is at most a constant times the fixed-time one, and $\<20>_s$ follows by Schauder from the
zero initial condition at $s$,
\begin{equation*}
	\dbr{\<20>_s}^{\wp}_{1-\kappa-4\theta;[s,t]}\ \le\ C\,[\<2>_s]^{\wp}_{-1-\kappa-4\theta;[s,t]} .
\end{equation*}

Since the trees \eqref{e:trees} are solved from zero initial conditions at time $s$, every entry of $\fX^{\wp}_{s,t}$ is a
functional of the noise on $[s,t]$ alone, and is therefore independent of $\fF_s$. A supremum over the
whole torus loses a power of $\log L$, so we measure the trees in the polynomial weight $\mathsf w$ of
\eqref{e:sfweights}, centred at an arbitrary point $c\in\RR^3$, and call
\begin{equation}\label{e:Mtorus}
	\fM^{L,c}_{s,t}\ \eqdef\ \fX^{\mathsf w(\cdot-c)}_{s,t}\ \ \text{on }\LatL,\qquad
	\fM^{L}_{s,t}\ \eqdef\ \fM^{L,0}_{s,t},
\end{equation}
the \emph{weighted model} centred at $c$, with the convention $L=\infty$ for the same object on $\Lat$,
where the trees are driven by $B^\eps$.

\begin{prop}\label{p:Mtorus}
	There are $C_p<\infty$, depending only on $p$ and $\theta$, such that for every
	$\varsigma\in(0,\kappa]$, every $c\in\RR^3$, every $\eps\in\Meshes$, every $L\in2\NN\cup\{\infty\}$,
	every $s\ge0$ and every $t\in(s,s+1]$,
	\begin{equation}\label{e:Mtorusmom}
		\EE\bigl[(\fM^{L,c}_{s,t})^{p}\bigr]^{1/p}\ \le\ C_p\,\varsigma^{-\bar k/2}\,(t-s)^{\theta}
		\qquad\text{for every }p<\infty .
	\end{equation}
\end{prop}

Proposition~\ref{p:Mtorus} is proved in \S\ref{ss:volume}.

The remainder forgets its initial condition: at every time $t>s$ it is bounded by a power of the model, with a
singularity in $t-s$ which does not depend on $\Xe(s)$.

\begin{thm}\label{t:cdiw}
	Let
	\begin{equation}\label{e:pcdi}
		\mathsf p\ \eqdef\ \frac{3+16\kappa}{1-4\kappa}\ \le\ 4 .
	\end{equation}
	There is $C<\infty$, locally bounded in $\mu$, such that for every $\varsigma\in(0,\kappa]$, $c\in\RR^3$,
	$\eps\in\Meshes$, $L\in2\NN\cup\{\infty\}$, $s\ge0$, $t\in(s,s+1]$ and every initial condition
	$\Xe(s)$, in $\HsL$ if $L<\infty$ and in the state space \eqref{e:statespace} if $L=\infty$,
	\begin{equation}\label{e:cdiw}
		\begin{aligned}
			\bigl\|\zeta_s(t)\bigr\|_{L^\infty(\mathsf w^{\mathsf p}(\cdot-c))}&\le C\bigl(1\vee\fM^{L,c}_{s,t}\bigr)^{\mathsf p}(t-s)^{-\frac12},\\
			\bigl\|\zeta_s(t)\bigr\|_{\cC^{\frac12+4\kappa}(\mathsf w^{\mathsf p}(\cdot-c))}&\le C\bigl(1\vee\fM^{L,c}_{s,t}\bigr)^{\mathsf p}(t-s)^{-\frac34-4\kappa} .
		\end{aligned}
	\end{equation}
\end{thm}

Theorem~\ref{t:cdiw} is proved in Appendix~\ref{s:cdi}, following the space-time localisation of Moinat
and Weber \cite{MW20}: a local, weight-free bound on any solution of \eqref{e:remeq} on a parabolic cylinder
(Theorem~\ref{t:cdilocal}), which needs as input a crude global bound obtained in a weight
(Lemma~\ref{l:crudew}).

\section{The entropy at time one}\label{s:entropy}

The goal of this section is to prove Theorem~\ref{t:entropy}. As explained in \S\ref{ss:ideas}, the route of \cite{BDW25}
through the Gaussian free field is closed in three dimensions. We use instead the log-Harnack inequality
\cite{RW10,Wan13}. It bounds the relative entropy of the laws of two solutions by the second moment of the
derivative flow along the segment joining their initial conditions (\S\ref{ss:LH}). The derivative flow solves a
linear equation of parabolic Anderson type whose potential has the structure treated in Appendix~\ref{s:prop}, and
its second moment is bounded by composing the bounds of the unit
blocks of the torus (\S\ref{ss:iter}). The volume enters only through the number $L^3$ of these blocks. In
\S\ref{ss:decay} we recall the decay of the entropy under the log-Sobolev inequality.

As stated in \ref{i:pair} of Theorem~\ref{t:entropy}, given $x,y\in\HsL$, our goal is to bound
\begin{equ}
	\Ent\bigl(\Pe_1(x,\cdot)\,\big\|\,\Pe_1(y,\cdot)\bigr)
\end{equ}
by a constant times $L^3$. We first restart the dynamics
at an intermediate time. Fix $T\in(0,1)$ and let
$\mathsf x\eqdef\Xe(x;1-T)$ and $\mathsf y\eqdef\Xe(y;1-T)$ be the two solutions at time $1-T$,
driven by the same noise. Call $\pi$ the joint law of $(\mathsf x,\mathsf y)$. By the Markov
property $\Pe_1(x,\cdot)=\int\pi(\dif\mathsf x,\dif\mathsf y)\,\Pe_T(\mathsf x,\cdot)$ and
$\Pe_1(y,\cdot)=\int\pi(\dif\mathsf x,\dif\mathsf y)\,\Pe_T(\mathsf y,\cdot)$, the two mixtures being
taken against the same coupling, so that the joint convexity of the relative entropy gives
\begin{equation}\label{e:relativeRestart}
	\Ent\bigl(\Pe_1(x,\cdot)\,\big\|\,\Pe_1(y,\cdot)\bigr)\ \le\ \EE\Bigl[\Ent\bigl(\Pe_T(\Xe(x;1-T),\cdot)\,\big\|\,\Pe_T(\Xe(y;1-T),\cdot)\bigr)\Bigr].
\end{equation}
Proposition~\ref{p:LH} below bounds the right-hand side of \eqref{e:relativeRestart} by
$\EE\|\mathsf x-\mathsf y\|^2_\eps$. We restart at a fixed positive time because we want to apply the coming down from
infinity to the remainder of the solution. At time $0$ the initial conditions are rough: in the limit they live in
$\cC^{-\frac12-\kappa}$, so their $L^2$ norm explodes as $\eps\downarrow0$, a typical configuration of $\nu^\eps_L$
having $\|\cdot\|^2_\eps$ of order $\eps^{-1}L^3$. At any positive time, instead, the remainder of the Da
Prato-Debussche decomposition \eqref{e:DPD} is the only part of the solution which depends on the initial data, and it
lives in a space of better regularity, which embeds in $L^2$. Moreover it is bounded uniformly in the initial data.
The trees therefore cancel in the difference,
\begin{equ}
	\mathsf x-\mathsf y\ =\ \zeta^x_0(1-T)-\zeta^y_0(1-T) ,
\end{equ}
and the coming down from infinity, Theorem~\ref{t:cdiw}, bounds the remainders,
so that $\EE\|\mathsf x-\mathsf y\|^2_\eps\lesssim L^3$. The Markov property allows us to restart at time $\frac12$ and to
run the whole argument from there.

\subsection{The log-Harnack inequality}\label{ss:LH}

Let $\fL$ be the generator \eqref{e:generator} and
\begin{equation*}
	\Gamma(G)\ \eqdef\ \|DG\|^2_\eps\ =\ \eps^{-3}\sum_{z\in\LatL}\bigl|\d_{\phi(z)}G\bigr|^2
\end{equation*}
its carr\'e du champ. Since $\fL$ is a second-order differential operator without zero-order term, for $g>0$
\begin{equation}\label{e:logid}
	\fL(G^2)-2G\,\fL G=2\,\Gamma(G),\qquad
	\fL\log g-\frac{\fL g}{g}=-\Gamma(\log g) .
\end{equation}
The additive noise drops out under differentiation, so the derivative flow of \eqref{e:SQ} solves
\begin{equation}\label{e:Jode}
	\d_t\Je_{s,t}\ =\ \bigl(\Delta_\eps-F_\eps'(\Xe(t))\bigr)\Je_{s,t},\qquad \Je_{s,s}=\id,
\end{equation}
with $F_\eps'(\Phi)$ the multiplication by $3\lambda\Phi^2+\mu-3C_\eps\ge-\vfl_\eps$, $\vfl_\eps\eqdef(3C_\eps-\mu)_+$.
Hence $\|\Je_{0,t}h\|_\eps\le e^{\vfl_\eps t}\|h\|_\eps$ pathwise, a bound which diverges as $\eps\downarrow0$ and
only justifies the differentiations below; the bound uniform in $\eps$ is Proposition~\ref{p:Jmoments}. Given
$\mathsf x,\mathsf y\in\HsL$ and $h\eqdef\mathsf x-\mathsf y$ we define
\begin{equation}\label{e:gammaN}
	\gamma^{\eps}_h(t)\ \eqdef\ \sup_{\sigma\in[0,1]}
	\EE\Bigl[\bigl\|\Je_{0,t}h\bigr\|_\eps^2\Bigm|\Xe(0)=\mathsf y+\sigma h\Bigr] .
\end{equation}

\begin{prop}\label{p:LH}
	Let $T\in(0,1]$ and $\mathsf x,\mathsf y\in\HsL$, and let $h\eqdef\mathsf x-\mathsf y$. Then
	\begin{equation}\label{e:loghARNACK}
		\Pe_T(\log\varphi)(\mathsf x)-\log\bigl(\Pe_T\varphi\bigr)(\mathsf y)
		\ \le\ \frac1{4T^2}\int_0^T\gamma^{\eps}_{h}(t)\,\dif t
	\end{equation}
	for every $\varphi\in C_b(\HsL)$ bounded away from $0$, and consequently
	\begin{equation}\label{e:entlevel}
		\Ent\bigl(\Pe_T(\mathsf x,\cdot)\,\big\|\,\Pe_T(\mathsf y,\cdot)\bigr)
		\ \le\ \frac1{4T^2}\int_0^T\gamma^{\eps}_{h}(t)\,\dif t .
	\end{equation}
\end{prop}

\begin{proof}
	We write $P_t=\Pe_t$, $X^v$ for the solution started at $v$ and $J_{0,t}(v)$ for its derivative flow. At fixed mesh
	the coefficients are smooth and the drift satisfies the one-sided bound above, so for $\varphi$ smooth with
	bounded derivatives $P_t\varphi$ is $C^2$, $\d_tP_t\varphi=\fL P_t\varphi$ and
	$DP_t\varphi(v)k=\EE\scal{D\varphi(X^v(t)),J_{0,t}(v)k}_\eps$ \cite{DPZ96}. Both sides of \eqref{e:loghARNACK} are
	continuous under bounded pointwise convergence of $\varphi$ bounded away from $0$, so by mollification it suffices
	to consider such $\varphi$. We interpolate between the two terms on the left of
	\eqref{e:loghARNACK}: with
	\begin{equ}
		z_t\eqdef\mathsf y+\tfrac tT\,h,\qquad
		g_t\eqdef P_{T-t}\varphi,\qquad
		\Lambda(t)\eqdef\bigl(P_t\log g_t\bigr)(z_t),
	\end{equ}
	one has $\Lambda(0)=\log(P_T\varphi)(\mathsf y)$ and $\Lambda(T)=P_T(\log\varphi)(\mathsf x)$. Since
	$\d_tg_t=-\fL g_t$, the second identity of \eqref{e:logid}, the Cauchy-Schwarz inequality and
	$-a^2+ab\le\frac14b^2$ give
	\begin{equ}
	\begin{aligned}
		\Lambda'(t)
		&=P_t\Bigl(\fL\log g_t-\frac{\fL g_t}{g_t}\Bigr)(z_t)
		+\frac1T\,\EE\scal{D\log g_t\bigl(X^{z_t}(t)\bigr),J_{0,t}(z_t)h}_\eps\\
		&\le-P_t\Gamma(\log g_t)(z_t)+\frac1T\bigl[P_t\Gamma(\log g_t)(z_t)\bigr]^{\frac12}\,
		\Bigl(\EE\bigl\|J_{0,t}(z_t)h\bigr\|^2_\eps\Bigr)^{\frac12}
		\ \le\ \frac1{4T^2}\,\gamma_h^\eps(t) ,
		\end{aligned}
	\end{equ}
	because $z_t=\mathsf y+\sigma h$ with $\sigma=t/T\in[0,1]$. Integrating over $[0,T]$ gives \eqref{e:loghARNACK}.
	Taking $\varphi=e^\psi$, $\psi\in C_b(\HsL)$, in the variational representation
	\begin{equ}
		\Ent\bigl(P_T(\mathsf x,\cdot)\,\big\|\,P_T(\mathsf y,\cdot)\bigr)
		\ =\ \sup_{\psi\in C_b(\HsL)}\Bigl\{P_T\psi(\mathsf x)-\log\bigl(P_Te^\psi\bigr)(\mathsf y)\Bigr\}
	\end{equ}
	gives \eqref{e:entlevel}.
\end{proof}

\subsection{The linearised propagator bound}\label{ss:iter}

By \eqref{e:Jode} the derivative flow $\Je_{s,\cdot}h$ solves
\begin{equation}\label{e:lin}
	\lL\,\Je_{s,\cdot}h=-\mathcal V^{\mathrm{lin}}_s\,\Je_{s,\cdot}h,
	\qquad \Je_{s,s}h=h,
	\qquad
	\mathcal V^{\mathrm{lin}}_s\eqdef3\lambda\Wick{\Xe^2}+9\lambda^2b_\eps+\mu-1 ,
\end{equation}
with $\Wick{\Xe^2}=\Xe^2-a_\eps$, since
$F_\eps'(\Phi)=3\lambda\Phi^2+\mu-3C_\eps=3\lambda\Wick{\Phi^2}+9\lambda^2b_\eps+\mu$, the summand $-1$
being the mass carried by $\lL$. Decomposing $\Xe=\<1>_s+Y_s$ as in \eqref{e:DPD} and using
$\Xe^2-a_\eps=\<2>_s-\Theta^{(1)}_s+2\<1>_sY_s+Y_s^2$,
\begin{equation}\label{e:Vsplitlin}
	\mathcal V^{\mathrm{lin}}_s
	=3\lambda\,\<2>_s
	+\underbrace{6\lambda\,\<1>_sY_s}_{\eqdef\ \mathcal V_\flat}
	+9\lambda^2b_\eps+3\lambda\,Y_s^2-3\lambda\,\Theta^{(1)}_s+\mu-1 ,
\end{equation}
This potential is of the type treated in Appendix~\ref{s:prop}. The problematic term is $\mathsf S\eqdef3\lambda\<2>_s$, of regularity $-1-\kappa$, whose product with a
function of regularity $1-$ is not defined in the limit. Writing $\mathsf S=\lL\mathsf S^{(1)}$ with
$\mathsf S^{(1)}\eqdef3\lambda\<20>_s$, which vanishes at time $s$ by \eqref{e:trees}, the paracontrolled
ansatz $U=-U\prec\mathsf S^{(1)}+U^\sharp$ of Appendix~\ref{s:prop}, $U=\Je_{s,\cdot}h$, reduces the product
$\mathsf S\,U$ to the resonant product $\mathsf S\odot\mathsf S^{(1)}$, whose mean diverges
logarithmically and is cancelled by the counterterm $9\lambda^2b_\eps$:
\begin{equation}\label{e:S2lin}
	\mathsf S^{(2)}\ \eqdef\ \mathsf S\odot\mathsf S^{(1)}-\EE\bigl[\mathsf S\odot\mathsf S^{(1)}\bigr]
	\ =\ 9\lambda^2\,\<2>_s\rodot\<20>_s,
	\qquad
	\EE\bigl[\mathsf S\odot\mathsf S^{(1)}\bigr]\ =\ 9\lambda^2\beta_s ,
\end{equation}
by \eqref{e:Theta1def} and \eqref{e:T6}, which leaves the scalar $9\lambda^2(b_\eps-\beta_s)=\Theta^{(2)}_s\ge0$
(Lemma~\ref{l:theta}). The term $\mathcal V_\flat=6\lambda\<1>_sY_s$ has regularity $-\frac12-\kappa$ and, by the
coming down from infinity, a size which blows up at most like an integrable power of the time elapsed since $s$, so
it is a perturbation on short time intervals. The term $\mathcal Q\eqdef3\lambda Y_s^2$ is of order $(t-s)^{-1}$ but
non-negative, and it is handled by comparison. Finally $\Theta\eqdef\Theta^{(1)}_s$ is the scalar of the initial
layer.

Quantitatively, these bounds hold in weights centred at any site $c\in\Lat$, on the event
$\{\fM^{L,c}_{s,t}\le M_\circ\}$ of the weighted model \eqref{e:Mtorus}, with $M_\circ$ defined below. On that event
Theorem~\ref{t:cdiw} reads
\begin{equation*}
	\|\zeta_s(t)\|_{L^\infty(\mathsf w^{\mathsf p}(\cdot-c))}\le C\,(t-s)^{-\frac12},
	\qquad
	\|\zeta_s(t)\|_{\cC^{\frac12+4\kappa}(\mathsf w^{\mathsf p}(\cdot-c))}\le C\,(t-s)^{-\frac34-4\kappa} .
\end{equation*}
Splitting $\mathcal V_\flat$ by \eqref{e:DPD} and paraproducts,
\begin{equation*}
	\mathcal V_\flat=\mathcal V_\sharp+\mathcal V_\natural,\qquad
	\mathcal V_\sharp\eqdef-6\lambda^2\,\<1>_s\<30>_s+6\lambda\,\bigl(\zeta_s\prec\<1>_s\bigr),\qquad
	\mathcal V_\natural\eqdef6\lambda\,\bigl(\<1>_s\prec\zeta_s\bigr)+6\lambda\,\bigl(\<1>_s\odot\zeta_s\bigr),
\end{equation*}
the estimates \ref{t:bony} in the weighted spaces (Lemma~\ref{l:wtoolbox}), with $\<1>_s\odot\<30>_s\in\fT$, give
\begin{equation}\label{e:Vflat}
	\|\mathcal V_\sharp(t)\|_{\cC^{-\frac12-2\kappa}(\mathsf w^{1+\mathsf p}(\cdot-c))}\le CM_\circ\Bigl(1+(t-s)^{-\frac12}\Bigr),
	\qquad
	\|\mathcal V_\natural(t)\|_{\cC^{2\kappa}(\mathsf w^{1+\mathsf p}(\cdot-c))}\le C M_\circ\,(t-s)^{-\frac34-4\kappa},
\end{equation}
and the definition \eqref{e:model} gives, in the weight $\mathsf w(\cdot-c)$,
\begin{equation}\label{e:gradIWbis}
	\bigl\|3\lambda\<2>_s(t)\bigr\|_{\cC^{-1-\kappa-4\theta}}\le C\,M_\circ,
	\quad
	\bigl\|3\lambda\<20>_s(t)\bigr\|_{\cC^{1-2\kappa-4\theta}}\le C\,M_\circ,
	\quad
	\bigl\|9\lambda^2\,\<2>_s\rodot\<20>_s(t)\bigr\|_{\cC^{-3\kappa-4\theta}}\le C\,M_\circ .
\end{equation}
Given $M\in(0,1]$ we take
\begin{equation}\label{e:Mcirc}
	M_\circ\ \eqdef\ M/C,
	\qquad C\ \text{the constant of \eqref{e:Vflat}--\eqref{e:gradIWbis}},
\end{equation}
and we write $\tT_c$ for the translation by $c$ of \S\ref{ss:blocks}.

\begin{lem}\label{l:linpot}
	Let $M\in(0,1]$ and let $M_\circ$ be as in \eqref{e:Mcirc}, let $\varsigma\in(0,\kappa/\mathsf P_\ast]$
	and $\ell\in(0,\tfrac12]$. Then, almost surely, for every
	initial condition, every $c\in\Lat$, every $s\ge0$ and every $t\in(s,s+\ell]$ with
	$\fM^{L,c}_{s,t}\le M_\circ$, the potential $\tT_c\mathcal V^{\mathrm{lin}}_s$ satisfies
	Assumption~\ref{a:pot} on $(s,t]$ with starting time $s$, threshold $M$.
\end{lem}

\begin{proof}
	On the event, \eqref{e:S2lin}--\eqref{e:gradIWbis} are \ref{i:P1} and \ref{i:P2}, with $k=1+\mathsf p$, in the
	weights centred at $c$, that is for $\tT_c\mathcal V^{\mathrm{lin}}_s$. Conditions \ref{i:P3}--\ref{i:P5} were
	checked above, and \ref{i:P6} holds because at fixed mesh the trees are finite sums of stochastic integrals against
	$B^{\eps,L}$.
\end{proof}

We now want to explain the idea behind the bound on the derivative flow. The torus grows with $L$, while on a torus of unit
size no factor of $L$ would appear. Tiling the torus into unit blocks brings back, on each block, the situation of the
unit torus. To glue the blocks back together without a factor of $L$ we need a weight: on the block $z$ we work in an
exponential weight centred at $z$, in which the contribution of a block $z'$ is damped by $e^{-\gamma d(z,z')}$, so that
the sum over the blocks contributes only a constant factor, independent of $L$. The volume then appears only in $\|h\|^2_\eps$, which
is of order $L^3$. We therefore run one restart chain per unit block
$z\in\fB\eqdef\ZZ^3/L\ZZ^3$, built from $\fY^{(z)}\eqdef\fM^{L,z}$, and compose the bounds as in \S\ref{ss:blocks}. The
hypotheses made there on the $\fY^{(z)}$ hold by Proposition~\ref{p:Mtorus}, with the parameters \eqref{e:lcparams} at the threshold
$M_\circ$.

\begin{prop}\label{p:Jmoments}
	Let $L\in2\NN$, let $M\eqdef1$ and $M_\circ$ be as in \eqref{e:Mcirc}, and let the parameters \eqref{e:lcparams} be those at the threshold $M_\circ$. There is $C_1<\infty$, independent of $\eps$, of $L$ and of
	the initial condition, such that for every $t\in[0,1]$, every $h\in\HsL$ and every $x\in\HsL$, with the
	dynamics started at $\Xe(0)=x$,
	\begin{equation}\label{e:Jmoments}
		\EE\bigl\|\Je_{0,t}h\bigr\|_\eps^2\ \le\ C_1\,\|h\|_\eps^2.
	\end{equation}
\end{prop}

\begin{proof}
	By \eqref{e:Jode} the derivative flow is the propagator of \eqref{e:lin}, so this is
	Proposition~\ref{p:blocks}\ref{i:blockmom} at $s_0=r=0$, with $C_1\eqdef K_3$.
\end{proof}

Since \eqref{e:Jmoments} holds for every starting point, \eqref{e:gammaN} gives, for every $T\in(0,1]$ and every
deterministic $h\in\HsL$,
\begin{equation}\label{e:gammabound}
	\int_0^{T}\gamma^\eps_{h}(t)\,\dif t\ \le\ C_1\,T\,\|h\|_\eps^2 .
\end{equation}

\begin{proof}[Proof of Theorem~\ref{t:entropy}\ref{i:pair}]
	Let $T\eqdef\tfrac12$, $\mathsf x\eqdef\Xe(x;\tfrac12)$, $\mathsf y\eqdef\Xe(y;\tfrac12)$ and
	$h\eqdef\mathsf x-\mathsf y$. Conditionally on $\fF_{1/2}$ the restarted dynamics are driven by a noise independent
	of $\fF_{1/2}$, so \eqref{e:gammabound} applies with $h$ frozen, and by \eqref{e:relativeRestart} and
	Proposition~\ref{p:LH}
	\begin{equ}
		\Ent\bigl(\Pe_1(x,\cdot)\,\big\|\,\Pe_1(y,\cdot)\bigr)
		\ \le\ \EE\Bigl[\frac1{4T^2}\int_0^T\gamma^\eps_h(t)\dif t\Bigr]
		\ \le\ \frac{C_1}{4T}\,\EE\bigl[\|h\|^2_\eps\bigr] .
	\end{equ}
	By \eqref{e:DPD}, $h=\zeta^x_0(\tfrac12)-\zeta^y_0(\tfrac12)$. With the partition $(\phi_z)_{z\in\fB}$ of
	\S\ref{ss:blocks}, $\|h\|^2_\eps=\sum_{z\in\fB}\|\phi_zh\|^2_\eps$, and since $\phi_z$ is supported in the periodic
	copies of $B_1(z)$, which contain at most $C\eps^{-3}$ sites and on which $\mathsf w^{-\mathsf p}(\cdot-z)\le2$,
	Theorem~\ref{t:cdiw} at the centre $z$ gives
	\begin{equ}
		\|\phi_zh\|_\eps\ \le\ \Bigl(\eps^3\,\#\bigl(B_1(z)\cap\LatL\bigr)\Bigr)^{\frac12}\,\|h\|_{L^\infty(B_1(z))}
		\ \le\ C\bigl(1\vee\fM^{L,z}_{0,1/2}\bigr)^{\mathsf p} ,
	\end{equ}
	whose second moment is bounded uniformly in $z$ by Proposition~\ref{p:Mtorus}. Summing over the $L^3$ blocks,
	\begin{equation}\label{e:mainexplicit}
		\Ent\bigl(\Pe_1(x,\cdot)\,\big\|\,\Pe_1(y,\cdot)\bigr)\ \le\ \frac{C_1}{4T}\,CL^3 .
	\end{equation}
\end{proof}

\begin{proof}[Proof of Theorem~\ref{t:entropy}\ref{i:nu}]
	The measure $\nu^\eps_L$ is invariant, so that $\nu^\eps_L=\int\Pe_1(y,\cdot)\,\nu^\eps_L(\dif y)$.
	Writing also $\Pe_1(x,\cdot)=\int\Pe_1(x,\cdot)\,\nu^\eps_L(\dif y)$ and using the joint convexity of the
	relative entropy and \eqref{e:mainexplicit},
	\[
		\Ent\bigl(\Pe_1(x,\cdot)\,\big\|\,\nu^\eps_L\bigr)\ \le\ \int\Ent\bigl(\Pe_1(x,\cdot)\,\big\|\,\Pe_1(y,\cdot)\bigr)\nu^\eps_L(\dif y)\ \le\ \frac{C_1}{4T}\,CL^3 .\qedhere
	\]
\end{proof}

\subsection{Exponential decay of the entropy}\label{ss:decay}

The log-Sobolev inequality \eqref{e:lsi} gives the exponential decay of the entropy by the classical argument
\cite[\S5.2]{BGL}, which we recall because the densities we propagate are not bounded.

\begin{prop}\label{p:decay}
	Let $\mu>\mu_c(\lambda)$ and $L\ge L_{\mathrm{LS}}$, as in Theorem~\ref{t:lsiintro}. For every probability measure $m$ on $\HsL$ with $\Ent(m\|\nu^\eps_L)<\infty$
	and every $t\ge0$,
	\begin{equation}\label{e:decayprop}
		\Ent\bigl(m\Pe_t\,\big\|\,\nu^\eps_L\bigr)\ \le\ e^{-2\varrho_{\mathrm{LS}}t}\,\Ent\bigl(m\,\big\|\,\nu^\eps_L\bigr) .
	\end{equation}
\end{prop}

\begin{proof}
	Let $\nu\eqdef\nu^\eps_L$, and assume first that $f\eqdef\dif m/\dif\nu$ is bounded. By reversibility the density of
	$m\Pe_t$ is $f_t\eqdef\Pe_tf$. The generator is essentially self-adjoint on $C^\infty_c(\HsL)$ in $L^2(\nu)$
	\cite[\S3.2]{BGL}, so its Dirichlet form is $\int\|DG\|^2_\eps\dif\nu$, and \eqref{e:lsi} with $G=\sqrt{f_t}$ gives
	\begin{equ}
		\frac{\dif}{\dif t}\Ent_\nu(f_t)\ =\ \int\fL f_t\,\log f_t\dif\nu
		\ =\ -\int\frac{\|Df_t\|^2_\eps}{f_t}\dif\nu
		\ =\ -4\int\bigl\|D\sqrt{f_t}\bigr\|^2_\eps\dif\nu
		\ \le\ -2\varrho_{\mathrm{LS}}\,\Ent_\nu(f_t) ,
	\end{equ}
	the computation being justified by replacing $f_t$ with $f_t+\eta$ and letting $\eta\downarrow0$. For a general
	$m$, the truncations $m_n\eqdef(f\wedge n)\nu/\nu(f\wedge n)$ have bounded densities,
	$\Ent(m_n\|\nu)\to\Ent(m\|\nu)$ by monotone convergence, and $m_n\Pe_t\to m\Pe_t$ in total variation, so the lower
	semicontinuity of the relative entropy gives \eqref{e:decayprop}.
\end{proof}

\begin{cor}\label{c:entdecay}
	Let $\mu>\mu_c(\lambda)$ and $L\ge L_{\mathrm{LS}}$, as in Theorem~\ref{t:lsiintro}, and let $C$ be the
	constant of Theorem~\ref{t:entropy}. For every $\eps\in\Meshes$ with $\eps\le\eps_0$, every $x\in\HsL$ and every $T\ge1$,
	\begin{equation}\label{e:entdecay}
		\Ent\bigl(\Pe_T(x,\cdot)\,\big\|\,\nu^\eps_L\bigr)\ \le\ C\,L^3\,e^{-2\varrho_{\mathrm{LS}}(T-1)} .
	\end{equation}
\end{cor}

\begin{proof}
	By Theorem~\ref{t:entropy}\ref{i:nu} the measure $m\eqdef\Pe_1(x,\cdot)$ has
	$\Ent(m\|\nu^\eps_L)\le CL^3<\infty$. By the Markov property $m\Pe_{T-1}=\Pe_T(x,\cdot)$, so
	Proposition~\ref{p:decay} at $t=T-1$ gives \eqref{e:entdecay}.
\end{proof}

\section{The propagation speed estimate}\label{s:speed}

The goal of this section is to compare the dynamics on the discrete torus $\LatL$ with the dynamics on the infinite lattice
$\Lat=\eps\ZZ^3$, that is, to prove Theorem~\ref{t:speedintro}. Section~\ref{s:entropy} bounds the relative entropy on the torus at time
$1$ by a multiple of $L^3$ and shows that it then decays exponentially, at a rate independent of $L$ and of the
mesh. To transfer this to the infinite lattice we let the torus grow with the time horizon, $L\asymp T^{\mathsf n}$.
We then need that at time $1+T$ the two dynamics, tested against $f$ with
$\supp f\subset B_{L/32}$, differ by at most a multiple of $e^{\mathsf rT^{\mathsf n}}e^{-\mathsf cL}$. This
is small for $L\ge\mathsf AT^{\mathsf n}$ with $\mathsf A$ large.
Everything is done at a fixed mesh $\eps\in\Meshes$ with constants independent of $\eps$.

We drive the two equations with noises that coincide in the box $Q_L$. The torus
process is started at time $1$ from a configuration that agrees on $Q_{L/2}$ with the solution on $\Lat$, so that the bound does
not depend on the initial condition. Inside the box the torus remainder relative to the trees of the infinite lattice
solves the same remainder equation (Lemma~\ref{l:shorttime}). The two solutions are therefore expanded around one
family of trees, and their difference solves a linear equation of the type of \eqref{e:lin}. After a
localisation, this equation is forced only at distance of order $L$ from the origin. We measure it in a norm carrying the factor
$\varrho_a(z)=e^{-a\br z}$ of \eqref{e:sfweights}, in which a field at distance $L/8$ from the origin has size
$e^{-aL/8}$, and Theorem~\ref{t:prop} bounds the propagator in that norm.

The main technical difference from \cite{BDW25} lies in the fact that the linearised propagator is the solution of a
singular SPDE, which makes its solution theory more technical (Appendix~\ref{s:prop}). The error in
\eqref{e:speedintro} differs from that of \cite[Theorem~3.1]{BDW25} in two ways. It decays like
$e^{-\mathsf cL}$ instead of $e^{-\mathsf cL^2/T}$, because the sources of the difference, at distance of order $L$ from the origin, are measured with the exponential factor $\varrho_a$. It grows like $e^{\mathsf rT^{\mathsf n}}$ in
the time horizon, because we follow the difference along a restart chain \eqref{e:cascade} and lose a constant factor at
every step, since a contraction of the linearised flow over long times is known only for small $\lambda$
\cite{DHYZ25}. The steps have length of order $(\log T)^{-\mathsf n_0}$, so there are of order
$T(\log T)^{\mathsf n_0}\le T^{\mathsf n}$ of them, \eqref{e:Nmoment}. In \S\ref{ss:tilt} we compare two
solutions on the same torus whose drifts differ by a term localised in space. There the steps have a length
independent of $T$, and the growth is $e^{\mathsf rT}$ (Lemma~\ref{l:tiltspeed}).

Recall the independent Brownian motions $B^\eps(\cdot,z)$, $z\in\Lat$, of variance
$\eps^{-3}t$, of \eqref{e:sitebm}. For $L\in2\NN$ the torus noise is, as in \eqref{e:sitebmL},
\begin{equation}\label{e:noiseL}
	B^{\eps,L}(t,z)\ \eqdef\ B^\eps(t,\bar z),\qquad z\in\LatL ,
\end{equation}
with $\bar z$ the representative of $z$ in $Q_L\cap\Lat$. This is a cylindrical Wiener process on
$(\HsL,\scal{\cdot,\cdot}_\eps)$ and, read as an $L$-periodic field on $\Lat$, it satisfies
$B^{\eps,L}(t,z)=B^\eps(t,z)$ for $z\in Q_L\cap\Lat$. With the counterterm $C_\eps=\lambda a_\eps-3\lambda^2b_\eps$ of \eqref{e:Ceps} on both lattices, we consider
\begin{equation}\label{e:SQpair}
	\begin{aligned}
		\dif\Xe&=\bigl[\Delta_\eps\Xe-\lambda\Xe^3-\mu\Xe+3C_\eps\Xe\bigr]\dif t+\sqrt2\,\dif B^\eps &&\text{on }\Lat,\\
		\dif\Xe^L&=\bigl[\Delta_\eps\Xe^L-\lambda(\Xe^L)^3-\mu\Xe^L+3C_\eps\Xe^L\bigr]\dif t+\sqrt2\,\dif B^{\eps,L} &&\text{on }\LatL .
	\end{aligned}
\end{equation}
The second equation is \eqref{e:SQ}, in the convention of \S\ref{ss:dyn}. The first one is well posed from initial conditions in $\cC^{-\frac12-\kappa}_0(\mathsf w_0)$ by
Lemma~\ref{l:fullwp} below, and $\hPe_t$ denotes its semigroup.  Fields on $\LatL$ are identified with $L$-periodic
fields on $\Lat$, and $\scal{f,\phi}_\eps\eqdef\eps^3\sum_{z\in\Lat}f(z)\phi(z)$ for $f\in C^\infty_c(\RR^3)$. For
periodic $\phi$ this is the pairing on $\LatL$ with the periodisation of $f$ as soon as the periodic copies of
$\supp f$ are disjoint.

\begin{figure}[ht]
	\centering
	\begin{tikzpicture}[scale=1,>=stealth,every node/.style={font=\small}]
		\def\h{3.2}
		\fill[black!15,even odd rule] (0,0) circle (0.375*\h) (0,0) circle (0.25*\h);
		\draw[thick] (-\h,-\h) rectangle (\h,\h); \draw (0,0) circle (\h);
		\draw[thick] (-0.5*\h,-0.5*\h) rectangle (0.5*\h,0.5*\h); \draw[dashed] (0,0) circle (0.5*\h);
		\draw (0,0) circle (0.375*\h); \draw (0,0) circle (0.25*\h); \draw[fill=black!40] (0,0) circle (\h/16);
		\node[anchor=north east] at (\h,-\h) {$Q_L$}; \node[anchor=north east] at (0.5*\h,-0.5*\h) {$Q_{L/2}$};
		\foreach \p/\y/\t in {{(2.77,1.6)}/2.8/{$B_{L/2}\supset\supp\chi_L$},{(1.39,0.8)}/1.8/{$B_{L/4}\supset\supp\psi_L$ (dashed)},
			{(1.13,0.41)}/0.8/{$B_{3L/16}\supset\supp\varphi_L$},{(0.99,-0.17)}/-0.2/{annulus},
			{(0.69,-0.4)}/-1.2/{$B_{L/8}$, on which $\varphi_L\equiv1$},{(0.1,-0.17)}/-2.2/{$B_{L/32}\supset\supp f$}}
			{\draw[<-] \p -- (3.45,\y) node[anchor=west] {\t};}
	\end{tikzpicture}
	\caption{The noises coincide on $Q_L$ and the configurations at the restart time on $Q_{L/2}$. The terms of \eqref{e:loceq}
	supported near the annulus live in the shaded region, at distance at least $L/8$ from the origin.}
	\label{f:cubes}
\end{figure}
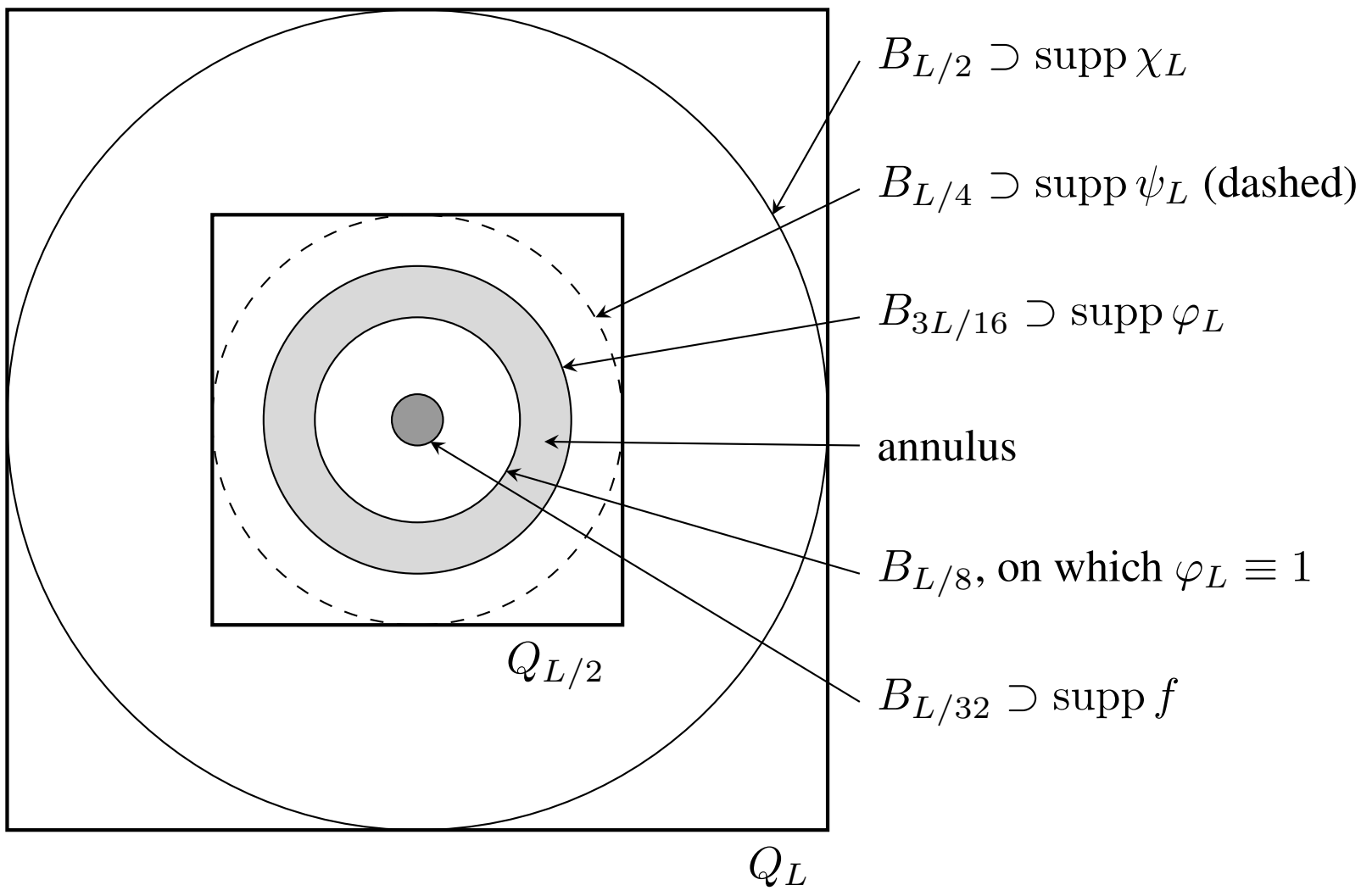

To start the two equations from the same point we cut a field $x$ on $\Lat$ inside the box and
periodise it,
\begin{equation}\label{e:periodise}
	x^L(z)\ \eqdef\ \sum_{n\in\ZZ^3}\bigl(\chi_L\,x\bigr)(z-Ln),\qquad z\in\Lat,
\end{equation}
with $\chi_L\eqdef\chi(\cdot/L)$, $\chi\in C^\infty_c(B_{1/2})$ and $\chi\equiv1$ on $B_{9/20}$. Since
$\chi_L\equiv1$ on $B_{9L/20}\supset Q_{L/2}$, $x^L=x$ on $Q_{L/2}\cap\Lat$. Figure~\ref{f:cubes} collects the geometry of the section.

We prove Theorem~\ref{t:speedintro}. All processes are driven by $B^\eps$ on $\Lat$ and by $B^{\eps,L}$ on $\LatL$.
Its stationary form \eqref{e:speedstatintro} is part~\ref{i:speedintroB} with $y$ distributed according to
$\nu^\eps_L$ and independent of the noise, the periodic fields lying in the state space of $\hPe_t$ by
Lemma~\ref{l:periodicdense}.

\subsection{The dynamics on the infinite lattice}\label{ss:fullspace}

At fixed mesh the equation on $\Lat$ is an infinite system of stochastic differential equations with a dissipative
cubic drift, whose classical theory \cite{Royer,DPZ96} we recall briefly. Every bound uniform in the mesh comes from
Theorem~\ref{t:cdiw} and Proposition~\ref{p:Mtorus}, which hold on $\Lat$.

On $\Lat$ the state space is $\cC^{-\frac12-\kappa}_0(\mathsf w_0)$, \eqref{e:statespace}. At
fixed mesh its norm is equivalent to the weighted supremum,
\begin{equation}\label{e:fixedmesh}
	C^{-1}\,\|x\|_{\cC^{-\frac12-\kappa}(\mathsf w_0)}\ \le\ \sup_{z\in\Lat}\mathsf w_0(z)|x(z)|
	\ \le\ C\,\eps^{-\frac12-\kappa}\,\|x\|_{\cC^{-\frac12-\kappa}(\mathsf w_0)} ,
\end{equation}
the first inequality because the blocks have kernels summable against $\br\cdot^{\kappa}$, the
second by \eqref{e:pointwise}, summing the $j_\eps+2\lesssim\log_2\tfrac1\eps$ blocks. So at fixed mesh the state
space consists of the fields with $\mathsf w_0(z)x(z)\to0$ as $|z|\to\infty$, with the topology of
$\|x\|_{\ell^\infty(\mathsf w_0)}$, where $\|x\|_{\ell^\infty(\wp)}\eqdef\sup_z\wp(z)|x(z)|$.

Let $\lL\<1>=\sqrt2\dot B^\eps$ on $\Lat$ with $\<1>(0)=0$. At each site $\<1>$ is a centred Gaussian process with
a continuous version and $\EE\sup_{t\le T}|\<1>(t,z)|^p\le C_{p,T}$ uniformly in $z$. For $\nu>0$ and $p>3/\nu$,
Chebyshev's inequality and the Borel-Cantelli lemma give
\begin{equation}\label{e:Anu}
	A_\nu\ \eqdef\ \sup_{t\le T}\sup_{z\in\Lat}\br z^{-\nu}\bigl|\<1>(t,z)\bigr|\ <\ \infty
	\qquad\text{almost surely},
\end{equation}
and since $\br z^{-\kappa}|\<1>|\le A_{\kappa/2}\br z^{-\kappa/2}$, the paths of $\<1>$ are continuous in
$\cC^{-\frac12-\kappa}_0(\mathsf w_0)$ by \eqref{e:fixedmesh}.

\begin{lem}\label{l:fullwp}
	Fix $\lambda>0$, $m\in\RR$, $c_\star\in\RR$ and $T<\infty$, and consider
	\begin{equation}\label{e:SQm}
		\dif X=\bigl[\Delta_\eps X-\lambda X^3-mX+c_\star X\bigr]\dif t+\sqrt2\,\dif B^\eps
		\qquad\text{on }\Lat .
	\end{equation}
	For every $x\in\cC^{-\frac12-\kappa}_0(\mathsf w_0)$ there is exactly one adapted process $X=X(x;\cdot)$ with
	$X(0)=x$, continuous in time at every site, of at most polynomial growth in space uniformly on $[0,T]$, which
	solves \eqref{e:SQm} in integral form at every site. Its paths are continuous with values in
	$\cC^{-\frac12-\kappa}_0(\mathsf w_0)$, and there is a deterministic $K=K(m,c_\star)<\infty$ such that,
	almost surely, for all initial conditions $x,x'$,
	\begin{equation}\label{e:fulllip}
		\sup_{t\le T}e^{-Kt}\bigl\|X(x;t)-X(x';t)\bigr\|_{\ell^\infty(\mathsf w_0)}\ \le\ \|x-x'\|_{\ell^\infty(\mathsf w_0)} .
	\end{equation}
\end{lem}

The first equation of \eqref{e:SQpair} is \eqref{e:SQm} with $m=\mu$ and $c_\star=3C_\eps$. The constant $K$ depends on the mesh through $c_\star$, so \eqref{e:fulllip} is
only qualitative.

\begin{proof}
	The proof is classical \cite{Royer,DPZ96}, and we only sketch it, pathwise on the event where $A_\nu<\infty$ for
	every rational $\nu>0$. The field $v\eqdef X-\<1>$ solves, site by site,
	\begin{equation}\label{e:vlat}
		\d_tv\ =\ \Delta_\eps v+N(t,v),\qquad
		N(t,v)\eqdef-\lambda(v+\<1>)^3+(c_\star-m)(v+\<1>)+\<1>,\qquad v(0)=x ,
	\end{equation}
	with $N(t,a)-N(t,b)\le(c_\star-m)_+(a-b)$ for $a\ge b$, and $|\Delta_\eps\br\cdot^\kappa|\le C\br\cdot^\kappa$. The comparison principle applied to $v-v'-Me^{Kt}\br\cdot^\kappa$, with
	$M\eqdef\|x-x'\|_{\ell^\infty(\mathsf w_0)}$ and $K\eqdef C+(c_\star-m)_+$, gives \eqref{e:fulllip} and
	uniqueness among fields of polynomial growth. Since the cubic term dominates, $R\br\cdot^\nu$ is a supersolution for
	$R\ge\sup_z\br z^{-\nu}|x(z)|\vee C(1+A_\nu)$, which gives
	\begin{equation}\label{e:apriorilat}
		\sup_{t\le T}\sup_z\br z^{-\nu}|v(t,z)|\ \le\ \sup_z\br z^{-\nu}|x(z)|\ \vee\ C\bigl(1+A_\nu\bigr) ,
	\end{equation}
	also for the solutions $v_n$ of \eqref{e:vlat} on the boxes $\{|z|_\infty\le n\}$, with $v_n=x$ outside. These are
	finite systems of ordinary differential equations, and by \eqref{e:apriorilat} and the Arzel\`a-Ascoli theorem a
	subsequence converges at every site to a solution of \eqref{e:vlat}. By uniqueness the whole sequence converges, so
	$v$ is adapted. Continuity in $\cC^{-\frac12-\kappa}_0(\mathsf w_0)$ follows from \eqref{e:apriorilat} with
	$\nu=\kappa/2$ for finitely supported $x$, and from \eqref{e:fulllip} and \eqref{e:fixedmesh} in general.
\end{proof}

\begin{thm}\label{t:latfullspace}
	Fix $\eps\in\Meshes$ and let $X(x;\cdot)$ be the solution of Lemma~\ref{l:fullwp} with $m=\mu$ and $c_\star=3C_\eps$. Then:
	\begin{enumerate}[label=\textup{(\roman*)},leftmargin=2.6em,itemsep=2pt]
		\item\label{i:lfsmarkov} $\hPe_tF(x)\eqdef\EE[F(X(x;t))]$ is a Markov semigroup on
		$\cC^{-\frac12-\kappa}_0(\mathsf w_0)$ with the Feller property: $\hPe_tF$ is bounded and continuous for every
		bounded continuous $F$.
		\item\label{i:lfseuc} For every $b\in\Lat$ and every element $R$ of the symmetry group of $\ZZ^3$ (the $48$
		signed permutations of the coordinates), the map $x\mapsto x(R\,\cdot+b)$ is a bijection of
		$\cC^{-\frac12-\kappa}_0(\mathsf w_0)$ which, together with its inverse, has norm at most $C\br b^{\kappa}$, with $C$ independent of $\eps$, and $X(x(R\,\cdot+b);t)$ has the
		law of $X(x;t)(R\,\cdot+b)$ for every $x$ and $t\ge0$.
		\item\label{i:fsper} The periodisation $x\mapsto x^L$ of \eqref{e:periodise} is bounded on
		$\cC^{-\frac12-\kappa}_0(\mathsf w_0)$ uniformly in $L\in2\NN$ and in $\eps$, and $x^L=x$ on
		$Q_{L/2}\cap\Lat$.
	\end{enumerate}
\end{thm}

\begin{proof}
	The Markov property follows from pathwise uniqueness and the independence of the increments of $B^\eps$, and the
	Feller property from \eqref{e:fulllip} and \eqref{e:fixedmesh}. For \ref{i:lfseuc}, $z\mapsto Rz+b$ preserves nearest
	neighbours and the law of $B^\eps$, so the covariance in law follows from uniqueness, and the map is bounded on the
	state space because the blocks are radial and $\mathsf w_0(R\,\cdot+b)$ and $\mathsf w_0$ agree up to a factor $2\br b^{\kappa}$. For \ref{i:fsper},
	multiplication by $\chi_L$ is bounded uniformly in $L$, the weight of the translate by $Ln$, $n\ne0$, satisfies
	$\br{Ln}^{-\kappa}\br L^{\kappa}\le C$, and the translates interact only through the rapidly decaying tails of the
	kernels of the blocks \cite[\S2]{MP19}.
\end{proof}

Since both dynamics appear, the weighted model of this section, in the weight $\mathsf w=\br\cdot^{-\varsigma}$ of
\eqref{e:sfweights}, is the maximum of the models \eqref{e:Mtorus} centred at the origin of the trees of $\Lat$ and of
$\LatL$, started at time $s$,
\begin{equation}\label{e:Mdef}
	\fM_{s,t}\ \eqdef\ \fM^{\infty,0}_{s,t}\ \vee\ \fM^{L,0}_{s,t} ,
\end{equation}
and by Proposition~\ref{p:Mtorus}, applied to both models, for $t\in(s,s+1]$,
\begin{equation}\label{e:Mmom}
	\EE\bigl[\fM_{s,t}^{\,p}\bigr]^{1/p}\ \le\ C_p\,\varsigma^{-\bar k/2}\,(t-s)^{\theta}
	\qquad\text{for every }p<\infty .
\end{equation}
So $\fM_{s,t}$ satisfies the hypotheses of Lemma~\ref{l:cascade} with the modulus $\fb=C_\bullet\varsigma^{-\bar k/2}$,
$C_\bullet$ the constant $C_p$ of \eqref{e:Mmom} at $p=1$, and \eqref{e:cdiw} at $c=0$ holds for both equations of \eqref{e:SQpair} with $\fM_{s,t}$ in place
of $\fM^{L,c}_{s,t}$.

\begin{lem}\label{l:periodicdense}
	Every $L$-periodic field on $\Lat$ belongs to $\cC^{-\frac12-\kappa}_0(\mathsf w_0)$. In particular $\nu^\eps_L$,
	read on periodic fields, is a probability measure on that space.
\end{lem}

\begin{proof}
	A periodic field takes finitely many values, so $\mathsf w_0(z)x(z)\to0$ as $|z|\to\infty$, and by
	\eqref{e:fixedmesh} it is the limit of its restrictions to the boxes $Q_R$, which are finitely supported.
\end{proof}

\begin{lem}\label{l:numoments}
	There are constants $C_q\le(Cq)^{Cq}$, $q<\infty$, independent of $\eps\in\Meshes$ and of $L\in2\NN$, such that
	the following hold.
	\begin{enumerate}[label=\textup{(\roman*)},leftmargin=2.6em,itemsep=2pt]
		\item\label{i:onestep} $\EE\|\Xe(x;1)\|^q_{\cC^{-\frac12-\frac\kappa2}(\mathsf w_0^{1/2})}\le C_q$ for every
		$x\in\cC^{-\frac12-\kappa}_0(\mathsf w_0)$, and
		$\EE\|\Xe^L(y;1)\|^q_{\cC^{-\frac12-\frac\kappa2}(\mathsf w_0^{1/2})}\le C_q$ for every $y\in\HsL$.
		\item\label{i:numom} $\int\|x\|^q_{\cC^{-\frac12-\frac\kappa2}(\mathsf w_0^{1/2})}\,\nu^\eps_L(\dif x)\le C_q$, where a
		torus field is identified with a periodic field on $\Lat$.
		\item\label{i:nutight} $((\iota_\eps)_*\nu^\eps_L)_{\eps\in\Meshes,L\in2\NN}$ is tight on the continuum $\cC^{-\frac12-\kappa}_0(\mathsf w_0)$, and at fixed $\eps$
		the family $(\nu^\eps_L)_{L\in2\NN}$, read on periodic fields of $\Lat$, is tight on the lattice $\cC^{-\frac12-\kappa}_0(\mathsf w_0)$.
	\end{enumerate}
\end{lem}

\begin{proof}
	Fix $\varsigma\eqdef\kappa/(2\mathsf P_\ast)$, so that $\mathsf w^{\mathsf p}\ge\mathsf w_0^{1/2}$ by \eqref{e:Pstar}. By
	\eqref{e:DPD} and \eqref{e:cdiw} at $c=0$,
	\[
		\|\Xe(1)\|_{\cC^{-\frac12-\frac\kappa2}(\mathsf w_0^{1/2})}
		\ \le\ \|\<1>_0(1)\|_{\cC^{-\frac12-\frac\kappa2}(\mathsf w)}+C\bigl(1\vee\fM^{\infty,0}_{0,1}\bigr)^{\mathsf p} ,
	\]
	and the same holds on the torus. Proposition~\ref{p:Mtorus} bounds the moments
	of the second term. The first is not controlled by the model, which contains $\<1>_0$ at the index
	$-\frac12-\kappa-4\theta$. Its moments are bounded as in the proof of Proposition~\ref{p:Mtorus}, since $\<1>_0$ satisfies
	\eqref{e:blockfromB} with $\alpha=-\frac12$, so that at the index $-\frac12-\frac\kappa2$ the factor $2^{-j\kappa/2}$ absorbs
	$(2+j)^{1/2}$. In both cases the constants are
	$(Cq)^{\bar k/2}$ at order $q$ by the hypercontractivity of Lemma~\ref{l:cube}. This is \ref{i:onestep}, and \ref{i:numom} follows by the invariance of $\nu^\eps_L$. For
	\ref{i:nutight}, by \ref{i:numom} and Lemma~\ref{l:ext} the measures give mass at least $1-C/R$ to a ball of radius
	$CR$ of the continuum space $\cC^{-\frac12-\frac\kappa2}(\mathsf w_0^{1/2})$, which is relatively compact in
	$\cC^{-\frac12-\kappa}_0(\mathsf w_0)$ \cite[\S2]{GH19}. At fixed $\eps$ the ball of radius $R$ of the lattice space
	is contained in $\{\sup_z\br z^{-\kappa/2}|x(z)|\le C_\eps R\}$ by \eqref{e:fixedmesh}, which is compact in the
	lattice space $\cC^{-\frac12-\kappa}_0(\mathsf w_0)$.
\end{proof}

\subsection{Reduction to a localised linear equation}\label{ss:diffeq}

The two dynamics of Theorem~\ref{t:speedintro} carry the same counterterm and differ only outside the box $Q_L$, where their noises are uncorrelated.

In both parts of Theorem~\ref{t:speedintro} one process runs from time $0$ and the other is started at time $1$ from a
configuration which agrees with the first one on $Q_{L/2}$. The two parts differ only in which process is started
at time $1$, and the following definition covers both.

\begin{defn}\label{d:restartpair}
	A restart pair is a pair $(\Xe,\Xe^L)$ of solutions of the two equations of \eqref{e:SQpair}, driven by $B^\eps$ and $B^{\eps,L}$, of one of the following kinds.
	\begin{enumerate}[label=\textup{(\Alph*)},leftmargin=2.6em,itemsep=2pt]
		\item\label{i:pairA} $\Xe$ is defined on $[0,\infty)$, from an $\fF_0$-measurable initial condition in
		$\cC^{-\frac12-\kappa}_0(\mathsf w_0)$, and $\Xe^L$ on $[1,\infty)$, from $\Xe^L(1)\eqdef\Xe(1)^L$.
		\item\label{i:pairB} $\Xe^L$ is defined on $[0,\infty)$, from an $\fF_0$-measurable initial condition in $\HsL$, and
		$\Xe$ on $[1,\infty)$, from $\Xe(1)\eqdef\Xe^L(1)$, identified with a periodic field on $\Lat$.
	\end{enumerate}
	In both cases the two configurations at time $1$ coincide on $Q_{L/2}\cap\Lat$. We call extended fields of the
	pair the processes on $[0,\infty)$, at the sites of $Q_{L/2}\cap\Lat$,
	\begin{equation}\label{e:extended}
		\begin{aligned}
		\text{in \ref{i:pairA}:}&\quad&
		X^\circ_\eps&\eqdef\Xe,
		&\qquad
		X^{L,\circ}_\eps&\eqdef\Xe\,\one_{[0,1)}+\Xe^L\,\one_{[1,\infty)},\\
		\text{in \ref{i:pairB}:}&\quad&
		X^\circ_\eps&\eqdef\Xe^L\,\one_{[0,1)}+\Xe\,\one_{[1,\infty)},
		&\qquad
		X^{L,\circ}_\eps&\eqdef\Xe^L .
		\end{aligned}
	\end{equation}
\end{defn}

An extended field follows, before time $1$, the process which is already running.
This lets us start the trees before the restart time, so that the bounds on the remainders do not blow up at time $1$ (Lemma~\ref{l:shorttime}).

\begin{prop}\label{p:pairspeed}
	In the setting of Theorem~\ref{t:speedintro}, for every restart pair,
	\begin{equation}\label{e:pairspeed}
		\EE\bigl|\scal{f,\Xe(1+T)-\Xe^L(1+T)}_\eps\bigr|
		\ \le\ C\,\|f\|_{\eps}\,e^{\mathsf rT^{\mathsf n}}\,e^{-\frac{3\gamma}{64}L} ,
	\end{equation}
	where $\|f\|_\eps$ is the norm of the restriction of $f$ in $L^2(\Lat)$.
\end{prop}

\begin{proof}[Proof of Theorem~\ref{t:speedintro} from Proposition~\ref{p:pairspeed}]
	The pairs of \ref{i:speedintroA} and \ref{i:speedintroB} are restart pairs of kinds \ref{i:pairA} and \ref{i:pairB},
	and $\|f\|_\eps\le C\|f\|_{\bB^1_2}$, so \eqref{e:pairspeed} gives \eqref{e:speedintro} with $\mathsf c=\frac{3\gamma}{64}$.
\end{proof}

For Proposition~\ref{p:pairspeed}, let $(\Xe,\Xe^L)$ be a restart pair
and $\Upsilon\eqdef\Xe-\Xe^L$ on $[1,\infty)\times\Lat$. Both equations carry the counterterm $C_\eps$
and the mass $\mu$, so by $\Xe^3-(\Xe^L)^3=(\Xe^2+\Xe\Xe^L+(\Xe^L)^2)\Upsilon$,
\begin{equation}\label{e:diffeq}
	\lL\Upsilon\ =\ -\,\mathcal U\,\Upsilon\ +\ \eta,
	\qquad \Upsilon(1)=\Xe(1)-\Xe^L(1) ,
\end{equation}
an exact identity at fixed $\eps$, in integral form site by site, with
\begin{equation*}
	\mathcal U\ \eqdef\ \lambda\bigl(\Xe^2+\Xe\Xe^L+(\Xe^L)^2\bigr)-3C_\eps+\mu-1 ,
	\qquad
	\eta\ \eqdef\ \sqrt2\bigl(\dot B^\eps-\dot B^{\eps,L}\bigr) .
\end{equation*}
The source $\eta$ vanishes on $Q_L\cap\Lat$ by \eqref{e:noiseL}. We subtract the solutions and not their Da
Prato-Debussche expansions \eqref{e:DPD}, so that the divergent constant $9\lambda^2b_\eps$ contained in
$C_\eps$ multiplies the unknown instead of a known field, where it would be a divergent source.

The pairing in \eqref{e:pairspeed} is $\scal{f,\Upsilon(1+T)}_\eps$ with $\supp f\subset B_{L/32}$,
but $\Upsilon$ is not small far from the origin, where the two noises are unrelated, so we localise. Let
$\varphi,\psi\in C^\infty_c(\RR^3)$ be radial with values in $[0,1]$,
\begin{equation*}
	\varphi\equiv1\ \text{ on }B_{1/8},\quad\supp\varphi\subset B_{3/16};
	\qquad
	\psi\equiv1\ \text{ on }B_{7/32},\quad\supp\psi\subset B_{1/4},
\end{equation*}
and $\varphi_L\eqdef\varphi(\cdot/L)$, $\psi_L\eqdef\psi(\cdot/L)$, restricted to $\Lat$. Then
$|\d^k\varphi_L|+|\d^k\psi_L|\le C_kL^{-|k|}$, the discrete derivatives obey the same bounds, and for $L\ge L_0$,
with $L_0\ge512$ an absolute constant fixed from now on, $\psi_L\equiv1$ at every site within distance $1$ of
$\supp\varphi_L$.

To bound $\Upsilon$ near the origin we shall expand both solutions around the same trees of $\Lat$. For the torus
solution this is possible only inside the box, where its noise and its Laplacian are those of $\Lat$, and, for trees
started before the restart time, only inside $Q_{L/2}$, where the two configurations agree at time $1$. We
therefore fix two regions on which the remainders will be bounded (Lemma~\ref{l:shorttime}), the first for trees
started after the restart time, the second for trees started before it,
\begin{equation}\label{e:RL}
	\mathsf R_L\ \eqdef\ \bigl\{z\in\Lat:\ |z|_\infty\le\tfrac L4+2\bigr\}\ \supset\ \supp\psi_L,
	\qquad
	\mathsf R^\circ_L\ \eqdef\ \bigl\{z\in\Lat:\ |z|\le\tfrac{7L}{32}+2\bigr\}.
\end{equation}
For $L\ge L_0$ every site within distance $4$ of $\mathsf R_L$ lies in $Q_L$ together with its nearest neighbours,
and every site within distance $4$ of $\mathsf R^\circ_L$ lies in $Q_{L/2}$ (see Figure~\ref{f:nested} below). Let
$V\eqdef\varphi_L\,\Upsilon$.
Since $\varphi_L\equiv1$ on $\supp f$, $\scal{f,\Upsilon}_\eps=\scal{f,V}_\eps$, and since $\Xe(1)=\Xe^L(1)$
on $Q_{L/2}\supset\supp\varphi_L$, $V(1)=0$. With $\nabla^\pm_ig(x)\eqdef\pm\eps^{-1}(g(x\pm\eps e_i)-g(x))$,
the discrete Leibniz rule reads
\begin{equation*}
	\Delta_\eps(\varphi_L\Upsilon)\ =\ \varphi_L\Delta_\eps\Upsilon+\Upsilon\,\Delta_\eps\varphi_L
	+\sum_{i=1}^3\sum_{\pm}\nabla^\pm_i\varphi_L\,\nabla^\pm_i\Upsilon ,
\end{equation*}
and multiplying \eqref{e:diffeq} by $\varphi_L$, with $\varphi_L\eta=0$ because $\supp\varphi_L\subset Q_L$,
\begin{equation}\label{e:loceq}
	\lL V\ =\ -\,\mathcal U\,V
	\ \underbrace{-\ \sum_{i,\pm}\nabla^\pm_i\varphi_L\,\nabla^\pm_i\Upsilon\ -\ (\Delta_\eps\varphi_L)\,\Upsilon}_{\eqdef\ \mathcal G},
	\qquad V(1)=0 .
\end{equation}
The terms $\mathcal G$ supported near the annulus live within distance $\eps$ of the annulus $B_{3L/16}\setminus B_{L/8}$ and are of
the size of the solution. They become small, of size $e^{-aL/8}$, only when measured with the factor $\varrho_a$.

To apply Theorem~\ref{t:prop} to \eqref{e:loceq} the potential has to be of the form
\eqref{e:potstruct}. We fix a starting time $s\ge1$ and expand both solutions around the trees \eqref{e:trees} of the
\emph{infinite} lattice started at time $s$,
\begin{equation}\label{e:twoexp}
	\begin{aligned}
	\Xe&=\<1>_s+Y_s\ \ \text{on }\Lat,
	&\qquad
	Y_s&=-\lambda\<30>_s+\zeta_s,\\
	\Xe^L&=\<1>_s+Y^L_s\ \ \text{at the sites of }Q_L,
	&\qquad
	Y^L_s&=-\lambda\<30>_s+\zeta^L_s .
	\end{aligned}
\end{equation}
The second expansion is useless far from the box, where the trees of $\Lat$ are unrelated to the torus noise, but
in $\mathsf R_L$ the field $\zeta^L_s$ solves the same remainder equation as $\zeta_s$, and
Lemma~\ref{l:shorttime} bounds it as Theorem~\ref{t:cdiw} bounds $\zeta_s$. On $Q_L$ the trees cancel,
$\Upsilon=\zeta_s-\zeta^L_s$. Far from the box, where the two solutions decorrelate, $\mathcal U$
contains a term of size $-\lambda a_\eps\asymp-\lambda\eps^{-1}$, but only its values on $\supp\varphi_L\supset\supp V$
matter, so we set
\begin{equation}\label{e:Ustar}
	\mathcal U_\star\ \eqdef\ \mathcal V^{\mathrm{lin}}+\psi_L\bigl(\mathcal U-\mathcal V^{\mathrm{lin}}\bigr),
	\qquad\text{so that}\qquad \mathcal U_\star=\mathcal U\ \text{ on }\supp\varphi_L .
\end{equation}
It is a function of $\Xe$ and $\Xe^L$ only, so it does not depend on the starting time (only its decomposition
into trees does), and there is one propagator for the whole horizon. Since $\mathcal U_\star V=\mathcal UV$,
\begin{equation*}
	\lL V\ =\ -\,\mathcal U_\star\,V\ +\ \mathcal G,
	\qquad V(1)=0 ,
\end{equation*}
and $V$ is produced by these terms alone. To decompose $\mathcal U_\star$ we use, on $\supp\psi_L$ and by
$\Xe^L=\Xe-\Upsilon$,
\begin{equ}
	\mathcal U-\mathcal V^{\mathrm{lin}}
	\ =\ -\lambda\,\Upsilon\bigl(\Xe^L+2\Xe\bigr)
	\ =\ -\lambda\bigl(Y_s-Y^L_s\bigr)\bigl(3\<1>_s+Y^L_s+2Y_s\bigr) ,
\end{equ}
together with $\Xe^2=\<2>_s+\EE[\<1>_s^2]+2\<1>_sY_s+Y_s^2$ and
$3C_\eps=3\lambda a_\eps-9\lambda^2b_\eps$. Collecting the terms,
\begin{equation}\label{e:Ustarsplit}
	\mathcal U_\star\ =\ 3\lambda\<2>_s+\mathcal V^\star_\flat+9\lambda^2b_\eps+\mathcal Q^\star_s
	-3\lambda\,\Theta^{(1)}_s+\mu-1 ,
\end{equation}
where, with $\Theta^{(1)}_s$ and $b_\eps$ those of the infinite lattice, \eqref{e:Theta1def} and \eqref{e:beps},
\begin{align*}
	\mathcal V^\star_\flat&\eqdef6\lambda\,\<1>_sY_s-3\lambda\,\<1>_s\,\psi_L\bigl(\zeta_s-\zeta^L_s\bigr),\\
	\mathcal Q^\star_s&\eqdef3\lambda\,(1-\psi_L)\,Y_s^2
	+\lambda\,\psi_L\bigl[Y_s^2+Y_sY^L_s+(Y^L_s)^2\bigr]\ \ \ge\ 0 ,
\end{align*}
Indeed, $Y_s-Y^L_s=\zeta_s-\zeta^L_s$, the quadratic part of $\psi_L(\mathcal U-\mathcal V^{\mathrm{lin}})$ combines with
$3\lambda Y_s^2$ into $\mathcal Q^\star_s$, non-negative by $0\le\psi_L\le1$ and
$Y_s^2+Y_sY^L_s+(Y^L_s)^2=\tfrac12[Y_s^2+(Y^L_s)^2+(Y_s+Y^L_s)^2]$, and the scalar part is that of
$\mathcal V^{\mathrm{lin}}$. Hence \eqref{e:Ustarsplit} is \eqref{e:Vsplitlin} up to the second summand of
$\mathcal V^\star_\flat$, a product of the first tree with a function.

\subsection{Proof of Proposition~\ref{p:pairspeed}}\label{ss:speedproof}

Let $\sJ_{r,t}$ be the propagator of $\lL+\mathcal U_\star$, so that $V(t)=\int_1^t\sJ_{r,t}\,\mathcal G(r)\dif r$. We
measure $V$ in $L^2(\varrho_a\mathsf w^{\mathsf P})$, $a\in[\gamma,2\gamma]$, the exponential factor entering as the
conjugation \eqref{e:conjconv}. Theorem~\ref{t:prop} bounds $\sJ_{r,t}$ in this norm while the model stays below a
threshold, so, as in \S\ref{ss:iter}, we use the restart chain \eqref{e:cascade} built from the model \eqref{e:Mdef}. We need
a bound on the torus remainder inside the box (Lemma~\ref{l:shorttime}), Assumption~\ref{a:pot} for
$\mathcal U_\star$ (Proposition~\ref{p:Ustar}), and the smallness of the terms supported near the annulus in a norm that
Theorem~\ref{t:prop} propagates (Proposition~\ref{p:source}).

For a restart pair and a starting time $\sigma\ge0$ let, at times $t\ge\sigma$, with the
trees of the \emph{infinite} lattice,
\begin{equation}\label{e:zetaext}
	\zeta^\circ_\sigma\ \eqdef\ X^\circ_\eps-\<1>_\sigma+\lambda\<30>_\sigma,
	\qquad
	\zeta^{L,\circ}_\sigma\ \eqdef\ X^{L,\circ}_\eps-\<1>_\sigma+\lambda\<30>_\sigma .
\end{equation}
For $\sigma\ge1$ they are defined on $Q_L$ and are the remainders $\zeta_\sigma$ and $\zeta^L_\sigma$
of \eqref{e:twoexp}. For $\sigma<1$ they are defined on $Q_{L/2}$, along the extended fields \eqref{e:extended},
which coincide there on $[0,1]$. Let $\mathsf K_{\sigma,t}\eqdef1\vee\fM_{\sigma,t}$.

\begin{lem}\label{l:shorttime}
	Let $\mathsf p$ be the exponent \eqref{e:pcdi} and $\mathsf R_L$, $\mathsf R^\circ_L$ the regions \eqref{e:RL}.
	There is $C<\infty$ such that
	for every $\eps\in\Meshes$, every $L\in2\NN$ with $L\ge L_0$, every restart pair, every $\sigma\ge1$,
	every $t\in(\sigma,\sigma+1]$ and every $\zeta\in\{\zeta^\circ_\sigma,\zeta^{L,\circ}_\sigma\}$,
	\begin{equation}\label{e:shorttime}
		\sup_{x\in\mathsf R_L}\mathsf w^{\mathsf p}(x)\bigl|\zeta(t,x)\bigr|
		\ \le\ C\,\mathsf K_{\sigma,t}^{\mathsf p}\,(t-\sigma)^{-\frac12},
		\qquad
		\bigl\|\chi\,\zeta(t)\bigr\|_{\cC^{\frac12+4\kappa}(\mathsf w^{\mathsf p})}
		\ \le\ C\,\mathsf K_{\sigma,t}^{\mathsf p}\,(t-\sigma)^{-\frac34-4\kappa} ,
	\end{equation}
	for every $\chi$ on $\Lat$ supported in $\mathsf R_L$ which is the restriction of $\chi_0(\cdot/L)$ with
	$\chi_0\in C^\infty_c(\RR^3)$, the constant depending on finitely many derivatives of $\chi_0$. For
	$\sigma\in[0,\frac12]$ the two bounds hold with the supremum over $\mathsf R^\circ_L$ and for $\chi$ supported in
	$\mathsf R^\circ_L$.
\end{lem}

\begin{proof}
	Let $X^\flat$ be one of the two extended fields, $\zeta$ its remainder \eqref{e:zetaext} and
	$v\eqdef\lambda^{1/2}(X^\flat-\<1>_\sigma)$ as in \eqref{e:vdef}. The coming down from infinity on a set of sites,
	Proposition~\ref{p:cdibox}, gives \eqref{e:shorttime} on $\mathsf R_L$ if $\sigma\ge1$, and on $\mathsf R^\circ_L$ if
	$\sigma\le\frac12$. It needs two inputs at the sites within distance $3$ of the region: $v$ solves \eqref{e:veq} without
	forcing, with the trees of $\Lat$ started at time $\sigma$, and it satisfies the crude bound \eqref{e:crudeR} with
	$\mathsf A=C\mathsf K_{\sigma,t}$.

	The equation holds because, by \eqref{e:noiseL}, the two equations of \eqref{e:SQpair} coincide at the sites of
	$Q_L$ whose neighbours lie in $Q_L$, and, if $\sigma\le\frac12$, because the two processes agree at time $1$ on
	$Q_{L/2}$, so that $X^\flat$ is continuous in time there. The regions \eqref{e:RL} are chosen so that the sites
	within distance $3$ lie, with their neighbours, in $Q_L$, respectively in $Q_{L/2}$. For the crude bound,
	Lemma~\ref{l:crudew} and \eqref{e:treesize} give, for a process $X$ of the pair defined on $[\sigma,\infty)$,
	\begin{equation}\label{e:crudebox}
		|X(r,x)|\ \le\ C\,\mathsf K_{\sigma,t}\,\mathsf w(x)^{-1}\Bigl[(r-\sigma)^{-\frac12}+\eps^{-\frac12-\bar\kappa}\Bigr]
		\qquad\text{for }r\in(\sigma,t]\text{ and }x\in\Lat .
	\end{equation}
	If $\sigma\le\frac12$ the process started at time $1$ starts from $Z(1)^L$ or from the periodic lift of $Z(1)$, $Z$
	being the other process. By \eqref{e:crudebox} for $Z$ at $r=1$, and since the periodisation does not increase a
	supremum weighted by $\mathsf w$, this initial condition is at most $C\mathsf K_{\sigma,t}\mathsf w^{-1}\eps^{-\frac12-\bar\kappa}$,
	and the second part of Lemma~\ref{l:crudew} gives \eqref{e:crudebox} on $[1,t]$ for it as well.
\end{proof}

Given $M\in(0,1]$ we fix the threshold
\begin{equation}\label{e:Mcircspeed}
	M_\circ\ \eqdef\ M/C_\lambda ,
\end{equation}
with $C_\lambda$ the constant of Proposition~\ref{p:Ustar}, and a power $\mathsf P\le\mathsf P_\ast$ of the weight with
$\mathsf P\ge2\mathsf p+1$. The exponents $1+\mathsf p$ and $2\mathsf p$ are at most $\mathsf P_\ast$.

\begin{prop}\label{p:Ustar}
	Let $(\Xe,\Xe^L)$ be a restart pair, $s\ge1$, $t\in(s,s+\ell]$ with $\ell\le\tfrac12$, and let
	$\mathcal U_\star$ be decomposed as in \eqref{e:Ustarsplit}. There is $C_\lambda<\infty$, depending only on
	$\theta$, $\lambda$ and $\mu$, such that on the event $\{\fM_{s,t}\le M_\circ\}$ the potential
	$\mathcal U_\star$ satisfies Assumption~\ref{a:pot} on $(s,t]$, on the infinite lattice, with starting time $s$, threshold
	$M$, provided $L\ge L_0$. Moreover $\mathcal Q^\star_s$ satisfies \eqref{e:Qrate} with $k=2\mathsf p$ and
	$M_{\mathcal Q}=C\mathsf K_{s,t}^{2\mathsf p}$.
\end{prop}

\begin{proof}
	On $\{\fM_{s,t}\le M_\circ\}$ we have $\mathsf K_{s,t}=1$. By \eqref{e:Ustarsplit}, $\mathcal U_\star$ differs from
	\eqref{e:Vsplitlin}, formed with the trees of $\Lat$, only through the non-negative $\mathcal Q^\star_s$ and the term
	$-3\lambda\<1>_s\,g$ of $\mathcal V^\star_\flat$, $g\eqdef\psi_L(\zeta_s-\zeta^L_s)$. So \ref{i:P1} and
	\ref{i:P3}--\ref{i:P5} hold as in Lemma~\ref{l:linpot}, with $\mathsf S^{(2)}=9\lambda^2\<2>_s\rodot\<20>_s$ and the
	constant $C_\lambda\ge9\lambda^2\vee3\lambda$, \ref{i:P6} holds at fixed mesh by Lemma~\ref{l:fullwp} and
	\eqref{e:Anu}, and \eqref{e:Vflat} gives \ref{i:P2} for $6\lambda\<1>_sY_s$. By Lemma~\ref{l:shorttime} with
	$\chi=\psi_L$, the function $g$ has the bounds of $\zeta_s$,
	\begin{equ}
		\|g(r)\|_{L^\infty(\mathsf w^{\mathsf p})}\ \le\ C\,(r-s)^{-\frac12},
		\qquad
		\|g(r)\|_{\cC^{\frac12+4\kappa}(\mathsf w^{\mathsf p})}\ \le\ C\,(r-s)^{-\frac34-4\kappa} ,
	\end{equ}
	so, as for \eqref{e:Vflat}, $g\prec\<1>_s$ contributes to $\mathcal V_\sharp$ and $\<1>_s\prec g+\<1>_s\odot g$ to
	$\mathcal V_\natural$, in the weight $\mathsf w^{1+\mathsf p}$, the resonant product being classical since
	$\frac12+4\kappa-\frac12-\kappa-4\theta>0$. Finally $0\le\mathcal Q^\star_s\le3\lambda(Y_s^2+\psi_L(Y^L_s)^2)$, and
	$|Y_s|$ and $\psi_L|Y^L_s|$ are at most $C\mathsf K_{s,t}^{\mathsf p}\mathsf w^{-\mathsf p}(u-s)^{-\frac12}$ by
	\eqref{e:cdiw} and Lemma~\ref{l:shorttime}, which gives \eqref{e:Qrate}.
\end{proof}

\begin{figure}[ht]
	\centering
	\begin{tikzpicture}[every node/.style={font=\small}]
		\def\radF{0.7}\def\radA{1.9}\def\radB{3.1}\def\radC{4.0}\def\radD{4.9}\def\radE{6.0}\def\radG{7.5}\def\radH{8.4}
		\def\radDp{5.2}\def\radEp{6.3}
		\foreach \xx in {\radF,\radA,\radB,\radC,\radD,\radE,\radG,\radH} {\draw[black!35,very thin] (\xx,0) -- (\xx,4.85);}
		\foreach \yy/\xend/\lab/\role in {
			4.5/\radF/{$\supp f$}/{test function},
			3.0/\radDp/{$\mathsf R^\circ_L$}/{Lemma~\ref{l:shorttime} for $\sigma\le\frac12$},
			2.0/\radE/{$Q_{L/2}$}/{same configuration at time $1$},
			1.5/\radEp/{$\mathsf R_L$}/{Lemma~\ref{l:shorttime} for $\sigma\ge1$},
			0.5/\radH/{$Q_L$}/{same noise and Laplacian}}
		{
			\draw[fill=white] (0,\yy-0.13) rectangle (\xend,\yy+0.13);
			\node[anchor=east] at (-0.15,\yy) {\lab};
			\node[anchor=west,font=\footnotesize] at (8.8,\yy) {\role};
		}
		\foreach \yy/\xone/\xzero/\lab/\role in {
			4.0/\radA/\radB/{$\varphi_L$}/{$V=\varphi_L\Upsilon$; $\mathcal G$ on the light part},
			3.5/\radC/\radD/{$\chi^\sharp_L$}/{cut-off in $\mathcal G_1$ \eqref{e:sourcetable}},
			2.5/\radD/\radE/{$\psi_L$}/{potential $\mathcal U_\star$ \eqref{e:Ustar}},
			1.0/\radG/\radH/{$\chi_L$}/{periodisation \eqref{e:periodise}}}
		{
			\fill[black!60] (0,\yy-0.13) rectangle (\xone,\yy+0.13);
			\fill[black!20] (\xone,\yy-0.13) rectangle (\xzero,\yy+0.13);
			\draw (0,\yy-0.13) rectangle (\xzero,\yy+0.13);
			\node[anchor=east] at (-0.15,\yy) {\lab};
			\node[anchor=west,font=\footnotesize] at (8.8,\yy) {\role};
		}
		\node[anchor=west,font=\scriptsize,inner sep=1.5pt] at (\radDp,3.0) {$+2$};
		\node[anchor=west,font=\scriptsize,inner sep=1.5pt] at (\radEp,1.5) {$+2$};
		\draw[->] (0,0) -- (8.75,0);
		\foreach \xx/\tl in {0/{$0$},\radF/{$\frac L{32}$},\radA/{$\frac L8$},\radB/{$\frac{3L}{16}$},\radC/{$\frac{13L}{64}$},
			\radD/{$\frac{7L}{32}$},\radE/{$\frac L4$},\radG/{$\frac{9L}{20}$},\radH/{$\frac L2$}}
			{\draw (\xx,0.06) -- (\xx,-0.06) node[anchor=north,font=\footnotesize] {\tl};}
	\end{tikzpicture}
	\caption{The cut-offs and the regions of this section along a coordinate half-axis, not to scale. A white bar is a
	set. For a cut-off, the dark part of the bar is where it equals $1$ and the light part is the rest of its support.
	The two regions \eqref{e:RL} exceed the marked radius by $2$, and for $L\ge L_0$ the marked radii are at distance at
	least $L/64\ge8$ from each other.}
	\label{f:nested}
\end{figure}
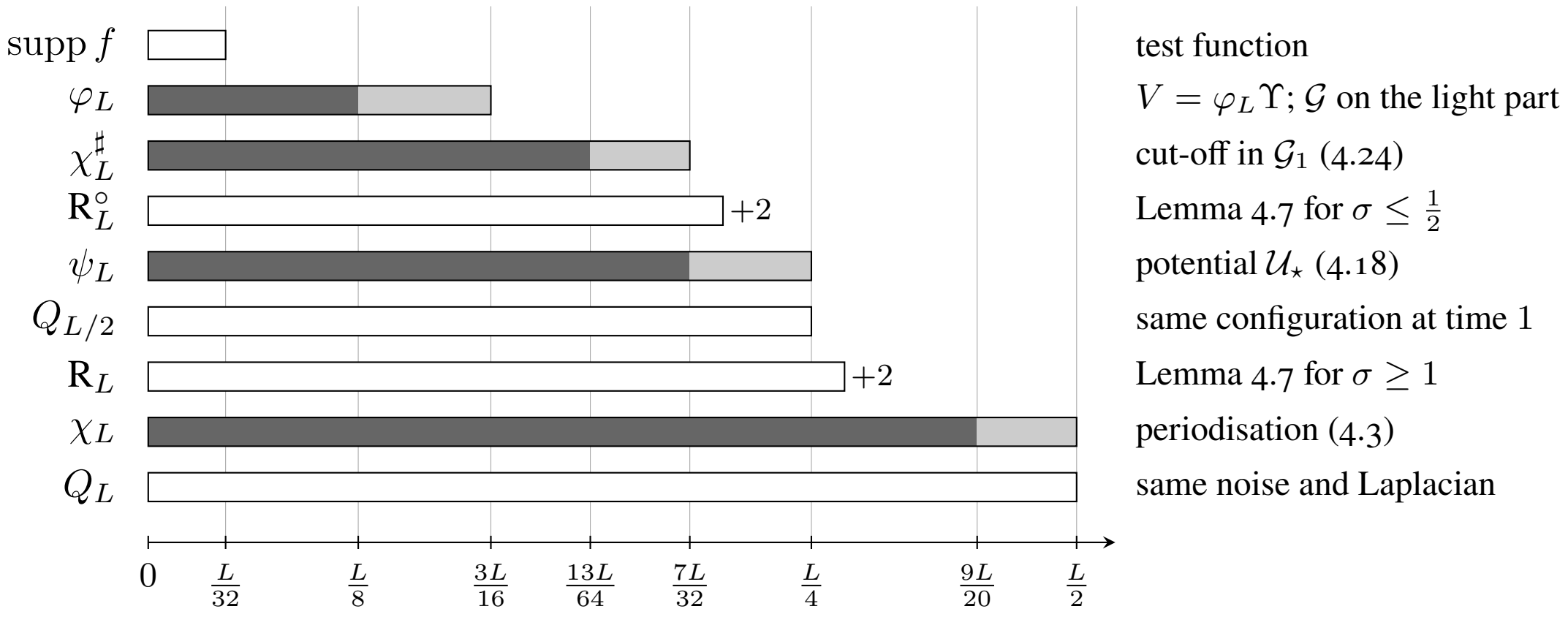

On $Q_{L/2}$, which contains the support of $\mathcal G$ and the neighbouring sites, the trees
cancel in $\Upsilon$, and for every starting time $\sigma$
\begin{equation*}
	\Upsilon\ =\ \zeta^\circ_\sigma-\zeta^{L,\circ}_\sigma
	\qquad\text{on }Q_{L/2}\cap\Lat\text{ and at times }t\ge1\vee\sigma .
\end{equation*}
Fix $\chi^\sharp\in C^\infty_c(\RR^3)$ with values in $[0,1]$, equal to $1$ on $B_{13/64}$ and supported in
$B_{7/32}$, and let $\chi^\sharp_L\eqdef\chi^\sharp(\cdot/L)$. For $L\ge L_0$, $\chi^\sharp_L\equiv1$ at every site
within distance $1$ of $\supp\varphi_L\subset B_{3L/16}$ and $\supp\chi^\sharp_L\subset\mathsf R^\circ_L\subset\mathsf R_L$,
so $\nabla^\pm_i\Upsilon=\nabla^\pm_i(\chi^\sharp_L\Upsilon)$ on $\supp\nabla^\pm_i\varphi_L$ and
\begin{equation}\label{e:sourcetable}
	\mathcal G\ =\ \mathcal G_1+\mathcal G_2,
	\qquad
	\mathcal G_1\eqdef-\sum_{i,\pm}\nabla^\pm_i\varphi_L\,\nabla^\pm_i\bigl(\chi^\sharp_L(\zeta^\circ_\sigma-\zeta^{L,\circ}_\sigma)\bigr),
	\qquad
	\mathcal G_2\eqdef-(\Delta_\eps\varphi_L)\bigl(\zeta^\circ_\sigma-\zeta^{L,\circ}_\sigma\bigr) .
\end{equation}
Figure~\ref{f:nested} shows how the cut-offs and the regions of this section are nested.

\begin{prop}\label{p:source}
	Let $\sigma\in[0,\frac12]\cup[1,\infty)$ and $t\in(\sigma,\sigma+1]$ with $t\ge1$, let $a\in[\gamma,2\gamma]$, and let
	$\fMs_{\sigma,t}\eqdef\mathsf K_{\sigma,t}^{\mathsf p}$. There is $C<\infty$ such that, for $L\ge L_0$,
	\begin{equation}\label{e:sourcebd}
		\bigl\|\mathcal G_1(t)\bigr\|_{\bB^{-\frac12+4\kappa}_{2}(\varrho_a\mathsf w^{\mathsf P})}
		\le C\,e^{-\frac{\gamma L}8}\,\fMs_{\sigma,t}\,(t-\sigma)^{-\frac34-4\kappa},
		\quad
		\bigl\|\mathcal G_2(t)\bigr\|_{L^2(\varrho_a\mathsf w^{\mathsf P})}
		\le C\,e^{-\frac{\gamma L}8}\,\fMs_{\sigma,t}\,(t-\sigma)^{-\frac12} .
	\end{equation}
\end{prop}

\begin{proof}
	The coefficients $\nabla^\pm_i\varphi_L$ and $\Delta_\eps\varphi_L$ are smooth on the scale $L$ and supported at
	distance at least $L/8-1$ from the origin, where $\varrho_a\le e^{\gamma}e^{-\gamma L/8}$. Precisely, let $h$ be the
	restriction to $\Lat$ of a smooth function supported in $B_L\setminus B_R$, $1\le R\le L$, with
	$\|\d^jh\|_{L^\infty}\le C_jL^{-m-j}$. Then for $\beta\in[0,1]$ and $a\in[\gamma,2\gamma]$,
	\begin{equation}\label{e:tool2}
		\bigl\|h\,g\bigr\|_{\bB^{-\beta}_2(\varrho_a\mathsf w^{\mathsf P})}\ \le\ C\,L^{1-m}\,e^{-aR}\,\bigl\|g\bigr\|_{\cC^{-\beta}(\mathsf w^{\mathsf P})} ,
	\end{equation}
	the norms being read as $L^2(\varrho_a\mathsf w^{\mathsf P})$ and $L^\infty(\mathsf w^{\mathsf P})$ for $\beta=0$. Indeed,
	$\varrho_ah=e^{-aR}\mathsf m$ with $\mathsf m\eqdef e^{-a(\br\cdot-R)}h$ smooth, whose $\bB^N_2$ norms are at most
	$CL^{-m}\|e^{-\gamma(|\cdot|-R)}\|_{L^2(\{|z|\ge R-2\})}\le CL^{1-m}$ \cite[\S2]{MP19}, and \ref{t:bony} for
	$\beta>0$, H\"older's inequality for $\beta=0$, bound the product $\mathsf m\,g$.

	By \ref{t:grad} and Lemma~\ref{l:shorttime} with $\chi=\chi^\sharp_L$, the fields
	$\nabla^\pm_i(\chi^\sharp_L(\zeta^\circ_\sigma-\zeta^{L,\circ}_\sigma))(t)$ in $\mathcal G_1$ are bounded in
	$\cC^{-\frac12+4\kappa}(\mathsf w^{\mathsf p})$ by $C\fMs_{\sigma,t}(t-\sigma)^{-\frac34-4\kappa}$, and \eqref{e:tool2}
	with $m=1$, $R=L/8-1$ and $\beta=\tfrac12-4\kappa$ gives the first bound of \eqref{e:sourcebd}. For $\mathcal G_2$,
	\eqref{e:tool2} with $m=2$, $\beta=0$ and the first bound of \eqref{e:shorttime} gives the second.
\end{proof}

The index $\beta=\tfrac12-4\kappa$ of $\mathcal G_1$ lies in the range
\eqref{e:betarange}, and the blow-ups in \eqref{e:sourcebd} are at the starting time $\sigma$ of the remainders, which we
take at a positive distance before the step on which the source is propagated.

\begin{proof}[Proof of Proposition~\ref{p:pairspeed}]
	We first fix the parameters. Let $M\eqdef1$ and $M_\circ$ as in \eqref{e:Mcircspeed}, so that on a step
	where $\fM\le M_\circ$ Assumption~\ref{a:pot} holds with threshold $M$ by Proposition~\ref{p:Ustar}. Let $\ell_1$
	be the length of Theorem~\ref{t:prop} and $C_\star$ the largest of its constants over $\beta=0$ and
	$\beta=\tfrac12-4\kappa$. Let $A\eqdef2^3(C_\star\vee1)^4\vee2$ and $\eta_0=\eta_0(A)$ as in
	Lemma~\ref{l:cascade}\ref{i:cascadelong}. We define, in this order,
	\begin{equation*}
		\varsigma\ \eqdef\ \frac{c_\ast}{\log(T+e)},\qquad
		\ell\ \eqdef\ \ell_1\wedge\ell_1(2\gamma)^{-2}\wedge\ell_0(\varsigma)\wedge\tfrac12,\qquad
		\varkappa\ \eqdef\ \frac{\gamma}{T},
	\end{equation*}
	where $c_\ast\in(0,\kappa/\mathsf P_\ast]$ is fixed below, independently of $T$, so that $\varsigma$ satisfies
	\eqref{e:Pstar}, and $\ell_0(\varsigma)=(\eta_0M_\circ\varsigma^{\bar k/2}/C_\bullet)^{1/\theta}$ is the length of
	Lemma~\ref{l:cascade} for the modulus $\fb=C_\bullet\varsigma^{-\bar k/2}$. With
	$\mathsf n_0\eqdef\bar k/(2\theta)$ we have $\ell\ge c\,\varsigma^{\mathsf n_0}$, with $c\in(0,1]$ independent of $T$
	and of $c_\ast$. Since $\log T\le\log(T+e)$ and $\varsigma\log\frac1\varsigma\le c_\ast(\frac1e+\log\frac1{c_\ast})$,
	\begin{equ}
		\varsigma\,\log\frac1{\varkappa\ell}
		\ \le\ \varsigma\Bigl(\log T+\log\tfrac1\gamma+\log\tfrac1c+\mathsf n_0\log\tfrac1\varsigma\Bigr)
		\ \le\ c_\ast\Bigl(1+\log\tfrac1\gamma+\log\tfrac1c+\mathsf n_0\bigl(\tfrac1e+\log\tfrac1{c_\ast}\bigr)\Bigr)\ \le\ 1
	\end{equ}
	for $c_\ast$ small enough, depending only on $\theta$, $\lambda$ and $\mu$. So \eqref{e:kappaell} and
	\eqref{e:ellrate} hold for every $T\ge1$, and Theorem~\ref{t:prop} applies with every rate
	$a\in[\gamma,2\gamma]$. Let $\tau(n)$ be the restart chain \eqref{e:cascade} built from $\fM_{s,t}$ at the
	threshold $M_\circ$ and started at $\tau(0)\eqdef1$, and $\mathsf N$ the number of its steps before $1+T$. By
	\eqref{e:Mmom} and Lemma~\ref{l:cascade}\ref{i:cascadelong},
	\begin{equation}\label{e:Nmoment}
		\EE\bigl[(1+\mathsf N)^4(C_\star\vee1)^{4(\mathsf N+1)}\bigr]
		\ \le\ 3!\,(C_\star\vee1)^4\,\EE\bigl[(1+\mathsf N)A^{\mathsf N}\bigr]\ \le\ C\,e^{CT/\ell}
		\ \le\ C\exp\bigl(C\,T(\log(T+e))^{\mathsf n_0}\bigr) .
	\end{equation}
	By the stopping rule and the continuity of the model in $t$, $\fM_{\tau(n-1),t}\le M_\circ\le1$ for
	$t\in[\tau(n-1),\tau(n)]$, so $\mathsf K_{\tau(n-1),\tau(n)}=1$.

	We now bound one step of the restart chain. Let $t_n\eqdef\tau(n)\wedge(1+T)$ and start the trees at time $\tau(n-1)$
	on $[\tau(n-1),t_n]$. Since $V$ and $\mathcal U_\star$ do not depend on the starting time,
	\begin{equ}
		V(t_n)=\sJ_{\tau(n-1),t_n}V(\tau(n-1))+\int_{\tau(n-1)}^{t_n}\sJ_{r,t_n}\,\mathcal G(r)\dif r ,
	\end{equ}
	by Duhamel's formula at fixed mesh. Let
	$a_n\eqdef\gamma+\varkappa(t_n-1)\in[\gamma,2\gamma]$ be the rate of the $n$-th step. Thanks to the truncation at
	$1+T$ the rates telescope, $a_{n-1}+\varkappa(t_n-\tau(n-1))=a_n$. In \eqref{e:propbd} and \eqref{e:propbdneg} the
	drift of the rate is measured from the starting time $\tau(n-1)$, so both apply to the initial condition and to each source at its
	own time, from the rate $a_{n-1}$ to $a_n$. By Proposition~\ref{p:Ustar}, Theorem~\ref{t:prop} applies on the
	$n$-th step with $M_{\mathcal Q}\le C\mathsf K^{2\mathsf p}_{\tau(n-1),\tau(n)}=C$, and
	\begin{equation}\label{e:duhameldiff}
		\begin{aligned}
			\bigl\|V(t_n)\bigr\|_{L^2(\varrho_{a_n}\mathsf w^{\mathsf P})}
			\ \le\ C_\star\Bigl[&\bigl\|V(\tau(n-1))\bigr\|_{L^2(\varrho_{a_{n-1}}\mathsf w^{\mathsf P})}
			+\int_{\tau(n-1)}^{t_n}\bigl\|\mathcal G_2(r)\bigr\|_{L^2(\varrho_{a_{n-1}}\mathsf w^{\mathsf P})}\dif r\\
			&+C\!\int_{\tau(n-1)}^{t_n}\!\!\bigl[(t_n-r)\wedge(r-\tau(n-1))\bigr]^{-\frac14+\kappa}\\
			&\hspace{8em}\times\bigl\|\mathcal G_1(r)\bigr\|_{\bB^{-\frac12+4\kappa}_{2}(\varrho_{a_{n-1}}\mathsf w^{\mathsf P})}\dif r\Bigr] ,
		\end{aligned}
	\end{equation}
	where $-\tfrac14+\kappa=-\tfrac\beta2-\kappa$ at $\beta=\tfrac12-4\kappa$. The rates increase along the chain, so the
	norms decrease and the steps compose. This is why the total drift $\varkappa T=\gamma$ has to be a constant.

	We now estimate the sources. We start the remainders in \eqref{e:sourcetable} at time
	$\sigma\eqdef\tau(n-2)$ for $n\ge2$ and $\sigma\eqdef\tfrac12$ for $n=1$, and set $\mathsf h_{n-1}\eqdef\tau(n-1)-\sigma$, so
	that $\mathsf h_0=\tfrac12$ and, for $n\ge2$, $\mathsf h_{n-1}$ is the length of the previous step. Then $t_n-\sigma\le1$, since
	$t_n-\tau(n-2)\le2\ell\le1$ and $t_1-\tfrac12\le\tfrac12+\ell\le1$, and $r-\sigma\ge\mathsf h_{n-1}$ for every $r$ in the
	step, so Proposition~\ref{p:source} applies at every $r\in[\tau(n-1),t_n]$ with
	$\fMs_n\eqdef\mathsf K^{\mathsf p}_{\sigma,\tau(n)}\ge\fMs_{\sigma,r}$. At the first step $\sigma=\tfrac12$ lies before the
	restart time and the remainders are read along the extended fields. Since the
	step has length at most $\ell$, $\mathsf h_{n-1}\le1$ and
	$\int_{\tau(n-1)}^{t_n}[(t_n-r)\wedge(r-\tau(n-1))]^{-\frac14+\kappa}\dif r\le C\ell^{\frac34+\kappa}$,
	\begin{equ}
		\begin{aligned}
		\int_{\tau(n-1)}^{t_n}\bigl\|\mathcal G_2(r)\bigr\|\dif r
		&\ \le\ C\,e^{-\gamma L/8}\,\fMs_n\,\mathsf h_{n-1}^{-\frac12}\,\ell ,\\
		\int_{\tau(n-1)}^{t_n}\!\!\bigl[(t_n-r)\wedge(r-\tau(n-1))\bigr]^{-\frac14+\kappa}\bigl\|\mathcal G_1(r)\bigr\|\dif r
		&\ \le\ C\,e^{-\gamma L/8}\,\fMs_n\,\mathsf h_{n-1}^{-1}\,\ell^{\frac34+\kappa} .
		\end{aligned}
	\end{equ}

	It remains to iterate over the steps. Iterating \eqref{e:duhameldiff} over $n=1,\dots,\mathsf N$ from
	$V(1)=0$,
	\begin{equation*}
		\bigl\|V(1+T)\bigr\|_{L^2(\varrho_{2\gamma}\mathsf w^{\mathsf P})}
		\ \le\ C\,e^{-\gamma L/8}\,\bigl(C_\star\vee1\bigr)^{\mathsf N+1}\,\bigl(1+\mathsf N\bigr)\,
		\max_{n\le\mathsf N}\Bigl(\fMs_n\bigl(1+\mathsf h_{n-1}^{-1}\bigr)\Bigr) .
	\end{equation*}
	We take expectations with the Cauchy-Schwarz inequality. The factor $(C_\star\vee1)^{\mathsf N+1}(1+\mathsf N)$ is
	bounded in $L^2$ by \eqref{e:Nmoment}. The maximum of $A_n\eqdef\fMs_n(1+\mathsf h_{n-1}^{-1})\ge0$, $n\le\mathsf N$, is at
	most their $\ell^2$ norm, and
	\begin{equ}
		\EE\bigl[\one_{\{\mathsf N\ge n\}}A_n^{2}\bigr]\le\PP(\mathsf N\ge n)^{1/2}\,\EE\bigl[A_n^{4}\bigr]^{1/2},
		\qquad
		\sum_{n\ge1}\PP(\mathsf N\ge n)^{1/2}\le\EE\bigl[A^{\mathsf N}\bigr]^{1/2}\sum_{n\ge1}A^{-\frac n2}\le C\,e^{CT/\ell} ,
	\end{equ}
	the second bound by Markov's inequality and Lemma~\ref{l:cascade}\ref{i:cascadelong}. In $A_n$, the model factor
	$\fM_{\sigma,\tau(n)}\le\fM_{\sigma,\sigma+1}$ has the law of $\fM_{0,1}$ by the strong Markov property at the
	stopping time $\sigma$ (deterministic for $n=1$), so \eqref{e:Mmom} applies. The negative power of the step length
	is bounded by Lemma~\ref{l:cascade}\ref{i:cascadeneg}, whose constant does not depend on $\varsigma$ since
	$\ell\le\ell_0(\varsigma)$, and the two are separated by the Cauchy-Schwarz
	inequality. Hence $\EE[\max_{n\le\mathsf N}A_n^{2}]^{1/2}\le C\varsigma^{-\bar k\mathsf p/2}\ell^{-1}e^{CT/\ell}$.
	Since $\ell^{-1}\le C(\log(T+e))^{\mathsf n_0}$ and $\varsigma^{-1}=c_\ast^{-1}\log(T+e)$, all these factors are at
	most $e^{\mathsf rT^{\mathsf n}}$ for $\mathsf n>1$ and $\mathsf r$ large, and
	\begin{equation}\label{e:EVprime}
		\EE\bigl\|V(1+T)\bigr\|_{L^2(\varrho_{2\gamma}\mathsf w^{\mathsf P})}
		\ \le\ C\,e^{\mathsf rT^{\mathsf n}}\,e^{-\gamma L/8} .
	\end{equation}

	We conclude by testing against $f$. Since $\varphi_L\equiv1$ on $B_{L/8}\supset\supp f$,
	$\scal{f,\Xe(1+T)-\Xe^L(1+T)}_\eps=\scal{f,V(1+T)}_\eps$, and by the Cauchy-Schwarz inequality, with
	$\varrho_{2\gamma}^{-1}\le e^{2\gamma(1+L/32)}$ and $\mathsf w^{-\mathsf P}\le CL^{\mathsf P\varsigma}$ on $B_{L/32}$,
	\begin{equation*}
		\bigl|\scal{f,V(1+T)}_\eps\bigr|\ \le\ \bigl\|\varrho_{2\gamma}^{-1}\mathsf w^{-\mathsf P}f\bigr\|_\eps
		\bigl\|V(1+T)\bigr\|_{L^2(\varrho_{2\gamma}\mathsf w^{\mathsf P})}
		\ \le\ C\,L^{\mathsf P\varsigma}\,e^{\gamma L/16}\,\|f\|_\eps\,\bigl\|V(1+T)\bigr\|_{L^2(\varrho_{2\gamma}\mathsf w^{\mathsf P})} .
	\end{equation*}
	By \eqref{e:EVprime} the last factor carries $e^{-\gamma L/8}$, and $L^{\mathsf P\varsigma}\le L^{\kappa}\le e^{\gamma L/64}$
	for $L\ge C_0$, so the exponents sum to
	\begin{equation*}
		-\tfrac\gamma8+\tfrac\gamma{16}+\tfrac\gamma{64}\ =\ -\tfrac{3\gamma}{64} ,
	\end{equation*}
	which is \eqref{e:pairspeed}.
\end{proof}

\subsection{The dynamics tilted by a localised drift}\label{ss:tilt}

The clustering of Theorem~\ref{t:OS} rests on one more comparison, between the torus dynamics $\Xe^L$ and the
dynamics $\Xe^H$ with the drift $DH$ of \eqref{e:Hdrift} added, started from the same point and driven by the same
noise. The drift is supported on $\supp f$, and we bound its effect on the pairing with $g_a$, at distance $|a|$ from
it. A growth $e^{\mathsf rT^{\mathsf n}}$, $\mathsf n>1$, as in Proposition~\ref{p:pairspeed}, would only give the decay
$e^{-c|a|^{1/\mathsf n}}$. A growth $e^{\mathsf rT}$ allows $T\asymp|a|$ and gives the decay $e^{-c|a|}$, with a rate
depending on $f$ only through $\|f\|_{L^\infty}$, which is what the mass gap requires. Unlike in
Proposition~\ref{p:pairspeed}, the two solutions live on the same torus and are driven by the same noise, so their
difference is produced by the drift alone and no localisation is needed.

Let $h\in C^2_b(\RR)$ with $\|h'\|_{L^\infty}\le1$ and let $f\in C^\infty_c(\RR^3)$ be supported in a ball $B_R(y_0)$
of radius $R\ge1$ and arbitrary centre. For $L\in2\NN$ with $L\ge2R$ the periodic copies of $\supp f$ are disjoint,
and $f^L$ denotes the periodisation of the restriction of $f$ to $\Lat$, read on $\LatL$, so that
$\scal{f,\phi}_\eps=\scal{f^L,\phi}_\eps$ for periodic $\phi$. We define
\begin{equation}\label{e:Hdrift}
	H(\phi)\eqdef h\bigl(\scal{f,\phi}_\eps\bigr),
	\qquad
	DH(\phi)=h'\bigl(\scal{f,\phi}_\eps\bigr)\,f^L ,
\end{equation}
where $DH$ is the gradient of $H$ in $(\HsL,\scal{\cdot,\cdot}_\eps)$, and we call $\Xe^H$ the solution of the
second equation of \eqref{e:SQpair} with the drift $DH(\Xe^H)\dif t$ added, driven by the same noise and started
from the same initial condition $y\in\HsL$ as $\Xe^L$. Its drift is that of $\Xe^L$ plus a bounded Lipschitz perturbation, so
this finite-dimensional equation is well posed and does not explode. The two solutions share the trees: for every
starting time $s$ we write $\Xe^L=\<1>^L_s+Y_s$ and $\Xe^H=\<1>^L_s+Y^H_s$ with $Y^H_s=-\lambda\<30>^L_s+\zeta^H_s$.

\begin{lem}\label{l:tiltcdi}
	Let $F_0\ge\|f\|_{L^\infty}$. The remainder $\zeta^H_s$ satisfies \eqref{e:cdiw} with $C$ replaced by a constant
	$C_{F_0}$ depending, besides $\theta$, $\lambda$ and $\mu$, only on $F_0$, polynomially, and not on $R$ or on the position of $\supp f$.
\end{lem}

\begin{proof}
	The remainder $\zeta^H_s$ solves \eqref{e:remeq} with the source $\mathcal S(t)\eqdef h'(\scal{f,\Xe^H(t)}_\eps)\,f^L$
	added, which is continuous in time at every site with $\|\mathcal S\|_{L^\infty}\le\|f^L\|_{L^\infty}=\|f\|_{L^\infty}\le F_0$,
	since $\|h'\|_{L^\infty}\le1$ and the periodic copies of $\supp f$ are disjoint. This is the forcing $\mathsf f$ of
	\eqref{e:forcing} with $\mathsf F=F_0$, for which Appendix~\ref{s:cdi} proves \eqref{e:cdiw} with a constant polynomial
	in $\mathsf F$.
\end{proof}

Let $\Upsilon\eqdef\Xe^H-\Xe^L$. Subtracting the two equations as in \eqref{e:diffeq}, with the same noise and
counterterm,
\begin{equation*}
	\lL\Upsilon\ =\ -\,\mathcal U^H\,\Upsilon+\mathcal S,
	\qquad\Upsilon(0)=0,
	\qquad
	\mathcal U^H\ \eqdef\ \lambda\bigl((\Xe^H)^2+\Xe^H\Xe^L+(\Xe^L)^2\bigr)-3C_\eps+\mu-1 ,
\end{equation*}
and, by $(\<1>^L_s)^2-a^L_\eps=\<2>^L_s-\Theta^{(1)}_s$ and $3C^L_\eps=3\lambda a^L_\eps-9\lambda^2b^L_\eps$ and $3C_\eps=3C^L_\eps-\delta_L$, \eqref{e:deltaL}, for every
starting time $s$, with the torus scalar $\Theta^{(1)}_s$,
\begin{equation*}
	\mathcal U^H\ =\ 3\lambda\,\<2>^L_s+3\lambda\,\<1>^L_s\bigl(Y_s+Y^H_s\bigr)+9\lambda^2b^L_\eps
	+\lambda\bigl(Y_s^2+Y_sY^H_s+(Y^H_s)^2\bigr)-3\lambda\,\Theta^{(1)}_s+\mu+\delta_L-1 .
\end{equation*}
This is \eqref{e:Vsplitlin} with $6\lambda\<1>_sY_s$ replaced by $3\lambda\<1>^L_s(Y_s+Y^H_s)$ and $3\lambda Y_s^2$ by
$\lambda(Y_s^2+Y_sY^H_s+(Y^H_s)^2)\ge0$. The potential $\mathcal U^H$ does not
depend on the starting time. The weighted model $\fM^{L,c}_{s,t}$ of \eqref{e:Mtorus} is formed here with the torus trees.

Let $M\eqdef1$, $F_0\ge1\vee\|f\|_{L^\infty}$ and $M_\circ\eqdef M/(C_\lambda C_{F_0})$. The proof of
Lemma~\ref{l:linpot} applies, with \eqref{e:cdiw} for $\zeta_s$, Lemma~\ref{l:tiltcdi} for $\zeta^H_s$, and
$Y_s^2+Y_sY^H_s+(Y^H_s)^2\ge0$ in place of $3\lambda Y_s^2\ge0$. It shows that for every centre $c$, every $s\ge0$ and every
$t\in(s,s+\ell]$, $\ell\le\frac12$, with $\fM^{L,c}_{s,t}\le M_\circ$, the potential $\tT_c\mathcal U^H$ satisfies
Assumption~\ref{a:pot} on $(s,t]$ with threshold $M$, uniformly in the position of
$\supp f$.

\begin{lem}\label{l:tiltspeed}
	Let $\theta$, $\lambda$ and $\mu$ be as in Theorem~\ref{t:speedintro}, let $h$, $f$ and $\Xe^H$ be as above,
	with $\supp f\subset B_R$ and $\|f\|_{L^\infty}\le F_0$ for some $F_0\ge1$, and let $g\in C^\infty_c(\RR^3)$ be
	supported in $B_R$. There are $C,\mathsf r<\infty$, depending on $\theta$, $\lambda$, $\mu$, $F_0$ and $R$
	only, with $\mathsf r$ independent of $R$, such that for every $T>0$, every $L\in2\NN$ with $L\ge8R$, every
	$a\in\RR^3$ with $|a|_\infty\le L/4$, every $y\in\HsL$ and every $\eps\in\Meshes$, with $g_a\eqdef g(\cdot-a)$,
	\begin{equation*}
		\EE\bigl|\scal{g_a,\Xe^H(T)-\Xe^L(T)}_\eps\bigr|
		\ \le\ C\,\|g\|_{L^\infty}\,e^{\mathsf rT}\,e^{-\gamma|a|/2} .
	\end{equation*}
\end{lem}

In Proposition~\ref{p:pairspeed} all the steps up to time $T$ are composed in one weight centred at the origin. By
\eqref{e:propbd} its rate increases along the restart chain, and it stays in $[\gamma,2\gamma]$ up to time $T$ only if
$\varkappa=\gamma/T$. Then \eqref{e:kappaell} forces $\varsigma\lesssim1/\log T$ and $\ell\asymp(\log T)^{-\mathsf n_0}$,
there are of order $T(\log T)^{\mathsf n_0}$ steps, and the bound grows like $e^{\mathsf rT^{\mathsf n}}$. On the torus
we avoid this growth as in Section~\ref{s:entropy}, by cutting $[0,T]$ into unit time windows and restarting the
weights at the beginning of every window. On the window $[m,m+1]$ we centre a weight at every block $z\in\fB$, whose rate
goes from $\gamma$ to $2\gamma$, so that $\varkappa=\gamma$ and $\varsigma$, $\ell$ do not depend on $T$, and we follow it
along the restart chain of the model centred at $z$. This bounds the propagator on the window by a matrix indexed by the
blocks, with entries decaying exponentially in their distance, \eqref{e:lcwindowbound},
\begin{equ}
	\bigl\|\phi_z\,\sJ_{r,t}(\phi_{z'}F)\bigr\|\ \le\ K_0\,A^{N^{(z)}_m}\,e^{-\gamma d(z',z)}\,\|\phi_{z'}F\| ,
	\qquad m\le r\le t\le m+1 ,
\end{equ}
and over several windows these matrices multiply, \eqref{e:lcpaths}, which is a sum over paths of blocks. The random
factor $A^{N^{(z)}_m}$ depends only on the noise in the $m$-th window, so the expectation factorises along every path,
every window contributes a constant factor, and the bound grows like $e^{\mathsf rT}$. This is Proposition~\ref{p:blocks}\ref{i:blockpaths}.

We fix $M_\circ$ as above, $L\ge8R$, and the parameters \eqref{e:lcparams} of \S\ref{ss:blocks} for the
processes $\fY^{(z)}\eqdef\fM^{L,z}$, $z\in\fB$, formed with the torus trees, which satisfy the hypotheses of
\S\ref{ss:blocks} by Proposition~\ref{p:Mtorus}. Then $\mathcal U^H$ satisfies the standing hypothesis of
\S\ref{ss:blocks}, and by Duhamel's formula
\begin{equation}\label{e:tiltduhamel}
	\Upsilon(T)\ =\ \int_0^T\sJ_{r,T}\,\mathcal S(r)\dif r .
\end{equation}

\begin{proof}[Proof of Lemma~\ref{l:tiltspeed}]
	Let $e^{\mathsf r_0}\eqdef K_0A_1\Sigma_{\gamma/2}\vee e$, with the constants of \S\ref{ss:blocks}, and
	$\mathsf r\eqdef\mathsf r_0+1$. The torus dynamics commutes with the translations by $a'\in\Lat$ of the noise, of
	the initial condition and of $f$, and the bounds below are uniform in the position of
	$\supp f$. Translating by $a'$ with $|a-a'|_\infty\le\eps/2$, it is therefore enough to bound
	$\EE|\scal{\tilde g,\Upsilon(T)}_\eps|$ for $\tilde g\eqdef g(\cdot-(a-a'))$, supported in $B_{R+1}$, when
	$\supp f\subset B_R(-a')$, whose torus distance from the origin is at least $|a|-1$.

	Pathwise $|\mathcal S|\le\|f\|_{L^\infty}\le F_0$, and $\supp\mathcal S(r)$ lies in
	the periodic copies of $B_R(-a')$. So $\|\phi_{z_0}\mathcal S(r)\|_\eps\le c_{z_0}\eqdef2F_0|B_1|^{1/2}\one_{\{d(z_0,-a')\le R+1\}}$,
	with $\phi_{z_0}$ the partition of \S\ref{ss:blocks} and $|B_1|^{1/2}$ bounding $\|\phi_{z_0}\|_\eps$ up to a factor
	$2$ for $\eps\le\tfrac12$. We call admissible the blocks $z_0$ with
	$d(z_0,-a')\le R+1$. Since $R+2<L/2$, the unit cubes centred at them are disjoint and lie in a ball of radius
	$R+1+\sqrt3/2$, so there are at most $n_R\eqdef5(R+3)^3$ of them.

	Let $m_\ast\eqdef\lceil T\rceil$, $0\le m<m_\ast$ and $r\in[m,m+1)\cap[0,T)$.
	Proposition~\ref{p:blocks}\ref{i:blockpaths}, with $G=\mathcal S(r)$, $t=T$ and $q=m_\ast-m$ windows, gives for
	every $z\in\fB$
	\[
		\EE\bigl\|\phi_z\sJ_{r,T}\mathcal S(r)\bigr\|_\eps\ \le\ 2F_0|B_1|^{1/2}\,(K_0A_1)^{m_\ast-m}\,\Sigma_{\gamma/2}^{\,m_\ast-m-1}\sum_{z_0\ \mathrm{adm.}}e^{-\frac\gamma2d(z_0,z)} .
	\]

	Let $z\in\fB$ with $d(z,0)\le R+2$. There are at most $n_{R+1}$
	such blocks, and for admissible $z_0$ the triangle inequality gives $d(z_0,z)\ge|a|-2(R+2)$. By
	\eqref{e:tiltduhamel}, integrating in $r$ over $[m,m+1)\cap[0,T)$, of length at most $1$, and summing over
	$0\le m<m_\ast$, with $(K_0A_1)^j\Sigma_{\gamma/2}^{j-1}\le e^{\mathsf r_0j}$,
	\[
		\EE\bigl\|\phi_z\Upsilon(T)\bigr\|_\eps\ \le\ 2F_0|B_1|^{1/2}\,n_R\,e^{\gamma(R+2)}\,m_\ast e^{\mathsf r_0m_\ast}\,e^{-\gamma|a|/2} .
	\]

	Write $\tilde g=\sum_z\phi_z^2\tilde g$. Only the blocks with $d(z,0)\le R+2$
	contribute, and $|\scal{\tilde g,\Upsilon(T)}_\eps|\le\sum_z\|\phi_z\tilde g\|_\eps\|\phi_z\Upsilon(T)\|_\eps
	\le2|B_1|^{1/2}\|g\|_{L^\infty}\sum_z\|\phi_z\Upsilon(T)\|_\eps$. Since $m_\ast\le T+1$ and
	$m_\ast e^{\mathsf r_0m_\ast}\le e^{\mathsf r(T+1)}$,
	\[
		\EE\bigl|\scal{\tilde g,\Upsilon(T)}_\eps\bigr|\ \le\ C\,\|g\|_{L^\infty}\,e^{\mathsf rT}e^{-\gamma|a|/2},
	\]
	with $C=4F_0|B_1|\,n_{R+1}^{\,2}\,e^{\gamma(R+2)}e^{\mathsf r}$.
\end{proof}

\appendix
\setcounter{section}{0}
\renewcommand{\thesection}{\Alph{section}}
\renewcommand{\theequation}{\Alph{section}.\arabic{equation}}
\makeatletter\@addtoreset{equation}{section}\makeatother
\renewcommand{\theHsection}{app.\arabic{section}}
\renewcommand{\theHsubsection}{app.\arabic{section}.\arabic{subsection}}
\renewcommand{\theHequation}{app.\arabic{section}.\arabic{equation}}
\renewcommand{\theHthm}{app.\arabic{section}.\arabic{thm}}

\section{The linearised propagator}\label{s:prop}

The goal of this appendix is to bound the propagator $\sJ_{r,t}$ of the linear equation $\lL G=-\mathcal VG$
for the three potentials appearing in the paper. The first is the linearised potential \eqref{e:Vsplitlin}, whose
propagator is the derivative flow of \S\ref{ss:iter}. The second is the potential of the difference of the solutions
on $\LatL$ and on $\Lat$ in Section~\ref{s:speed}, and the third that of the difference of the tilted and the untilted dynamics in \S\ref{ss:tilt}. All three
are the linearisation of the cubic nonlinearity around the solution, and after the decomposition $\Xe=\<1>_s+Y_s$ of
\eqref{e:DPD} they read, up to a summand of the type of the second one,
\begin{equation*}
	\mathcal V\ =\ 3\lambda\,\<2>_s\ +\ 6\lambda\,\<1>_sY_s\ +\ 9\lambda^2b_\eps\ +\ 3\lambda\,Y_s^2\ -\ 3\lambda\,\Theta^{(1)}_s\ +\ \mu-1 .
\end{equation*}
We prove one bound for the class of potentials with this structure, Assumption~\ref{a:pot} and Theorem~\ref{t:prop}.

The main difficulty comes from the first summand. The tree $\<2>_s$ has regularity $-1-\kappa$, while $G$ has at
best regularity $1-\kappa$, so the product $\<2>_sG$ has no limit as $\eps\downarrow0$. This is the power counting of the
parabolic Anderson model in two dimensions, and we treat it as for that model on the lattice \cite{GIP15,MP19}. As we said in \S\ref{ss:ideas}, this is the main, but
not unique, difference from \cite{DHYZ25}, who use instead the exponential transform of \cite{HairerLabbePAM2}. Since
$3\lambda\<2>_s=\lL(3\lambda\<20>_s)$, the solution looks locally like a multiple of $-3\lambda\<20>_s$, and we impose the
paracontrolled ansatz $G=-G\prec3\lambda\<20>_s+G^\sharp$, with $G^\sharp$ of regularity larger than $1+\kappa$. The
resonant product then becomes
\begin{equation*}
	3\lambda\<2>_s\odot G\ =\ -\,9\lambda^2\,G\,\bigl(\<2>_s\odot\<20>_s\bigr)-\mathsf C\bigl(G,3\lambda\<20>_s,3\lambda\<2>_s\bigr)
	+3\lambda\<2>_s\odot G^\sharp ,
	\qquad
	\<2>_s\odot\<20>_s\ =\ \<2>_s\rodot\<20>_s+\beta_s ,
\end{equation*}
where $\mathsf C$ is a commutator of positive regularity and $\beta_s\asymp\log\frac1\eps$ is the mean
\eqref{e:betas}. The divergent part $-9\lambda^2\beta_sG$ is cancelled by the counterterm $9\lambda^2b_\eps G$, and what
is left is the renormalised tree $\<2>_s\rodot\<20>_s$, an element of the model, and the scalar
$\Theta^{(2)}_s=9\lambda^2(b_\eps-\beta_s)$, which is non-negative (Lemma~\ref{l:theta}). Of the other summands,
$6\lambda\<1>_sY_s$ has regularity $-\frac12-\kappa$, while $3\lambda Y_s^2$, which blows up like
$(t-s)^{-1}$ by the coming down from infinity, and $\Theta^{(2)}_s$ are non-negative, and $\Theta^{(1)}_s$, of size
$\eps^{-1}$ at $t=s$, has a bounded time integral. These three are removed by the Feynman-Kac formula
(Proposition~\ref{p:comparison}).

In \cite{DHYZ25} the bound has to contract in time: in the proof of \cite[Proposition~3.29]{DHYZ25} every factor
which would make the bound grow is killed by the smallness of $\lambda$, and the estimate closes in one round. We
cannot do this, and we do not even expect a bound which does not explode in time without the smallness of $\lambda$.
We therefore close the estimate on short time windows of length $\ell$: the fixed point for the pair $(G,G^\sharp)$
contracts only on a short interval on which the model, restarted at its left endpoint, stays below a threshold $M$. Over a unit time we restart
the trees and the fixed point whenever the model reaches $M$, which gives the restart chain \eqref{e:cascade}. Each step
contributes a constant factor $C_\star$, and the number of steps has exponential moments, since the model restarted at time $s$
depends only on the noise after $s$ and is small over short times (Lemma~\ref{l:cascade}).

The bound is needed in a weight with the exponential factor $\varrho_a=e^{-a\br\cdot}$: in Section~\ref{s:speed} it makes the
sources at distance $L$ of size $e^{-aL}$, and on the torus it localises the norm around a centre. The conjugation by
$\varrho_a$ adds a drift of size $a$ to the equation (Lemma~\ref{l:conj}), and the rate of the weight has to increase from
$a$ to $a+\varkappa(t-s)$ along a step (Theorem~\ref{t:prop}). Following the propagator for a time $T$ in a single weight
centred at the origin, as in Section~\ref{s:speed}, therefore forces $\varkappa\lesssim1/T$, hence short steps, and a bound
growing like $e^{\mathsf rT^{\mathsf n}}$.

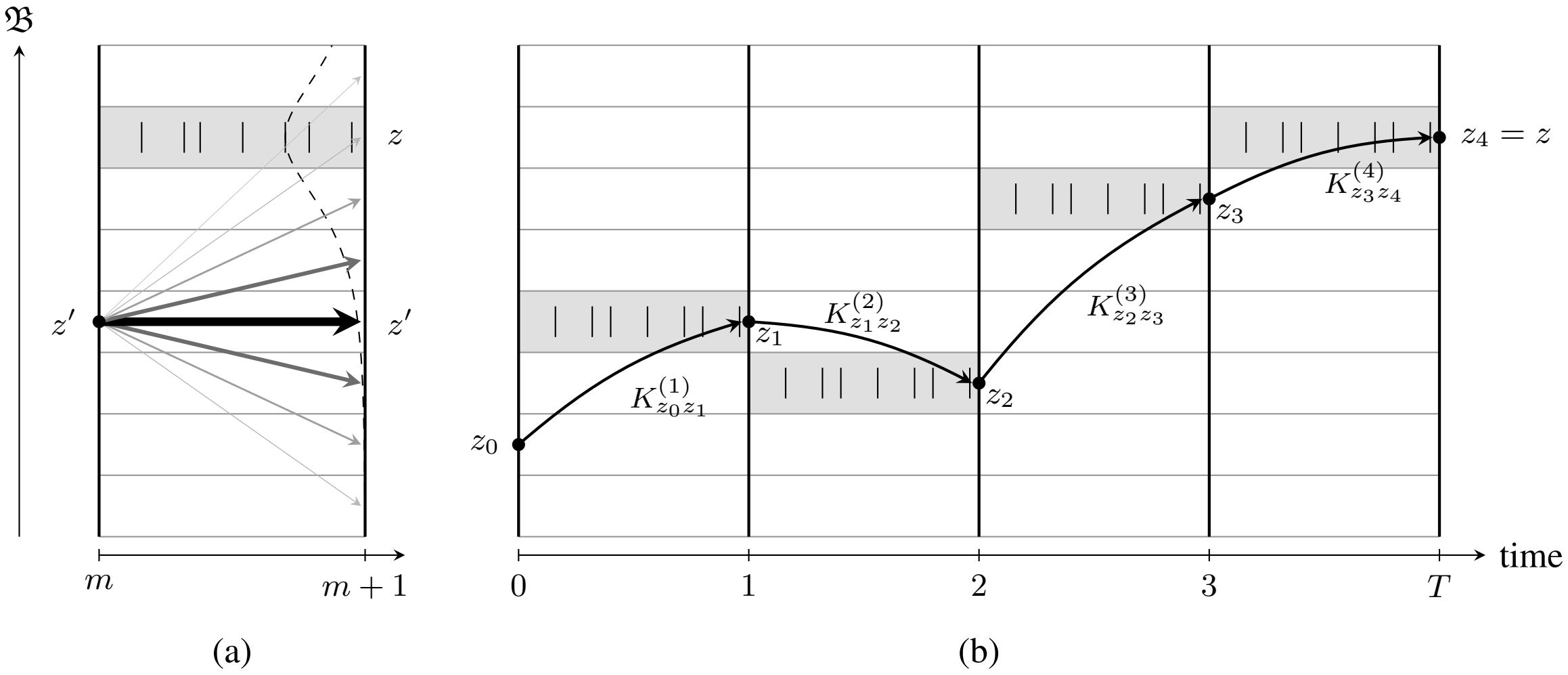
\begin{figure}[ht]
	\centering
	\begin{tikzpicture}[every node/.style={font=\small},y=0.6cm,>=stealth]
		\begin{scope}[x=2.6cm]
			\fill[black!12] (0,6) rectangle (1,7);
			\foreach \b in {0,...,8} {\draw[black!40] (0,\b) -- (1,\b);}
			\draw[thick] (0,0) -- (0,8) (1,0) -- (1,8);
			\foreach \x in {0.16,0.32,0.38,0.54,0.70,0.79,0.95} {\draw (\x,6.25) -- (\x,6.75);}
			\draw[dashed,domain=0:8,samples=120,variable=\y] plot ({1-0.3*exp(-1.1*(sqrt(1+(\y-6.5)^2)-1))},\y);
			\foreach \b in {0,...,7} {
				\pgfmathsetmacro{\w}{2.4*exp(-0.75*abs(\b-3))}
				\pgfmathsetmacro{\s}{20+80*exp(-0.75*abs(\b-3))}
				\draw[->,black!\s,line width=\w pt] (0,3.5) -- (0.985,\b+0.5);
			}
			\fill (0,3.5) circle (1.8pt);
			\node[anchor=east,font=\footnotesize] at (-0.03,3.5) {$z'$};
			\node[anchor=west,font=\footnotesize] at (1.03,6.5) {$z$};
			\node[anchor=west,font=\footnotesize] at (1.03,3.5) {$z'$};
			\draw[->] (0,-0.3) -- (1.15,-0.3);
			\foreach \m/\tl in {0/{$m$},1/{$m+1$}} {\draw (\m,-0.2) -- (\m,-0.4) node[anchor=north,font=\footnotesize] {\tl};}
			\draw[->] (-0.3,0) -- (-0.3,8) node[anchor=south] {$\fB$};
			\node at (0.5,-1.9) {(a)};
		\end{scope}
		\begin{scope}[xshift=4.1cm,x=2.25cm]
			\foreach \m/\b in {0/3,1/2,2/5,3/6} {
				\fill[black!12] (\m,\b) rectangle (\m+1,\b+1);
				\foreach \x in {0.16,0.32,0.40,0.56,0.72,0.80,0.96} {\draw (\m+\x,\b+0.25) -- (\m+\x,\b+0.75);}
			}
			\foreach \b in {0,...,8} {\draw[black!40] (0,\b) -- (4,\b);}
			\foreach \m in {0,...,4} {\draw[thick] (\m,0) -- (\m,8);}
			\foreach \m/\a/\b/\j/\p in {0/1/3/1/{below right},1/3/2/2/above,2/2/5/3/{below right},3/5/6/4/{below right}} {
				\draw[->,thick] (\m,\a+0.5) to[bend left=12] node[\p,font=\scriptsize,inner sep=1.5pt] {$K^{(\j)}_{z_{\the\numexpr\j-1\relax}z_{\j}}$} (\m+0.97,\b+0.5);
			}
			\foreach \m/\b in {0/1,1/3,2/2,3/5,4/6} {\fill (\m,\b+0.5) circle (1.8pt);}
			\node[anchor=east,font=\footnotesize] at (-0.02,1.5) {$z_0$};
			\foreach \m/\b/\j in {1/3/1,2/2/2,3/5/3} {\node[anchor=north west,font=\footnotesize,inner sep=1.5pt] at (\m,\b+0.5) {$z_{\j}$};}
			\node[anchor=west,font=\footnotesize] at (4.03,6.5) {$z_4=z$};
			\draw[->] (0,-0.3) -- (4.2,-0.3) node[anchor=west] {time};
			\foreach \m/\tl in {0/{$0$},1/{$1$},2/{$2$},3/{$3$},4/{$T$}} {\draw (\m,-0.2) -- (\m,-0.4) node[anchor=north,font=\footnotesize] {\tl};}
			\node at (2,-1.9) {(b)};
		\end{scope}
	\end{tikzpicture}
	\caption{(a) One unit window $[m,m+1]$, with time horizontal and one coordinate of $\TT^3_L$, cut into the blocks
	of $\fB$, vertical. The propagator $\sJ_{m,m+1}$ acts on the whole torus and moves the piece of the initial condition in the
	block $z'$ to every block $z$, by an amount of order $e^{-\gamma d(z',z)}$ (arrows), so the window is bounded by the
	matrix $K_{z'z}=K_0A^{N^{(z)}_m}e^{-\gamma d(z',z)}$ of \eqref{e:lcwindowbound}. The entry with output block $z$ is
	obtained in the weight centred at $z$ (dashed), along the restart chain of the model centred at $z$ (ticks). Only
	these weights and chains are restarted in every window and every block, not the dynamics. (b) Over $q$ windows the
	matrices multiply, and by \eqref{e:lcpaths} the bound is a sum over sequences $z_0,\dots,z_q=z$ of the products
	$K^{(1)}_{z_0z_1}\cdots K^{(q)}_{z_{q-1}z}$, with $K^{(j)}$ the matrix of the $j$-th window. The ticks in the $j$-th window are the restart times of its
	output block $z_j$. The random factors of different windows are independent, and the sum over $z_1,\dots,z_{q-1}$
	is \eqref{e:lcpathsums}.}
	\label{f:blocks}
\end{figure}

As we said in Section~\ref{s:entropy}, on the torus we avoid this growth, and we obtain bounds in $L^2(\LatL)$ instead of a norm centred at one point, by
composing across spatial blocks, Figure~\ref{f:blocks}. We cut $\TT^3_L$ into its $L^3$ unit blocks $z\in\fB$ and time
into unit windows. On the window $[m,m+1]$ and for every output block $z$ we follow the propagator in the weight centred at
$z$, with rate going from $\gamma$ to $2\gamma$, along the restart chain of the model centred at $z$, with $N^{(z)}_m$ steps.
The weight of rate $\gamma$ centred at $z$ gives the block $z'$ the factor $e^{-\gamma d(z',z)}$, so the window is bounded by a
matrix indexed by the blocks,
\begin{equation*}
	\bigl\|\phi_z\,\sJ_{r,t}(\phi_{z'}F)\bigr\|\ \le\ K_0\,A^{N^{(z)}_m}\,e^{-\gamma d(z',z)}\,\|\phi_{z'}F\| ,
	\qquad m\le r\le t\le m+1 ,
\end{equation*}
with $(\phi_z)_{z\in\fB}$ a partition of unity subordinate to the blocks. Over several windows the bound is the product of
these matrices, that is a sum over paths of blocks $z_0,\dots,z_q$. The random factor $A^{N^{(z)}_m}$ depends only on the
noise in $[m,m+1]$, so along every path the expectation factorises. Every window contributes a constant factor independent of $L$,
since the rows of $(e^{-\gamma d(z',z)})$ are summable, and the rate starts again from $\gamma$ in every
window, so the bound grows like $e^{\mathsf rT}$ (Proposition~\ref{p:blocks}). In Section~\ref{s:entropy} this gives the
second moment of the derivative flow in $L^2(\LatL)$ at time $1$, and in \S\ref{ss:tilt} the linear light cone of the tilted
dynamics. A sum over paths of blocks also bounds the propagation of a perturbation in the proof of the mass gap
for the fractional $\Phi^4_2$ model by Duch and Gubinelli \cite{DG26}.

In \S\ref{ss:structure} we state Assumption~\ref{a:pot}, Theorem~\ref{t:prop} and the restart chain, in \S\ref{ss:blocks} we
compose the bound across the blocks, and in \S\ref{ss:para} we prove Theorem~\ref{t:prop}. Throughout, $\Dom$ is $\LatL$ or
$\Lat$, a field on $\LatL$ is identified with an $L$-periodic field on $\Lat$, and all norms are those of \eqref{e:besov}.

The weight $\mathsf w$ of \eqref{e:sfweights} is \emph{admissible},
\begin{equation}\label{e:admissible}
	\mathsf w(x)\le 2^{\varsigma/2}\,\mathsf w(y)\br{x-y}^{\varsigma}\qquad(x,y\in\RR^3),
\end{equation}
by $\br x^2\le2\br y^2\br{x-y}^2$, and the weighted lattice spaces \eqref{e:besov} are formed with its powers. The exponential
factor $\varrho_a$ is used only through a \emph{conjugation},
\begin{equation}\label{e:conjconv}
	\bigl\|f\bigr\|_{\bB^{\alpha}_{p}(\varrho_a\wp)}\ \eqdef\ \bigl\|\varrho_a f\bigr\|_{\bB^{\alpha}_{p}(\wp)}
	\qquad(\wp\ \text{a power of }\mathsf w) ,
\end{equation}
because a block $\delta_j$, $j<j_\eps$, has a compactly supported symbol, so its kernel does not decay exponentially
and $\delta_j$ is not bounded on $L^p(\varrho_a)$. Pointwise products factorise, $\varrho_{a_1+a_2}(fg)=(\varrho_{a_1}f)(\varrho_{a_2}g)$, but paraproducts
do not, so they are always formed with the conjugated unknown.

As in \cite[Lemma~3.14]{DHYZ25}, every field is measured in a power of $\mathsf w$, and a product of fields is
measured in the product of their weights. A tree is measured in $\mathsf w$ (Proposition~\ref{p:Mtorus}) and a remainder
in $\mathsf w^{\mathsf p}$, with $\mathsf p\in[3,4]$ of \eqref{e:pcdi} (Theorem~\ref{t:cdiw}). Hence a product
of a tree and a remainder is measured in $\mathsf w^{1+\mathsf p}$, the square of a remainder in \eqref{e:Qrate} in
$\mathsf w^{2\mathsf p}$, and the unknown of the linear equations is measured in $\mathsf w^{\mathsf P}$, with
$\mathsf P\ge2\mathsf p+1$ in Section~\ref{s:speed}. All these exponents are bounded by
\begin{equation}\label{e:Pstar}
	\mathsf P_\ast\ \eqdef\ 2\mathsf p+3\ \le\ 11,
	\qquad\text{and we always take}\qquad
	\varsigma\ \le\ \frac\kappa{\mathsf P_\ast},
	\qquad\text{so that}\qquad
	\mathsf w_0\ \le\ \mathsf w^{\mathsf P}\quad(\mathsf P\le\mathsf P_\ast) .
\end{equation}
In the fixed point of \S\ref{ss:para} the unknown, measured in $\mathsf w^{\mathsf P}$, is multiplied by coefficients measured in $\mathsf w^k$, $k\le\mathsf P_\ast$, so there the exponents are at most $2\mathsf P_\ast$.

\subsection{The structure assumption and the restart chain}\label{ss:structure}

The linearised potential \eqref{e:Vsplitlin} and the potentials of the differences of two solutions in
Section~\ref{s:speed} and in \S\ref{ss:tilt} have the following structure.

\begin{assumption}\label{a:pot}
	Let $\lambda>0$ and $\mu\in\RR$ be the coupling and the mass of \eqref{e:SQ}, $\ell\in(0,\frac12]$ the maximal step of
	the restart chain \eqref{e:cascade}, $s\ge0$, $\mathsf T\in(s,s+\ell]$, $M\in(0,1]$. A random field $\mathcal V$ on $(s,\mathsf
	T]\times\Dom$ is a \emph{potential of $\Phi^4_3$ type started at time $s$, with threshold $M$} if
	\begin{equation}\label{e:potstruct}
		\mathcal V\ =\ \mathsf S\ +\ \mathcal V_\flat\ +\ 9\lambda^2b_\eps\ +\ \mathcal Q
		\ -\ 3\lambda\,\Theta\ +\ \mu-1
	\end{equation}
	with the following properties, all of them on $(s,\mathsf T]$.
	\begin{enumerate}[label=\textup{(P\arabic*)},leftmargin=2.8em,itemsep=2pt]
		\item\label{i:P1} $\mathsf S=\lL\mathsf S^{(1)}$ for a field $\mathsf S^{(1)}$ with $\mathsf S^{(1)}(s)=0$, and
		\[
			\begin{gathered}
			\mathsf S^{(2)}\ \eqdef\ \mathsf S\odot\mathsf S^{(1)}-\mathfrak e,\qquad\mathfrak e\ \eqdef\ \EE\bigl[\mathsf S\odot\mathsf S^{(1)}\bigr],
			\\
			\bigl[\mathsf S\bigr]_{-1-\kappa-4\theta}^{\mathsf w}\ \vee\
			\bigl[\mathsf S^{(1)}\bigr]_{1-2\kappa-4\theta}^{\mathsf w}\ \vee\
			\bigl[\mathsf S^{(2)}\bigr]_{-4\kappa-4\theta}^{\mathsf w}\ \le\ M ,
			\end{gathered}
		\]
		where $[\cdot]^{\wp}_{\alpha}$ is the seminorm \eqref{e:seminorm} in $\cC^\alpha(\wp)$ over $[s,\mathsf T]$, and the
		expectation is taken pointwise in $(t,x)$.
		\item\label{i:P2} $\mathcal V_\flat=\mathcal V_\sharp+\mathcal V_\natural$ with, for some $k\le\mathsf P_\ast$,
		\[
			\bigl\|\mathcal V_\sharp(t)\bigr\|_{\cC^{-\frac12-2\kappa}(\mathsf w^{k})}\le M\bigl(1+(t-s)^{-\frac12}\bigr),
			\qquad
			\bigl\|\mathcal V_\natural(t)\bigr\|_{\cC^{2\kappa}(\mathsf w^{k})}\le M\,(t-s)^{-\frac34-4\kappa} .
		\]
		\item\label{i:P3} $\mathcal Q\ge0$ pointwise.
		\item\label{i:P4} $\Theta=\Theta^{(1)}_s$, the initial-layer scalar \eqref{e:Theta1}.
		\item\label{i:P5} $\Theta^{(2)}\eqdef9\lambda^2b_\eps-\mathfrak e$ is a non-negative function of time alone.
		\item\label{i:P6} At fixed $\eps$ every field above is continuous in time at each site of $\Dom$ on $(s,\mathsf
		T]$. On $\LatL$ every field is bounded, and on $\Lat$ the fields $\mathsf S$, $\mathsf S^{(1)}$, $\mathcal V_\flat$
		and $\mathfrak e$ grow at most linearly in space.
	\end{enumerate}
\end{assumption}

In \ref{i:P1} the divergent mean $\mathfrak e$ is never estimated, since it cancels against
$9\lambda^2b_\eps$ up to the remainder described by \ref{i:P5}. Condition \ref{i:P6} carries no uniformity and makes the
Feynman-Kac formula of Lemma~\ref{l:FK} an identity. Every constant below is locally bounded in $\mu$.

\begin{thm}\label{t:prop}
	Let Assumption~\ref{a:param} hold, let $\lambda>0$, $\mu\in\RR$, $M\in(0,1]$ and $\ell\in(0,\frac12]$, let $\varsigma\in[0,\kappa]$ and
	$\mathsf P\le\mathsf P_\ast$ satisfy \eqref{e:Pstar}, and let $a\in[0,2]$. Let either $\varsigma=\varkappa=0$, or
	$\varsigma>0$ and $\varkappa\in(0,1]$ with
	\begin{equation}\label{e:kappaell}
		\varsigma\,\log\frac1{\varkappa\ell}\ \le\ 1 .
	\end{equation}
	There is $\ell_1=\ell_1(\kappa,M,\lambda,\mu)>0$, independent of $\varsigma$, of $\varkappa$ and of the
	rate $a$, such that if
	\begin{equation}\label{e:ellrate}
		\ell\ \le\ \ell_1\wedge\bigl(\ell_1a^{-2}\bigr)
	\end{equation}
	and $\mathcal V$ satisfies Assumption~\ref{a:pot} on $(s,\mathsf T]$, then the propagator $\sJ_{r,t}$ of $\lL+\mathcal V$,
	mapping an initial condition $g$ at time $r$ to the solution at time $t$ of $\lL G=-\mathcal VG$, of at most exponential growth on
	$\Lat$ (Lemma~\ref{l:FK}), satisfies the following.
	\begin{enumerate}[label=\textup{(\roman*)},leftmargin=2.6em,itemsep=2pt]
		\item\label{i:propzero} For every $s\le r\le t\le\mathsf T$, with $\wp_u\eqdef\varrho_{a+\varkappa(u-s)}\mathsf w^{\mathsf P}$,
		\begin{equation}\label{e:propbd}
			\bigl\|\sJ_{r,t}g\bigr\|_{L^2(\wp_t)}
			\ \le\ C_\star\,\bigl\|g\bigr\|_{L^2(\wp_r)}\ \le\ C_\star\,\bigl\|g\bigr\|_{L^2(\varrho_{a}\mathsf w^{\mathsf P})} ,
		\end{equation}
		with $C_\star=C_\star(\kappa,M,\lambda,\mu,\mathsf P)$ independent of the quantities listed for $\ell_1$.
		\item\label{i:propneg} Suppose moreover that, for some $k\le\mathsf P_\ast$ and $M_{\mathcal Q}<\infty$,
		\begin{equation}\label{e:Qrate}
			\bigl\|\mathcal Q(u)\bigr\|_{L^\infty(\mathsf w^{k})}\ \le\ M_{\mathcal Q}\,(u-s)^{-1}
			\qquad(u\in(s,\mathsf T]) .
		\end{equation}
		Then for every
		\begin{equation}\label{e:betarange}
			\beta\ \in\ \bigl(0,\ \tfrac34-3\kappa\bigr]
		\end{equation}
		and every $s<r\le t\le\mathsf T$,
		\begin{equation}\label{e:propbdneg}
			\bigl\|\sJ_{r,t}g\bigr\|_{L^2(\varrho_{a+\varkappa(t-s)}\mathsf w^{\mathsf P})}
			\ \le\ C_\star\,\bigl(1\vee M_{\mathcal Q}\bigr)^{\beta}\,
			\bigl[(t-r)\wedge(r-s)\bigr]^{-\frac\beta2-\kappa}\,
			\bigl\|g\bigr\|_{\bB^{-\beta}_{2}(\varrho_{a}\mathsf w^{\mathsf P})} ,
		\end{equation}
		with $C_\star=C_\star(\kappa,M,\lambda,\mu,\mathsf P,\beta)$ independent of the same quantities and of $M_{\mathcal
		Q}$.
	\end{enumerate}
\end{thm}
The drift $\varkappa(t-s)$ of the rate is counted from the start $s$ of the step, not from the initial time $r$, so that each
step ends at the rate at which the next one starts. In \ref{i:propneg} the initial condition is a distribution, so
$\mathcal Q\ge0$ cannot be removed by comparison, and by \eqref{e:Qrate} it allows smoothing only up to time $r-s$, whence
the minimum in \eqref{e:propbdneg}.

Theorem~\ref{t:prop} is a bound on one step, on which the model stays below the threshold. Over longer times we compose it
along a restart chain, the stopping-time argument of \cite{CLL13} in the form of \cite[\S3.2]{KT25}, which we state for a general
modulus $\fY_{s,t}$, in the applications a model restarted at time $s$.

\begin{defn}\label{d:cascade}
	Let $(s,t)\mapsto\fY_{s,t}$ be non-decreasing and continuous in $t$, jointly measurable in $(s,t)$, with $\fY_{s,s+u}$ a measurable function, the same for every $s$, of the increments of the noise on $[s,s+u]$, and let $M\in(0,1]$ and $\ell\in(0,\tfrac12]$. Set
	\begin{equation}\label{e:cascade}
		\begin{gathered}
			T_s\ \eqdef\ \inf\bigl\{t\ge s:\ \fY_{s,t}\ge M\bigr\}\wedge(s+\ell),\\
			\tau(0)=0,\qquad\tau(n)=T_{\tau(n-1)},\qquad
			N_t\eqdef\min\{n\ge1:\tau(n)\ge t\} .
		\end{gathered}
	\end{equation}
\end{defn}

\begin{lem}\label{l:cascade}
	Let $\fb>0$ and $\theta$ be as in \eqref{e:window}, and suppose $\EE[\fY_{s,t}]\le\fb\,(t-s)^{\theta}$ for every $s\ge0$ and $t\in(s,s+1]$, and that
	$\EE[\fY_{s,t}^{p}]^{1/p}\le C_p\fb\,(t-s)^{\theta}$ for every $p<\infty$. Then:
	\begin{enumerate}[label=\textup{(\roman*)},leftmargin=2.6em,itemsep=2pt]
		\item\label{i:cascadeone} $\PP(T_s-s<u)\le\fb\,u^{\theta}/M$ for every $u\in(0,\ell]$.
		\item\label{i:cascadelong} For every $A<\infty$ there is $\eta_0=\eta_0(A)\in(0,1)$ such that, if
		$\ell\le\ell_0\eqdef(\eta_0M/\fb)^{1/\theta}\wedge\tfrac12$, then $\PP(T_s-s<\ell)\le\eta_0$,
		$\EE[(1+N_t)A^{N_t}]\le C(A)\,e^{C(A)t/\ell}$ and $\EE[N_t]\le C(1+t/\ell)$ for every $t\ge0$.
		\item\label{i:cascadeneg} For every $q<\infty$ there is $C_q$, depending on $q$, $M$ and $\fb$ but not on $s$, with
		$\EE[(T_s-s)^{-q}]\le C_q\,\ell^{-q}$. If $\ell\le\ell_0$ for some $A$ in \ref{i:cascadelong}, then $C_q$ depends only on $q$, $\theta$ and the constants $C_p$ of the hypothesis.
	\end{enumerate}
\end{lem}

\begin{proof}
	Since $u\mapsto\fY_{s,u}$ is non-decreasing and $T_s\le s+\ell$, $\{T_s-s<u\}\subseteq\{\fY_{s,s+u}\ge M\}$ for
	$u\le\ell$, and \ref{i:cascadeone} is Markov's inequality. Continuity makes $T_s$ a stopping time and gives
	$\fY_{s,t}\le M$ for $t\in[s,T_s]$. In the applications the continuity holds because at fixed $\eps$ the trees are continuous in time, at every site and, on $\Lat$, in the weighted supremum norm, by the argument giving \eqref{e:Anu}. Since $\fY_{s,s+\cdot}$ is the same function of the increments of the noise after $s$ for every $s$, the strong Markov property of the noise at the stopping times $\tau(i)$ shows that the increments $\mathsf h_i\eqdef\tau(i)-\tau(i-1)\le\ell$ are i.i.d.\ with the law of $T_0$.
	For \ref{i:cascadelong}, \ref{i:cascadeone} at $u=\ell\le\ell_0$ gives $\PP(\mathsf h_i<\ell)\le\eta_0$, and for $n-1\ge
	m\eqdef\lceil4t/\ell\rceil$,
	\[
	\PP\bigl(N_t\ge n\bigr)=\PP\Bigl(\sum_{i<n}\mathsf h_i<t\Bigr)
	\le\PP\Bigl(\#\bigl\{i<n:\mathsf h_i=\ell\bigr\}<\tfrac{n-1}4\Bigr)
	\le\binom{n-1}{\le\frac{n-1}4}\eta_0^{\frac34(n-1)} ,
	\]
	which is at most $(2\eta_0^{3/4})^{n-1}$. Choosing $2\eta_0^{3/4}(1\vee A)^2\le\tfrac12$ makes $\sum_{n>m}(1+n)A^n\PP(N_t\ge n)$ bounded, while $\sum_{n\le
	m}(1+n)A^n\le Ce^{Ct/\ell}$, and it gives $\EE[N_t]=\sum_{n\ge1}\PP(N_t\ge n)\le m+2\le4t/\ell+3$. For \ref{i:cascadeneg}, Chebyshev's inequality at an exponent $p>(q+1)/\theta$ gives
	$\PP(T_s-s<u)\le(C_p\fb/M)^pu^{p\theta}$ for $u\le\ell$, and $T_s-s=\ell$ otherwise, so
	\[
		\EE\bigl[(T_s-s)^{-q}\bigr]\ \le\ \ell^{-q}+q\int_0^{\ell}u^{-q-1}\PP(T_s-s<u)\dif u
		\ \le\ \ell^{-q}\Bigl(1+\frac q{p\theta-q}\Bigl(\frac{C_p\fb}M\Bigr)^p\ell^{p\theta}\Bigr) .
	\]
	For $\ell\le\ell_0$ we have $(C_p\fb/M)^p\ell^{p\theta}\le(C_p\eta_0)^p\le C_p^p$, and $p\theta-q>1$, so the bracket is at most
	$1+qC_p^p$, which depends neither on $\fb$ nor on $M$.
\end{proof}

\subsection{Composition across blocks}\label{ss:blocks}

We now carry out the composition described at the beginning of this appendix, Figure~\ref{f:blocks}.
Throughout, $\Dom=\LatL$ with $L\in2\NN$, $M\in(0,1]$ and
$\mathsf P\le\mathsf P_\ast$ are fixed, $C_\star$ and $\ell_1$ are
those of Theorem~\ref{t:prop}\ref{i:propzero}, and $A\eqdef C_\star\vee1$. Let $\fB\eqdef\ZZ^3/L\ZZ^3$ be the set of
\emph{blocks}, each a site of $\LatL$ since $\eps\in\Meshes$, and $d$ the quotient distance on $\TT^3_L$. Fix
$\phi\in C^\infty_c(B_1)$ with $\phi\ge0$ and $\phi>0$ on the closure of $Q_1$, let $\phi^L$ be its $L$-periodisation, and
\[
	\phi_z\ \eqdef\ \frac{\phi^L(\cdot-z)}{\bigl(\sum_{z'\in\fB}\phi^L(\cdot-z')^2\bigr)^{1/2}}\qquad(z\in\fB),
\]
read on $\LatL$, so that $0\le\phi_z\le1$, $\sum_z\phi_z^2=1$, and $\supp\phi_z$ lies in the periodic copies of $B_1(z)$.
For $z\in\Lat$ let $(\tT_zF)(x)\eqdef F(x+z)$, and for $a\ge0$ and an $L$-periodic field $F$ let
\[
	\|F\|_{a;z}\ \eqdef\ \bigl\|\varrho_a(\cdot-z)\,\mathsf w^{\mathsf P}(\cdot-z)\,F\bigr\|_{L^2(\Lat)}\ =\ \bigl\|\tT_zF\bigr\|_{L^2(\varrho_a\mathsf w^{\mathsf P})} .
\]
A norm without index is that of $L^2(\LatL)$. The discrete blocks and $\Delta_\eps$ commute with lattice translations, so
$\|\tT_zf\|_{\cC^\alpha(\wp)}=\|f\|_{\cC^\alpha(\wp(\cdot-z))}$, likewise for the parabolic norms, and
Assumption~\ref{a:pot} for $\tT_z\mathcal V$ is Assumption~\ref{a:pot} for $\mathcal V$ with every weight $\wp$ replaced by
$\wp(\cdot-z)$, while \ref{i:P3}--\ref{i:P5} are unchanged.

Since $\lL$ commutes with $\tT_z$, $\tT_z\sJ_{r,t}\tT_z^{-1}$ is the propagator of $\lL+\tT_z\mathcal V$, so if
$\tT_z\mathcal V$ satisfies Assumption~\ref{a:pot} on $(s,\mathsf T]$, Theorem~\ref{t:prop}\ref{i:propzero} gives, for
$s\le r\le t\le\mathsf T$ and $F\in L^2(\LatL)$,
\begin{equation}\label{e:lctransl}
	\bigl\|\sJ_{r,t}F\bigr\|_{a+\varkappa(t-s);z}\ \le\ C_\star\,\|F\|_{a;z} .
\end{equation}

Let now $\fY^{(z)}_{s,t}$, $z\in\fB$, be processes as in Definition~\ref{d:cascade}, depending on $\varsigma\in(0,\kappa]$
and satisfying the hypotheses of Lemma~\ref{l:cascade} with $\fb=C_\bullet\varsigma^{-\bar k/2}$, uniformly in $z$ and
$\varsigma$; in the applications $\fY^{(z)}$ is the model centred at $z$. Let $M_\circ\in(0,1]$ and $\eta_0=\eta_0(A^4)$ as
in Lemma~\ref{l:cascade}\ref{i:cascadelong}, and let $\varkappa\eqdef\gamma$, $\mathsf n_0\eqdef\bar k/(2\theta)$ and
\begin{equation}\label{e:lcparams}
	\ell_0(\varsigma)\ \eqdef\ \Bigl(\frac{\eta_0M_\circ\varsigma^{\bar k/2}}{C_\bullet}\Bigr)^{1/\theta}\wedge\tfrac12\ =\ c_2\varsigma^{\mathsf n_0}\wedge\tfrac12,
	\qquad
	\ell\ \eqdef\ \ell_1\wedge\ell_0(\varsigma) .
\end{equation}
Since $\ell_0(\varsigma)$ is a power of $\varsigma$, $\varsigma\log\frac1{\gamma\ell}\to0$ as $\varsigma\downarrow0$, and we fix
$\varsigma\in(0,\kappa/\mathsf P_\ast]$ with $\varsigma\log\frac1{\gamma\ell}\le1$. Then Theorem~\ref{t:prop} applies with
$\varkappa=\gamma$ and every $a\in[\gamma,2\gamma]$.

Let $\mathsf I$ be $[0,\infty)$ or $(0,\infty)$, and let $\mathcal V$ be a potential on $(0,\infty)\times\LatL$ whose
propagator $\sJ_{r,t}$, $r\le t$ in $\mathsf I$, is at fixed $\eps$ a family of linear maps of $\HsL$, continuous in
$(r,t)$, with $\sJ_{r,t}=\sJ_{u,t}\sJ_{r,u}$. Our standing hypothesis is that, almost surely, for every $z\in\fB$ the
potential $\tT_z\mathcal V$ satisfies Assumption~\ref{a:pot} with starting time $s$, threshold $M$ on every interval $(s,u]$ with $u-s\le\ell$ and $\fY^{(z)}_{s,u}\le M_\circ$. For $s_0\ge0$ let
$\mathfrak G_{s_0}\eqdef\fF_{s_0,s_0+1}$, so that the $\mathfrak G_n$, $n\in\NN_0$, are independent. For $z\in\fB$ let $T^{(z)}_s$
be the restart time \eqref{e:cascade} built from $\fY^{(z)}$ at the threshold $M_\circ$ with the length $\ell$, and
\[
	\tau(0)\eqdef s_0,\qquad\tau(k)\eqdef T^{(z)}_{\tau(k-1)},\qquad N^{(z)}_{s_0}\eqdef\min\bigl\{k\ge1:\ \tau(k)\ge s_0+1\bigr\},
\]
with $t_k\eqdef\tau(k)\wedge(s_0+1)$ and $a_k\eqdef\gamma+\gamma(t_k-s_0)\in[\gamma,2\gamma]$. We do not display the dependence on $z$ and
$s_0$.

\begin{lem}\label{l:lcwindow}
	For every $z\in\fB$ and $s_0\ge0$:
	\begin{enumerate}[label=\textup{(\roman*)},leftmargin=2.6em,itemsep=2pt]
		\item\label{i:lcwlaw} $\EE\bigl[A^{4N^{(z)}_{s_0}}\bigr]\le A_1\eqdef C(A^4)e^{C(A^4)/\ell}$, with $C(A^4)$ the constant of
		Lemma~\ref{l:cascade}\ref{i:cascadelong} for $A^4$, and hence $\EE\bigl[A^{qN^{(z)}_{s_0}}\bigr]\le A_1^{q/4}$ for
		$q\in[0,4]$.
		\item\label{i:lcwmeas} $N^{(z)}_{s_0}$ is $\mathfrak G_{s_0}$-measurable.
		\item\label{i:lcwsteps} Almost surely, for $1\le k\le N^{(z)}_{s_0}$ one has $0<\tau(k)-\tau(k-1)\le\ell$,
		$t_{k-1}=\tau(k-1)$ and $\fY^{(z)}_{\tau(k-1),\tau(k)}\le M_\circ$.
	\end{enumerate}
\end{lem}

\begin{proof}
	As in the proof of Lemma~\ref{l:cascade}, $N^{(z)}_{s_0}$ has the law of $N_1$, so \ref{i:lcwlaw} is
	Lemma~\ref{l:cascade}\ref{i:cascadelong} at $t=1$ with Jensen's inequality. Each $\tau(k)\wedge(s_0+1)$ is determined by
	the $\fY^{(z)}_{s,t}$ with $s_0\le s\le t\le s_0+1$, which gives \ref{i:lcwmeas}, and \ref{i:lcwsteps} is the definition
	of $T_s$, with the cap $\ell$ and the continuity of $u\mapsto\fY^{(z)}_{\tau(k-1),u}$.
\end{proof}

\begin{lem}\label{l:lcwindowbound}
	Let $K_1^2\eqdef5e^{2\gamma}\sum_{j\ge0}(3+j)^3e^{-2\gamma j}$, $K_2\eqdef e^{2\sqrt2\gamma}2^{\kappa/2}$ and $K_0\eqdef
	K_1K_2$. For all $z,z'\in\fB$ and $F,G\in L^2(\LatL)$,
	\begin{equation}\label{e:lcweights}
		\|\phi_{z'}F\|_{\gamma;z}\ \le\ K_1\,e^{-\gamma d(z',z)}\,\|\phi_{z'}F\|, \qquad \|\phi_zG\|\ \le\ K_2\,\|G\|_{2\gamma;z},
	\end{equation}
	and for every $s_0\ge0$, almost surely, for every $s_0\le r\le t\le s_0+1$ with $r\in\mathsf I$,
	\begin{equation}\label{e:lcwindowbound}
		\bigl\|\phi_z\,\sJ_{r,t}(\phi_{z'}F)\bigr\|\ \le\ K_0\,A^{N^{(z)}_{s_0}}\,e^{-\gamma d(z',z)}\,\|\phi_{z'}F\| .
	\end{equation}
\end{lem}

\begin{proof}
	As a field on $\Lat$, $\phi_{z'}F$ is a copy of its restriction to $B_1(z')$ on each of the disjoint balls $B_1(z'+Lk)$,
	$k\in\ZZ^3$, where $\mathsf w\le1$ and $\br{x-z}\ge|z'-z+Lk|-1$, so $\|\phi_{z'}F\|_{\gamma;z}^2\le e^{2\gamma}\sum_k
	e^{-2\gamma|z'-z+Lk|}\|\phi_{z'}F\|^2$, and since at most $5(j+3)^3$ of the points $z'-z+Lk$ have norm in
	$[d(z',z)+j,d(z',z)+j+1)$ (centres of disjoint cubes of side $L$), the first bound of \eqref{e:lcweights} follows. For
	the second, on $B_1(z)$ one has $\varrho_{2\gamma}(\cdot-z)\mathsf w^{\mathsf P}(\cdot-z)\ge
	e^{-2\sqrt2\gamma}2^{-\mathsf P\varsigma/2}\ge K_2^{-1}$ by \eqref{e:Pstar}.

	For \eqref{e:lcwindowbound} fix $z$ and $1\le k_0\le k_1\le N^{(z)}_{s_0}$ with $r\in[t_{k_0-1},t_{k_0}]$
	and $t\in[t_{k_1-1},t_{k_1}]$, and write $\sJ_{r,t}=\sJ_{t_{k_1-1},t}\cdots\sJ_{t_{k_0},t_{k_0+1}}\sJ_{r,t_{k_0}}$. Each
	factor acts inside some $[t_{k-1},t_k]$, on which $\tT_z\mathcal V$ satisfies Assumption~\ref{a:pot} with restart time
	$\tau(k-1)$ by Lemma~\ref{l:lcwindow}\ref{i:lcwsteps} and the monotonicity of $\fY^{(z)}$, so \eqref{e:lctransl}
	with the rate $a_{k-1}$ bounds it by $C_\star$, from $\|\cdot\|_{a_{k-1};z}$ to $\|\cdot\|_{a_{k-1}+\gamma(t'-\tau(k-1));z}$
	with $t'$ its right endpoint. The first factor starts at $r\in[\tau(k_0-1),t_{k_0}]$, inside a step, and \eqref{e:propbd}
	with $s=\tau(k_0-1)$ maps rate $a_{k_0-1}$ at time $r$ to rate $a_{k_0}$ at time $t_{k_0}$. The rates telescope, $a_{k-1}+\gamma(t_k-\tau(k-1))=a_k$, and as $a\mapsto\varrho_a$ is
	non-increasing, $\|\sJ_{r,t}G\|_{2\gamma;z}\le C_\star^{\,k_1-k_0+1}\|G\|_{a_{k_0-1};z}\le A^{N^{(z)}_{s_0}}\|G\|_{\gamma;z}$. This at
	$G=\phi_{z'}F$, between the two bounds of \eqref{e:lcweights}, gives \eqref{e:lcwindowbound}.
\end{proof}

If linear operators $J_1,\dots,J_q$ on $L^2(\LatL)$ satisfy
$\|\phi_zJ_j(\phi_{z'}F)\|\le K^{(j)}_{z'z}\|\phi_{z'}F\|$ for all $z,z'\in\fB$ and $F$, then
\begin{equation}\label{e:lcpaths}
	\bigl\|\phi_zJ_q\cdots J_1F\bigr\|\ \le\ \sum_{z_0\in\fB}\bigl(K^{(1)}K^{(2)}\cdots K^{(q)}\bigr)_{z_0z}\,\|\phi_{z_0}F\| ,
\end{equation}
by induction on $q$, writing $F=\sum_{z'}\phi_{z'}(\phi_{z'}F)$ and using $0\le\phi_{z'}\le1$. With
$\Sigma_c\eqdef\sum_{v\in\ZZ^3}e^{-c|v|}$, one has $\sup_{z'}\sum_{z\in\fB}e^{-c\,d(z',z)}\le\Sigma_c$, as
distinct $z$ give distinct $v\in(z'-z)+L\ZZ^3$ with $|v|=d(z',z)$. Writing the entry of the $q$-th power as a sum over
$z_1,\dots,z_{q-1}$, with $z_q\eqdef z$, and using $\sum_jd(z_{j-1},z_j)\ge d(z_0,z)$, one index at a time,
\begin{equation}\label{e:lcpathsums}
	\Bigl(\bigl(e^{-\gamma d(z',z)}\bigr)_{z',z\in\fB}^{\,q}\Bigr)_{z_0z}\ \le\ \Sigma_{\gamma/2}^{\,q-1}\,e^{-\frac\gamma2d(z_0,z)} .
\end{equation}

\begin{prop}\label{p:blocks}
	Let $K_0$ and $A_1$ be as in Lemmas~\ref{l:lcwindowbound} and \ref{l:lcwindow}.
	\begin{enumerate}[label=\textup{(\roman*)},leftmargin=2.6em,itemsep=2pt]
		\item\label{i:blockmom} For every $s_0\ge0$, every $s_0\le r\le t\le s_0+1$ with $r\in\mathsf I$ and every
		deterministic $h\in L^2(\LatL)$, with $K_3\eqdef K_0^2A_1^{1/2}\Sigma_\gamma^2$,
		\[
			\EE\bigl\|\sJ_{r,t}h\bigr\|^2\ \le\ K_3\,\|h\|^2 .
		\]
		\item\label{i:blockpaths} Let $r\in\mathsf I$, $t\ge r$, $m\eqdef\lfloor r\rfloor$ and $q\eqdef(\lceil
		t\rceil-m)\vee1$. For every $z\in\fB$ and every random $G\in L^2(\LatL)$ with $\|\phi_{z_0}G\|\le c_{z_0}$ almost surely
		for all $z_0\in\fB$, with deterministic numbers $c_{z_0}\ge0$,
		\[
			\EE\bigl\|\phi_z\sJ_{r,t}G\bigr\|\ \le\ (K_0A_1)^{q}\,\Sigma_{\gamma/2}^{\,q-1}\sum_{z_0\in\fB}c_{z_0}\,e^{-\frac\gamma2d(z_0,z)} .
		\]
	\end{enumerate}
\end{prop}

\begin{proof}
	\ref{i:blockmom} By \eqref{e:lcpaths} at $q=1$ and Lemma~\ref{l:lcwindowbound}, we have
	$\|\phi_z\sJ_{r,t}h\|\le K_0A^{N^{(z)}_{s_0}}b_z$ with $b_z\eqdef\sum_{z'}e^{-\gamma d(z',z)}\|\phi_{z'}h\|$ deterministic. Since
	$\sum_z\phi_z^2=1$ and the kernel $e^{-\gamma d(z',z)}$ is symmetric with row sums at most $\Sigma_\gamma$, the
	Cauchy-Schwarz inequality gives $\sum_zb_z^2\le\Sigma_\gamma^2\|h\|^2$. 
	\[
		\begin{aligned}
		\EE[\left \|\sJ_{r,t}h \right \|^2] &= \EE \left [ \sum_{z} \left \| \phi_z \sJ_{r,t} h \right \|^2 \right ]\\
		&\le K_0^2 \sum_{z} \EE[A^{2N^{(z)}_{s_0}}]\, b_z^2\\
		&\le K_0^2 A_1^{1/2} \Sigma_\gamma^2 \|h\|^2.
		\end{aligned}
	\]

	\ref{i:blockpaths} Write $\sJ_{r,t}=J_q\cdots J_1$ with $J_1\eqdef\sJ_{r,(m+1)\wedge t}$ and $J_j\eqdef\sJ_{m+j-1,(m+j)\wedge t}$
	for $2\le j\le q$. By Lemma~\ref{l:lcwindowbound} at $s_0=m+j-1$, \eqref{e:lcpaths} applies pathwise with
	$K^{(j)}_{z'z}\eqdef K_0A^{N^{(z)}_{m+j-1}}e^{-\gamma d(z',z)}$, so that
	\[
		\bigl\|\phi_z\sJ_{r,t}G\bigr\|\ \le\ \sum_{z_0\in\fB}c_{z_0}\bigl(K^{(1)}\cdots K^{(q)}\bigr)_{z_0z} .
	\]
	The entries of $K^{(j)}$ are $\mathfrak G_{m+j-1}$-measurable by Lemma~\ref{l:lcwindow}\ref{i:lcwmeas}, hence independent
	for distinct $j$, and $\EE K^{(j)}_{z'z}\le K_0A_1e^{-\gamma d(z',z)}$ by Lemma~\ref{l:lcwindow}\ref{i:lcwlaw}, so
	$\EE(K^{(1)}\cdots K^{(q)})_{z_0z}=(\EE K^{(1)}\cdots\EE K^{(q)})_{z_0z}$, and \eqref{e:lcpathsums} concludes.
\end{proof}

\subsection{The paracontrolled fixed point}\label{ss:para}\label{ss:comparison}

We prove Theorem~\ref{t:prop} along the lines of the beginning of this appendix: we conjugate by the exponential weight,
remove the summands with a sign by comparison, and solve the rest by a paracontrolled fixed point on one step. By
\ref{i:P5}, $9\lambda^2b_\eps=\mathfrak e+\Theta^{(2)}$.

We first collect the weighted and the conjugated forms of the estimates of \S\ref{ss:latt}, which are
\cite[Proposition~3.6, Lemmas~3.10, 4.2 and~4.4, and (62)]{MP19} with the weights carried as in \cite[\S3.1]{DHYZ25}.

\begin{lem}\label{l:wtoolbox}
	The estimates \ref{t:schauder}--\ref{t:grad} hold on $\Dom$ without change in the weighted spaces \eqref{e:besov}, provided each
	product is measured in the product of the weights of its factors, with constants depending only on the exponents, at most
	$2\mathsf P_\ast$, and uniform in $\varsigma\in(0,\kappa]$. The same holds for the
	commutator estimates of Lemma~\ref{l:paratools}. Moreover,
	\begin{equation}\label{e:LinftytoL2}
		\bigl\|f\bigr\|_{\bB^{-\beta}_2(\varrho_a\mathsf w^{\mathsf P})}
		\ \le\ C\,\bigl\|f\bigr\|_{\cC^{-\beta}(\mathsf w^{\mathsf P})}\ \ (\beta>0), \qquad \bigl\|f\bigr\|_{L^2(\varrho_a\mathsf w^{\mathsf P})}
		\ \le\ C\,\bigl\|f\bigr\|_{L^\infty(\mathsf w^{\mathsf P})} ,
	\end{equation}
	for $a\in[\gamma,2\gamma]$, with $\gamma=\frac3{256}$ the rate fixed in \eqref{e:sfweights} and $C$ depending only on
	$\beta$ and $\mathsf P_\ast$. In addition, for $\beta>0$ and $u\in(0,1]$,
	\begin{equation}\label{e:wsharp}
		\bigl\|\pP_uf\bigr\|_{L^2(\wp)}\ \le\ C_\beta\,u^{-\frac\beta2}\,\|f\|_{\bB^{-\beta}_2(\wp)},
	\end{equation}
	with $C_\beta$ depending on $\beta$, together with $\|f\|_{\bB^0_2(\wp)}\le C\|f\|_{L^2(\wp)}$ and the bounds $\|\pP_uf\|_{L^2(\wp)}\le C\|f\|_{L^2(\wp)}$,
	$\|\nabla^\pm_i\pP_uf\|_{L^2(\wp)}\le Cu^{-\frac12}\|f\|_{L^2(\wp)}$.
\end{lem}

\begin{proof}
	By \eqref{e:admissible}, $\wp(x)|K_j*f(x)|\le C\eps^3\sum_y|K_j(x-y)|\br{x-y}^{k\varsigma}\wp(y)|f(y)|$, and
	$\br{x-y}^{k\varsigma}$ is absorbed by the moments of the kernels of the blocks, of their partial sums, of the paraproducts
	and of $\pP_u$ (Lemma~\ref{l:kernel}). For \eqref{e:LinftytoL2} we decompose $\varrho_af$ by \ref{t:bony}, and at $\beta=0$
	use H\"older's inequality. For \eqref{e:wsharp}, $\omega_k\ge1+\frac4{\pi^2}|k|^2$ gives
	$\|\wp\pP_u\delta_jf\|_{L^2}\le Ce^{-cu2^{2j}}\|\wp\delta_jf\|_{L^2}$, and
	summing over $j$, $\sum_je^{-cu2^{2j}}2^{j\beta}\le C_\beta u^{-\frac\beta2}$.
\end{proof}

Since $\sup_{u\ge1}u^{k\varsigma}e^{-bu}\le b^{-k\varsigma}$, a factor $\varrho_b$ trades $k$ powers of $\mathsf w$ for
$b^{-k\varsigma}$: by the weighted \ref{t:bony}--\ref{t:prodneg}, for $b\in(0,1]$ and $k\le\mathsf P_\ast$,
\begin{equation}\label{e:rhomult}
	\bigl\|\varrho_{b}\,g\bigr\|_{\bB^{\alpha}_{p}(\mathsf w^{\mathsf P})}
	\ \le\ C\,b^{-k\varsigma}\,\bigl\|g\bigr\|_{\bB^{\alpha}_{p}(\mathsf w^{\mathsf P+k})} ,
\end{equation}
with $C$ depending on $|\alpha|$.

Let $\phi\eqdef\br\cdot$ and, for $a\ge0$, $i\in\{1,2,3\}$ and $x\in\Lat$,
\begin{equation*}
	\mathsf g^{\pm}_{a,i}(x)\ \eqdef\ \pm\,\eps^{-1}\bigl(e^{a(\phi(x\pm\eps e_i)-\phi(x))}-1\bigr),
	\qquad
	\mathsf u_a(x)\ \eqdef\ \eps^{-2}\sum_{i=1}^3\sum_{\pm}\bigl(e^{a(\phi(x\pm\eps e_i)-\phi(x))}-1\bigr),
\end{equation*}
and $\mathsf g_a\cdot\nabla_\eps U\eqdef\sum_{i,\pm}\mathsf g^\pm_{a,i}\,\nabla^\pm_iU$, with
$\nabla^\pm_iU(x)=\pm\eps^{-1}(U(x\pm\eps e_i)-U(x))$.

\begin{lem}\label{l:conj}
	Let $a\ge0$ with $a\eps\le\tfrac32$, and let $F$ solve $\lL F=-\mathcal V F+\mathcal H$ on a time interval, on $\Dom$.
	Then $U\eqdef\varrho_aF$ solves, with the conjugated initial condition,
	\begin{equation}\label{e:conjeq}
		\lL U\ =\ -\,\mathcal V\,U\ +\ \mathsf g_a\cdot\nabla_\eps U\ +\ \mathsf u_a\,U\ +\ \varrho_a\mathcal H .
	\end{equation}
	The coefficients are deterministic restrictions to the lattice of smooth functions on $\RR^3$ with
	\begin{equation}\label{e:gbounds}
		\bigl|\mathsf g^\pm_{a,i}\bigr|\ \le\ 3a,\qquad
		\bigl\|\mathsf g^\pm_{a,i}\bigr\|_{\cC^m}\ \le\ C_m\,a,\qquad
		0\ \le\ \mathsf u_a\ \le\ 3a+14a^2,\qquad
		\bigl\|\mathsf u_a\bigr\|_{\cC^m}\ \le\ C_m\bigl(a+a^2\bigr),
	\end{equation}
	with $C_m$ independent of $a$ in the stated range.
\end{lem}

\begin{proof}
	Since $\Delta_\eps$ is a sum of nearest-neighbour differences,
	\[
		e^{-a\phi(x)}\Delta_\eps\bigl(e^{a\phi}U\bigr)(x)
		\ =\ \Delta_\eps U(x)+\eps^{-2}\sum_{i,\pm}\bigl(e^{a(\phi(x\pm\eps e_i)-\phi(x))}-1\bigr)U(x\pm\eps e_i) ,
	\]
	and $U(x\pm\eps e_i)=U(x)\pm\eps\nabla^\pm_iU(x)$ gives \eqref{e:conjeq}. The bounds \eqref{e:gbounds} follow from
	$|a(\phi(x\pm\eps e_i)-\phi(x))|\le a\eps\le\frac32$, from $\sum_\pm(e^{y_\pm}-1)\ge y_++y_-\ge0$ by the convexity of $\phi$,
	and from the expansion of $e^y-1$ to first, respectively second, order.
\end{proof}

\begin{lem}\label{l:conjschauder}
	For $a\in[0,3]$ and $\tau>0$ let $\pP^{(a)}_\tau\eqdef\varrho_a\pP_\tau\varrho_a^{-1}$ and $\wp\eqdef\mathsf
	w^{\mathsf P}$. There is $c_{\mathrm S}=c_{\mathrm S}(\kappa,\mathsf P)>0$ such that for $0<\tau\le1$ with $a^2\tau\le
	c_{\mathrm S}$, for $-\tfrac32\le\beta\le\alpha\le\tfrac32$ with $\alpha-\beta<2$ and for $\beta'\in(0,1-2\kappa]$,
	\begin{equation}\label{e:conjschauder}
		\begin{gathered}
		\bigl\|\pP^{(a)}_\tau f\bigr\|_{\bB^\alpha_2(\wp)}\le C\,\tau^{-\frac{\alpha-\beta}2}\|f\|_{\bB^\beta_2(\wp)}, \qquad \bigl\|\pP^{(a)}_\tau f\bigr\|_{L^2(\wp)}\le C\,\|f\|_{L^2(\wp)},
		\\
		\bigl\|\pP^{(a)}_\tau f\bigr\|_{L^2(\wp)}\le C_{\beta'}\,\tau^{-\frac{\beta'}2}\|f\|_{\bB^{-\beta'}_2(\wp)},
		\end{gathered}
	\end{equation}
	and for $-\tfrac32\le\beta\le\bar\alpha\le\tfrac32$ with $\bar\alpha-\beta<3$ and $\beta+\bar\alpha\le2$,
	\begin{equation}\label{e:conjdiff}
		\bigl\|\bigl(\pP^{(a)}_\tau-\pP_\tau\bigr)f\bigr\|_{\bB^{\bar\alpha}_2(\wp)}
		\ \le\ C\,a\,\tau^{\frac{1-\bar\alpha+\beta}2}\,\|f\|_{\bB^\beta_2(\wp)} ,
	\end{equation}
	with $C=C(\mathsf P,\bar\alpha-\beta)$ and $C_{\beta'}=C_{\beta'}(\mathsf P)$ independent of $a$ and of $\tau$.
\end{lem}

\begin{proof}
	By Lemma~\ref{l:conj} applied to $F=\pP_\sigma\varrho_a^{-1}f$, $U(\sigma)\eqdef\pP^{(a)}_\sigma f$ solves
	\begin{equation}\label{e:volterra}
		U(\tau)\ =\ \pP_\tau f+\int_0^\tau\pP_{\tau-\sigma}\bigl(\mathsf g_a\cdot\nabla_\eps U+\mathsf u_aU\bigr)(\sigma)\dif\sigma .
	\end{equation}
	By \eqref{e:gbounds}, \ref{t:grad} and \ref{t:schauder}, the integral has norm at most
	$C(a\tau^{\frac12}+(a+a^2)\tau)\le\frac12$ in the norm
	$\sup_{\sigma\le\tau,\,\alpha'\in[\beta,\alpha]}\sigma^{\frac{\alpha'-\beta}2}\|U(\sigma)\|_{\bB^{\alpha'}_2(\wp)}$ if $c_{\mathrm S}$
	is small, so \eqref{e:volterra} is solved by a contraction, whose fixed point is $U$ by uniqueness at fixed $\eps$ among
	fields of at most exponential growth. This is the first bound of \eqref{e:conjschauder}, and the other two are the same
	argument in $L^2(\wp)$, with \eqref{e:wsharp}. The difference in \eqref{e:conjdiff} is the integral in \eqref{e:volterra},
	which we bound with the first bound of \eqref{e:conjschauder} at $\alpha'\eqdef\frac12(\beta+\bar\alpha+1)$.
\end{proof}

The non-negative $\mathcal Q$, carrying the non-integrable blow-up of the square of the
remainder, the non-negative $\Theta^{(2)}$, and the initial-layer scalar $\Theta^{(1)}_s$, of size $\eps^{-1}$ at $t=s$, are
removed by their signs.

\begin{lem}\label{l:Theta1}
	The scalar $\Theta^{(1)}_s$ of \eqref{e:Theta1def} is constant in space,
	\begin{equation}\label{e:Theta1}
		\Theta^{(1)}_s(t)=L^{-3}\!\!\sum_{k\in\widehat{\LatL}}\!\frac{e^{-2\omega_k(t-s)}}{\omega_k}\ \ge\ 0
	\end{equation}
	on $\LatL$, and is given by the corresponding integral $(2\pi)^{-3}\int_{\mathbb B_\eps}\dif k$ on $\Lat$, with $\mathbb B_\eps$ as defined in \S\ref{ss:latt}. It
	satisfies
	\begin{equation}\label{e:Rbound}
		\mathsf I_s(t)\eqdef\int_s^t\Theta^{(1)}_s(r)\dif r\ \le\ C_\Theta, \qquad 0\ \le\ \Theta^{(1)}_s(t)\ \le\ C\,(t-s)^{-\frac12}\quad(t\in(s,s+1]) ,
	\end{equation}
	with $C_\Theta$ and $C$ independent of $\eps$, of $L$ and of $s$.
\end{lem}

\begin{proof}
	In the Fourier basis of $\LatL$, $\<1>_s=\sum_k\psi_ke_k$ with $\dif\psi_k=-\omega_k\psi_k\dif t+\sqrt2\dif\beta_k$,
	$\psi_k(s)=0$, with uncorrelated complex Brownian motions $\beta_k$ of unit variance rate, so
	$\EE|\psi_k(t)|^2=\omega_k^{-1}(1-e^{-2\omega_k(t-s)})$. By $|e_k|^2=L^{-3}$ and \eqref{e:aeps},
	$a_\eps-\EE[\<1>_s(t,x)^2]=L^{-3}\sum_k\omega_k^{-1}e^{-2\omega_k(t-s)}$, which is \eqref{e:Theta1}. Integrating in time, we get
	$\mathsf I_s(t)\le L^{-3}\sum_k(2\omega_k^2)^{-1}$, and Lemma~\ref{l:riemann} and $\omega_k\ge1+\frac4{\pi^2}|k|^2$ bound it
	by $C\int_{\RR^3}(1+|v|^2)^{-2}\dif v$. The same comparison gives $\Theta^{(1)}_s(t)\le C\int_0^\infty
	e^{-\frac8{\pi^2}\rho^2(t-s)}\dif\rho=C(t-s)^{-1/2}$. On $\Lat$ the sums are integrals over $\mathbb B_\eps$.
\end{proof}

Up to the term $1$ in $1+W$, the following lemma is the lattice analogue of \cite[Section~5.7.B, Theorem~7.6, p.~366]{ISBook}.

\begin{lem}\label{l:FK}
	Fix $\eps\in\Meshes$ and $r<\mathsf T$, and let $W$ be a field on $[r,\mathsf T]\times\Dom$, continuous in time at each
	site, bounded below on $\LatL$, and with negative part growing at most linearly in space on $\Lat$. Let $(X_u)_{u\ge0}$
	be the continuous-time simple random walk on $\Dom$ generated by $\Delta_\eps$, jumping to each neighbour at rate
	$\eps^{-2}$, and $\EE_x$ its law started at $x$. For every initial condition $g$ of at most exponential growth,
	\begin{equation}\label{e:FK}
		G(t,x)\ \eqdef\ \EE_x\Bigl[\exp\Bigl(-\int_0^{t-r}\bigl(1+W\bigr)\bigl(t-u,X_u\bigr)\dif u\Bigr)\,g\bigl(X_{t-r}\bigr)\Bigr]
	\end{equation}
	is the unique solution of $\lL G=-WG$ on $(r,\mathsf T]$ with $G(r)=g$ in the class of fields of at most exponential
	growth, uniformly in time. In particular the solution operator is positivity preserving, and it is non-increasing in
	$W$ on non-negative initial conditions.
\end{lem}

\begin{prop}\label{p:comparison}
	Let $\mathcal V$ satisfy Assumption~\ref{a:pot}, let $G$ solve $\lL G=-\mathcal VG$ on $(r,\mathsf T]$ with initial condition $g$
	at $r\in[s,\mathsf T)$, and let $G^{(1)}$ solve
	\begin{equation}\label{e:D1}
		\lL G^{(1)}=-\bigl(\mathsf S+\mathcal V_\flat+\mathfrak e+\mu-1\bigr)G^{(1)},
		\qquad G^{(1)}(r)=|g| ,
	\end{equation}
	both in the class of Lemma~\ref{l:FK}. Then, with $C_\Theta$ the constant of \eqref{e:Rbound},
	\begin{equation}\label{e:comparison}
		\bigl|G(t,x)\bigr|\ \le\ e^{3\lambda C_\Theta}\,G^{(1)}(t,x)
		\qquad\text{for all }t\in[r,\mathsf T],\ x\in\Dom,
	\end{equation}
	uniformly in $\eps$ and in $L$.
\end{prop}

\begin{proof}
	Let $\widetilde G\eqdef e^{-3\lambda\mathsf I_s}G$. By \eqref{e:potstruct} and \ref{i:P3}--\ref{i:P5},
	\[
		\lL\widetilde G\ =\ -\bigl(\mathsf S+\mathcal V_\flat+\mathfrak e+\mu-1+\mathcal W\bigr)\widetilde G,
		\qquad
		\mathcal W\ \eqdef\ \mathcal Q+\Theta^{(2)}\ \ge\ 0 .
	\]
	By \ref{i:P6}, Lemma~\ref{l:FK} applies to $\widetilde G$ and $G^{(1)}$, and comparing the two formulas \eqref{e:FK},
	with $\widetilde G(r)=e^{-3\lambda\mathsf I_s(r)}g$ and $\mathsf I_s\ge0$,
	\[
		\bigl|\widetilde G(t,x)\bigr|\ \le\ G^{(1)}(t,x) .
	\]
	Since $|G|=e^{3\lambda\mathsf I_s}|\widetilde G|$, $\mathsf I_s\le C_\Theta$ by \eqref{e:Rbound},
	this gives \eqref{e:comparison}.
\end{proof}

For the linearised potential the sign required by \ref{i:P5} holds.

\begin{lem}\label{l:theta}
	Let $\mathsf S=3\lambda\<2>_s$ and $\mathsf S^{(1)}=3\lambda\<20>_s$, on $\LatL$ or on $\Lat$. Then $\EE[\mathsf
	S\odot\mathsf S^{(1)}](t)=9\lambda^2\beta_s(t)$ with
	\begin{equation}\label{e:betas}
		\beta_s(t)\ \eqdef\ \EE\bigl[\<2>_s(t)\odot\<20>_s(t)\bigr]\ =\ \EE\bigl[\<2>_s(t)\,\<20>_s(t)\bigr] ,
	\end{equation}
	which is constant in space, and
	\begin{equation}\label{e:theta2}
		\Theta^{(2)}_s(t)\ \eqdef\ 9\lambda^2\bigl(b_\eps-\beta_s(t)\bigr)\ \ge\ 0
	\end{equation}
	for every $t\ge s$, every $\eps$ and every $L$, so that \ref{i:P5} holds. Moreover, with $C$ independent of $\eps$, of $L$ and of $s$,
	\begin{equation}\label{e:theta2decay}
		\Theta^{(2)}_s(t)\ \le\ C\,(t-s)^{-\frac12},\qquad t\in(s,s+1] .
	\end{equation}
\end{lem}

\begin{proof}
	For jointly translation invariant fields, $\EE[\delta_if(x)\,\delta_jg(x)]=0$ for $|i-j|\ge2$, since $\EE[\hat
	f(k)\overline{\hat g(k')}]$ vanishes unless $k=k'$, the blocks are even and $\varphi^\eps_i\varphi^\eps_j\equiv0$, so
	$\EE[f\prec g]=\EE[f\succ g]=0$. This gives \eqref{e:betas}, the trees started at time $s$ being jointly invariant in law under
	lattice translations, and by \eqref{e:beps} $b_\eps=\EE[\<2>_{\mathrm{stat}}\<20>_{\mathrm{stat}}]$. It remains to show
	$\beta_s(t)\le b_\eps$, mode by mode. In the notation of the proof of Lemma~\ref{l:Theta1}, for $u,u'\ge s$,
	$\cC^{s}_k(u,u')\eqdef\EE[\psi_k(u)\overline{\psi_k(u')}]=\omega_k^{-1}(e^{-\omega_k|u-u'|}-e^{-\omega_k(u+u'-2s)})$ satisfies
	$0\le\cC^s_k\le\cC^{\mathrm{stat}}_k\eqdef\omega_k^{-1}e^{-\omega_k|u-u'|}$, as $|u-u'|\le u+u'-2s$. Since
	$\<20>_s(t)=\int_s^t\pP_{t-u}\<2>_s(u)\dif u$, $\beta_s(t)=L^{-3}\sum_k\int_s^te^{-\omega_k(t-u)}G^{s}_k(t,u)\dif u$ with
	$G^{s}_k(t,u)\eqdef\EE[\widehat{\<2>}_s(t,k)\overline{\widehat{\<2>}_s(u,k)}]$, and likewise $b_\eps$ with $\int_{-\infty}^t$
	and the stationary covariance. By Wick's theorem
	$G^\bullet_k=2L^{-3}\sum_{k_1+k_2\equiv k}\cC^\bullet_{k_1}\cC^\bullet_{k_2}$, the sum running over the pairs with sum $k$
	modulo $\frac{2\pi}\eps\ZZ^3$, so $0\le G^s_k\le G^{\mathrm{stat}}_k$, and a smaller non-negative integrand over a smaller
	domain gives $\beta_s(t)\le b_\eps$.

	For \eqref{e:theta2decay}, $\Theta^{(2)}_s/(9\lambda^2)=A+B$, with $A$ the part of $b_\eps$ coming from times $u<s$ and
	$B\eqdef L^{-3}\sum_k\int_s^te^{-\omega_k(t-u)}(G^{\mathrm{stat}}_k-G^s_k)(t,u)\dif u$. With $\varrho\eqdef t-s$
	and $k=k_1+k_2$,
	\begin{equ}
		A=2L^{-6}\!\!\sum_{k_1,k_2}\frac{e^{-(\omega_k+\omega_{k_1}+\omega_{k_2})\varrho}}{\omega_{k_1}\omega_{k_2}(\omega_k+\omega_{k_1}+\omega_{k_2})}
		\ \le\ 2\Bigl(L^{-3}\!\sum_{k_1}\omega_{k_1}^{-2}\Bigr)\Bigl(L^{-3}\!\sum_{k_2}\frac{e^{-\omega_{k_2}\varrho}}{\omega_{k_2}}\Bigr)
		\ \le\ C\varrho^{-\frac12},
	\end{equ}
	by Lemma~\ref{l:riemann} and \eqref{e:Rbound}, the second factor being $\Theta^{(1)}_s(s+\frac\varrho2)$. For $B$,
	$ab-a'b'\le a(b-b')+(a-a')b$ ($0\le a'\le a$, $0\le b'\le b$), the symmetry in $(k_1,k_2)$ and
	$(\cC^{\mathrm{stat}}_{k}-\cC^s_{k})(t,u)\le\omega_{k}^{-1}e^{-\omega_{k}\varrho}$ for $u\ge s$ bound $B$ by twice the
	same product. On $\Lat$ the sums are integrals over $\mathbb B_\eps$.
\end{proof}

After the comparison principle only $\mathsf S$ cannot be multiplied by the unknown:
the unknown is at best in $\cC^{1-\kappa}$, and $\mathsf S\odot G$ has no meaning uniformly in $\eps$. This is the power
counting of the two-dimensional parabolic Anderson model, and we resolve it in the same way \cite{GIP15,MP19}: as
$\mathsf S=\lL\mathsf S^{(1)}$ with $\mathsf S^{(1)}$ a function by \ref{i:P1}, the unknown should look locally like a
multiple of $-\mathsf S^{(1)}$. Since the initial condition is given at a time $r\ge s$, we use the primitive started at $r$,
\begin{equation}\label{e:Sr}
	\mathsf S^{(1)}_r(t)\ \eqdef\ \int_r^t\pP_{t-u}\mathsf S(u)\dif u\ =\ \mathsf S^{(1)}(t)-\pP_{t-r}\mathsf S^{(1)}(r),
	\qquad t\in[r,\mathsf T],
\end{equation}
which vanishes at $t=r$ and equals $\mathsf S^{(1)}$ for $r=s$. For a field $U$ on $(r,\mathsf T]$ the
\emph{paracontrolled ansatz}, imposed in the fixed point on the conjugated unknown, is
\begin{equation}\label{e:ansatz}
	U(t)\ =\ -\,U(t)\prec\mathsf S^{(1)}_r(t)\ +\ U^\sharp(t),
\end{equation}
and we measure the unknown up to $\alpha_1\eqdef1-4\kappa$ and the remainder at $\alpha_\sharp\eqdef1+3\kappa$. Thus
$\alpha_1<1$, as the unknown is paracontrolled by a function of regularity $1-$, $\alpha_1+1+\kappa+4\theta<2$, so that
$U\prec\mathsf S$ can be smoothed up to $\alpha_1$, and $\alpha_\sharp-1-\kappa-4\theta>0$, so that $\mathsf S\odot U^\sharp$ is
meaningful.

\begin{lem}\label{l:paratools}
	Let $\wp_1,\wp_2,\wp_3$ be powers of $\mathsf w$ with exponents at most $\mathsf P_\ast$. The following hold on $\Dom$
	with constants depending only on the exponents and uniform in $\eps$, in $L$ and in $\varsigma\in(0,\kappa]$.
	\begin{enumerate}[label=\textup{(\roman*)},leftmargin=2.6em,itemsep=2pt]
		\item\label{i:pt1} For $\alpha\in(0,1)$ and $\beta_1,\beta_2\in\RR$ with
		$\beta_1+\beta_2<0<\alpha+\beta_1+\beta_2$, the trilinear map $\mathsf C(f,g,h)\eqdef(f\prec g)\odot h-f\,(g\odot h)$
		satisfies
		\[
			\bigl\|\mathsf C(f,g,h)\bigr\|_{\bB^{\alpha+\beta_1+\beta_2}_2(\wp_1\wp_2\wp_3)}
			\ \lesssim\ \|f\|_{\bB^\alpha_2(\wp_1)}\|g\|_{\cC^{\beta_1}(\wp_2)}\|h\|_{\cC^{\beta_2}(\wp_3)} .
		\]
		\item\label{i:pt2} For $\alpha\in(0,1)$, $\beta\in\RR$ and
		$\bar\alpha\in[\alpha+\beta,\alpha+\beta+2)$, uniformly in $\tau\in(0,1]$,
		\[
			\bigl\|\pP_\tau(f\prec g)-f\prec\pP_\tau g\bigr\|_{\bB^{\bar\alpha}_2(\wp_1\wp_2)}
			\ \lesssim\ \tau^{\frac{\alpha+\beta-\bar\alpha}{2}}\,\|f\|_{\bB^\alpha_2(\wp_1)}\|g\|_{\cC^\beta(\wp_2)} .
		\]
		\item\label{i:pt3} For $\vartheta\in[0,1]$, $\alpha\in\RR$ and
		$\tau\in(0,1]$, $\|(\pP_\tau-\id)f\|_{\bB^{\alpha-2\vartheta}_2(\wp_1)}\lesssim\tau^{\vartheta}\|f\|_{\bB^{\alpha}_2(\wp_1)}$.
		\item\label{i:pt4} Let $h$ be the restriction to the lattice
		of a function in $C^2_b(\RR^3)$. For $\beta\in(-2,-1]$,
		\[
			\bigl\|h\,(f\prec g)-(hf)\prec g\bigr\|_{\bB^{1+\beta}_2(\wp_1\wp_2)}
			\ \lesssim\ \|h\|_{\cC^2}\,\|f\|_{L^2(\wp_1)}\|g\|_{\cC^\beta(\wp_2)} .
		\]
	\end{enumerate}
\end{lem}

\begin{proof}
	Item \ref{i:pt1} is \cite[Lemma~4.4]{MP19} with $p=2$. Item \ref{i:pt2} is \cite[Lemma~2.5]{CC18}, whose proof holds on
	the lattice \cite[\S\S2--4]{MP19}, the first-order Taylor expansion of the low-frequency factor producing the difference quotients
	$\nabla^\pm_i$, which is legitimate as $2^{-j}\ge\eps$ for $j\le j_\eps$, and the weights are carried as in
	Lemma~\ref{l:wtoolbox}. Item \ref{i:pt3} holds because on the $j$-th block the symbol $e^{-\tau\omega_k}-1$ is
	$\lesssim(\tau2^{2j})^\vartheta$.

	For \ref{i:pt4}, with $S_{j-1}\eqdef\sum_{i\le j-2}\delta_i$,
	\[
		h\,(f\prec g)-(hf)\prec g\ =\ \sum_{j,m}\bigl[\delta_mh,S_{j-1}\bigr]f\ \delta_jg ,
		\qquad
		\bigl[h',S_{j-1}\bigr]f\ \eqdef\ h'\,S_{j-1}f-S_{j-1}(h'f) .
	\]
	For $m\le j-6$ the commutator gains the factor $|x-y|\lesssim2^{-j}$ from the kernel of $S_{j-1}$ and
	$\|\nabla^\pm_i\delta_mh\|_{L^\infty}\lesssim2^{-m}\|h\|_{\cC^2}$, so that, by \eqref{e:admissible},
	\[
		\bigl\|[\delta_mh,S_{j-1}]f\bigr\|_{L^2(\wp_1)}\ \lesssim\ 2^{-j-m}\|h\|_{\cC^2}\|f\|_{L^2(\wp_1)} ,
	\]
	and as the product with $\delta_jg$ has Fourier support in an annulus of radii comparable to $2^j$, these terms sum in
	$\bB^{1+\beta}_2(\wp_1\wp_2)$. For $m>j-6$ we use $\|\delta_mh\|_{L^\infty}\lesssim2^{-2m}\|h\|_{\cC^2}$ and
	$\sum_m\sum_{j<m+6}2^{-2m}2^{-j\beta}<\infty$, as $\beta>-2$, and these terms sum in
	$L^2(\wp_1\wp_2)\subset\bB^{1+\beta}_2(\wp_1\wp_2)$, as $1+\beta\le0$.
\end{proof}

The first consequence of the ansatz is an expansion of the rough product in which $\mathfrak e$ cancels and only
$\mathsf S^{(2)}$ remains. By \eqref{e:Sr},
\begin{equation}\label{e:frak}
	\mathsf S\odot\mathsf S^{(1)}_r\ =\ \mathsf S^{(2)}+\mathfrak e-\mathsf R_r, \qquad \mathsf R_r(u)\ \eqdef\ \mathsf S(u)\odot\pP_{u-r}\mathsf S^{(1)}(r),
\end{equation}
and $\mathsf R_r$ vanishes identically when $r=s$.

\begin{lem}\label{l:resexp}
	Assume \ref{i:P1}, let $r\in[s,\mathsf T)$ and $u\in(r,\mathsf T]$, and let $U(u)$ and $U^\sharp(u)$ be lattice fields
	with \eqref{e:ansatz} at $t=u$. Then, all fields being evaluated at $u$,
	\begin{equation}\label{e:resexp}
		\bigl(\mathsf S+\mathfrak e\bigr)U
		\ =\ U\prec\mathsf S+\mathsf S\prec U-U\,\mathsf S^{(2)}+U\,\mathsf R_r
		-\mathsf C\bigl(U,\mathsf S^{(1)}_r,\mathsf S\bigr)+\mathsf S\odot U^\sharp ,
	\end{equation}
	with $\mathsf C$ as in Lemma~\ref{l:paratools}\ref{i:pt1}. Moreover
	\begin{equation}\label{e:Srbounds}
		\bigl\|\mathsf S^{(1)}_r(u)\bigr\|_{\cC^{1-2\kappa-4\theta}(\mathsf w)}\ \le\ C\,M, \qquad \bigl\|\mathsf R_r(u)\bigr\|_{L^\infty(\mathsf w^2)}\ \le\ C\,M^2\,(u-r)^{-3\kappa} .
	\end{equation}
\end{lem}

\begin{proof}
	By Bony's decomposition, $\mathsf SU=U\prec\mathsf S+\mathsf S\prec U+\mathsf S\odot U$, and by \eqref{e:ansatz}, the
	definition of $\mathsf C$ and \eqref{e:frak}, $\mathsf S\odot U=-(U\prec\mathsf S^{(1)}_r)\odot\mathsf S+\mathsf S\odot
	U^\sharp=-U(\mathsf S^{(2)}+\mathfrak e-\mathsf R_r)-\mathsf C(U,\mathsf S^{(1)}_r,\mathsf S)+\mathsf S\odot U^\sharp$. Adding
	$\mathfrak eU$ gives \eqref{e:resexp}. The first bound of \eqref{e:Srbounds} follows from \eqref{e:Sr},
	\ref{i:P1} and \ref{t:schauder}. For the second, \ref{t:schauder} gives $\|\pP_{u-r}\mathsf
	S^{(1)}(r)\|_{\cC^{1+3\kappa}(\mathsf w)}\le CM(u-r)^{-\frac{5\kappa}2-2\theta}$, its resonant product with $\mathsf
	S(u)\in\cC^{-1-\kappa-4\theta}(\mathsf w)$ lies in $\cC^{\kappa}(\mathsf w^2)\hookrightarrow L^\infty(\mathsf w^2)$ by
	\ref{t:bony}, as $2\kappa-4\theta\ge\kappa$, and $\frac{5\kappa}2+2\theta\le3\kappa$.
\end{proof}

The second consequence is that the rough paraproduct, integrated against the semigroup, reproduces the paraproduct of
the ansatz up to the four smoother remainders $\mathsf M_1,\dots,\mathsf M_4$ defined in Lemma~\ref{l:absorb}.
$\mathsf M_1$ and $\mathsf M_2$ come from crossing the multiplier $\varrho_{a_t-a_u}$ and the conjugated semigroup,
$\mathsf M_3$ is the commutator of the semigroup with the paraproduct, and $\mathsf M_4$ compares the unknown at the
times $u$ and $t$.

\begin{lem}\label{l:absorb}
	Assume \ref{i:P1}. Let $r<t$ in $[s,\mathsf T]$, let $u\mapsto a_u$ be non-decreasing on $[r,t]$ with values in
	$[0,3]$, $b_u\eqdef a_t-a_u\le1$ and $a_t^2(t-r)\le c_{\mathrm S}$, and let $U$ be a field on $(r,t]$, with
	$c_{\mathrm S}$ and $\pP^{(a)}_\tau=\varrho_a\pP_\tau\varrho_a^{-1}$ as in Lemma~\ref{l:conjschauder}. Then
	\begin{equation}\label{e:absorb}
		\begin{aligned}
		\int_r^t\pP^{(a_t)}_{t-u}\Bigl[\varrho_{b_u}\bigl(U(u)\prec\mathsf S(u)\bigr)\Bigr]\dif u
		\ &=\ U(t)\prec\mathsf S^{(1)}_r(t)\\
		&\qquad+\ \int_r^t\Bigl(\pP^{(a_t)}_{t-u}\mathsf M_1(u)+\mathsf M_2(u)+\mathsf M_3(u)+\mathsf M_4(u)\Bigr)\dif u ,
		\end{aligned}
	\end{equation}
	where
	\[
		\begin{aligned}
			\mathsf M_1(u)&\eqdef\varrho_{b_u}\bigl(U(u)\prec\mathsf S(u)\bigr)-\bigl(\varrho_{b_u}U(u)\bigr)\prec\mathsf S(u),\\
			\mathsf M_2(u)&\eqdef\bigl(\pP^{(a_t)}_{t-u}-\pP_{t-u}\bigr)\Bigl[\bigl(\varrho_{b_u}U(u)\bigr)\prec\mathsf S(u)\Bigr],\\
			\mathsf M_3(u)&\eqdef\pP_{t-u}\Bigl[\bigl(\varrho_{b_u}U(u)\bigr)\prec\mathsf S(u)\Bigr]-\bigl(\varrho_{b_u}U(u)\bigr)\prec\pP_{t-u}\mathsf S(u),\\
			\mathsf M_4(u)&\eqdef\bigl(\varrho_{b_u}U(u)-U(t)\bigr)\prec\pP_{t-u}\mathsf S(u) .
		\end{aligned}
	\]
	Moreover, with all norms on the left taken in $\bB^{\alpha_\sharp}_2(\mathsf w^{\mathsf P+1})$, for every $u\in(r,t)$,
	\begin{equation}\label{e:Mbounds}
		\begin{aligned}
			\bigl\|\pP^{(a_t)}_{t-u}\mathsf M_1(u)\bigr\|+\bigl\|\mathsf M_2(u)\bigr\|
			&\ \le\ C\,M\,(1+a_t)\,(t-u)^{-\frac12-2\kappa-2\theta}\,\bigl\|U(u)\bigr\|_{L^2(\mathsf w^{\mathsf P})},\\
			\bigl\|\mathsf M_3(u)\bigr\|
			&\ \le\ C\,M\,(t-u)^{-\frac12-4\kappa-2\theta}\,\bigl\|U(u)\bigr\|_{\bB^{\alpha_1}_2(\mathsf w^{\mathsf P})},\\
			\bigl\|\mathsf M_4(u)\bigr\|
			&\ \le\ C\,M\,(t-u)^{-1-2\kappa-2\theta}\,\bigl\|\varrho_{b_u}U(u)-U(t)\bigr\|_{L^2(\mathsf w^{\mathsf P})} ,
		\end{aligned}
	\end{equation}
	with $C=C(\mathsf P)$ independent of $\eps$, of $L$ and of the rates.
\end{lem}

\begin{proof}
	Adding and subtracting $\pP^{(a_t)}_{t-u}[(\varrho_{b_u}U(u))\prec\mathsf S(u)]$, $\pP_{t-u}[(\varrho_{b_u}U(u))\prec\mathsf
	S(u)]$ and $(\varrho_{b_u}U(u))\prec\pP_{t-u}\mathsf S(u)$, the integrand on the left of \eqref{e:absorb} is
	$\pP^{(a_t)}_{t-u}\mathsf M_1+\mathsf M_2+\mathsf M_3+\mathsf M_4+U(t)\prec\pP_{t-u}\mathsf S(u)$, and the last term integrates to
	$U(t)\prec\mathsf S^{(1)}_r(t)$ by \eqref{e:Sr}. For the bounds, $\|\mathsf S(u)\|_{\cC^{-1-\kappa-4\theta}(\mathsf
	w)}\le M$, and $\varrho_{b_u}$ is bounded on $L^2(\mathsf w^{\mathsf P})$ and $\bB^{\alpha_1}_2(\mathsf w^{\mathsf P})$ by
	\eqref{e:rhomult} at $k=0$. For $\mathsf M_1$, Lemma~\ref{l:paratools}\ref{i:pt4} with $h=\varrho_{b_u}$ and
	$\beta=-1-\kappa-4\theta$ gives a bound in $\bB^{-\kappa-4\theta}_2(\mathsf w^{\mathsf P+1})$, and \eqref{e:conjschauder}
	across the gap $1+4\kappa+4\theta<2$ gives the factor $(t-u)^{-\frac12-2\kappa-2\theta}$. For $\mathsf M_2$, \ref{t:bony}
	gives a bound in $\bB^{-1-\kappa-4\theta}_2(\mathsf w^{\mathsf P+1})$, and \eqref{e:conjdiff} with $\beta=-1-\kappa-4\theta$
	and $\bar\alpha=\alpha_\sharp$ the factor $Ca_t(t-u)^{-\frac12-2\kappa-2\theta}$. For $\mathsf M_3$,
	Lemma~\ref{l:paratools}\ref{i:pt2} with $f=\varrho_{b_u}U(u)$, $\alpha=\alpha_1$, $g=\mathsf S(u)$ and
	$\bar\alpha=\alpha_\sharp$, admissible as $\alpha_\sharp-\alpha_1+1+\kappa+4\theta<2$, gives the exponent
	$-\frac12-4\kappa-2\theta$. For $\mathsf M_4$, the first estimate of \ref{t:bony} and $\|\pP_{t-u}\mathsf
	S(u)\|_{\cC^{\alpha_\sharp}(\mathsf w)}\le CM(t-u)^{-1-2\kappa-2\theta}$, by \ref{t:schauder}, give the claim.
\end{proof}

We now solve the equation left by the comparison principle on one step of a restart chain. Let
$\varsigma$ and $\varkappa$ be as in Theorem~\ref{t:prop}, $a\in[0,2]$, and
\begin{equation}\label{e:ratedrift}
	a_t\ \eqdef\ a+\varkappa(t-s)\ \le\ \bar a\ \eqdef\ a+1\ \le\ 3, \qquad \wp_t\ \eqdef\ \varrho_{a_t}\mathsf w^{\mathsf P} ,
\end{equation}
so that $a_t-a_u=\varkappa(t-u)$. On $(r,\mathsf T]$, $s\le r<\mathsf T$, we consider the solution $\mathcal G$ of
\begin{equation}\label{e:fpeq}
	\lL\mathcal G\ =\ -\,\bigl(\mathsf S+\mathcal V_\flat+\mathfrak e+\mu-1+\mathcal P\bigr)\mathcal G ,
	\qquad \mathcal G(r)=g_r ,
\end{equation}
with $\mathcal P$ continuous in time at each site and $\|\mathcal P(u)\|_{L^\infty(\mathsf w^{k})}\le N_{\mathcal P}$ on
$(r,\mathsf T]$ for some $k\le\mathsf P_\ast$. Equation \eqref{e:D1} is the case $\mathcal P=0$. With $U_u\eqdef\varrho_{a_u}\mathcal
G(u)$ and $\varrho_{a_t}\pP_{t-u}=\pP^{(a_t)}_{t-u}\varrho_{a_t-a_u}\varrho_{a_u}$, Duhamel's formula conjugated at the final
time reads
\begin{equation}\label{e:duhamel}
	U_t\ =\ \pP^{(a_t)}_{t-r}\bigl[\varrho_{a_t-a_r}U_r\bigr]
	-\int_r^t\pP^{(a_t)}_{t-u}\Bigl[\varrho_{a_t-a_u}\bigl(\mathsf S+\mathfrak e+\mathcal V_\flat+\mu-1+\mathcal P\bigr)(u)\,U_u\Bigr]\dif u ,
\end{equation}
so the products are formed with the conjugated unknown in polynomial weights, and $\varrho_{a_t-a_u}$, applied afterwards,
absorbs the growth of the coefficients by \eqref{e:rhomult}.

The fixed point is taken on pairs $(U,U^\sharp)$ with $U^\sharp$ an independent component, since \eqref{e:absorb}
produces the remainder of the image with the argument, not the image, in the paraproduct, and
$f\prec\mathsf S^{(1)}_r\notin\bB^{\alpha_\sharp}_2$ for $f$ merely in $L^2$. The factor $(t-u)^{-1-2\kappa-2\theta}$ in the
bound on $\mathsf M_4$ is not integrable in $u$, so the norm also controls the time increment
$U_t-\varrho_{a_t-a_u}U_u=\varrho_{a_t}(\mathcal G(t)-\mathcal G(u))$ by $(t-u)^{3\kappa}$, which restores integrability as
$3\kappa>2\kappa+2\theta$.
For $\beta\in[0,\tfrac34-3\kappa]$ let
$\xX^\beta_r$ be the space of pairs $\mathfrak U=(U,U^\sharp)$ of lattice fields on $(r,\mathsf T]$, continuous in time, with
\begin{equation}\label{e:X}
	\begin{aligned}
		\bigl\|\mathfrak U\bigr\|_{\xX^\beta_r}\ \eqdef\
		&\sup_{t\in(r,\mathsf T]}(t-r)^{\frac\beta2}\Bigl(\bigl\|U_t\bigr\|_{L^2(\mathsf w^{\mathsf P})}
		\ \vee\ \sup_{\alpha\in[0,\alpha_1]}(t-r)^{\frac\alpha2+\kappa}\bigl\|U_t\bigr\|_{\bB^\alpha_{2}(\mathsf w^{\mathsf P})}\\
		&\hspace{9.5em}\vee\ (t-r)^{\frac{\alpha_\sharp}2+\kappa}\bigl\|U^\sharp_t\bigr\|_{\bB^{\alpha_\sharp}_{2}(\mathsf w^{\mathsf P+1})}\Bigr)\\
		&\vee\ \sup_{\substack{r<u<t\le\mathsf T\\ t-u\le u-r}}(u-r)^{\frac\beta2+4\kappa}\,(t-u)^{-3\kappa}\,
		\bigl\|U_t-\varrho_{a_t-a_u}U_u\bigr\|_{L^2(\mathsf w^{\mathsf P})} ,
	\end{aligned}
\end{equation}
the remainder carrying $\mathsf w^{\mathsf P+1}$ because $U\prec\mathsf S^{(1)}_r$ does. For a solution $\mathcal G$ of
\eqref{e:fpeq}, $\|\mathcal G\|_{\xX^\beta_r}$ is the norm of the pair $(U,U+U\prec\mathsf S^{(1)}_r)$. Given $\mathfrak
U\in\xX^\beta_r$ with the coefficients at $u$, let
\begin{equation}\label{e:Sigma}
	\mathfrak F(u)\ \eqdef\ U_u\prec\mathsf S+\mathsf S\prec U_u-U_u\,\mathsf S^{(2)}+U_u\,\mathsf R_r
	-\mathsf C\bigl(U_u,\mathsf S^{(1)}_r,\mathsf S\bigr)+\mathsf S\odot U^\sharp_u
	+\mathcal V_\flat U_u+(\mu-1+\mathcal P)U_u ,
\end{equation}
and, with $U^0\eqdef\varrho_{a_r}g_r$ fixed, $\Xi(\mathfrak U)\eqdef(\widehat U,\widehat U^\sharp)$,
\begin{equation}\label{e:map}
	\widehat U_t\ \eqdef\ \pP^{(a_t)}_{t-r}\bigl[\varrho_{a_t-a_r}U^0\bigr]
	-\int_r^t\pP^{(a_t)}_{t-u}\bigl[\varrho_{a_t-a_u}\mathfrak F(u)\bigr]\dif u , \qquad \widehat U^\sharp_t\ \eqdef\ \widehat U_t+U_t\prec\mathsf S^{(1)}_r(t) .
\end{equation}
A pair is a fixed point of $\Xi$ exactly when $U^\sharp=U+U\prec\mathsf S^{(1)}_r$, which is \eqref{e:ansatz}, and $U$
satisfies the first identity of \eqref{e:map}, which under the ansatz is \eqref{e:duhamel} by Lemma~\ref{l:resexp}.

The main difficulty of this appendix is the fixed point of Proposition~\ref{p:fp}. Its indices are determined by two
sources of \eqref{e:Sigma}. The paraproduct $U\prec\mathsf S$ has regularity $-1-\kappa$, so the heat semigroup lifts it to
regularity below $1-\kappa$ but not above $1$. This is why the unknown is measured only up to $\alpha_1=1-4\kappa$. It is
also why the remainder $U^\sharp$ is obtained not by smoothing $U\prec\mathsf S$ but through Lemma~\ref{l:absorb}, which replaces
the time integral of $U\prec\mathsf S$ by the paraproduct $U(t)\prec\mathsf S^{(1)}_r(t)$ of the ansatz. In that exchange
the unknown is frozen at the final time, and the error $\mathsf M_4$ carries the non-integrable factor
$(t-u)^{-1-2\kappa-2\theta}$, compensated by the H\"older bound of order $3\kappa$ in time contained in \eqref{e:X}. The
resonant product $\mathsf S\odot U^\sharp$ needs $\alpha_\sharp>1+\kappa+4\theta$, and it limits the negative regularity
of the initial condition to $\beta<1-5\kappa$. All the other sources gain a positive power of the step length, the least
one, $\frac14-4\kappa$, coming from $\mathcal V_\natural$, whose blow-up $(u-s)^{-\frac34-4\kappa}$ at the beginning of the
step is integrable. The smallness of the linear part of the map comes from these powers of $\ell$, and not from
$\lambda$.

\begin{prop}\label{p:fp}
	Let $M\in(0,1]$, and let \ref{i:P1}--\ref{i:P2} and \ref{i:P6} hold.
	Let $\mathcal G$ solve \eqref{e:fpeq}, with $N_{\mathcal P}\eqdef\sup_{u\in(r,\mathsf T]}\|\mathcal P(u)\|_{L^\infty(\mathsf
	w^{k})}$ for some $k\le\mathsf P_\ast$.
	There are $\ell_{\mathrm{fp}}=\ell_{\mathrm{fp}}(\kappa,\mathsf P,\mu)\in(0,\tfrac12]$, $c_{\mathrm P}=c_{\mathrm P}(\kappa,\mathsf
	P)>0$ and $C_{\mathrm{fp}}=C_{\mathrm{fp}}(\kappa,\mathsf P,\beta)<\infty$, independent of $s$, of $\bar a$ and of $g_r$, such that for $\ell\le\ell_{\mathrm{fp}}\wedge\ell_{\mathrm{fp}}\bar
	a^{-2}$ and $N_{\mathcal P}(\mathsf T-r)^{1-\kappa}\le c_{\mathrm P}$:
	\begin{enumerate}[label=\textup{(\alph*)},leftmargin=2.6em,itemsep=2pt]
		\item\label{i:fpzero} At $\beta=0$, for every $r\in[s,\mathsf T)$,
		\begin{equation}\label{e:fp}
			\bigl\|\mathcal G\bigr\|_{\xX^0_r}\ \le\ C_{\mathrm{fp}}\,\bigl\|g_r\bigr\|_{L^2(\wp_r)} .
		\end{equation}
		\item\label{i:fpneg} At $\beta\in(0,\tfrac34-3\kappa]$, for every $r\in(s,\mathsf T)$ with $\mathsf T-r\le r-s$,
		\begin{equation}\label{e:fpneg}
			\bigl\|\mathcal G\bigr\|_{\xX^\beta_r}\ \le\ C_{\mathrm{fp}}\,\bigl\|g_r\bigr\|_{\bB^{-\beta}_2(\wp_r)} .
		\end{equation}
	\end{enumerate}
\end{prop}

\begin{proof}
	The argument is that of \cite[Proposition~3.29]{DHYZ25}, with the smallness supplied by the step length instead of
	$\lambda\le\lambda_\star$. Let $\mathfrak U\in\xX^\beta_r$, $\|\mathfrak U\|\eqdef\|\mathfrak U\|_{\xX^\beta_r}$, and take
	$\ell_{\mathrm{fp}}\le c_{\mathrm S}$, so that $a_t^2(t-u)\le\bar a^2\ell\le c_{\mathrm S}$ and Lemmas~\ref{l:conjschauder}
	and \ref{l:absorb} apply.

	We first bound the sources one by one. Using the bounds on $U_u$ and $U^\sharp_u$ contained in \eqref{e:X},
	Table~\ref{t:sources} records for each source $\mathfrak F_\bullet$ of \eqref{e:Sigma} a prefactor $N$, an index $\beta'$ and a
	power $k$ carried by the coefficient, with
	\begin{equation*}
		\bigl\|\mathfrak F_\bullet(u)\bigr\|_{\bB^{\beta'}_2(\mathsf w^{\mathsf P+k})}
		\ \le\ N\,(u-s)^{-p_\bullet}(u-r)^{-q_\bullet-\frac\beta2}\,\|\mathfrak U\| ,
	\end{equation*}
	where $p_\bullet$ is the blow-up of the coefficient at $s$ and $q_\bullet$ that of the unknown, or of a coefficient
	singular at $r$ ($q_\bullet=\tfrac{\alpha'}2+\kappa$ when the unknown is measured in $\bB^{\alpha'}_2$, $q_\bullet=0$ in $L^2$),
	and $d_\bullet\eqdef p_\bullet+q_\bullet$. By \eqref{e:rhomult} and $\varkappa^{-\varsigma}\le e$ from \eqref{e:kappaell},
	$\varrho_{a_t-a_u}$ maps $\bB^{\beta'}_2(\mathsf w^{\mathsf P+k})$ into $\bB^{\beta'}_2(\mathsf w^{\mathsf P+j})$, for $j\le k$, with
	norm at most $C(t-u)^{-(k-j)\varsigma}$, where $(k-j)\varsigma\le\kappa$ by \eqref{e:Pstar}. So \eqref{e:conjschauder}
	bounds the contribution of $\mathfrak F_\bullet$ to the $\alpha$-component of \eqref{e:X}, $\alpha\in[0,\alpha_1]$, by
	\begin{equation}\label{e:fpsource}
		C\,N\ (t-r)^{\frac{\alpha+\beta}2+\kappa}\,\|\mathfrak U\|\ \int_r^t(t-u)^{-\frac{\alpha-\beta'}2-k\varsigma}(u-s)^{-p_\bullet}(u-r)^{-q_\bullet-\frac\beta2}\dif u	.
	\end{equation}
	Its contribution to the remainder component is bounded by \eqref{e:fpsource} with $\alpha=\alpha_\sharp$ and $(k-1)_+$ in
	place of $k$, and that to the $L^2$-component by \eqref{e:fpsource} with $\alpha=\kappa$ and without $(t-r)^{\kappa}$, as
	$\bB^{\kappa}_2\hookrightarrow L^2$ uniformly in $\eps$ while $\bB^0_2$ does not. In case \ref{i:fpzero}, as $(u-s)^{-p_\bullet}\le(u-r)^{-p_\bullet}$,
	these are at most $CN(t-r)^{\mathrm s}\|\mathfrak U\|$, respectively $CN(t-r)^{\mathrm s_0}\|\mathfrak U\|$, with the
	exponents $\mathrm s\eqdef1+\tfrac{\beta'}2-d_\bullet$ and $\mathrm s_0\eqdef\mathrm s-\tfrac{3\kappa}2$, provided
	$\tfrac{\alpha-\beta'}2+k\varsigma<1$ and $d_\bullet<1$. In case \ref{i:fpneg},
	$(u-s)^{-p_\bullet}\le(r-s)^{-p_\bullet}$, the beta integral over $(u-r)^{-q_\bullet-\beta/2}$ converges if
	$q_\bullet+\tfrac\beta2<1$, and $(r-s)^{-p_\bullet}(t-r)^{\mathrm s+p_\bullet}\le(t-r)^{\mathrm s}$ by $t-r\le r-s$.

	\begin{table}[ht]\centering\small
	\renewcommand{\arraystretch}{1.25}
	\begin{tabular}{@{}clcccc l@{}}
	\toprule
	\# & source $\mathfrak F_\bullet(u)$ & prefactor & $k$ & $(\beta',\,p_\bullet+q_\bullet)$ & $\mathrm s=1+\tfrac{\beta'}2-d_\bullet$ & by\\
	\midrule
	1 & $U_u\prec\mathsf S$ & $M$ & $1$ & $(-1-\kappa,\ 0+0)$ & $\tfrac12-\tfrac\kappa2$ & \ref{t:bony}\\
	2 & $\mathsf S\prec U_u$ & $M$ & $1$ & $(-5\kappa,\ 0+\tfrac12-\kappa)$ & $\tfrac12-\tfrac{3\kappa}2$ & \ref{t:bony}\\
	3 & $U_u\,\mathsf S^{(2)}$ & $M$ & $1$ & $(-4\kappa,\ 0+4\kappa)$ & $1-6\kappa$ & \ref{t:prodneg}\\
	4 & $U_u\,\mathsf R_r$ & $CM^2$ & $2$ & $(0,\ 0+3\kappa)$ & $1-3\kappa$ & \eqref{e:Srbounds}\\
	5 & $\mathsf C(U_u,\mathsf S^{(1)}_r,\mathsf S)$ & $CM^2$ & $2$ & $(1-7\kappa,\ 0+\tfrac12-\kappa)$ & $1-\tfrac{5\kappa}2$ & Lemma~\ref{l:paratools}\ref{i:pt1}\\
	6 & $\mathsf S\odot U^\sharp_u$ & $M$ & $2$ & $(2\kappa,\ 0+\tfrac12+\tfrac{5\kappa}2)$ & $\tfrac12-\tfrac{3\kappa}2$ & \ref{t:bony}\\
	7 & $\mathcal V_\natural U_u$ & $M$ & $k$ & $(0,\ \tfrac34+4\kappa+0)$ & $\tfrac14-4\kappa$ & $\cC^{2\kappa}\hookrightarrow L^\infty$\\
	8 & $U_u\prec\mathcal V_\sharp$ & $2M$ & $k$ & $(-\tfrac12-2\kappa,\ \tfrac12+0)$ & $\tfrac14-\kappa$ & \ref{t:bony}\\
	9 & $\mathcal V_\sharp\prec U_u+\mathcal V_\sharp\odot U_u$ & $2M$ & $k$ & $(\tfrac\kappa2,\ \tfrac12+\tfrac14+\tfrac{9\kappa}4)$ & $\tfrac14-2\kappa$ & \ref{t:bony}\\
	10 & mass $(\mu-1)U_u$ & $|\mu-1|$ & $0$ & $(0,\ 0+0)$ & $1$ & Lemma~\ref{l:conjschauder}\\
	11 & $\mathcal P\,U_u$ & $N_{\mathcal P}$ & $k$ & $(0,\ 0+0)$ & $1$ & Lemma~\ref{l:conjschauder}\\
	\bottomrule
	\end{tabular}
	\caption{The sources of \eqref{e:Sigma} at the nominal indices of \ref{i:P1}: rows 1--6 are the expansion
	\eqref{e:resexp}, row~1 entering the remainder component only through Lemma~\ref{l:absorb}, and rows 7--9 the
	splitting \ref{i:P2}.}\label{t:sources}
	\end{table}

	Row~1 determines $\alpha_1$: for it the exponent $\frac{\alpha-\beta'}2+k\varsigma$ of $t-u$ in \eqref{e:fpsource} at
	$\alpha=\alpha_1$ is $1-\frac{3\kappa}2+\varsigma<1$. The unknown is measured in
	$\bB^{\alpha_1}_2$ in rows~2 and~5, in $\bB^{6\kappa}_2$ in row~3, and in $\bB^{\frac12+\frac{5\kappa}2}_2$ in row~9, the
	least index at which the resonance is defined. Row~5 is Lemma~\ref{l:paratools}\ref{i:pt1} with $\beta_1=1-2\kappa$,
	$\beta_2=-1-\kappa$. In rows~7, 10 and~11 the unknown is measured in $L^2$, and row~11 contributes, by the $L^2$
	contraction, at most $CN_{\mathcal P}(t-r)^{1-\kappa}\le Cc_{\mathrm P}$. Every row has $d_\bullet<1$, exponent of
	$t-u$ below one at every index up to $\alpha_\sharp$ (at most $\frac34+\frac{7\kappa}2$, in row~8), and $\mathrm
	s\ge\tfrac14-4\kappa$. In case \ref{i:fpneg}, the most restrictive condition $q_\bullet+\tfrac\beta2<1$ is that of
	row~6, $\beta<1-5\kappa$. Finally, \ref{i:P1} gives $\mathsf S$, $\mathsf S^{(1)}$, $\mathsf S^{(2)}$ at indices lowered by
	$4\theta$, and each of rows~1--6 involves at most two of them, so each exponent $\mathrm s$ decreases by at most $8\theta\le2\kappa$
	and all the conditions above still hold. The tightest are $\alpha_\sharp-1-\kappa-4\theta\ge\kappa$ in row~6 and
	$1-7\kappa-8\theta>0$ in row~5, while rows~7--9 use \ref{i:P2} as stated.

	We now bound the term with the initial condition. Let $N_g\eqdef\|g_r\|_{\bB^{-\beta}_2(\wp_r)}$ for $\beta>0$ and
	$N_g\eqdef\|g_r\|_{L^2(\wp_r)}$ for $\beta=0$. By \eqref{e:conjschauder} and \eqref{e:rhomult} at $k=0$ for
	$\varrho_{a_t-a_r}$, the term with the initial condition of \eqref{e:map} has $\alpha$-components and remainder component at most
	$C(t-r)^{\kappa}N_g$, as $\alpha_\sharp+\beta<2$ and $\mathsf w^{\mathsf P+1}\le\mathsf w^{\mathsf P}$, and $L^2$-component at
	most $C_\beta N_g$, as $\beta\le1-2\kappa$.

	By \eqref{e:map}, \eqref{e:Sigma} and \eqref{e:absorb}, with
	$\mathsf M\eqdef\pP^{(a_t)}_{t-u}\mathsf M_1+\mathsf M_2+\mathsf M_3+\mathsf M_4$,
	\[
		\widehat U^\sharp_t\ =\ \pP^{(a_t)}_{t-r}\bigl[\varrho_{a_t-a_r}U^0\bigr]
		-\int_r^t\pP^{(a_t)}_{t-u}\bigl[\varrho_{a_t-a_u}\bigl(\mathfrak F-U\prec\mathsf S\bigr)(u)\bigr]\dif u
		-\int_r^t\mathsf M(u)\dif u .
	\]
	The first
	two terms are bounded by \eqref{e:fpsource} and by the bound on the term with the initial condition, rows~2--11 entering at $\alpha_\sharp$. By \eqref{e:Mbounds},
	after multiplication by $(t-r)^{\frac{\alpha_\sharp+\beta}2+\kappa}$, $\mathsf M_1$ and $\mathsf M_2$ contribute at most
	$CM(1+\bar a)(t-r)^{1+\frac\kappa2-2\theta}\|\mathfrak U\|$, and $\mathsf M_3$, with the unknown measured in $\bB^{\alpha_1}_2$, at most
	$CM(t-r)^{\frac12-\frac\kappa2-2\theta}\|\mathfrak U\|$, the integral converging as $\frac12-\kappa+\frac\beta2<1$. For
	$\mathsf M_4$ we split at $u=\frac{t+r}2$. For $u\ge\frac{t+r}2$ the last
	component of \eqref{e:X} gives $\|\varrho_{a_t-a_u}U_u-U_t\|_{L^2(\mathsf w^{\mathsf P})}\le
	C(t-u)^{3\kappa}(t-r)^{-\frac\beta2-4\kappa}\|\mathfrak U\|$, and this part is at most
	$CM(t-r)^{\frac{\alpha_\sharp}2-3\kappa}\int_{(t+r)/2}^t(t-u)^{-1+\kappa-2\theta}\dif u\,\|\mathfrak U\|\le
	CM(t-r)^{\frac12-\frac\kappa2-2\theta}\|\mathfrak U\|$, the integral converging because $\kappa-2\theta\ge\frac\kappa2$. For $u<\frac{t+r}2$, $t-u\ge\frac{t-r}2$ and
	$\|\varrho_{a_t-a_u}U_u-U_t\|\le\|U_u\|+\|U_t\|\le2(u-r)^{-\frac\beta2}\|\mathfrak U\|$ give at most
	$CM(t-r)^{\frac12+\frac\kappa2-2\theta}\|\mathfrak U\|$.

	For the time increment let $r<u<t\le\mathsf T$ with $t-u\le u-r$. The first identity of \eqref{e:map}
	says that $\varrho_{a_v}^{-1}\widehat U_v=\pP_{v-r}g_r-\int_r^v\pP_{v-w}[\varrho_{a_w}^{-1}\mathfrak F(w)]\dif w$. Taking $v=u$ and $v=t$,
	multiplying by $\varrho_{a_t}$ and using the semigroup property,
	\begin{equation*}
		\begin{gathered}
		\widehat U_t-\varrho_{a_t-a_u}\widehat U_u\ =\ \bigl(\pP^{(a_t)}_{t-u}-\id\bigr)\bigl[\varrho_{a_t-a_u}\widehat U_u\bigr]
		-\int_u^t\pP^{(a_t)}_{t-w}\bigl[\varrho_{a_t-a_w}\mathfrak F(w)\bigr]\dif w ,\\
		\varrho_{a_t-a_u}\widehat U_u\ =\ \pP^{(a_t)}_{u-r}\bigl[\varrho_{a_t-a_r}U^0\bigr]
		-\int_r^u\pP^{(a_t)}_{u-w}\bigl[\varrho_{a_t-a_w}\mathfrak F(w)\bigr]\dif w .
		\end{gathered}
	\end{equation*}
	For $F\in\bB^{7\kappa}_2(\mathsf w^{\mathsf P})$ and $\tau\le1$, Lemma~\ref{l:paratools}\ref{i:pt3} at $\vartheta=3\kappa$,
	\eqref{e:conjdiff} at $\bar\alpha=\beta=7\kappa$ and $a_t\tau^{\frac12}\le3\tau^{3\kappa}$ give
	\begin{equation*}
		\bigl\|\bigl(\pP^{(a_t)}_\tau-\id\bigr)F\bigr\|_{L^2(\mathsf w^{\mathsf P})}
		\ \le\ C\bigl\|\bigl(\pP^{(a_t)}_\tau-\id\bigr)F\bigr\|_{\bB^{\kappa}_2(\mathsf w^{\mathsf P})}
		\ \le\ C\,\tau^{3\kappa}\,\|F\|_{\bB^{7\kappa}_2(\mathsf w^{\mathsf P})} ,
	\end{equation*}
	which we apply to the two terms of the second identity separately. The term with the initial condition has
	$\bB^{7\kappa}_2(\mathsf w^{\mathsf P})$ norm at most $C(u-r)^{-\frac{7\kappa+\beta}2}N_g$, hence contributes at most
	$C(u-r)^{\frac\kappa2}N_g$ to the last component of \eqref{e:X}. For the integral term, \eqref{e:fpsource} at the index
	$7\kappa$, with $\varrho_{a_t-a_w}\le\varrho_{a_u-a_w}$ costing at most $(u-w)^{-k\varsigma}$, bounds each row by
	$CN(u-r)^{1+\frac{\beta'}2-d_\bullet-\frac{7\kappa}2-k\varsigma-\frac\beta2}\|\mathfrak U\|$, the exponent $\frac{7\kappa-\beta'}2+k\varsigma$ of
	$u-w$ being below one also in row~1, and with $(t-u)^{3\kappa}$ and the weight $(u-r)^{\frac\beta2+4\kappa}(t-u)^{-3\kappa}$ this is at most
	$CN(u-r)^{\mathrm s-\frac\kappa2}\|\mathfrak U\|$. In the integral of the first identity, $w\in[u,t]$ gives
	$(w-s)^{-p_\bullet}(w-r)^{-q_\bullet}\le(u-r)^{-d_\bullet}$, using $u-r\le r-s$ in case \ref{i:fpneg}, so each row
	contributes at most $CN(u-r)^{-d_\bullet-\frac\beta2}(t-u)^{1-\frac{\kappa-\beta'}2-k\varsigma}\|\mathfrak U\|$ in $L^2$. With the
	weight this is at most $CN(u-r)^{\mathrm s-\frac\kappa2}\|\mathfrak U\|$, because the exponent of $t-u$ minus $3\kappa$ is
	non-negative (least in row~1, $\frac12-4\kappa-2\theta-\varsigma$) and $t-u\le u-r$.

	We can now conclude. By the bounds above, the image of $0$ under $\Xi$ has norm
	at most $C_\beta N_g$, and $\mathfrak U\mapsto\Xi(\mathfrak U)-\Xi(0)$ is linear on $\xX^\beta_r$ with norm at most
	\begin{equation}\label{e:fpsum}
		C(\mathsf P)\Bigl[M\,\ell^{\frac14-\frac{15}2\kappa}\ +\ |\mu-1|\,\ell^{1-3\kappa}
		\ +\ M\,\bar a\,\ell^{1-2\kappa}\Bigr]\ +\ C(\mathsf P)\,c_{\mathrm P} ,
	\end{equation}
	since every exponent $\mathrm s$ is at least $\frac14-\frac{15}2\kappa>0$ after the loss $\frac{3\kappa}2$ of the $L^2$-component,
	respectively $\frac\kappa2$ of the time increment, and $2\kappa$ of the degradation, and $M^2\le M$. Moreover $\bar
	a\ell^{1-2\kappa}\le(\bar a^2\ell)^{\frac12}\ell^{\frac12-2\kappa}\le\ell_{\mathrm{fp}}^{1-2\kappa}$. Choosing $\ell_{\mathrm{fp}}$ and
	$c_{\mathrm P}$ so that \eqref{e:fpsum} is at most $\tfrac12$, $\Xi$ is a contraction, whose fixed point $\mathfrak
	U_\ast$ has norm at most $2C_\beta N_g$.

	The first component $U_\ast$ of $\mathfrak U_\ast$ satisfies \eqref{e:duhamel}, so $\mathcal
	G_\ast\eqdef\varrho_{a_\cdot}^{-1}U_\ast$ solves \eqref{e:fpeq}. At fixed $\eps$ all lattice Besov norms are equivalent,
	so the fixed point of case \ref{i:fpneg} is that of case \ref{i:fpzero}, and by $|f(x)|\le\eps^{-3/2}\|f\|_{L^2}$,
	$\mathcal G_\ast$ grows at most like $e^{\bar a\br x}\mathsf w(x)^{-\mathsf P}$, uniformly in time. By \ref{i:P6},
	Lemma~\ref{l:FK} gives $\mathcal G_\ast=\mathcal G$, and \eqref{e:fp}, respectively \eqref{e:fpneg}, holds with
	$C_{\mathrm{fp}}\eqdef2C_\beta$.
\end{proof}

\begin{proof}[Proof of Theorem~\ref{t:prop}]
	We do it on $\Lat$; the case of $\LatL$ is the same. Let $G\eqdef\sJ_{r,\cdot}g$, in the class of
	Lemma~\ref{l:FK}, and run the fixed point with the rate \eqref{e:ratedrift}. By \eqref{e:ellrate}, $\bar
	a^2\ell\le2a^2\ell+2\ell\le4\ell_1$, so Proposition~\ref{p:fp} applies once $\ell_1\le\tfrac14\ell_{\mathrm{fp}}$. As
	$a\mapsto\varrho_a$ is non-increasing and $a_r\ge a$, $\|g\|_{L^2(\wp_r)}\le\|g\|_{L^2(\varrho_a\mathsf w^{\mathsf P})}$, and
	$L^2(\varrho_{a+\varkappa(t-s)}\mathsf w^{\mathsf P})=L^2(\wp_t)$.

	We first treat $\beta=0$. Let $G^{(1)}$ solve \eqref{e:D1} with initial condition $|g|$ at $r\in[s,\mathsf T)$, that is,
	\eqref{e:fpeq} with $\mathcal P=0$. The first component of \eqref{e:X} at $\beta=0$ is $\sup_t\|G^{(1)}(t)\|_{L^2(\wp_t)}$,
	so Proposition~\ref{p:fp}\ref{i:fpzero} gives $\|G^{(1)}(t)\|_{L^2(\wp_t)}\le C_{\mathrm{fp}}\|g\|_{L^2(\wp_r)}$.
	Proposition~\ref{p:comparison} is a pointwise inequality between non-negative functions, preserved by every positive
	weight, so $\|G(t)\|_{L^2(\wp_t)}\le e^{3\lambda C_\Theta}C_{\mathrm{fp}}\|g\|_{L^2(\wp_r)}$, which is \eqref{e:propbd}, with $C_\star$ independent of $a$, $\varkappa$, $\varsigma$ and $M_{\mathcal Q}$.

	We now treat $\beta>0$. Let $s<r\le t\le\mathsf T$. An initial condition of negative regularity is not a function, so
	Proposition~\ref{p:comparison} is not available, and on a short interval after $r$ we keep $\mathcal Q$ in the equation.
	Let
	\[
		h\ \eqdef\ c_1(r-s)^{1+2\kappa}(1\vee M_{\mathcal Q})^{-2}\ \le\ r-s,\qquad r'\ \eqdef\ (r+h)\wedge t,
	\]
	with $c_1=c_1(\kappa,\lambda,\mathsf P)\in(0,1]$ fixed below, and
	\[
		\overline G(u)\ \eqdef\ \exp\Bigl(\int_r^u\bigl(\Theta^{(2)}-3\lambda\Theta^{(1)}_s\bigr)(v)\dif v\Bigr)\,G(u) .
	\]
	By \eqref{e:potstruct} and \ref{i:P4}--\ref{i:P5},
	$\mathcal V=\mathsf S+\mathcal V_\flat+\mathfrak e+\mu-1+\Theta^{(2)}-3\lambda\Theta^{(1)}_s+\mathcal P$ with
	\[
		\mathcal P\ \eqdef\ \mathcal Q,\qquad
		\bigl\|\mathcal P(u)\bigr\|_{L^\infty(\mathsf w^{k})}\ \le\ M_{\mathcal Q}(r-s)^{-1}\ \eqdef\ N_{\mathcal P}
		\quad(u\in[r,r']),
	\]
	by \eqref{e:Qrate} and $u-s\ge r-s$, so $\overline G$ solves \eqref{e:fpeq} on $(r,r']$ with initial condition $g$. Since
	$h\le\ell\le\ell_1$,
	\[
		N_{\mathcal P}\,h^{1-\kappa}\ \le\ c_1^{1-\kappa}\ \le\ c_{\mathrm P}
	\]
	for $c_1$ small, and $r'-r\le h\le r-s$, so Proposition~\ref{p:fp}\ref{i:fpneg} applies to $\overline G$ on
	$(r,r']$. With $\Theta^{(2)}\ge0$, $\int_r^{r'}\Theta^{(1)}_s\le C_\Theta$ and \eqref{e:rhomult} at $k=0$ for
	$\varrho_{a_r-a}$, it gives
	\begin{equation}\label{e:shortstep}
		\bigl\|G(r')\bigr\|_{L^2(\wp_{r'})}\ \le\ e^{3\lambda C_\Theta}\bigl\|\overline G(r')\bigr\|_{L^2(\wp_{r'})}
		\ \le\ C\,(r'-r)^{-\frac\beta2}\,\|g\|_{\bB^{-\beta}_2(\varrho_a\mathsf w^{\mathsf P})} .
	\end{equation}
	If $r'=t$, then $t-r\le r-s\le1$ and \eqref{e:shortstep} gives \eqref{e:propbdneg}. If $r'<t$, then $r'-r=h$,
	\eqref{e:propbd} on $[r',t]$ gives $\|G(t)\|_{L^2(\wp_t)}\le C_\star\|G(r')\|_{L^2(\wp_{r'})}$, and, by $\beta\le1$ and
	$r-s\le1$,
	\[
		h^{-\frac\beta2}\ =\ c_1^{-\frac\beta2}(1\vee M_{\mathcal Q})^{\beta}(r-s)^{-\frac\beta2-\kappa\beta}
		\ \le\ c_1^{-\frac12}(1\vee M_{\mathcal Q})^{\beta}\bigl[(t-r)\wedge(r-s)\bigr]^{-\frac\beta2-\kappa} ,
	\]
	which gives \eqref{e:propbdneg}. The proof allows every $\beta<1-5\kappa$ (row~6 of Table~\ref{t:sources}).
\end{proof}

\section{Stochastic estimates}\label{s:stoch}

The goal of this appendix is to prove the stochastic estimates used in the paper: the bounds on the kernels of the lattice
(Lemma~\ref{l:kernel}), the identification of the counterterms \eqref{e:Ceps} with the Wick constants \eqref{e:aeps}
and \eqref{e:beps}, and Proposition~\ref{p:Mtorus}. We work at a fixed mesh $\eps\in\Meshes$, on $\LatL$ for
$L\in2\NN$ and on $\Lat$, which we call the case $L=\infty$. Most of the appendix is the adaptation to the lattice of the
bounds on the classical $\Phi^4_3$ diagrams of \cite[\S6]{ZZ15}. The noise is white, so every leg of a tree is the
exact lattice propagator. The lattice is visible only through the reduction modulo $\tfrac{2\pi}\eps\ZZ^3$ of the
frequencies of products \eqref{e:umklapp} and through the top Littlewood-Paley block, which lives at the scale $\eps$.
The differences from \cite{ZZ15} are the following. The mean $\beta_s$ of the resonant product $\<2>_s\odot\<20>_s$ of the trees
started at time $s$ is compared with $b_\eps$ (Lemma~\ref{l:covariance}), which gives the damping
$\Theta^{(2)}_s\ge0$. The three renormalised resonant products of $\fT$ are bounded in position space, through the
decorrelation of the high Wiener chaoses left after the renormalisation (Lemma~\ref{l:localgain}). The moments of
the weighted model are uniform in the volume and in the mesh (\S\ref{ss:volume}), although a supremum over the
$\eps^{-3}$ sites of a unit cube loses, by a union bound, a power of $\log\frac1\eps$. The cubic tree $\<3>_s$, of
pointwise size $\eps^{-3/2}$, appears only in the entry
$\fq^{\wp}_{s,t}=\eps^{\frac32+4\kappa}\sup_{r\in[s,t]}\|\<3>_s(r)\|_{L^\infty(\wp)}$ of \eqref{e:model}.

\subsection{Kernels and counterterms}\label{ss:cov}

We use the Fourier conventions of \S\ref{ss:latt}, with
$\hat f_k\eqdef\eps^3\sum_xf(x)\overline{e_k(x)}$, and write $[v]$ for the
representative of $v+\tfrac{2\pi}\eps\ZZ^3$ in $\mathbb B_\eps$. Since
$e^{\iu\frac{2\pi}\eps n\cdot x}=1$ on $\eps\ZZ^3$, products are computed with the convolution
modulo $\tfrac{2\pi}\eps\ZZ^3$, $\widehat{(fg)}_k=L^{-3/2}\sum_{[k_1+k_2]=k}\hat f_{k_1}\hat g_{k_2}$. If $k_1,\dots,k_n,k\in\mathbb B_\eps$ and $[k_1+\dots+k_n]=k$, then
$k_1+\dots+k_n=k+\tfrac{2\pi}\eps\iota$ with $\iota\in\ZZ^3$, and if $\iota\ne0$ some coordinate of
the sum has modulus at least $\tfrac\pi\eps\ge|k|/\sqrt3$, so that in both cases
\begin{equation}\label{e:umklapp}
	\max_{i\le n}|k_i|\ \ge\ \frac{|k|}{n\sqrt3} ,
\end{equation}
exactly as in $\RR^3$. We write $\int_kF(k)$ for $L^{-3}\sum_{k\in\widehat{\LatL}}F(k)$ when
$L\in2\NN$ and for $(2\pi)^{-3}\int_{\mathbb B_\eps}F(k)\dif k$ when $L=\infty$. The computations
below are written on $\LatL$, and on $\Lat$ they hold in the same way with $\int_k$ in place of
$L^{-3}\sum_k$ and with the spectral measure of a stationary field in place of its Fourier modes.
By \eqref{e:symbol}, $\tfrac4{\pi^2}\br k^2\le\omega_k\le\br k^2$ on $\mathbb B_\eps$, with
$\br k\eqdef(1+|k|^2)^{1/2}$, which we write $\omega_k\asymp\br k^2$. The Littlewood-Paley blocks of \S\ref{ss:latt}
have $2^{j_\eps}=2\eps^{-1}$, so that, by $|k|\le\sqrt3\pi/\eps$ on $\mathbb B_\eps$, $\br k\asymp2^j$
on the support of $\varphi_j$ for every $-1\le j\le j_\eps$, including $j=j_\eps$.

\begin{lem}\label{l:riemann}\leavevmode
	\begin{enumerate}[label=\textup{(\roman*)},leftmargin=2.4em,itemsep=1pt]
		\item\label{i:riemannfreq} Let $g(v)=G(|v|)$ with $G:[0,\infty)\to[0,\infty)$ non-increasing
		and $\int_0^\infty G(r)\,r^2\dif r<\infty$. Then, for every $L\ge1$, with $C$ absolute,
		\begin{equation*}
			L^{-3}\!\!\sum_{k\in\frac{2\pi}L\ZZ^3}\!\!g(k)\ \le\ C\Bigl(L^{-3}G(0)+\int_{\RR^3}g\Bigr).
		\end{equation*}
		\item\label{i:riemannsite} Let $F:[0,\infty)\to[0,\infty)$ be non-increasing. Then
		$\eps^3\sum_{z\in\Lat\setminus\{0\}}F(|z|)\le8\int_{\RR^3}F(|x|/2)\dif x$. In particular,
		for $a\in[0,3)$, $A\ge0$ and $R\ge\eps$,
		\begin{equation}\label{e:riemannsite}
			\eps^3\!\!\!\sum_{z\in\Lat,\,|z|\le R}\!\!\!\bigl(|z|+A+\eps\bigr)^{-a}\le C_aR^{3-a},
			\qquad
			\eps^3\!\!\!\sum_{z\in\Lat,\,|z|\le R}\!\!\!\bigl(|z|+A+\eps\bigr)^{-3}\le C\Bigl(1+\log^+\frac{R}{A+\eps}\Bigr).
		\end{equation}
	\end{enumerate}
\end{lem}

\begin{proof}
	Both bounds compare each term with the integral over a cell of the same volume on which the integrand
	dominates it: for \ref{i:riemannfreq} the cubes $\tfrac k2+[0,\tfrac\pi L)^3$, pairwise disjoint, on which
	$|v|\le|k|$ as soon as $|k|\ge2\sqrt3\pi/L$, the at most $C$ remaining $k$ contributing $CL^{-3}G(0)$; for
	\ref{i:riemannsite} the cells $z+[-\tfrac\eps2,\tfrac\eps2)^3$, on which $|x|\le2|z|$ for $z\ne0$. Then
	\eqref{e:riemannsite} is \ref{i:riemannsite} for $F(r)=(r+A+\eps)^{-a}\one_{r\le R}$, the site $z=0$ contributing
	$\eps^3(A+\eps)^{-a}\le R^{3-a}$.
\end{proof}

\begin{lem}\label{l:count}
	Uniformly in $\eps\in\Meshes$, $L\in2\NN\cup\{\infty\}$ and $k\in\mathbb B_\eps$:
	\begin{enumerate}[label=\textup{(\roman*)},leftmargin=2.4em,itemsep=1pt]
		\item\label{i:ball} $\int_k\one_{\br k\le R}\le CR^3$ for $R\ge1$. In particular
		$\int_k\varphi_j(k)^2\le C2^{3j}$ for $-1\le j\le j_\eps$.
		\item\label{i:conv} For $a,b\in(0,3)$ with $a+b>3$,
		$\int_{k_1}\br{k_1}^{-a}\br{[k-k_1]}^{-b}\le C_{a,b}\br k^{3-a-b}$.
	\end{enumerate}
\end{lem}

\begin{proof}
	For $L<\infty$ the sums over $\widehat{\LatL}$ are at most those over $\tfrac{2\pi}L\ZZ^3$, so \ref{i:ball} is
	Lemma~\ref{l:riemann}\ref{i:riemannfreq} for $\one_{|v|\le R}$. Without the reduction $[\cdot]$, \ref{i:conv} is the
	classical bound $\int_{\RR^3}\br{k_1}^{-a}\br{k-k_1}^{-b}\dif k_1\le C_{a,b}\br k^{3-a-b}$, and the sum over
	$\widehat{\LatL}$ is compared with it by Lemma~\ref{l:riemann}\ref{i:riemannfreq}, applied on
	$\{|k_1|\le|k-k_1|\}$ to the radial non-increasing majorant $(1+|k_1|)^{-a}(1+|k_1|\vee\frac{|k|}2)^{-b}$ and
	symmetrically on the complement. The reduction writes $[k-k_1]=\ell_\iota-k_1$ with
	$\ell_\iota\eqdef k+\tfrac{2\pi}\eps\iota$, $\iota\in\{-1,0,1\}^3$, so the left-hand side of \ref{i:conv} is at most
	$\sum_\iota C_{a,b}\br{\ell_\iota}^{3-a-b}$. For $\iota\ne0$, $|\ell_\iota|\ge\tfrac\pi\eps\ge|k|/\sqrt3$, and
	$3-a-b<0$ gives $\br{\ell_\iota}^{3-a-b}\le C\br k^{3-a-b}$.
\end{proof}

Let $p_t$ be the kernel of $e^{t\Delta_\eps}$ on $\Lat$ with respect to $\eps^3$
times the counting measure. Then $P_u\eqdef e^{-u}p_u$ is the kernel of $\pP_u$,
$K_\tau\eqdef\int_\tau^\infty P_u\dif u$ that of $(1-\Delta_\eps)^{-1}\pP_\tau$, with symbol
$e^{-\omega_k\tau}/\omega_k$, and $K_0=G$ is the Green's function of \eqref{e:Ceps}. Since the Laplacian of $\LatL$ is that of
$\Lat$ acting on $L$-periodic fields, the kernels on $\LatL$ are the periodisations
$p^L_t\eqdef\sum_{m\in\ZZ^3}p_t(\cdot+Lm)$, $P^L$, $K^L$ and $G^L$. The operator $\Delta_\eps$
generates the continuous-time random walk $(X_t)$ on $\eps\ZZ^3$ that jumps to each of its six neighbours
at rate $\eps^{-2}$, so that, with $e^{-6t/\eps^2}$ the probability of no jump before $t$,
\[
	p_t(z)\ =\ \eps^{-3}\PP_0(X_t=z)\ \ge\ 0,\qquad \eps^3\sum_zp_t(z)\ =\ 1,\qquad
	p_t(0)\ \ge\ \eps^{-3}e^{-6t/\eps^2}\,.
\]
We write $\mathsf k_i$ for the
kernel of $\delta_i$ on $\Lat$, and $\mathrm{dist}_L(z)\eqdef\min_{m\in\ZZ^3}|z+Lm|$, with
$\mathrm{dist}_\infty(z)\eqdef|z|$.

\begin{lem}\label{l:kernel}
	There are $c,C,\mathsf c_0>0$ such that, uniformly in $\eps\in\Meshes$:
	\begin{enumerate}[label=\textup{(\roman*)},leftmargin=2.4em,itemsep=2pt]
		\item\label{i:pt} For every $t>0$, $z\in\Lat$ and every multi-index $\alpha$ of discrete
		derivatives $\nabla^\pm_\eps$ with $|\alpha|\le2$,
		\begin{equation}\label{e:ptbound}
			\bigl|\nabla^\alpha p_t(z)\bigr|\ \le\ C\,(t\vee\eps^2)^{-\frac32-\frac{|\alpha|}2}
			\exp\Bigl(-c\min\Bigl\{\frac{|z|^2}t,\frac{|z|}\eps\Bigr\}\Bigr)
			\ \le\ C'(t\vee\eps^2)^{-\frac32-\frac{|\alpha|}2}e^{-c|z|/\sqrt{t\vee\eps^2}} .
		\end{equation}
		\item\label{i:LP} For every $M$ there is $C_M$ such that, for $-1\le i\le j_\eps$, $u\ge0$ and
		$x\in\Lat$,
		\begin{equation}\label{e:LPkernel}
			\bigl|(\mathsf k_i*P_u)(x)\bigr|+2^{-i}\bigl|\nabla^\pm_\eps(\mathsf k_i*P_u)(x)\bigr|
			\ \le\ C_M\,e^{-c2^{2i}u}\,2^{3i}\bigl(1+2^i|x|\bigr)^{-M},
		\end{equation}
		and $\eps^3\sum_x\mathsf k_i(x)=0$ for $i\ge0$.
		\item\label{i:Green} For every $\tau\ge0$ and $z\in\Lat$,
		\begin{equation}\label{e:Ktaillat}
			0\ \le\ K_\tau(z)\ \le\ \frac{C\,e^{-c|z|}}{|z|+\tau^{1/2}+\eps},
			\qquad
			0\ \le\ G(z)\ \le\ \frac{C\,e^{-c|z|}}{|z|\vee\eps},
			\qquad
			\eps^3\!\sum_zG(z)=1 ,
		\end{equation}
		and for $L\in2\NN$, $0\le K^L_\tau(z)\le C(\mathrm{dist}_L(z)+\tau^{1/2}+\eps)^{-1}$.
		\item\label{i:Lclose} For $L\in2\NN$, $\sup_{z\in Q_L}\sum_{m\ne0}G(z+Lm)\le Ce^{-cL}$, and the
		counterterms \eqref{e:Ceps} of $\LatL$ and of $\Lat$ satisfy $0\le a^L_\eps-a_\eps\le Ce^{-\mathsf c_0L}$
		and $0\le b^L_\eps-b_\eps\le Ce^{-\mathsf c_0L}$.
	\end{enumerate}
\end{lem}

\begin{proof}
	\ref{i:pt} The kernel factorises, $p_t(z)=\prod_{i=1}^3q_t(z_i)$, with
	\[
		q_t(x)\ =\ \frac1{2\pi}\int_{-\pi/\eps}^{\pi/\eps}e^{-t\,\omega^{(1)}(k)}e^{\iu kx}\dif k ,
		\qquad \omega^{(1)}(k)\eqdef\frac2{\eps^2}\bigl(1-\cos(\eps k)\bigr) .
	\]
	For $x\ge0$ we shift the contour to $k+\iu\eta$, with $\eta=\frac x{4t}\wedge\frac1\eps$. Since
	$\mathrm{Re}\,\omega^{(1)}(k+\iu\eta)\ge\omega^{(1)}(k)-\frac2{\eps^2}(\cosh(\eps\eta)-1)$ and
	$\cosh y-1\le y^2$ for $y\le1$,
	\[
		|q_t(x)|\ \le\ C(t\vee\eps^2)^{-\frac12}\exp\Bigl(-\eta x+\frac{2t}{\eps^2}\bigl(\cosh(\eps\eta)-1\bigr)\Bigr)
		\ \le\ C(t\vee\eps^2)^{-\frac12}\exp\Bigl(-\frac18\min\Bigl\{\frac{x^2}t,\frac x\eps\Bigr\}\Bigr),
	\]
	and a discrete derivative multiplies the integrand by $O(|k|+\eta)$, which gives a factor $(t\vee\eps^2)^{-1/2}$ and
	part of the exponential. This gives \eqref{e:ptbound}.

	\ref{i:LP} For $0\le i<j_\eps$, $\varphi_i(k)=\varphi_0(2^{-i}k)$, and the change of variables $k=2^ik'$ writes
	$\mathsf k_i*P_u$ as $2^{3i}$ times the inverse Fourier transform, at $2^ix$, of the symbol
	$\varphi_0(k')e^{-u\omega_{2^ik'}}$, whose derivatives are all $O(e^{-cu2^{2i}})$ because
	$\omega_{2^ik'}\asymp2^{2i}$ on $\supp\varphi_0$. Integrating by parts $M$ times gives \eqref{e:LPkernel}. The block
	$i=-1$ is the same with $\omega_k\ge1$, and the top block $i=j_\eps$ is the same on $[-\pi,\pi)^3$ after the change
	of variables $k=k'/\eps$, its symbol vanishing near $k'=0$.

	\ref{i:Green} Integrating \eqref{e:ptbound} against $e^{-u}\dif u$ on $[\tau,\infty)$, with
	$e^{-u/2}e^{-\frac c2\min\{|z|^2/u,|z|\}}\le e^{-c'|z|}$, bounds $K_\tau(z)e^{c'|z|}$ by $C(\tau\vee\eps^2)^{-1/2}$
	and, splitting the integral at $u=\eps|z|$, by $C|z|^{-1}$. This is \eqref{e:Ktaillat}, together with $K_\tau(z)\le Ce^{-\tau/4}e^{-c|z|}(|z|+\tau^{1/2}+\eps)^{-1}$; moreover
	$\eps^3\sum_zG(z)=\int_0^\infty e^{-u}\dif u=1$. On $\LatL$, the images $z+Lm$ other than the nearest one are at
	distance at least $\frac L2|m-m_\ast|_\infty$, so
	\begin{equation}\label{e:KLimages}
		K^L_\tau(z)\ =\ \sum_mK_\tau(z+Lm)\ \le\ \frac C{\mathrm{dist}_L(z)+\tau^{1/2}+\eps}+Ce^{-\frac\tau4}\sum_{n\ne0}e^{-\frac{cL}2|n|_\infty}
		\ \le\ \frac C{\mathrm{dist}_L(z)+\tau^{1/2}+\eps} .
	\end{equation}

	\ref{i:Lclose} For $z\in Q_L$ the nearest image is $z$ itself, and \eqref{e:KLimages} at $\tau=0$ gives
	$R(z)\eqdef\sum_{m\ne0}G(z+Lm)\le Ce^{-cL/4}$. By \eqref{e:Ceps}, $a^L_\eps-a_\eps=R(0)$ and, with
	$g_m\eqdef G(z+Lm)$,
	\[
		\begin{aligned}
		0\ \le\ b^L_\eps-b_\eps\ &=\ \frac23\,\eps^3\!\!\sum_{z\in Q_L\cap\Lat}\Bigl[\Bigl(\sum_mg_m\Bigr)^3-\sum_mg_m^3\Bigr]\\
		&\le\ \frac23\,\eps^3\!\!\sum_{z\in Q_L\cap\Lat}\bigl(3G^2R+3GR^2+R^3\bigr)(z)\ \le\ C(1+L^3)e^{-\frac{cL}4}\ \le\ Ce^{-\mathsf c_0L} ,
		\end{aligned}
	\]
	by $\eps^3\sum_zG(z)^2\le C$ and $\eps^3\sum_zG(z)=1$, from \eqref{e:Ktaillat} and Lemma~\ref{l:riemann}\ref{i:riemannsite}.
\end{proof}

By \eqref{e:sitebm}, the $B^\eps(\cdot,y)$, $y\in\Lat$, are independent Brownian motions with
$\EE[B^\eps(v,y)B^\eps(v',y')]=\eps^{-3}\one_{y=y'}\,(v\wedge v')$, and by Duhamel's formula, on $\Lat$,
\begin{equation}\label{e:lolliint}
	\<1>_s(t,x)\ =\ \sqrt2\int_s^t\eps^3\!\sum_{y\in\Lat}\!P_{t-v}(x-y)\dif B^\eps(v,y),
\end{equation}
and on $\LatL$, by \eqref{e:sitebmL}, the same with $P^L$ in place of $P$ and the sum restricted to
the sites $y\in Q_L\cap\Lat$, which form a set of representatives of $\LatL$.

The next lemma identifies the constants \eqref{e:Ceps} as Wick constants of the trees, $a_\eps=G(0)$ and
$b_\eps=\frac23\eps^3\sum_zG(z)^3$. The latter is the mean of $\<2>\odot\<20>$ for the stationary trees. For the
trees started at time $s$ this mean is $\beta_s(r)\le b_\eps$, so that the scalar
$\Theta^{(2)}_s=9\lambda^2(b_\eps-\beta_s)$ left by the renormalisation of the paracontrolled ansatz is non-negative,
and it is only logarithmically singular at $r=s$, hence integrable in time.

\begin{lem}\label{l:covariance}
	Let $L\in2\NN\cup\{\infty\}$, with the kernels of $\LatL$ when $L<\infty$, let $s\le t,t'$,
	$r\in(s,s+1]$ and $u\eqdef r-s$. Then:
	\begin{enumerate}[label=\textup{(\roman*)},leftmargin=2.4em,itemsep=2pt]
		\item\label{i:covpos} $\EE[\<1>_s(t,x)\<1>_s(t',x')]=K_{|t-t'|}(x-x')-K_{t+t'-2s}(x-x')$, which
		lies between $0$ and $K_{|t-t'|}(x-x')$. The Fourier modes $\psi_k$ of $\<1>_s$ are uncorrelated
		for distinct $k$, and
		\begin{equation}\label{e:cov}
			\cC^s_k(t,t')\eqdef\EE\bigl[\psi_k(t)\overline{\psi_k(t')}\bigr]
			=\frac{e^{-\omega_k|t-t'|}-e^{-\omega_k(t+t'-2s)}}{\omega_k}
			\ \le\ \frac{e^{-\omega_k|t-t'|}}{\omega_k}\Bigl(1\wedge2\omega_k\bigl(t\wedge t'-s\bigr)\Bigr) .
		\end{equation}
		\item\label{i:aeps} $\EE[\<1>_{\mathrm{stat}}^2]=G(0)=a_\eps$ and $c\eps^{-1}\le a_\eps\le C\eps^{-1}$.
		Moreover $\Theta^{(1)}_s(r)=K_{2u}(0)\ge0$, and $V_s(r)\eqdef\EE[\<1>_s(r,x)^2]=a_\eps-\Theta^{(1)}_s(r)$
		satisfies
		\begin{equation}\label{e:vbranches}
			c\,\min\bigl\{\eps^{-1},u\,\eps^{-3}\bigr\}\ \le\ V_s(r)\ \le\ C\,\min\bigl\{\eps^{-1},u\,\eps^{-3}\bigr\} .
		\end{equation}
		\item\label{i:beps} If $f$, $g$ are jointly stationary in space, then $\EE[f\odot g]=\EE[fg]$. Moreover
		$\EE[\<2>_{\mathrm{stat}}\,\<20>_{\mathrm{stat}}]=\tfrac23\eps^3\sum_zG(z)^3=b_\eps$ and
		$0\le b_\eps\le C(1+\log\tfrac1\eps)$.
		\item\label{i:betas} $\beta_s(r)=\EE[\<2>_s(r)\,\<20>_s(r)]$ depends on $(s,r)$ through $u$
		alone, and
		\begin{equation}\label{e:betasbound}
			0\ \le\ b_\eps-\beta_s(r)\ \le\ C\bigl(1+\log\tfrac1u\bigr),
			\qquad
			0\ \le\ \d_r\beta_s(r)\ \le\ C\,u^{-1} .
		\end{equation}
	\end{enumerate}
\end{lem}

\begin{proof}
	By \eqref{e:lolliint}, It\^o's isometry and the semigroup property of the symmetric kernels $P$, the covariance
	is
	\[
		2\int_s^{t\wedge t'}(P_{t-v}*P_{t'-v})(x-x')\dif v\ =\ \int_{|t-t'|}^{t+t'-2s}P_\sigma(x-x')\dif\sigma
		\ \in\ \bigl[0,K_{|t-t'|}(x-x')\bigr] ,
	\]
	the same on $\LatL$ with $P^L$, and \eqref{e:cov} is its Fourier form, $K_\tau$ having symbol
	$e^{-\omega_k\tau}/\omega_k$, with $1-e^{-a}\le1\wedge a$. For \ref{i:aeps}, $V_s(r)=\int_0^{2u}P_\sigma(0)\dif\sigma$,
	and integrating
	\[
		e^{-2}\eps^{-3}e^{-6\sigma/\eps^2}\ \le\ P_\sigma(0)\ \le\ C(\sigma\vee\eps^2)^{-3/2}\qquad(\sigma\le2),
	\]
	which follows from the lower bound on $p_\sigma(0)$ and from \eqref{e:ptbound}, gives \eqref{e:vbranches}; then
	$c\eps^{-1}\le V_s(s+1)\le a_\eps=G(0)\le C\eps^{-1}$ by Lemma~\ref{l:kernel}\ref{i:Green}--\ref{i:Lclose}.

	For \ref{i:beps}, the blocks $\delta_if$ and $\delta_{i'}g$ of jointly stationary fields are uncorrelated for
	$|i-i'|\ge2$, because their Fourier modes are uncorrelated, so the paraproducts have mean zero. By Wick's theorem and
	\ref{i:covpos}, $\EE[\<2>_{\mathrm{stat}}(t,0)\<2>_{\mathrm{stat}}(v,y)]=2K_{t-v}(y)^2$, and with
	$\<20>_{\mathrm{stat}}(t)=\int_{-\infty}^t\pP_{t-v}\<2>_{\mathrm{stat}}(v)\dif v$ and $P_\tau=-\d_\tau K_\tau$,
	\begin{equation}\label{e:bepsint}
		\EE\bigl[\<2>_{\mathrm{stat}}\,\<20>_{\mathrm{stat}}\bigr]
		=\int_0^\infty\eps^3\!\sum_yP_\tau(y)\,2K_\tau(y)^2\dif\tau
		=\tfrac23\,\eps^3\!\sum_yG(y)^3 ,
	\end{equation}
	which is $b_\eps$ by \eqref{e:Ceps}. Its logarithmic bound is \eqref{e:Ktaillat} and \eqref{e:riemannsite} at $a=3$,
	together with Lemma~\ref{l:kernel}\ref{i:Lclose} on $\LatL$.

	For \ref{i:betas}, the covariance of the trees started at time $s$ is $K_\tau-K_{2u-\tau}$ by \ref{i:covpos},
	$\tau\eqdef r-v$, and the computation \eqref{e:bepsint} gives
	\[
		\begin{aligned}
		\beta_s(r)\ &=\ \int_0^u\eps^3\sum_yP_\tau\,2\bigl(K_\tau-K_{2u-\tau}\bigr)^2\dif\tau ,\\
		b_\eps-\beta_s(r)\ &=\ \underbrace{\int_u^\infty\eps^3\sum_yP_\tau\,2K_\tau^2\dif\tau}_{I_1}
		\ +\ \underbrace{\int_0^u\eps^3\sum_yP_\tau\,2\bigl(K_\tau^2-(K_\tau-K_{2u-\tau})^2\bigr)\dif\tau}_{I_2} .
		\end{aligned}
	\]
	With $\eps^3\sum_yP_\tau(y)=e^{-\tau}$, $\sup K_\tau\le C(\tau\vee\eps^2)^{-1/2}$,
	$\sup P_\tau\le C(\tau\vee\eps^2)^{-3/2}$ and $0\le K_{2u-\tau}\le K_\tau$ for $\tau\le u$,
	\[
		\begin{aligned}
		0&\le I_1\le C\int_u^\infty\frac{e^{-\tau}\dif\tau}{\tau\vee\eps^2}\le C\bigl(1+\log\tfrac1u\bigr),\\
		0&\le I_2\le4\int_0^u\eps^3\sum_yP_\tau K_\tau K_{2u-\tau}\dif\tau\le C\int_0^u\tau^{-\frac12}u^{-\frac12}\dif\tau=2C ,
		\end{aligned}
	\]
	and differentiating in $u$, with $\d_\sigma K_\sigma=-P_\sigma$,
	\[
		0\ \le\ \d_r\beta_s(r)\ =\ \int_0^u\eps^3\sum_yP_\tau\,8\bigl(K_\tau-K_{2u-\tau}\bigr)P_{2u-\tau}\dif\tau
		\ \le\ C(u\vee\eps^2)^{-\frac32}\int_0^u(\tau\vee\eps^2)^{-\frac12}\dif\tau\ \le\ Cu^{-1} .
	\]
\end{proof}

\subsection{The chaos bounds}\label{ss:variances}

In this subsection we bound the second moments of the Littlewood-Paley blocks of the trees of
$\fT$ and of their time increments (Proposition~\ref{p:chaos}), with the factor
$(2^{2j}(r-s)\wedge1)^{2\theta}$, which vanishes as $r\downarrow s$ because the trees start from zero at time $s$.
For $\<1>_s$, $\<2>_s$, $\<20>_s$ and $\<30>_s$ these are the Fourier computations of \cite[\S6]{ZZ15}. The three
resonant products $\<1>_s\odot\<30>_s$, $\rTs$ and $\<2>_s\rodot\<20>_s$ need an additional mechanism. The block
$\delta_j$ of a resonant product collects the products of the blocks of its factors at every finer scale $2^{-i}$,
$i\ge j$. The sum over $i$ converges only because the renormalisation has removed the low chaoses: the mean
$\beta_s$ from $\<2>_s\odot\<20>_s$ and the first chaos from $\<2>_s\odot\<30>_s$. What is left lies in the chaoses
of order at least $n_\ast\ge2$, so that in every Wick pairing of $\EE[h(y)h(y')]$ at least $n_\ast$ covariances join
the vertices near $y$ to those near $y'$. Each of them is at most $C/|y-y'|$ instead of $C2^i$, and the product
decorrelates at the rate $(2^i|y-y'|)^{-n_\ast}$, which gives the gain $2^{-n_\ast(i-j)}$ on $\delta_j$
(Lemma~\ref{l:localgain}). This is done in position space, where each block of each factor is a kernel applied to a
Wick power of $\<1>_s$, for instance
\[
	\delta_i\<2>_s(t,y)\ =\ \eps^3\!\sum_w\mathsf k_i(y-w)\Wick{\<1>_s(t,w)^2},
	\qquad
	\delta_i\<20>_s(t,y)\ =\ \int_s^t\eps^3\!\sum_w(\mathsf k_i*P_{t-r})(y-w)\Wick{\<1>_s(r,w)^2}\dif r ,
\]
whose kernels decay on the scale $2^{-i}$ and have total size $C$, respectively at most $C2^{-2i}$
thanks to the time integration (Lemma~\ref{l:vertexdata}), and where, by Lemma~\ref{l:covariance}\ref{i:covpos} and
Lemma~\ref{l:kernel}\ref{i:Green}, on either lattice,
\begin{equation}\label{e:gammaL}
	0\ \le\ \EE\bigl[\<1>_s(r,w)\,\<1>_s(r',w')\bigr]\ \le\ \Gamma_L\bigl(w-w',|r-r'|\bigr)
	\eqdef\frac{C}{\mathrm{dist}_L(w-w')+|r-r'|^{1/2}+\eps} .
\end{equation}
Trees on $\LatL$ are read as $L$-periodic fields on $\Lat$. Definition~\ref{d:vertex} records the decay and the total
size of the kernels. Condition \eqref{e:logmass} is needed only for the Wick cube, whose three legs at one vertex
produce a logarithmic singularity in time, see \eqref{e:plegs}.

\begin{defn}\label{d:vertex}
	Let $-1\le i\le j_\eps$, $s<t\le s+1$, and let $\upsilon$ be either the Dirac measure $\delta_t$ or
	Lebesgue measure on $[s,t]$. A function $\mu(y;r,w)$, $y,w\in\Lat$, is a \emph{vertex kernel at
	scale $2^{-i}$ with size $\vmass$} if there is $\mathsf t_\mu\ge0$ with
	$\int\mathsf t_\mu\dif\upsilon\le\vmass$ such that for every $M$
	\begin{equation}\label{e:vertexdef}
		\bigl|\mu(y;r,w)\bigr|\ \le\ C_M\,\mathsf t_\mu(r)\,2^{3i}\bigl(1+2^i|y-w|\bigr)^{-M} .
	\end{equation}
	A random field $f$ \emph{has the vertex form $(\mu,k)$} if:
	\begin{enumerate}[label=\arabic*.,leftmargin=2.4em,itemsep=2pt]
		\item it is given by
		\begin{equation*}
			f(y)\ =\ \int_{[s,t]}\eps^3\!\sum_{w\in\Lat}\mu(y;r,w)\,\Wick{\<1>_s(r,w)^k}\,\upsilon(\dif r) ;
		\end{equation*}
		\item if $k=3$, $\upsilon$ is Lebesgue measure;
		\item if $k=3$, for every $r_\ast\in\RR$,
		\begin{equation}\label{e:logmass}
			\int_s^t\mathsf t_\mu(r)\,\log^+\bigl(2^{-2i}/|r-r_\ast|\bigr)\,\dif r\ \le\ \vmass .
		\end{equation}
	\end{enumerate}
\end{defn}

\begin{lem}\label{l:vertexdata}
	Let $-1\le i\le j_\eps$, $s<t\le s+1$ and $u\eqdef t-s$. On either lattice, each field $f$ below
	has the vertex form $(\mu,k)$ with the $k$, $\mu$ and $\upsilon$ of its row, and $\mu$ is a vertex
	kernel at scale $2^{-i}$ with the size $\vmass$ of its row, uniformly in $\eps\in\Meshes$,
	$L\in2\NN\cup\{\infty\}$, $s\ge0$ and $t\in(s,s+1]$:
	\begin{center}\small
		\begin{tabular}{@{}lccl@{}}
			\toprule
			$f$ & $k$ & $\vmass$ & $\mu(y;r,w)$, \ $\upsilon$\\
			\midrule
			$\delta_i\<1>_s$, $\delta_i\<2>_s$ & $1$, $2$ & $C$ & $\mathsf k_i(y-w)$, \ $\upsilon=\delta_t$\\
			$\delta_i\<20>_s$, $\delta_i\<30>_s$ & $2$, $3$ & $C2^{-2i}(2^{2i}u\wedge1)^{\frac12}$
			& $(\mathsf k_i*P_{t-r})(y-w)$, \ $\upsilon=\dif r$\\
			\bottomrule
		\end{tabular}
	\end{center}
\end{lem}

\begin{proof}
	The identities are Definition~\ref{d:model} read through Duhamel's formula, $\delta_i$ acting on
	$L$-periodic fields as the convolution with the kernel $\mathsf k_i$ of $\Lat$. By
	Lemma~\ref{l:kernel}\ref{i:LP} the first row has $\mathsf t_\mu\equiv C$, and the second
	$\mathsf t_\mu(r)=Ce^{-c(t-r)2^{2i}}$, of integral at most
	$C\min\{u,2^{-2i}\}\le C2^{-2i}(2^{2i}u\wedge1)^{1/2}$. For \eqref{e:logmass} in the row of
	$\<30>_s$ we use $\mathsf t_\mu\le C$ and
	$\int_s^t\log^+(2^{-2i}/|r-r_\ast|)\dif r\le\min\{2^{1-2i},2u(1+\log^+\frac{2^{-2i}}u)\}$, which is
	at most $C2^{-2i}(2^{2i}u\wedge1)^{1/2}$ because $x(1+\log^+\frac1x)\le Cx^{1/2}$.
\end{proof}

The decorrelation described at the beginning of this subsection is quantified by the next lemma, with
$\mathsf e_n(\ell)\eqdef2^{-n\ell_+}$ for $n\le2$, $\mathsf e_3(\ell)\eqdef(1+\ell_+)2^{-3\ell_+}$ and
$\mathsf e_n(\ell)\eqdef2^{-3\ell_+}$ for $n\ge4$, with $\ell_+\eqdef\ell\vee0$.

\begin{lem}\label{l:localgain}
	Let $f$ have the vertex form $(\mu,k)$ at scale $2^{-i}$ with size $\vmass_1$ and $g$ the vertex
	form $(\nu,l)$ at scale $2^{-i'}$ with size $\vmass_2$, with $|i-i'|\le1$ and $1\le k,l\le3$. Let
	$\bar h$ be the part of $h\eqdef fg$ in the Wiener chaoses of order at least $n_\ast$, and
	$\mathsf K_i\eqdef\vmass_1^2\vmass_2^2\,2^{i(k+l)}$. Then, uniformly in $\eps\in\Meshes$,
	$L\in2\NN\cup\{\infty\}$, $s\ge0$, $t\in(s,s+1]$ and $y,y',z\in\Lat$,
	\begin{equation}\label{e:localdecay}
		\bigl|\EE\bigl[\bar h(y)\,\bar h(y')\bigr]\bigr|
		\ \le\ C\,\mathsf K_i\,\bigl(1+2^{i}\,\mathrm{dist}_L(y-y')\bigr)^{-n_\ast} .
	\end{equation}
	There is an absolute $C_0$ such that $\delta_j\bar h=0$ for $j>i+C_0$. And for $j\le i+C_0$
	\begin{equation}\label{e:localgain}
		\EE\bigl|\delta_j\bar h(z)\bigr|^{2}\ \le\ C\,\mathsf K_i\,\mathsf e_{n_\ast}(i-j) .
	\end{equation}
\end{lem}

\begin{proof}
	We expand $\EE[\bar h(y)\bar h(y')]$ by Wick's theorem: each pairing contracts at least $n_\ast$
	of the $k+l$ legs of the first factor with legs of the second, and each contraction is bounded by
	\eqref{e:gammaL}. We use three properties of a vertex kernel $\mu$ at scale $2^{-i}$ with size $\vmass$:
	\begin{enumerate}[label=\textup{(\alph*)},leftmargin=2.4em,itemsep=2pt]
		\item\label{i:vka} $\int\eps^3\sum_w|\mu(y;r,w)|\,\upsilon(\dif r)\le C\vmass$, by \eqref{e:vertexdef} at $M=4$ and
		Lemma~\ref{l:riemann}\ref{i:riemannsite};
		\item\label{i:vkb} $p\le k$ legs attached to $\mu$ cost $2^{ip}$: for arbitrary base points $(b_a,r_a)$,
		\begin{equation}\label{e:plegs}
			\int\eps^3\!\sum_w|\mu(y;r,w)|\prod_{a\le p}\Gamma_L(w-b_a,|r-r_a|)\,\upsilon(\dif r)\ \le\ C\vmass\,2^{ip} ;
		\end{equation}
		\item\label{i:vkc} for $\sigma\ge0$, the truncation $\mu\,\one_{\{|y-w|>\sigma\}}$ is a vertex kernel of size
		$C_M\vmass(1+2^i\sigma)^{-M}$, by \eqref{e:vertexdef} with $2M$ in place of $M$.
	\end{enumerate}
	For \ref{i:vkb}, by the arithmetic-geometric mean inequality,
	\[
		\prod_{a\le p}\Gamma_L\bigl(w-b_a,|r-r_a|\bigr)\ \le\ \frac1p\sum_{a\le p}\Gamma_L\bigl(w-b_a,|r-r_a|\bigr)^p ,
	\]
	so it suffices to prove \eqref{e:plegs} with $\Gamma_L(w-b,|r-r_a|)^p$, for one base point $(b,r_a)$, in place of the
	product.
	For $|w-y|_\infty\le L/4$ we have $\Gamma_L(w-b,\cdot)\le C\Gamma_\infty(w-\bar b,\cdot)$
	with $\bar b$ the image of $b$ nearest to $y$, and each cell of side $L$ further out carries the
	factor $C_M(2^iL|m|)^{-M}$ of \eqref{e:vertexdef}. We split the sum over $w$ at $|w-\bar b|=2^{-i}$:
	on the inner part \eqref{e:riemannsite} with $A=|r-r_a|^{1/2}$ gives $C2^{-i(3-p)}$ for $p\le2$ and
	$C(1+\log^+(2^{-2i}/|r-r_a|))$ for $p=3$, and on the outer part $\Gamma_L\le C2^i$ and the decay
	of the kernel give $C2^{i(p-3)}$. With the factor $\mathsf t_\mu(r)2^{3i}$ of the kernel this is
	$C\mathsf t_\mu(r)2^{ip}$ for $p\le2$, and
	$C\mathsf t_\mu(r)2^{3i}(1+\log^+(2^{-2i}/|r-r_a|))$ for $p=3$, which gives $C\vmass2^{3i}$ after
	the time integration, since $p=3$ forces $k=3$ and \eqref{e:logmass} is then available.

	Let $D\eqdef\mathrm{dist}_L(y-y')$. In each pairing, the four kernels $\mu(y;\cdot)$, $\nu(y;\cdot)$, $\mu(y';\cdot)$ and
	$\nu(y';\cdot)$ are joined by $k+l$ covariances. We sum over the vertex of one kernel at a time, bounding the
	covariances that join it to kernels not yet summed by \ref{i:vkb}, with the vertices of those kernels as base points,
	and the last kernel by \ref{i:vka}. Every covariance is used once, so
	\[
		\bigl|\EE\bigl[\bar h(y)\,\bar h(y')\bigr]\bigr|\ \le\ C\,\vmass_1^2\vmass_2^2\,2^{i(k+l)}\ =\ C\,\mathsf K_i .
	\]
	For the decay in $D$, at least $n_\ast$ covariances join a kernel based at $y$ to a kernel based at $y'$. We split
	each kernel by \ref{i:vkc} at $\sigma=D/4$. A truncated kernel contributes the factor $C_M(1+2^iD)^{-M}$. If no kernel
	is truncated, all vertices lie within $D/4$ of their base points, so each of the $n_\ast$ crossing covariances is
	at most $C/D=2^i(2^iD)^{-1}$, instead of the factor $2^i$ it costs in \ref{i:vkb}. Both cases give
	\eqref{e:localdecay}.

	The Fourier support of $h$ consists of the $[k_1+k_2]$ with $\br{k_1}\lesssim2^i$ and
	$\br{k_2}\lesssim2^{i'}$. If $2^i\le c\eps^{-1}$ for a small absolute $c$, then $[k_1+k_2]=k_1+k_2$ and the
	support lies in $\{\br k\le C2^i\}$, on which the symbol of $\delta_j$ vanishes for $j>i+C_0$. If
	$2^i>c\eps^{-1}$, then $j\le j_\eps\le i+C_0$ anyway. The chaos projection commutes with $\delta_j$,
	so the same holds for $\bar h$. Finally \eqref{e:localgain} follows from
	$\EE|\delta_j\bar h(z)|^2=\eps^6\sum_{y,y'}\mathsf k_j(z-y)\mathsf k_j(z-y')\EE[\bar h(y)\bar h(y')]$,
	from \eqref{e:localdecay} and from
	$\eps^3\sum_v(1+2^i|v|)^{-n}|\mathsf k_j*\mathsf k_j(v)|\le C\mathsf e_n(i-j)$ for $j\le i+C_0$,
	which is a consequence of \eqref{e:LPkernel} and \eqref{e:riemannsite}, the factor $1+\ell_+$ of
	$\mathsf e_3$ coming from the borderline sum at $n=3$. Each image $y'+Lm$, $m\ne0$, adds at most
	$C_M(2^jL|m|)^{-M}\mathsf e_n(i-j)$.
\end{proof}

\begin{prop}\label{p:chaos}
	For every $\tau\in\fT$, uniformly in $\eps\in\Meshes$, $L\in2\NN\cup\{\infty\}$, $s\ge0$,
	$r,r'\in[s,s+1]$, $z$ in the lattice and $-1\le j\le j_\eps$,
	\begin{equation}\label{e:chaosgain}\begin{aligned}
		\EE\bigl|\delta_j\tau(r,z)\bigr|^{2}&\ \le\ C\,2^{-2j\alpha_\tau}\bigl(2^{2j}(r-s)\wedge1\bigr)^{2\theta} ,\\
		\EE\bigl|\delta_j\tau(r,z)-\delta_j\tau(r',z)\bigr|^{2}&\ \le\ C\,2^{-2j\alpha_\tau}\bigl(2^{2j}|r-r'|\wedge1\bigr)^{2\theta} .
	\end{aligned}\end{equation}
	Moreover $\<30>_s$ satisfies the increment bound with the full power,
	\begin{equation}\label{e:incrfull}
		\EE\bigl|\delta_j\<30>_s(r,z)-\delta_j\<30>_s(r',z)\bigr|^{2}\ \le\ C\,2^{-j}\bigl(2^{2j}|r-r'|\wedge1\bigr),
	\end{equation}
	and, with $V_s$ as in \eqref{e:vbranches}, $V\eqdef V_s(t)$ and $s\le r'<r\le t\le s+1$,
	\begin{equation}\label{e:cubepoint}
		\EE\bigl|\<3>_s(r,z)\bigr|^{2}=6\,V_s(r)^{3}\le6V^3,
		\qquad
		\EE\bigl|\<3>_s(r,z)-\<3>_s(r',z)\bigr|^2\ \le\ C\,V^{3}\min\Bigl\{1,\ \frac{r-r'}{V\eps^{3}}\Bigr\} .
	\end{equation}
\end{prop}

\begin{proof}
	Let $u\eqdef r-s$ and $x_j\eqdef2^{2j}u\wedge1$. Every tree commutes with the translations of the lattice, so its
	Fourier modes at a fixed time are uncorrelated and, with $B_\tau(k)\eqdef\EE|\hat\tau_k(r)|^2$,
	$\EE|\delta_j\tau(r,z)|^2=\int_k\varphi_j(k)^2B_\tau(k)$. By Lemma~\ref{l:count}\ref{i:ball}, the first bound of
	\eqref{e:chaosgain} follows from
	\begin{equation}\label{e:blockfromB}
		B_\tau(k)\ \le\ C\br k^{-3-2\alpha}\bigl(\br k^2u\wedge1\bigr)^{2\theta}\qquad\text{for some }\alpha\ge\alpha_\tau .
	\end{equation}
	The gain comes from the factor $1\wedge2\omega_ku$ of \eqref{e:cov} and, for time integrals, from
	\begin{equation}\label{e:timeint}
		\int_s^r\!\!\int_s^r e^{-\omega(2r-v-v')}e^{-\Omega|v-v'|}\dif v\dif v'
		\ \le\ \frac{2\,(\omega u\wedge1)}{\omega(\omega+\Omega)}\qquad(\omega,\Omega>0),
	\end{equation}
	obtained by integrating over $\{v'\le v\}$, first in $v'$.

	Let $k_2\eqdef[k-k_1]$, $k_3\eqdef[k-k_1-k_2]$, $\Omega_{12}\eqdef\omega_{k_1}+\omega_{k_2}\ge c\br k^2$ and
	$\Omega_{123}\eqdef\Omega_{12}+\omega_{k_3}\ge\prod_i\omega_{k_i}^{1/3}$. By \eqref{e:cov}, Wick's theorem,
	\eqref{e:timeint} and Lemma~\ref{l:count}\ref{i:conv},
	\[
		\begin{aligned}
		B_{\<1>}(k)&\ \le\ \frac{2(\omega_ku\wedge1)}{\omega_k},
		&B_{\<2>}(k)&\ \le\ C\int_{k_1}\frac{(\omega_{k_1}u\wedge1)^{2\theta}+(\omega_{k_2}u\wedge1)^{2\theta}}{\omega_{k_1}\omega_{k_2}},\\
		B_{\<20>}(k)&\ \le\ 4\int_{k_1}\frac{\omega_ku\wedge1}{\omega_{k_1}\omega_{k_2}\,\omega_k(\omega_k+\Omega_{12})},
		&B_{\<30>}(k)&\ \le\ 12\int_{k_1}\!\!\int_{k_2}\frac{\omega_ku\wedge1}{\omega_{k_1}\omega_{k_2}\omega_{k_3}\,\omega_k(\omega_k+\Omega_{123})},
		\end{aligned}
	\]
	which give \eqref{e:blockfromB} with $\alpha=-\frac12$, $-1$, $1$ and $\frac12$, using \eqref{e:umklapp} to keep the
	gain of the larger of $k_1,k_2$ in $B_{\<2>}$.

	The trees $\<1>_s\odot\<30>_s$, $\rTs=\<2>_s\odot\<30>_s-\Pchaos[\<2>_s\odot\<30>_s]$ of \eqref{e:T6} and
	$\<2>_s\rodot\<20>_s$ are sums over $|i-i'|\le1$ of products of two fields of vertex form (Lemma~\ref{l:vertexdata}),
	and Lemma~\ref{l:localgain} applies with
	\[
		\begin{array}{l|cccc}
			 & (k,\vmass_1) & (l,\vmass_2) & n_\ast & \mathsf K_i\\[2pt]
			\hline
			\rule{0pt}{12pt}\<1>_s\odot\<30>_s & (1,C) & (3,C2^{-2i}x_i^{1/2}) & 2 & C\,x_i\\[3pt]
			\rTs & (2,C) & (3,C2^{-2i}x_i^{1/2}) & 3 & C\,2^{i}x_i\\[3pt]
			\<2>_s\rodot\<20>_s & (2,C) & (2,C2^{-2i}x_i^{1/2}) & 2 & C\,x_i
		\end{array}
	\]
	where $n_\ast$ is the lowest chaos order left after the subtraction of the first chaos in $\rTs$ and of
	$\beta_s=\EE[\<2>_s\odot\<20>_s]$ in $\<2>_s\rodot\<20>_s$. By \eqref{e:localgain} and
	$x_i^{1/2}\le2^{2\theta(i-j)_+}x_j^\theta$,
	\[
		\bigl(\EE\bigl|\delta_j\tau(r,z)\bigr|^2\bigr)^{1/2}
		\ \le\ C\!\!\sum_{i\ge j-C_0}\!\!\bigl(\mathsf K_i\,\mathsf e_{n_\ast}(i-j)\bigr)^{1/2}
		\ \le\ C\,2^{j\mathsf b}x_j^\theta ,
	\]
	with $\mathsf b=0$ in the first and third rows and $\mathsf b=\frac12$ in the second, the series converging since
	$\mathsf b+2\theta<\frac{n_\ast}2$.

	For $\mathsf r_s$, let $\mathsf C_{r,v}(x)\eqdef\EE[\<1>_s(r,x)\<1>_s(v,0)]$ and $\tau\eqdef r-v$. Contracting the two
	legs of $\<2>_s(r)$ with two of the three legs of $\<3>_s(v)$ gives
	\[
		\Pchaos\bigl[\<2>_s\odot\<30>_s\bigr](r,z)=6\int_s^r\eps^3\!\sum_wF_{r,v}(z-w)\,\<1>_s(v,w)\dif v,
		\qquad
		F_{r,v}\eqdef\sum_{|i-i'|\le1}\delta_i\bigl(\mathsf C_{r,v}^2\bigr)\,\delta_{i'}P_{\tau} ,
	\]
	and $6\int_s^r\eps^3\sum_xF_{r,v}(x)\dif v=3\beta_s(r)$ by Parseval's identity and the formula for $\beta_s$ in the
	proof of Lemma~\ref{l:covariance}. Hence, by \eqref{e:T6},
	\[
		\mathsf r_s(r,z)\ =\ 3\bigl(\beta_s(r)-b_\eps\bigr)\<1>_s(r,z)
		+6\int_s^r\eps^3\!\sum_wF_{r,v}(z-w)\bigl(\<1>_s(v,w)-\<1>_s(r,z)\bigr)\dif v .
	\]
	The symbol of $F_{r,v}$ lives on frequencies of size at least $c\br k$, so $|\widehat F_{r,v}(k)|\le C\tau^{-1}e^{-c\br k^2\tau}$
	and $\int_0^1|\widehat F_{r,v}(k)-\widehat F_{r,v}(0)|\dif\tau\le C\log(2+|k|)$. With \eqref{e:cov} for
	$\psi_k(v)-\psi_k(r)$ and $\psi_k(r)$, the integral term satisfies \eqref{e:blockfromB} at $\alpha=-\frac12$ up to the
	factor $\log^2(2+|k|)$, and $0\le b_\eps-\beta_s(r)\le C(1+\log\frac1u)$ by \eqref{e:betasbound}. Both logarithms
	are absorbed by the $\kappa$ in $\alpha_{\mathsf r_s}=-\frac12-\kappa$ and by $x_j(1+\log\frac1{x_j})^2\le Cx_j^{2\theta}$.

	For the increments let $h\eqdef r-r'>0$. If $h\ge r'-s$, then $r-s\le2h$ and $r'-s\le h$, and the second bound of
	\eqref{e:chaosgain} follows from the first at the times $r$ and $r'$. Let $h<r'-s$. The increment of a tree is a sum of
	terms in which one heat kernel, or one leg at the final time, is replaced by its increment. A kernel increment gives the
	factor $2^{2i}h\wedge1$ on $\delta_i$, and a leg increment has covariance at most $(\omega_kh)^{2\theta}$ times that of the
	leg, which gives the factor $(2^{2i}h)^{2\theta}$ in Lemma~\ref{l:localgain}. In $\mathsf r_s$ the mean $\beta_s$ changes as
	well, and by \eqref{e:betasbound}
	\[
		\bigl|\beta_s(r)-\beta_s(r')\bigr|\ \le\ C\log\Bigl(1+\frac h{r'-s}\Bigr)\ \le\ C\Bigl(\frac h{r'-s}\Bigr)^{\theta} .
	\]
	Since $r-s\le2(r'-s)$ and $h<r'-s$,
	\[
		\Bigl(\frac h{r'-s}\Bigr)^{2\theta}\bigl(2^{2j}(r-s)\wedge1\bigr)^{2\theta}\ \le\ 2\bigl(2^{2j}h\wedge1\bigr)^{2\theta} ,
	\]
	so with the first bound of \eqref{e:chaosgain} for $\<1>_s(r)$ the term $3(\beta_s(r)-\beta_s(r'))\<1>_s(r)$ satisfies the
	second bound. In the term $3(\beta_s(r')-b_\eps)(\<1>_s(r)-\<1>_s(r'))$ the logarithm of \eqref{e:betasbound} is at most
	$C(1+\log\frac1h)$, and the increment of $\<1>_s$ has the full power $2^{2j}h\wedge1$ by \eqref{e:cov}, so
	$(1+\log\frac1h)^2(2^{2j}h\wedge1)\le C2^{2j\kappa}(2^{2j}h\wedge1)^{2\theta}$ is absorbed by the $\kappa$ in
	$\alpha_{\mathsf r_s}$. This gives the second bound of \eqref{e:chaosgain}. For \eqref{e:incrfull} we write
	$\widehat{\<30>}_k(r)-\widehat{\<30>}_k(r')=(e^{-\omega_kh}-1)\widehat{\<30>}_k(r')+\int_{r'}^re^{-\omega_k(r-v)}\widehat{\<3>}_k(v)\dif v$
	and repeat the computation of $B_{\<30>}$, with $\omega_ku\wedge1$ replaced by $\omega_kh\wedge1$.

	Finally, $\EE|\<3>_s(r,z)|^2=6V_s(r)^3\le6V^3$ by Wick's theorem, with $V=V_s(t)$ as in \eqref{e:cubepoint}, and since
	$\<3>_s=\<1>_s^3-3V_s\<1>_s$, Gaussian hypercontractivity gives
	\[
		\EE\bigl|\<3>_s(r,z)-\<3>_s(r',z)\bigr|^2\ \le\ CV^2\Bigl(\EE\bigl|\<1>_s(r,z)-\<1>_s(r',z)\bigr|^2+V_s(r)-V_s(r')\Bigr) .
	\]
	Both terms in the bracket are at most $4V$, and at most $Ch\eps^{-3}$ by Lemma~\ref{l:covariance}\ref{i:covpos}, the
	convexity of $\sigma\mapsto K_\sigma(0)$ and $P_\sigma(0)\le C\eps^{-3}$. This gives \eqref{e:cubepoint}.
\end{proof}

\subsection{The weighted model}\label{ss:volume}

Here we turn the second-moment bounds of Proposition~\ref{p:chaos} into moments of the weighted
model \eqref{e:Mtorus}, which proves Proposition~\ref{p:Mtorus}. Every
seminorm of the model is a supremum over space, which in the weight $\mathsf w(\cdot-c)$ is
controlled by a weighted sum over the unit cubes of $\RR^3$. On a single cube the chaos bounds give
moments growing like $p^{\bar k/2}$, and the weight makes the sum over the cubes converge once
$p\varsigma>3$, up to the factor $\varsigma^{-\bar k/2}$ and without any power of $L$. 

The supremum over a unit cube is a maximum over its $\eps^{-3}$ sites. For a field in the chaoses of order at most
$\bar k$, a union bound over $N$ sites together with hypercontractivity costs a factor $(\log N)^{\bar k/2}$, which at
$N=\eps^{-3}$ is a power of $\log\frac1\eps$, not uniform in the mesh (Lemma~\ref{l:cube}\ref{i:union}). For a
Littlewood-Paley block $\delta_j\tau$ with $2^j\ll\eps^{-1}$ this is avoided: its Fourier support lies in
$\{|k|\le2^{j+2}\}$, so it is determined by its values on the coarser lattice $2^{-j-4}\ZZ^3$, which has $C2^{3j}$
points in a unit cube, and the union bound costs only $(p+j)^{\bar k/2}$ (Lemma~\ref{l:cube}\ref{i:block}). The power of
$j$ is absorbed by the factor $2^{-\kappa j}$ left by the homogeneities, and when $2^j\gtrsim\eps^{-1}$ one has
$\log\frac1\eps\le Cj$ anyway.

\begin{lem}\label{l:cube}
	Let $s<t\le s+1$, $u\eqdef t-s$, let $\mathsf Q=a+[0,1)^3$ with $a\in\ZZ^3$, and let $X$ be a
	random field on $[s,t]\times\Lat$, continuous in time at every site, in the Wiener chaoses of
	order at most $\bar k$, with $\EE|X(r,z)|^2\le\sigma^2$ and
	$\EE|X(r,z)-X(r',z)|^2\le\sigma^2(|r-r'|/\ell)^{2\theta}$ for all $r,r'\in[s,t]$ and $z\in\Lat$, for
	some $\ell\in(0,u]$. Write $\sup_{\mathsf Q}$ for the
	supremum over $[s,t]\times(\mathsf Q\cap\Lat)$. Then, uniformly in $\mathsf Q$, $\eps\in\Meshes$ and
	$p\ge2$, with $C=C(\bar k,\theta)$:
	\begin{enumerate}[label=\textup{(\roman*)},leftmargin=2.4em,itemsep=1pt]
		\item\label{i:union} $\EE[\sup_{\mathsf Q}|X|^p]^{1/p}\le C\bigl(p+\log\frac1\eps+\log\frac u\ell\bigr)^{\bar k/2}\sigma$.
		\item\label{i:block} If $j\ge-1$, $\ell=u\wedge2^{-2j}$, and either $2^{j+4}\eps>1$ or every
		$X(r,\cdot)$ has Fourier support in $\{|k|\le2^{j+2}\}$, then
		$\EE[\sup_{\mathsf Q}|X|^p]^{1/p}\le C(p+j)^{\bar k/2}\sigma$.
	\end{enumerate}
\end{lem}

\begin{proof}
	Part \ref{i:union} is Kolmogorov's chaining combined with hypercontractivity. Let
	$D_m\eqdef[s,t]\cap(s+2^{-m}\ell\ZZ)$, a set of at most $(u/\ell+1)2^m$ points, let $r_m$ be the largest point of
	$D_m$ not exceeding $r$, and
	\[
		Y_0(z)\ \eqdef\ \max_{r\in D_0}|X(r,z)|,\qquad
		Y_m(z)\ \eqdef\ \max_{r\in D_m}\bigl|X(r,z)-X(r_{m-1},z)\bigr|\quad(m\ge1),
	\]
	so that $\sup_r|X(r,z)|\le\sum_{m\ge0}Y_m(z)$, each $Y_m$ being a maximum of variables of second moment at most
	$4\sigma^22^{-2\theta m}$. Hypercontractivity, $\|F\|_{L^q}\le(q-1)^{\bar k/2}\|F\|_{L^2}$ on the chaoses of order
	at most $\bar k$, and a union bound over the $N$ variables of a maximum give
	\begin{equation}\label{e:unionq}
		\bigl\|\max Y_m\bigr\|_{L^q}\ \le\ N^{1/q}(q-1)^{\bar k/2}\,2\sigma2^{-\theta m} ,
	\end{equation}
	and $N^{1/q}\le2$ at $q\eqdef p+\log_2N$. In \ref{i:union}, $N\le\eps^{-3}(\frac u\ell+1)2^m$, and the sum over $m$
	of $q^{\bar k/2}2^{-\theta m}$ gives the claim.

	For \ref{i:block} with $2^{j+4}\eps>1$ this is \ref{i:union}, because $\log\frac1\eps\le(j+4)\log2$
	and $u/\ell\le2^{2j+2}$. Otherwise $X(r,\cdot)$ has Fourier support in $\{|k|\le R\}$, $R\eqdef2^{j+2}$, so it is
	determined by its values on the coarser lattice $\eta\ZZ^3\subset\Lat$, $\eta\eqdef2^{-j-4}$: with
	$\widehat\phi\in C^\infty_c(\{|k|\le2R\})$ equal to $1$ on $\{|k|\le R\}$, Poisson summation gives
	$X(r,\cdot)=\eta^3\sum_{w\in\eta\ZZ^3}X(r,w)\,\phi(\cdot-w)$ on $\Lat$, hence
	$\sup_{\mathsf Q\cap\Lat}|X(r,\cdot)|\le C\sup_{w\in\eta\ZZ^3}a_w|X(r,w)|$ with
	$a_w\eqdef(1+R\,\mathrm{dist}(w,\mathsf Q))^{-4}$. The union bound now runs over $C2^{3j}$ effective points instead
	of $\eps^{-3}$ sites: $\sum_wa_w^q\le CR^3$ and $D_m$ has at most $2^{2j+m+3}$ points, so \eqref{e:unionq} with the
	weights $a_w$, at $q\eqdef p+5j+m+12$, and the sum over $m$ give \ref{i:block}.
\end{proof}

The two entries of the model which are not Besov seminorms of trees are the parabolic H\"older
seminorm of $\<30>_s$ and the entry $\fq^{\wp}_{s,t}$ of \eqref{e:model}. For the first we separate space from time:
for a weight $\wp=\mathsf w(\cdot-c)^a=\br{\cdot-c}^{-a\varsigma}$ with $a\varsigma\le\kappa$, for $\alpha\in(\kappa,1)$
and for the time modulus
$\fh^{\wp}_{\alpha;[s,t]}(\tau)\eqdef\sup_x\wp(x)\sup_{s\le r'<r\le t}|\tau(r,x)-\tau(r',x)|(r-r')^{-\alpha/2}$,
\begin{equation}\label{e:parsplit}
	\dbr{\tau}^{\wp}_{\alpha;[s,t]}\ \le\ C\Bigl([\tau]^{\wp}_{\alpha;[s,t]}+\fh^{\wp}_{\alpha;[s,t]}(\tau)\Bigr),
\end{equation}
with $C$ independent of $\eps$. Indeed, the spatial increment at fixed time is bounded by the Besov norm: for
$|x-x'|\le1$ by the Bernstein inequality $\wp|\nabla^\pm_\eps\delta_jf|\le C2^j\|\wp\,\delta_jf\|_{L^\infty}$ along a
lattice path, summed over $j$, and for $|x-x'|>1$ by the supremum and $\wp(x)/\wp(x')\le C\br{x-x'}^{\kappa}$.

\begin{lem}\label{l:cube3}
	Let $\alpha\eqdef\frac12-3\kappa-4\theta$, $s<t\le s+1$, $u\eqdef t-s$, and let $\mathsf Q$ be a
	unit cube as in Lemma~\ref{l:cube}. Write $\fh^{\mathsf Q}$ and $\fq^{\mathsf Q}$ for the time
	modulus $\fh_{\alpha;[s,t]}(\<30>_s)$ and for the entry $\fq_{s,t}$, both without weight and with
	the spatial supremum restricted to $\mathsf Q\cap\Lat$. Then, uniformly in $\eps\in\Meshes$,
	$L\in2\NN\cup\{\infty\}$, $s\ge0$, $\mathsf Q$ and $p\ge2$,
	\begin{equation*}
		\EE\bigl[(\fh^{\mathsf Q})^p\bigr]^{1/p}+\EE\bigl[(\fq^{\mathsf Q})^p\bigr]^{1/p}
		\ \le\ C\,p^{\bar k/2}\,u^{\theta} .
	\end{equation*}
\end{lem}

\begin{proof}
	For the time modulus fix $s\le r'<r\le t$, let $h\eqdef r-r'$ and $\Delta\eqdef\<30>_s(r)-\<30>_s(r')$. By
	\eqref{e:incrfull} and the sampling argument of Lemma~\ref{l:cube}\ref{i:block}, applied to each $\delta_j\Delta$ in
	the third chaos, and summing over $j$ split at $2^{2J}=h^{-1}$,
	\[
		\EE\bigl[\|\Delta\|^q_{L^\infty(\mathsf Q\cap\Lat)}\bigr]^{1/q}
		\ \le\ C\sum_j(q+j)^{\frac32}2^{-\frac j2}\min\bigl\{2^jh^{\frac12},1\bigr\}
		\ \le\ Cq^{\frac32}h^{\frac14}\bigl(1+\log\tfrac1h\bigr)^{\frac32}\ \le\ Cq^{\frac32}h^{\beta},
	\]
	with $\beta\eqdef\frac14-\frac\kappa2$.
	Kolmogorov's continuity criterion for $r\mapsto\<30>_s(r)$ with values in $L^\infty(\mathsf Q\cap\Lat)$, at the
	exponent $\frac\alpha2=\beta-\kappa-2\theta$ and with $q\ge2/\kappa$, gives
	$\EE[(\fh^{\mathsf Q})^q]^{1/q}\le Cq^{3/2}u^{\kappa+2\theta}$, and Jensen's inequality covers $2\le p<2/\kappa$.

	By \eqref{e:cubepoint}, $X=\<3>_s$ satisfies the hypotheses of Lemma~\ref{l:cube} with $\bar k=3$,
	$\sigma^2=CV_s(t)^3$ and $\ell\eqdef V_s(t)\eps^3\wedge u$, and $u/\ell\le C\eps^{-2}$ by \eqref{e:vbranches}. Hence
	Lemma~\ref{l:cube}\ref{i:union}, \eqref{e:vbranches} again in the form
	$(\eps V_s(t))^{3/2}\le C\min\{1,(u\eps^{-2})^{3/2}\}$, and $\eps^{\kappa}(1+\log\frac1\eps)^{3/2}\le C$ give
	\[
		\EE\bigl[(\fq^{\mathsf Q})^p\bigr]^{1/p}
		\ \le\ Cp^{\frac32}\eps^{\frac32+4\kappa}\bigl(1+\log\tfrac1\eps\bigr)^{\frac32}V_s(t)^{\frac32}
		\ \le\ C\,p^{\frac32}\,\eps^{3\kappa}\min\bigl\{1,(u\eps^{-2})^{\frac32}\bigr\}\ \le\ C\,p^{\frac32}\,u^\theta ,
	\]
	the last step by $\eps^{3\kappa}\le u^{\theta}$ if $u\ge\eps^2$ and $\eps^{3\kappa}(u\eps^{-2})^{3/2}\le u^{\theta}$ otherwise.
\end{proof}

\begin{proof}[Proof of Proposition~\ref{p:Mtorus}]
	Let $u\eqdef t-s$ and $\mathsf Q_n\eqdef n+[0,1)^3$, $n\in\ZZ^3$. The weight appears only in the sum over the
	cubes: given $p_0\ge2$ let $p\eqdef(6/\varsigma)\vee p_0$, so that $\sum_n\br{n-c}^{-\varsigma p}\le C$ uniformly in
	$c$, and for non-negative random variables $A_n$ with $\EE[A_n^p]^{1/p}\le A$ for every $n$
	\begin{equation}\label{e:cubesum}
		\EE\Bigl[\bigl(\sup_n\br{n-c}^{-\varsigma}A_n\bigr)^{p_0}\Bigr]^{1/p_0}
		\ \le\ \Bigl(\sum_n\br{n-c}^{-\varsigma p}\,\EE\bigl[A_n^p\bigr]\Bigr)^{1/p}\ \le\ C\,A .
	\end{equation}
	The moments of Lemmas~\ref{l:cube} and~\ref{l:cube3} grow like $p^{\bar k/2}\le C_{p_0}\varsigma^{-\bar k/2}$, which is
	the factor $\varsigma^{-\bar k/2}$ of \eqref{e:Mtorusmom}, and no power of $L$ appears.

	Fix $\tau\in\fT$ and $-1\le j\le j_\eps$. By \eqref{e:chaosgain}, $\delta_j\tau$ satisfies the hypotheses of
	Lemma~\ref{l:cube}\ref{i:block} with $\sigma_j\eqdef C2^{-j\alpha_\tau}(2^{2j}u\wedge1)^{\theta}$ and
	$\ell\eqdef u\wedge2^{-2j}$, so that, by \eqref{e:cubesum},
	\[
		\EE\Bigl[\sup_{r\in[s,t]}\bigl\|\mathsf w(\cdot-c)\,\delta_j\tau(r)\bigr\|_{L^\infty}^{p_0}\Bigr]^{1/p_0}
		\ \le\ C_{p_0}\varsigma^{-\bar k/2}(2+j)^{\bar k/2}\sigma_j .
	\]
	At the index $\alpha_\tau-4\theta$ the factor $2^{-4j\theta}$ absorbs $(2+j)^{\bar k/2}$: splitting the sum over $j$
	at $2^{2J}=u^{-1}$,
	\[
		\begin{aligned}
		\sum_j(2+j)^{\frac{\bar k}2}2^{j(\alpha_\tau-4\theta)}\sigma_j
		&\ \le\ Cu^\theta\sum_{j\le J}(2+j)^{\frac{\bar k}2}2^{-2j\theta}+Cu^{2\theta}(2+J)^{\frac{\bar k}2}\sum_{j>J}(1+j-J)^{\frac{\bar k}2}2^{-4(j-J)\theta}\\
		&\ \le\ Cu^\theta ,
		\end{aligned}
	\]
	which bounds the $p_0$-th moment of $[\tau]^{\mathsf w(\cdot-c)}_{\alpha_\tau-4\theta;[s,t]}$ by
	$C_{p_0}\varsigma^{-\bar k/2}u^\theta$. For the remaining two entries, \eqref{e:parsplit} at
	$\alpha\eqdef\frac12-3\kappa-4\theta$ and $\mathsf w(\cdot-c)\le C\br{n-c}^{-\varsigma}$ on $\mathsf Q_n$ give
	\[
		\dbr{\<30>_s}^{\mathsf w(\cdot-c)}_{\alpha;[s,t]}\ \le\ C\Bigl([\<30>_s]^{\mathsf w(\cdot-c)}_{\alpha;[s,t]}
		+\sup_n\br{n-c}^{-\varsigma}\fh^{\mathsf Q_n}\Bigr),
		\qquad
		\fq^{\mathsf w(\cdot-c)}_{s,t}\ \le\ C\sup_n\br{n-c}^{-\varsigma}\fq^{\mathsf Q_n} ,
	\]
	and Lemma~\ref{l:cube3} with \eqref{e:cubesum} bounds both suprema.
\end{proof}

\section{Coming down from infinity}\label{s:cdi}

The goal of this appendix is to prove Theorem~\ref{t:cdiw}, together with the two variants needed in
Section~\ref{s:speed}: with a bounded forcing (Proposition~\ref{p:cdiforce}), and localised to a set
$\mathsf R\subseteq\Lat$ near which the equation \eqref{e:veq} and a crude bound are known
(Proposition~\ref{p:cdibox}).

We follow the space-time localisation of Moinat and Weber \cite{MW20}. The term $-v^3$ gives a
comparison principle: on a parabolic cylinder a solution is bounded at a point at distance $d$ from the
boundary by $C(d^{-1}+(t-s)^{-\frac12})$, plus terms coming from the forcing, whatever its boundary values.
The rough terms are handled by expanding the solution around each space-time point $z$ in the trees, with
a remainder $U(z,\cdot)$ bounded by a Schauder estimate in its second variable, uniformly in $z$. The two are
combined at a single scale: if the solution has size $\mathsf m$ on a cylinder, the equation is mollified at
the scale $\mathsf m^{-1}$, at which the Laplacian and the cubic balance. The mollified solution satisfies the
comparison principle up to errors controlled by the expansion, so its size halves on a slightly smaller
cylinder, and iterating towards the centre gives the local bound, Theorem~\ref{t:cdilocal}. The noise enters
only through the local model, which is compared with the weighted model in Proposition~\ref{p:modelcompare}.

The main difference from \cite{MW20} is in the comparison principle. Indeed, in \cite[Lemma~2.7]{MW20} the
supersolution is infinite on the lateral boundary of the cylinder, so that it dominates every boundary value.
On the lattice a supersolution $\bar u$ infinite at a site has $\Delta_\eps\bar u$ infinite at the neighbouring
sites, where $(\d_t-\Delta_\eps)\bar u\ge-\bar u^3$ fails, and in fact no bound independent of the boundary
values holds: by the balance $\eps^{-2}u_{k-1}\approx u_k^3$ between the discrete Laplacian and the cubic, a
solution equal to $\mathsf M$ on a lattice plane is, at distance $k\eps$ from it,
\[
	u_k\ \approx\ \eps^{-1}(\eps\mathsf M)^{3^{-k}} ,
\]
unbounded as $\mathsf M\to\infty$ at every fixed distance. What survives is that a supersolution truncated at a
value $\mathsf m$ which already bounds the solution is still a supersolution, provided $\mathsf m\lesssim\eps^{-1}$
(Lemma~\ref{l:maxprinlocal}). The local argument therefore takes as an input a bound near the lateral
boundary, the crude bound of Lemma~\ref{l:crudew},
\[
	|v(r,x)|\ \le\ C\bigl(\mathsf K\vee \mathsf F^{\frac13}\bigr)\,\mathsf w_c(x)^{-1}\Bigl[(r-s)^{-\frac12}+\eps^{-\frac12-\bar\kappa}\Bigr] ,
\]
which follows from a comparison principle on the whole lattice, where there is no lateral boundary, and is
admissible as a boundary value since $\eps^{-\frac12-\bar\kappa}\ll\eps^{-1}$. The iteration only treats sizes
below a small multiple of $\eps^{-1}$, the mesh condition of Definition~\ref{d:admissible}. Where the solution is
larger, $\eps^{-1}$ is controlled by the solution and the crude bound concludes (Proposition~\ref{p:iterate}).

The other modifications do not affect the argument of \cite{MW20}. The mollifier of \cite{MW20} is replaced by a lattice kernel $\Psi^\eps_T$ with
the same semigroup and moment properties, whose derivatives are bounded only for $T\ge\bar\eps\eqdef C_0\eps$
(Lemma~\ref{l:kernelprops}). Hence the reconstruction stops at the scale $\bar\eps$ and leaves a residue there
(Theorem~\ref{t:recon}), and the Schauder estimate needs, at scales below $C_\flat\bar\eps$, a bound on the
unmollified equation (Lemma~\ref{l:schauder4}). The trees are started at time $s$ with time-dependent Wick
constants, which adds to the equation the scalars $\Theta^{(1)}_s$ and $\Theta^{(2)}_s$, of size $(t-s)^{-\frac12}$.
Everything else is the argument of \cite{MW20}, to which we refer at each point.

With $\kappa$ and $\theta$ of Assumption~\ref{a:param} we set
\begin{equation*}
	\bar\kappa\eqdef2\kappa,
	\qquad
	\alpha_\star\eqdef\tfrac32-5\bar\kappa\in(1,2),
	\qquad
	\mathsf p_1\eqdef\frac{2}{1-2\bar\kappa}=\frac{2}{1-4\kappa},
\end{equation*}
so that $\mathsf p=\mathsf p_1(\tfrac32+8\kappa)$ is \eqref{e:pcdi}. The exponent $\bar\kappa\ge\kappa+4\theta$ is the
$\varepsilon$ of \cite{MW20}. Constants are as in the Notation paragraph of Section~\ref{s:intro}, and moreover uniform in the centre $c$ of the
weight and in $\varsigma\in(0,\kappa]$. We write $\mathbb L$ for either of $\LatL$ and $\Lat$, and $|x|$ for the
supremum norm (of the torus on $\LatL$).

\subsection{The global crude bound}\label{ss:cdieq}

The method of \cite{MW20} is homogeneous for the equation with unit cubic coefficient, and the coupling
is a strength of the noise (\S\ref{ss:conventions}). We therefore rescale the unknown by $\lambda^{1/2}$ and
each tree \eqref{e:trees}, started at time $s$, by $\lambda^{1/2}$ per noise leg:
\begin{equation}\label{e:resctrees}
	\begin{gathered}
	\<1>^\lambda\eqdef\lambda^{\frac12}\<1>_s,\quad
	\<2>^\lambda\eqdef\lambda\<2>_s,\quad
	\<3>^\lambda\eqdef\lambda^{\frac32}\<3>_s,\quad
	\<20>^\lambda\eqdef\lambda\<20>_s,\quad
	\<30>^\lambda\eqdef\lambda^{\frac32}\<30>_s,\\
	b^\lambda\eqdef\lambda^2b_\eps,\qquad
	\beta^\lambda_s\eqdef\lambda^2\beta_s,\qquad
	\Theta^\lambda_s\eqdef\lambda\Theta^{(1)}_s,
	\end{gathered}
\end{equation}
so that $\Theta^{(2)}_s=9(b^\lambda-\beta^\lambda_s)$ by \eqref{e:Theta1def}, and set
\begin{equation}\label{e:vdef}
	v\ \eqdef\ \lambda^{\frac12}Y_s\ =\ \lambda^{\frac12}\bigl(\Xe-\<1>_s\bigr),
	\qquad\text{so that}\qquad
	\lambda^{\frac12}\zeta_s\ =\ v+\<30>^\lambda .
\end{equation}
Since the tilted dynamics of Section~\ref{s:speed} adds a bounded drift, we let $\Xe$ solve \eqref{e:SQ}
on $\LatL$, or \eqref{e:SQpair} on $\Lat$, with a term $\mathsf f\dif t$ added to the drift, $\mathsf f$ being continuous in
time at each site with
\begin{equation}\label{e:forcing}
	\|\mathsf f\|_{L^\infty((s,s+1]\times\mathbb L)}\ \le\ \mathsf F<\infty ,
\end{equation}
and $\mathsf f=0$ is the case of Theorem~\ref{t:cdiw}.

\begin{lem}\label{l:cdieq}
	On $(s,\infty)\times\mathbb L$ the function $v$ is continuously differentiable in time at
	each site and
	\begin{equation}\label{e:veq}
		\begin{aligned}
		\bigl(\d_t-\Delta_\eps\bigr)v\ =\ &-v^3-3\,\<1>^\lambda v^2-3\,\<2>^\lambda v-\<3>^\lambda
		-9\,b^\lambda\bigl(v+\<1>^\lambda\bigr)\\
		&+3\,\Theta^\lambda_s\bigl(v+\<1>^\lambda\bigr)-\mu\bigl(v+\<1>^\lambda\bigr)+\<1>^\lambda+\lambda^{\frac12}\mathsf f ,
		\end{aligned}
	\end{equation}
	with initial condition $v(s)=\lambda^{1/2}\Xe(s)$.
\end{lem}

\begin{proof}
	The noise cancels: by \eqref{e:trees}, $\d_t\<1>_s=\Delta_\eps\<1>_s-\<1>_s+\sqrt2\,\dot B$, so
	$\d_tY_s=\Delta_\eps Y_s-\lambda\Xe^3+3C_\eps\Xe-\mu\Xe+\<1>_s+\mathsf f$, an ordinary differential equation at
	each site with continuous coefficients. Inserting $\Xe=\<1>_s+Y_s$, $C_\eps=\lambda a_\eps-3\lambda^2b_\eps$,
	$\<1>_s^2=\<2>_s+\EE[\<1>_s^2]$, $\<1>_s^3=\<3>_s+3\EE[\<1>_s^2]\<1>_s$ and $\Theta^{(1)}_s=a_\eps-\EE[\<1>_s^2]$ gives
	$-\lambda\Xe^3+3C_\eps\Xe=-\lambda\<3>_s-3\lambda\<2>_sY_s-3\lambda\<1>_sY_s^2-\lambda Y_s^3+3\lambda\Theta^{(1)}_s\Xe-9\lambda^2b_\eps\Xe$.
	Multiply by $\lambda^{1/2}$.
\end{proof}

Equation \eqref{e:veq} is \cite[(2.20)]{MW20} plus the initial layer $3\Theta^\lambda_s(v+\<1>^\lambda)$, the
mass term, the source $\<1>^\lambda$, coming from the mass $1$ carried by $\lL$, and the forcing. The
initial-layer scalars are of size $\eps^{-1}$ and $\log\frac1\eps$ at $t=s$. The argument needs their
decay, $0\le\Theta^{(1)}_s(t),\Theta^{(2)}_s(t)\le C(t-s)^{-\frac12}$ for $t\in(s,s+1]$, which is \eqref{e:Rbound} and \eqref{e:theta2}--\eqref{e:theta2decay}.

At fixed mesh a negative Besov norm of a field controls its pointwise values, up to a negative
power of the mesh (first bound of \eqref{e:pointwise}). We write $\mathsf w_c\eqdef\mathsf w(\cdot-c)$, $c\in\RR^3$, $\varsigma\in(0,\kappa]$.
By \eqref{e:admissible}, $\mathsf w_c(y)\le2\mathsf w_c(x)$ if $|x-y|\le4$.

\begin{lem}\label{l:pointwise}
	Let $\alpha<0$, $\beta\in(0,1)$ and let $f$ be a field on $\mathbb L$. Then, uniformly in
	$\eps$, $L$, $c$ and $\varsigma\le\kappa$,
	\begin{equation}\label{e:pointwise}
		|f(x)|\ \le\ C_\alpha\,\eps^{\alpha}\,\mathsf w_c(x)^{-1}\,\|f\|_{\cC^{\alpha}(\mathsf w_c)},
		\quad
		|f(x)|+\sup_{0<|y-x|\le1}\frac{|f(x)-f(y)|}{|x-y|^\beta}\ \le\ C_\beta\,\mathsf w_c(x)^{-1}\|f\|_{\cC^\beta(\mathsf w_c)} .
	\end{equation}
	Consequently, with $\mathsf K\eqdef1\vee\fM^{L,c}_{s,t}$ and
	$\mathsf K_{x}\eqdef\mathsf w_c(x)^{-1}\mathsf K$, for every $r\in[s,t]$ and $x\in\mathbb L$,
	\begin{equation}\label{e:treesize}
		\eps^{\frac12+\bar\kappa}|\<1>^\lambda(r,x)|+\eps^{1+2\bar\kappa}|\<2>^\lambda(r,x)|
		+\eps^{\frac32+3\bar\kappa}|\<3>^\lambda(r,x)|+|\<20>^\lambda(r,x)|+|\<30>^\lambda(r,x)|
		\ \le\ C\,\mathsf K_x .
	\end{equation}
\end{lem}

\begin{proof}
	For the first bound sum $|\delta_jf(x)|\le2^{-j\alpha}\mathsf w_c(x)^{-1}\|f\|$ over $j\le j_\eps$,
	$2^{j_\eps}\asymp\eps^{-1}$. For the second, bound $|\delta_jf(x)-\delta_jf(y)|$ by
	$2\|\delta_jf\|_{L^\infty(B(x,1))}$ if $2^{-j}\le|x-y|$ and by $C|x-y|2^{j}\|\delta_jf\|_{L^\infty(B(x,3))}$
	otherwise ($2^{-j}\ge\eps$, \cite[\S3]{MP19}), and sum. For \eqref{e:treesize} apply the first bound to
	$\<1>_s$, $\<2>_s$ at the indices $-\tfrac12-\kappa-4\theta\ge-\tfrac12-\bar\kappa$, $-1-\kappa-4\theta\ge-1-2\bar\kappa$
	of \eqref{e:model}, the entry $\fq$ to $\<3>_s$, and the second bound to $\<20>_s$, $\<30>_s$.
\end{proof}

The first comparison principle is global: on the whole lattice, or on the torus, there is no lateral boundary on which a
supersolution has to dominate $u$, so it can be finite in space, a function of time plus a multiple of $\mathsf w_c^{-1}$.

\begin{lem}\label{l:maxpringlobal}
	Let $q\in(0,1]$, $s_0\ge0$, $t_1\in(s_0,s_0+1]$, let $G\ge1$ and $\bar\ell\ge0$ be constants, and
	let $u$ be a function on $[s_0,t_1]\times\mathbb L$, continuous on $[s_0,t_1]$ and continuously
	differentiable on $(s_0,t_1]$ at each site, of at most polynomial growth in space uniformly in
	time (a condition only on $\Lat$). Assume that at every $(t,x)\in(s_0,t_1]\times\mathbb L$
	with $u(t,x)\ge0$,
	\begin{equation}\label{e:maxglobalass}
		\bigl(\d_t-\Delta_\eps\bigr)u\ \le\ -\,q\,u^3+g+\ell\,u ,
		\qquad
		|g(t,x)|\le q\,G\,\mathsf w_c(x)^{-3},\qquad 0\le\ell(t,x)\le q\,\bar\ell .
	\end{equation}
	Then, for every $(t,x)\in(s_0,t_1]\times\mathbb L$,
	\begin{equation}\label{e:maxglobal}
		u(t,x)\ \le\ 2q^{-\frac12}\Bigl[(t-s_0)^{-\frac12}+2\,G^{\frac13}\,\mathsf w_c(x)^{-1}+\bar\ell^{\frac12}\Bigr] .
	\end{equation}
	If moreover $u(s_0,x)\le2q^{-\frac12}[2G^{\frac13}\mathsf w_c(x)^{-1}+\bar\ell^{\frac12}]$ for every $x\in\mathbb L$, then
	\eqref{e:maxglobal} holds on $[s_0,t_1]\times\mathbb L$ without the term $(t-s_0)^{-\frac12}$. If the same holds for
	$-u$, the bounds hold for $|u|$.
\end{lem}

\begin{proof}
	Let $\sigma\eqdef t-s_0$, $\omega\eqdef\mathsf w_c^{-1}=\br{\cdot-c}^{\varsigma}$ and
	\[
		h\ \eqdef\ 2q^{-\frac12}\varphi,\qquad \varphi\ \eqdef\ \sigma^{-\frac12}+2G^{\frac13}\omega+\bar\ell^{\frac12} .
	\]
	The second derivatives of $\omega$ are at most $C\varsigma\br{x-c}^{\varsigma-2}\le\omega$, so $|\Delta_\eps\omega|\le3\omega$, and,
	the summands of $\varphi$ being non-negative and $G,\omega\ge1$,
	\[
		qh^3\ =\ 8q^{-\frac12}\varphi^3\ \ge\ 8q^{-\frac12}\bigl(\sigma^{-\frac32}+2G\omega^3+6G^{\frac13}\omega+\bar\ell^{\frac32}\bigr) .
	\]
	This dominates $|\d_th|=q^{-\frac12}\sigma^{-\frac32}$, $|\Delta_\eps h|\le12q^{-\frac12}G^{\frac13}\omega$, $|g|\le qG\omega^3$ and
	$\ell h\le q^{\frac12}(\tfrac43\bar\ell^{\frac32}+\tfrac23\varphi^3)$, so $h$ is a supersolution of \eqref{e:maxglobalass}.
	On $\Lat$, if $|u|\le C_u\br x^{2N}$, let $\Phi_\eta\eqdef\eta\br x^{2N+2}+\gamma_\eta$ with
	$\gamma_\eta\eqdef(C_Nq^{-2}\eta^{6/(4N+6)})^{1/3}\to0$, for which $-\Delta_\eps\Phi_\eta+q\Phi_\eta^3\ge0$ by
	$|\Delta_\eps\br x^{2N+2}|\le C_N\br x^{2N}$. As $(h+\Phi_\eta)^3\ge h^3+\Phi_\eta^3+3h^2\Phi_\eta$ and $3qh^2\ge12\bar\ell\ge\ell$,
	$H_\eta\eqdef h+\Phi_\eta$ is again a supersolution ($H_\eta\eqdef h$ on $\LatL$). Since $H_\eta\to\infty$ as $\sigma\downarrow0$ and
	$u-H_\eta\to-\infty$ as $|x|\to\infty$, a positive supremum of $u-H_\eta$ is attained at some $z_0$ with $t_0>s_0$, where
	$u>H_\eta>0$ and
	\[
		0\ \le\ \bigl(\d_t-\Delta_\eps\bigr)(u-H_\eta)(z_0)\ \le\ -q\bigl(u^3-H_\eta^3\bigr)+\ell\,(u-H_\eta)
		\ \le\ \bigl((u-H_\eta)(\ell-3qH_\eta^2)\bigr)(z_0)\ <\ 0 .
	\]
	Hence $u\le H_\eta$, and $\eta\downarrow0$ gives \eqref{e:maxglobal}. Without the term $\sigma^{-\frac12}$ the function $h$ is
	still a supersolution, and the assumption at time $s_0$ replaces the blow-up of $H_\eta$ as $\sigma\downarrow0$.
\end{proof}

Applied to \eqref{e:veq}, Lemma~\ref{l:maxpringlobal} gives the following bounds. The second one, for a solution
started later than its trees, is used in Lemma~\ref{l:shorttime}.

\begin{lem}\label{l:crudew}
	Let $v$ be as in Lemma~\ref{l:cdieq}, on $\LatL$ or, with an initial condition in the state space of
	Theorem~\ref{t:latfullspace}, on $\Lat$. Then, with $\mathsf K$ as in
	Lemma~\ref{l:pointwise}, for every $(r,x)\in(s,t]\times\mathbb L$,
	\begin{equation*}
		|v(r,x)|\ \le\ C\,\bigl(\mathsf K\vee \mathsf F^{\frac13}\bigr)\,\mathsf w_c(x)^{-1}
		\Bigl[(r-s)^{-\frac12}+\eps^{-\frac12-\bar\kappa}\Bigr] .
	\end{equation*}
	If instead $\Xe$ is started at a time $s_1\in(s,t)$, while the trees are still started at time $s$, from an initial condition with
	$|\Xe(s_1,x)|\le\mathsf A\,\mathsf w_c(x)^{-1}\eps^{-\frac12-\bar\kappa}$ for every $x\in\mathbb L$ and some
	$\mathsf A\ge1$, then for every $(r,x)\in[s_1,t]\times\mathbb L$,
	\begin{equation*}
		|v(r,x)|\ \le\ C\,\bigl(\mathsf K\vee\mathsf A\vee \mathsf F^{\frac13}\bigr)\,\mathsf w_c(x)^{-1}\,\eps^{-\frac12-\bar\kappa} .
	\end{equation*}
\end{lem}

\begin{proof}
	At fixed $\eps$, $v$ grows at most polynomially in space, uniformly on $[s,t]$: on $\Lat$ because $\Xe$
	does (Lemma~\ref{l:fullwp}) and $\<1>_s$ grows slower than any power by \eqref{e:Anu}. Where $v\ge0$, the bounds
	$3|\<1>^\lambda|v^2\le\tfrac14v^3+C|\<1>^\lambda|^3$ and $3|\<2>^\lambda|v\le\tfrac14v^3+C|\<2>^\lambda|^{3/2}$
	turn \eqref{e:veq} into \eqref{e:maxglobalass} with $q=\tfrac12$, $\ell\eqdef3\Theta^\lambda_s+|\mu|$ and
	\begin{equ}
		|g|\le C\Bigl(|\<1>^\lambda|^3+|\<2>^\lambda|^{\frac32}+|\<3>^\lambda|
		+\bigl(1+b^\lambda+\Theta^\lambda_s+|\mu|\bigr)|\<1>^\lambda|+\mathsf F\Bigr)
		\le C\bigl(\mathsf K^3\eps^{-\frac32-3\bar\kappa}+\mathsf F\bigr)\mathsf w_c(x)^{-3},
	\end{equ}
	by \eqref{e:treesize}, $0\le\Theta^\lambda_s\le\lambda a_\eps\le C\eps^{-1}$ and $0\le b^\lambda\le C\log\tfrac2\eps$
	(\eqref{e:aeps}, \eqref{e:beps}), so $\bar\ell\le C\eps^{-1}$. The same holds for $-v$, and
	Lemma~\ref{l:maxpringlobal} with $s_0=s$ and $G=C(\mathsf K^3\eps^{-\frac32-3\bar\kappa}+\mathsf F)$ gives
	$|v|\le C[(r-s)^{-\frac12}+(\mathsf K\eps^{-\frac12-\bar\kappa}+\mathsf F^{\frac13})\mathsf w_c(x)^{-1}+\eps^{-\frac12}]$.

	In the second case $v$ solves \eqref{e:veq} on $(s_1,\infty)$, and $|v(s_1,x)|\le C(\mathsf A\vee\mathsf K)\mathsf w_c(x)^{-1}\eps^{-\frac12-\bar\kappa}$
	by \eqref{e:treesize}, which is the additional assumption of Lemma~\ref{l:maxpringlobal} at $s_0=s_1$, with
	$G=C((\mathsf A\vee\mathsf K)^3\eps^{-\frac32-3\bar\kappa}+\mathsf F)$.
\end{proof}

\subsection{The model on a cylinder}\label{ss:parsem}

From now on every field lives on $\Lat$: a field on $\LatL$ is identified with its $L$-periodic lift, \eqref{e:veq}
holds for the lifts, and their weighted norms are those of the paper, so the local argument does not
depend on $L$.

The space-time lattice carries the measure and the parabolic distance
\begin{equation*}
	\int f(z)\dif z\ \eqdef\ \int_\RR\eps^3\!\!\sum_{x\in\Lat}\!f(t,x)\,\dif t ,
	\qquad
	d(z,\bar z)\ \eqdef\ \max\bigl\{\sqrt{|t-\bar t|},\,|x-\bar x|\bigr\},
\end{equation*}
for $z=(t,x)$, $\bar z=(\bar t,\bar x)$, and convolutions are taken with respect to it. The past ball is
$B(z,R)\eqdef\{\bar z:d(z,\bar z)<R,\ \bar t<t\}$. A seminorm on $B(z,R)$ is taken on $B(z,R)\cup\{z\}$. The
local argument runs on the cylinders
\begin{equation}\label{e:cylinder}
	D\ \eqdef\ \bigl\{(t,x):\ s<t\le s+\tau_0,\ x\in\Lat,\ |x-x_0|<\rho_0\bigr\},
	\qquad x_0\in\Lat,\ \tau_0\in(0,1],\ \rho_0\in(0,2] ,
\end{equation}
with $d(z,\d D)\eqdef\min\{\sqrt{t-s},\rho_0-|x-x_0|\}$. We write $D_r\eqdef\{z\in D:d(z,\d D)>r\}$ and, as
in \cite{MW20}, $\Dom_d\eqdef\{z\in\Dom:B(z,d)\subseteq\Dom\}$ for $\Dom\subseteq D$, so that
$(D_r)_d\supseteq D_{r+d}$. We also write $\|f\|_{\Dom}\eqdef\sup_\Dom|f|$ and
$\|F\|_{\Dom,r}\eqdef\sup\{|F(z,\bar z)|:z,\bar z\in\Dom,\ d(z,\bar z)\le r\}$.

Fix a smooth $\varphi:\RR\times\RR^3\to[0,1]$, supported in the closed past unit ball,
even in space, with $\int\varphi=1$ and $\bar\varphi(0)>0$, where $\bar\varphi(x)\eqdef\int\varphi(t,x)\dif t$. Let
$\varphi_r(t,x)\eqdef r^{-5}\varphi(t/r^2,x/r)$. The lattice kernels are the renormalised restrictions and
their dyadic products,
\begin{equation}\label{e:Psieps}
	\varphi^\eps_r\ \eqdef\ \frac{\varphi_r|_{\RR\times\Lat}}{\int\varphi_r(z)\dif z},
	\qquad
	\Psi^\eps_{T,n}\eqdef\varphi^\eps_{T2^{-1}}*\dots*\varphi^\eps_{T2^{-n}},
	\qquad
	\Psi^\eps_{T}\eqdef\lim_{n\to\infty}\Psi^\eps_{T,n},
\end{equation}
with $\Psi^\eps_{T,0}\eqdef\delta_0$ and $\int\varphi_r\ge\eps^3r^{-3}\bar\varphi(0)>0$. We write $f_{T,n}$ and $f_T$ for the
convolutions of $f$ with $\Psi^\eps_{T,n}$ and $\Psi^\eps_T$.

\begin{lem}\label{l:kernelprops}
	For every $T\in(0,1]$ and $n\ge0$ the limit in \eqref{e:Psieps} exists, and:
	\begin{enumerate}[label=\textup{(\roman*)},leftmargin=2.4em,itemsep=1pt]
		\item\label{i:kprob} $\Psi^\eps_{T,n}$ and $\Psi^\eps_T$ are probability densities, even in space and
		supported in $\overline{B(0,T)}$.
		\item\label{i:ksemi} $f_{T,n+m}=(f_{T2^{-n},m})_{T,n}$ and $f_T=(f_{T2^{-n}})_{T,n}$ for all $n,m\ge0$,
		with no restriction relating $T$, $n$ and $\eps$.
		\item\label{i:kmom} For $\alpha\ge0$, $\int\Psi^\eps_{T}(z-\bar z)d(z,\bar z)^\alpha\dif\bar z\le T^\alpha$ and
		$\int\Psi^\eps_{T}(z-\bar z)\,\nu\cdot(\bar x-x)\dif\bar z=0$ for $\nu\in\RR^3$, and likewise for $\Psi^\eps_{T,n}$.
		\item\label{i:kcomm} Convolution with $\Psi^\eps_{T,n}$ commutes with $\d_t$ and the
		discrete gradients.
		\item\label{i:kder} There is $\bar\eps\eqdef C_0\eps$, $C_0=C_0(\varphi)\ge8$, such that for $T\ge\bar\eps$,
		$m\le5$ and $\nabla^m_\eps$ any product of $m$ discrete gradients, $\int|\nabla^m_\eps\Psi^\eps_{T}|\le CT^{-m}$,
		$\int|\d_t\Psi^\eps_{T}|\le CT^{-2}$ and $\sup_{t}\eps^3\sum_x|\nabla^m_\eps\Psi^\eps_T(t,x)|\le CT^{-2-m}$.
		\item\label{i:kmarg} For every $T>0$, $\sup_t\eps^3\sum_x\Psi^\eps_T(t,x)\le C\,T^{-2}$.
	\end{enumerate}
\end{lem}

\begin{proof}
	Convolution preserves unit mass and evenness and adds supports, and $\sum_{j\ge1}T2^{-j}=T$. Writing
	$\Psi^\eps_{T,n}=\varphi^\eps_{T/2}*\mu_n$, the measures $\mu_n$ are Cauchy in the Wasserstein distance, so the limit exists.
	This gives \ref{i:kprob}, and \ref{i:ksemi}--\ref{i:kcomm} follow by associativity. Items \ref{i:kder} and \ref{i:kmarg}
	reduce to $\varphi^\eps_r$, $r=T/2$. The normalisation $\int\varphi_r=\mathsf h^3\sum_{y\in\mathsf h\ZZ^3}\bar\varphi(y)$,
	$\mathsf h\eqdef\eps/r$, is a Riemann sum for $\int\bar\varphi=1$, hence lies in $[\tfrac12,2]$ for $r\ge\bar\eps/2$ if $C_0$ is large and
	is bounded below by a constant for $r\ge\eps$, and the derivative bounds are those of $\varphi_r$. If $r<\eps$, only $x=0$
	contributes, $\int\varphi_r=\eps^3r^{-3}\bar\varphi(0)$ and $\eps^3\varphi^\eps_r(t,0)=r^{-2}\varphi(t/r^2,0)/\bar\varphi(0)$.
\end{proof}

Only \ref{i:kder} requires $T\ge\bar\eps$. Item \ref{i:kmarg} allows testing functions of time which are singular at
the initial time $s$: if $0\le\vartheta(u)\le C_\vartheta(u-s)^{-1/2}$ and $T^2\le t-s$, then, $\Psi^\eps_T$ living on times
in $(-T^2,0]$,
\begin{equation}\label{e:Thetaavg}
	\int\Psi^\eps_T(z-\bar z)\,\vartheta(\bar t)\dif\bar z
	\ \le\ CT^{-2}\!\int_{t-T^2}^t\!\vartheta(u)\dif u
	\ \le\ 2CC_\vartheta(t-s)^{-\frac12} ,
\end{equation}
by $\sqrt a-\sqrt{a-b}\le b/\sqrt a$.
Hence, by \eqref{e:Rbound} and \eqref{e:theta2}--\eqref{e:theta2decay}, $\varpi_s\eqdef\Theta^\lambda_s+\Theta^{(2)}_s$ satisfies, for every cylinder $D$
starting at time $s$, for all $z\in D$ and $T\le d(z,\d D)\le\sqrt{t-s}$,
\begin{equation}\label{e:Sigmamoll}
	0\ \le\ \varpi_s(t)\ \le\ C\,d(z,\d D)^{-1},
	\qquad
	0\ \le\ (\varpi_s)_T(z)\ \le\ C\,d(z,\d D)^{-1} .
\end{equation}

For $\Dom\subseteq D$, $u$ on $\Dom$ and $\alpha\in(0,1)$, $U$ on $\Dom\times\Dom$ with $U(z,z)=0$
and $\alpha\in(1,2)$, and a space-time field $\tau$ and $\alpha<0$,
\begin{equation}\label{e:holderlow}
\begin{aligned}
	\dbr{u}_{\alpha;\Dom,r}\ &\eqdef\ \sup_{\substack{z\ne\bar z\in\Dom\\ d(z,\bar z)\le r}}\,
	\frac{|u(z)-u(\bar z)|}{d(z,\bar z)^\alpha} ,\\
	\dbr{U}_{\alpha;\Dom,r}\ &\eqdef\ \sup_{z\in\Dom}\ \inf_{\nu\in\RR^3}\ \sup_{\substack{\bar z\in\Dom\setminus\{z\}\\ d(z,\bar z)\le r}}\,
	\frac{\bigl|U(z,\bar z)-\nu\cdot(\bar x-x)\bigr|}{d(z,\bar z)^\alpha} ,
\end{aligned}
\end{equation}
\begin{equation}\label{e:negsem}
	\dbr{\tau}_{\alpha;\Dom}\ \eqdef\ \sup_{z\in\Dom}\ \sup_{0<T\le1\wedge d(z,\d D)}
	T^{-\alpha}\,\bigl|\tau_T(z)\bigr| ,
\end{equation}
with $\dbr{\cdot}_{\alpha;\Dom}\eqdef\dbr{\cdot}_{\alpha;\Dom,\infty}$. As in \cite{MW20}, a measurable near-minimiser
$\nu:\Dom\to\RR^3$ of the infimum in \eqref{e:holderlow} is fixed and called the coefficient of $U$. For the unknown and the objects built from it we use in
\eqref{e:holderlow} the truncated distance $d_\eps(z,\bar z)\eqdef d(z,\bar z)\vee\bar\eps$ in the
denominators, so these seminorms make no claim below the mesh. The seminorms of the model are not
truncated, and \eqref{e:negsem} runs over all scales. By Lemma~\ref{l:kernelprops}\ref{i:kmom}, for
$B(z,T)\subseteq\Dom$,
\begin{equation}\label{e:molerr}
	\bigl|u_T(z)-u(z)\bigr|\le(T\vee\bar\eps)^\alpha\dbr{u}_{\alpha;B(z,T),T},
	\qquad
	\bigl|\bigl(U(z,\cdot)\bigr)_T(z)\bigr|\le(T\vee\bar\eps)^\alpha\dbr{U}_{\alpha;B(z,T)} .
\end{equation}
The local argument bounds H\"older seminorms on cylinders around each point, while \eqref{e:cdiw} is a weighted Besov
bound; the next lemma, used at the very end, converts the former into the latter.

\begin{lem}\label{l:localbesov}
	Let $\beta\in(0,1)$, $k\le\mathsf P_\ast$ and let $f$ be a field on $\Lat$. Define
	\begin{equ}
		S\ \eqdef\ \sup_{x_0\in\Lat}\ \mathsf w_c(x_0)^{k}\Bigl(\sup_{|x-x_0|\le1}|f(x)|
		+\sup_{\substack{x\ne y\\ |x-x_0|,|y-x_0|\le1}}\frac{|f(x)-f(y)|}{|x-y|^\beta}\Bigr) .
	\end{equ}
	Then $\|f\|_{\cC^\beta(\mathsf w_c^k)}\le C\,S$, uniformly in $\eps$, $c$ and $\varsigma\le\kappa$.
\end{lem}

\begin{proof}
	By \cite[\S2]{MP19} the kernel $K_j$ of $\delta_j$ satisfies $|K_j(y)|\le C_N2^{3j}(1+2^j|y|)^{-N}$ uniformly
	in $j\le j_\eps$ and $\eps$, and $\eps^3\sum_yK_j(y)=0$ for $j\ge0$. For $j\ge0$ write
	$\delta_jf(x)=\eps^3\sum_yK_j(x-y)(f(y)-f(x))$, and bound $|f(y)-f(x)|$ by $S\mathsf w_c(x)^{-k}|x-y|^\beta$ if
	$|y-x|\le1$ and by $CS\mathsf w_c(x)^{-k}\br{x-y}^{\kappa}$ otherwise, by \eqref{e:admissible} and
	$k\varsigma\le\kappa$ \eqref{e:Pstar}. Since $\beta,\kappa<1$, any $N>4$ makes both sums over $y$ at most $C2^{-j\beta}$, and with $N=5$
	this gives $\mathsf w_c(x)^k|\delta_jf(x)|\le CS2^{-j\beta}$.
	For $j=-1$ the same computation without the subtraction gives $CS$.
\end{proof}

The trees are tested against kernels at a scale $T$ above the mesh, and such a test is bounded by the negative
Besov norm.

\begin{lem}\label{l:kerneltest}
	Let $\gamma'\in(-5,0)$, $T\in(0,1]$, $\mathsf N\ge1$, and let $k$ be a kernel on $\Lat$ supported in $\{|y|\le T\}$ with
	$\|\nabla^m_\eps k\|_{L^1}\le\mathsf NT^{-m}$ for $m\le5$. Then for every field $f$ on $\Lat$ and every $x\in\Lat$
	\begin{equation}\label{e:kerneltest}
		|k*f(x)|\ \le\ C\,\mathsf N\,T^{\gamma'}\,\mathsf w_c(x)^{-1}\,\|f\|_{\cC^{\gamma'}(\mathsf w_c)} .
	\end{equation}
\end{lem}

\begin{proof}
	We write $k*f=\sum_{j\le j_\eps}k*\delta_jf$. Since $\mathsf w_c(x-y)^{-1}\le2\mathsf w_c(x)^{-1}$ for $|y|\le1$ by
	\eqref{e:admissible}, for $2^{-j}\ge T$
	\[
		|k*\delta_jf(x)|\ \le\ \|k\|_{L^1}\sup_{|y|\le T}|\delta_jf(x-y)|\ \le\ 2\mathsf N\,2^{-j\gamma'}\,\mathsf w_c(x)^{-1}\|f\|_{\cC^{\gamma'}(\mathsf w_c)} .
	\]
	For $2^{-j}<T$, hence $j\ge0$, the symbol of $\delta_j$ vanishes near the origin, and summation by parts moves five
	difference quotients from $\delta_jf$ onto $k$, with a factor $C2^{-5j}$ by the bounds \cite[(27)]{MP19} on the kernels
	of the blocks, whose tails absorb the weight by \eqref{e:admissible}:
	\[
		|k*\delta_jf(x)|\ \le\ C\mathsf N\,T^{-5}\,2^{-j(5+\gamma')}\,\mathsf w_c(x)^{-1}\|f\|_{\cC^{\gamma'}(\mathsf w_c)} .
	\]
	Since $\gamma'<0<5+\gamma'$, both sums over $j$ are dominated by $2^{-j}\asymp T$, which gives \eqref{e:kerneltest}.
\end{proof}

As in \cite{MW20}, the trees are tested against $\Psi^\eps_T$ at a space-time base
point. The list is the same as in \cite[(2.16)--(2.19)]{MW20}. It contains also
three recentred products $\<31>$, $\<22>$, $\<32>$,
whose subtractions are the renormalisations of the model. Here $\beta^\lambda_s=\lambda^2\beta_s$ is the mean of $\<20>^\lambda\odot\<2>^\lambda$,
and $\<30>^\lambda\odot\<2>^\lambda-3b^\lambda\<1>^\lambda=\lambda^{\frac52}(\rTs+\mathsf r_s)$, where by \eqref{e:T6} $\rTs$ is
$\<2>_s\odot\<30>_s$ minus its first-chaos part and $\mathsf r_s$ is that part minus $3b_\eps\<1>_s$. The list contains
moreover the pairing $X\<2>$ of $\<2>^\lambda$ with the linear polynomial, and the test of $\<1>^\lambda$ against $\Theta^\lambda_s$, which does
not commute with the mollification.

\begin{defn}\label{d:parmodel}
	For $\Dom\subseteq D$ let $\mathbb M_\Dom$ be the maximum of the following quantities,
	with the suprema in the recentred entries running over $z=(t,x)\in\Dom$ and
	$0<T\le1\wedge d(z,\d D)$:
	\begin{equation}\label{e:parmodel}
		\begin{gathered}
		\dbr{\<1>^\lambda}_{-\frac12-\bar\kappa;\Dom},\quad
		\dbr{\<2>^\lambda}_{-1-2\bar\kappa;\Dom},\quad
		\dbr{\<3>^\lambda}_{-\frac32-3\bar\kappa;\Dom},\quad
		\dbr{\<20>^\lambda}_{1-2\bar\kappa;\Dom}\vee\|\<20>^\lambda\|_{\Dom},\quad
		\dbr{\<30>^\lambda}_{\frac12-3\bar\kappa;\Dom}\vee\|\<30>^\lambda\|_{\Dom},\\
		\dbr{X\<2>}_{-2\bar\kappa;\Dom}\eqdef\sup_{z,T}T^{2\bar\kappa}
		\Bigl|\int\Psi^\eps_T(z-\bar z)\,(\bar x-x)\,\<2>^\lambda(\bar z)\dif\bar z\Bigr|,\\
		\dbr{\<31>}_{-4\bar\kappa;\Dom}\eqdef\sup_{z,T}T^{4\bar\kappa}
		\Bigl|\int\Psi^\eps_T(z-\bar z)\bigl(\<30>^\lambda(\bar z)-\<30>^\lambda(z)\bigr)\<1>^\lambda(\bar z)\dif\bar z\Bigr|,\\
		\dbr{\<22>}_{-4\bar\kappa;\Dom}\eqdef\sup_{z,T}T^{4\bar\kappa}
		\Bigl|\int\Psi^\eps_T(z-\bar z)\Bigl[\bigl(\<20>^\lambda(\bar z)-\<20>^\lambda(z)\bigr)\<2>^\lambda(\bar z)-\beta^\lambda_s(\bar t)\Bigr]\dif\bar z\Bigr|,\\
		\dbr{\<32>}_{-\frac12-5\bar\kappa;\Dom}\eqdef\sup_{z,T}T^{\frac12+5\bar\kappa}
		\Bigl|\int\Psi^\eps_T(z-\bar z)\Bigl[\bigl(\<30>^\lambda(\bar z)-\<30>^\lambda(z)\bigr)\<2>^\lambda(\bar z)-3b^\lambda\<1>^\lambda(\bar z)\Bigr]\dif\bar z\Bigr| ,\\
		\dbr{\Theta\<1>}_{-\frac12-\bar\kappa;\Dom}\eqdef\sup_{z,T}d(z,\d D)\,T^{\frac12+\bar\kappa}
		\bigl|\bigl(\Theta^\lambda_s\<1>^\lambda\bigr)_T(z)\bigr| ,
		\end{gathered}
	\end{equation}
	the entries of the first line being the (untruncated) seminorms \eqref{e:negsem} and
	\eqref{e:holderlow}. We write $\mathfrak L$ for the list of these ten objects and $(\gamma_\tau,n_\tau)$ for the
	homogeneity and the number of noises of $\tau\in\mathfrak L$, namely, in the order of \eqref{e:parmodel},
	$(-\tfrac12-\bar\kappa,1)$, $(-1-2\bar\kappa,2)$, $(-\tfrac32-3\bar\kappa,3)$, $(1-2\bar\kappa,2)$,
	$(\tfrac12-3\bar\kappa,3)$, $(-2\bar\kappa,2)$, $(-4\bar\kappa,4)$, $(-4\bar\kappa,4)$, $(-\tfrac12-5\bar\kappa,5)$,
	$(-\tfrac12-\bar\kappa,1)$.
\end{defn}

The only probabilistic input of this appendix is the following pathwise comparison: on a cylinder of size
one around $x_0$ the local model is controlled by the weighted model divided by the weight at $x_0$.

\begin{prop}\label{p:modelcompare}
	Let $s\ge0$, $t\in(s,s+1]$, $x_0\in\Lat$, $c\in\RR^3$ the centre of the weight $\mathsf w_c=\mathsf w(\cdot-c)$, and let
	$D$ be a cylinder \eqref{e:cylinder} with
	$s+\tau_0\le t$ and $\rho_0\le2$. With $\mathsf K_{x_0}\eqdef\mathsf w_c(x_0)^{-1}\bigl(1\vee\fM^{L,c}_{s,t}\bigr)$,
	\begin{equation*}
		\dbr{\tau}_{\gamma_\tau;D}\ \le\ C\,\mathsf K_{x_0}^{\,n_\tau\wedge2}\ \le\ C\,\mathsf K_{x_0}^{\,n_\tau}
		\qquad(\tau\in\mathfrak L),
		\qquad\text{in particular}\qquad
		\max_{\tau\in\mathfrak L}\dbr{\tau}^{\frac1{n_\tau(\frac12-\bar\kappa)}}_{\gamma_\tau;D}
		\ \le\ C\,\mathsf K_{x_0}^{\,\mathsf p_1},
	\end{equation*}
	uniformly in $\eps$, $L\in2\NN\cup\{\infty\}$, $s$, $c$ and $\varsigma\in(0,\kappa]$.
\end{prop}

\begin{proof}
	The tests at $z\in D$, $T\le1$, involve the trees only on the $4$-neighbourhood of $x_0$, where the weight varies by
	at most a factor $2$. The Littlewood-Paley blocks are not localised, but their kernels decay faster than any power,
	which turns the growth of $\mathsf w_c^{-1}$ away from $x_0$ into a constant, as in the proof of Lemma~\ref{l:localbesov}.
	Below the scale $\bar\eps$ every entry is bounded pointwise by \eqref{e:treesize}, the negative powers of the mesh being
	powers of $T$. Above $\bar\eps$ the tests of the trees are bounded by their weighted Besov norms through
	\eqref{e:kerneltest}, and the recentred products reduce to the resonant products of the model through \eqref{e:localis}.

	The parabolic H\"older seminorm of $\<30>_s$ is an entry of the
	model, of index $\tfrac12-3\kappa-4\theta\ge\tfrac12-3\bar\kappa$. The spatial increments of $\<20>^\lambda$ are
	bounded by \eqref{e:pointwise}. For the time increments write
	$\<20>_s(r)-\<20>_s(r')=(\pP_{r-r'}-\id)\<20>_s(r')+\int_{r'}^{r}\pP_{r-u}\<2>_s(u)\dif u$, bound both terms in
	$\cC^{\kappa}(\mathsf w_c)$ by $C\mathsf K(r-r')^{\frac12-\frac32\kappa-2\theta}$ with the weighted \ref{t:schauder}
	(Lemma~\ref{l:wtoolbox}), and \eqref{e:pointwise}.

	Let $T\le\bar\eps$. As $\eps^{-1}\le C_0T^{-1}$,
	\eqref{e:treesize} bounds $|\<1>^\lambda_T|$, $|\<2>^\lambda_T|$, $|\<3>^\lambda_T|$ and
	the test in $X\<2>$ by $C\mathsf K_{x_0}T^{\gamma_\tau}$. In the recentred products we
	bound the integrand pointwise with the H\"older bound on $\<30>^\lambda$, e.g.\
	$|(\<30>^\lambda(\bar z)-\<30>^\lambda(z))\<2>^\lambda(\bar z)|\le C\mathsf K_{x_0}^2T^{\frac12-3\bar\kappa}\eps^{-1-2\bar\kappa}\le
	C\mathsf K_{x_0}^2T^{-\frac12-5\bar\kappa}$, and $0\le\beta^\lambda_s\le b^\lambda\le C\log\tfrac2\eps\le CT^{-4\bar\kappa}$.

	Let $T\ge\bar\eps$ and $g\in\{\<1>^\lambda,\<2>^\lambda\}$,
	bounded in $\cC^{\gamma'}(\mathsf w_c)$ by $C\mathsf K$ at $\gamma'=-\tfrac12-\kappa-4\theta$, resp.\ $-1-\kappa-4\theta$.
	Writing $g_T(z)=\int\dif\bar t\,(k_{\bar t}*g(\bar t))(x)$ with $k_{\bar t}\eqdef\Psi^\eps_T(t-\bar t,\cdot)$, by
	\ref{i:kder} it suffices that a spatial kernel $k$ supported in $\{|y|\le T\}$ with
	$\|\nabla^m_\eps k\|_{L^1}\le\mathsf NT^{-m}$, $m\le5$, satisfies \eqref{e:kerneltest}, which is
	Lemma~\ref{l:kerneltest}. The kernel $(\bar x-x)\Psi^\eps_T(z-\bar z)$ is $T$ times a kernel with the same bounds, thus $\dbr{X\<2>}\le C\mathsf K_{x_0}$.
	No fixed-time norm of $\<3>_s$ is bounded uniformly in $\eps$. Instead, by $\lL\<30>^\lambda=\<3>^\lambda$ and
	\ref{i:kcomm}, $\<3>^\lambda_T=(\d_t\Psi^\eps_T)*\<30>^\lambda-(\Delta_\eps\Psi^\eps_T)*\<30>^\lambda+\<30>^\lambda_T$, both
	kernels have zero mean, so the convolutions may be recentred at $z$, and \ref{i:kder} with the H\"older bound on $\<30>^\lambda$ gives
	$|\<3>^\lambda_T|\le C\mathsf K_{x_0}T^{-\frac32-3\bar\kappa}$.

	If $\sup_r\|\sigma(r)\|_{\cC^{a}(\mathsf w_c)}\le\mathsf K$,
	$a<0$, and $\dbr{f}_{b}\vee\|f\|\le C\mathsf K_{x_0}$ near $D$, $b\in(0,1)$, $a+b<0$, then for $z\in D$ and
	$\bar\eps\le T\le1\wedge d(z,\d D)$
	\begin{equation}\label{e:localis}
		\Bigl|\int\Psi^\eps_T(z-\bar z)\bigl(f(\bar z)-f(z)\bigr)\sigma(\bar z)\dif\bar z
		-\bigl(f\odot\sigma\bigr)_T(z)\Bigr|\ \le\ C\,\mathsf K_{x_0}^2\,T^{a+b} .
	\end{equation}
	At each time, Bony's decomposition writes the difference of the integrands as
	$(f-f(z))\prec\sigma+\sigma\prec(f-f(z))-f(z)\odot\sigma$. The last term involves only $\delta_{-1}\sigma$,
	$\delta_0\sigma$. The second lies in $\cC^{a+b}(\mathsf w_c^2)$ by \ref{t:bony}, and \eqref{e:kerneltest} bounds its test. In the
	first, the block $j$ contributes as in the proof of Lemma~\ref{l:kerneltest} at most
	$C\min\{1,(T2^j)^{-5}\}2^{-ja}\mathsf K_{x_0}\cdot\mathsf K_{x_0}(T^b+2^{-jb})$, and $a+b<0$. We apply \eqref{e:localis} to
	$(\<30>^\lambda,\<1>^\lambda)$, $(\<20>^\lambda,\<2>^\lambda)$, $(\<30>^\lambda,\<2>^\lambda)$, with $a+b=-7\kappa-4\theta$,
	$-5\kappa-4\theta$, $-\tfrac12-7\kappa-4\theta$, where $\<30>^\lambda\odot\<1>^\lambda=\lambda^2\<1>_s\odot\<30>_s$,
	$\<20>^\lambda\odot\<2>^\lambda-\beta^\lambda_s=\lambda^2\<2>_s\rodot\<20>_s$ and
	$\<30>^\lambda\odot\<2>^\lambda-3b^\lambda\<1>^\lambda=\lambda^{\frac52}(\rTs+\mathsf r_s)$.

	For $T\le\bar\eps$, \eqref{e:Thetaavg}
	and \eqref{e:treesize} give $|(\Theta^\lambda_s\<1>^\lambda)_T(z)|\le Cd(z,\d D)^{-1}\mathsf K_{x_0}T^{-\frac12-\bar\kappa}$. For
	$T\ge\bar\eps$ argue as for $\<1>^\lambda$ with $k_{\bar t}\eqdef\Theta^\lambda_s(\bar t)\Psi^\eps_T(t-\bar t,\cdot)$, for which the slice
	bound of \ref{i:kder} and \eqref{e:Thetaavg} give $\mathsf N=Cd(z,\d D)^{-1}$.
\end{proof}

\subsection{Reconstruction and Schauder estimate}\label{ss:recon}

We now carry over the small-scale part of \cite{MW20}. Throughout, $v$ solves \eqref{e:veq},
$\zeta^\lambda\eqdef v+\<30>^\lambda=\lambda^{1/2}\zeta_s$, and, following \cite[(2.29)]{MW20}, $v$ is described around
$z$ by the two-point function
\begin{equation}\label{e:Udef}
	U(z,\bar z)\ \eqdef\ v(\bar z)-v(z)+\<30>^\lambda(\bar z)-\<30>^\lambda(z)+3\,v(z)\bigl(\<20>^\lambda(\bar z)-\<20>^\lambda(z)\bigr),
\end{equation}
with $U(z,z)=0$. Its coefficient $\nu$ is the near-minimiser in $\dbr{U}_{\alpha_\star}$, \eqref{e:holderlow}, formally
the spatial gradient of $U(z,\cdot)$ at $z$.

\begin{lem}\label{l:Uheat}
	For every $z$, as functions of the second variable,
	\begin{equation}\label{e:Uheat}
		\bigl(\d_t-\Delta_\eps\bigr)U(z,\cdot)
		\ =\ -v^3-3\,\<1>^\lambda v^2-3\Bigl[\bigl(v-v(z)\bigr)\<2>^\lambda+3b^\lambda\bigl(v+\<1>^\lambda\bigr)\Bigr]+E_z ,
	\end{equation}
	with $E_z\eqdef\<1>^\lambda-\mu(v+\<1>^\lambda)-\<30>^\lambda-3v(z)\<20>^\lambda+3\Theta^\lambda_s(v+\<1>^\lambda)+\lambda^{\frac12}\mathsf f$,
	and for all $z_1,z_2,\bar z$
	\begin{equation}\label{e:threepoint}
		U(z_1,\bar z)-U(z_2,\bar z)-U(z_1,z_2)\ =\ 3\bigl(v(z_1)-v(z_2)\bigr)\bigl(\<20>^\lambda(\bar z)-\<20>^\lambda(z_2)\bigr).
	\end{equation}
\end{lem}

\begin{proof}
	Add \eqref{e:veq} to $(\d_t-\Delta_\eps)(\<30>^\lambda+3v(z)\<20>^\lambda)=\<3>^\lambda-\<30>^\lambda+3v(z)(\<2>^\lambda-\<20>^\lambda)$.
	Expand \eqref{e:Udef} for \eqref{e:threepoint}.
\end{proof}

These are the computation preceding \cite[(4.5)]{MW20} and the identity behind \cite[(4.7)]{MW20}. In
particular, for $z_2\in B(z_1,\NL_1)$ and $\bar z\in B(z_2,\NL_2)$ in $\Dom$,
\begin{equation}\label{e:threepointbd}
	\bigl|U(z_1,\bar z)-U(z_2,\bar z)-U(z_1,z_2)\bigr|
	\ \le\ 3\,\dbr{v}_{\frac12-3\bar\kappa;\Dom,\NL_1}\dbr{\<20>^\lambda}_{1-2\bar\kappa;\Dom}\,
	d_\eps(z_1,z_2)^{\frac12-3\bar\kappa}d(\bar z,z_2)^{1-2\bar\kappa} ,
\end{equation}
and the bounds \cite[(4.9), (4.10), (4.13)]{MW20} of $\dbr{v}_{\frac12-3\bar\kappa;\Dom_d,d}$,
$\dbr{\zeta^\lambda}_{1-2\bar\kappa;\Dom_d,d}$ and $\|U\|_{\Dom_d,d}$ in terms of $\dbr{U}_{\alpha_\star;\Dom_d}$, $\|\nu\|_{\Dom_d}$,
$\|v\|_{\Dom_d}$ and the model, which we call the elementary bounds, hold without change for $d\ge\bar\eps$:
one solves \eqref{e:Udef} for the increments, bounds
$|U(z,\bar z)|\le\dbr{U}_{\alpha_\star}d_\eps(z,\bar z)^{\alpha_\star}+\|\nu\|d(z,\bar z)$, and uses
$d(z,\bar z)\le d_\eps(z,\bar z)\le d$ whenever $d(z,\bar z)\le d$.

The reconstruction theorem \cite[Theorem~2.8]{MW20} stops at a
scale of the order of the mesh, and leaves a residue at that single scale.

\begin{thm}\label{t:recon}
	Let $\gamma>0$, $A\subset(-\infty,\gamma]$ finite, $T\in(0,1]$, $N\in\NN$ with $T2^{-N}\ge\bar\eps$,
	and $B(z,T)\subseteq D$. Let $F:B(z,T)^2\to\RR$, and assume that for every $\beta\in A$ there are $C_\beta\ge0$
	and $\gamma_\beta\ge\gamma$ such that
	\begin{equation}\label{e:reconass}
		\Bigl|\int\Psi^\eps_{t}(z_2-\bar z)\bigl(F(z_1,\bar z)-F(z_2,\bar z)\bigr)\dif\bar z\Bigr|
		\ \le\ \sum_{\beta\in A}C_\beta\,d_\eps(z_1,z_2)^{\gamma_\beta-\beta}\,t^{\beta}
	\end{equation}
	for $t\in[T2^{-N},T)$ and $z_1,z_2\in B(z,T-t)$ with $d(z_1,z_2)\le t$. Then, with
	$f(\bar z)\eqdef F(\bar z,\bar z)$ and $C$ depending only on $\gamma$ and $A$,
	\begin{equ}
		\begin{aligned}
		\Bigl|\int\Psi^\eps_{T}(z-\bar z)\bigl(F(z,\bar z)-f(\bar z)\bigr)\dif\bar z\Bigr|
		\ \le\ &C\sum_{\beta\in A}C_\beta\,T^{\gamma_\beta}\\
		&+\sup_{z'\in B(z,T)}\Bigl|\int\Psi^\eps_{T2^{-N}}(z'-\bar z)\bigl(F(z',\bar z)-f(\bar z)\bigr)\dif\bar z\Bigr|.
		\end{aligned}
	\end{equ}
\end{thm}

\begin{proof}
	The proof of \cite[Theorem~2.8]{MW20} in \cite[\S5.2.1]{MW20} telescopes over the scales $T2^{-n}$, using
	only $\Psi^\eps_{T2^{-n}}=\varphi^\eps_{T2^{-n-1}}*\Psi^\eps_{T2^{-n-1}}$, the support of
	$\varphi^\eps_{T2^{-n-1}}$ and the moment bound, which hold by Lemma~\ref{l:kernelprops}, with
	$\int\varphi^\eps_r(z_1-z_2)d_\eps(z_1,z_2)^a\dif z_2\le r^a$ for $r\ge\bar\eps$. Stopping at $n=N$ leaves the function
	$z'\mapsto\int\Psi^\eps_{T2^{-N}}(z'-\bar z)(F(z',\bar z)-f(\bar z))\dif\bar z$ convolved with $\Psi^\eps_{T,N}$ at $z$, by
	$f_T=(f_{T2^{-N}})_{T,N}$ (Lemma~\ref{l:kernelprops}\ref{i:ksemi}). This is an average over $B(z,T)$, bounded by
	the supremum in the statement.
\end{proof}

We take $N\eqdef\max\{n:T2^{-n}\ge\bar\eps\}$, so $T2^{-N}\in[\bar\eps,2\bar\eps)$, and
estimate the residue by the identities that give \eqref{e:reconass}: a bound by the size of the trees
alone would be a negative power of the mesh, which under the mesh condition no power of the solution
controls. Let $\mathsf K_D\ge1$ be such that
\begin{equation}\label{e:KD}
	\eps^{\frac12+\bar\kappa}|\<1>^\lambda(z)|+\eps^{1+2\bar\kappa}|\<2>^\lambda(z)|+|\<30>^\lambda(z)|\ \le\ \mathsf K_D
	\qquad(z\in D) ,
\end{equation}
so that $|\<1>^\lambda|\le C\mathsf K_D(T2^{-N})^{-\frac12-\bar\kappa}$ and $|\<2>^\lambda|\le C\mathsf K_D(T2^{-N})^{-1-2\bar\kappa}$ on
$D$, and for $B\eqdef B(z,T)$ define
\begin{equation}\label{e:residue}
	\begin{aligned}
	\fR_{z,T}\ \eqdef\ &C\mathsf K_D\Bigl(\|v\|_B\dbr{\zeta^\lambda}_{1-2\bar\kappa;B}T^{\frac12-3\bar\kappa}
	+\bigl(\dbr{v}_{\frac12-3\bar\kappa;B}\dbr{\<30>^\lambda}_{\frac12-3\bar\kappa}+\dbr{U}_{\alpha_\star;B}\bigr)T^{\frac12-7\bar\kappa}\Bigr)\\
	&+C\dbr{v}_{\frac12-3\bar\kappa;B}T^{\frac12-5\bar\kappa} .
	\end{aligned}
\end{equation}
The next two lemmas are \cite[Lemmas~2.9 and~2.10]{MW20} plus the residue and, in the second, the scalar
$\Theta^{(2)}_s$. In both, $B(z,T)\subseteq\Dom\subseteq D$, $\bar\eps\le T\le d(z,\d D)\wedge1$, and the model
seminorms are those of \eqref{e:parmodel} on $D$.

\begin{lem}\label{l:prodA}
	With $B\eqdef B(z,T)$,
	\begin{equation}\label{e:prodA}
		\begin{aligned}
			\bigl|(v^2\<1>^\lambda)_T(z)\bigr|\ \lesssim\ &
			T^{\frac12-3\bar\kappa}\,\|v\|_B\,\dbr{\zeta^\lambda}_{1-2\bar\kappa;B}\,\dbr{\<1>^\lambda}_{-\frac12-\bar\kappa}\\
			&+T^{\frac12-7\bar\kappa}\,\dbr{v}_{\frac12-3\bar\kappa;B}
			\Bigl(\dbr{\<30>^\lambda}_{\frac12-3\bar\kappa}\dbr{\<1>^\lambda}_{-\frac12-\bar\kappa}+\dbr{\<31>}_{-4\bar\kappa}\Bigr)\\
			&+\|v\|^2_B\dbr{\<1>^\lambda}_{-\frac12-\bar\kappa}T^{-\frac12-\bar\kappa}
			+\|v\|_B\dbr{\<31>}_{-4\bar\kappa}T^{-4\bar\kappa}\ +\ \fR_{z,T} .
		\end{aligned}
	\end{equation}
\end{lem}

\begin{proof}
	This is the proof of \cite[Lemma~2.9]{MW20} in \cite[\S5.2.2]{MW20}, with $d_\eps$ in place of $d$ and
	Theorem~\ref{t:recon} in place of \cite[Theorem~2.8]{MW20}, applied to
	\[
		F(z_1,\bar z)\eqdef v(z_1)^2\<1>^\lambda(\bar z)+2v(z_1)(\<30>^\lambda(z_1)-\<30>^\lambda(\bar z))\<1>^\lambda(\bar z)
	\]
	of \cite[(5.10)]{MW20}. The only new term is the residue: the identity
	\[
		F(z',\bar z)-F(\bar z,\bar z)=[(v(z')+v(\bar z))(\zeta^\lambda(z')-\zeta^\lambda(\bar z))
	+(v(z')-v(\bar z))(\<30>^\lambda(z')-\<30>^\lambda(\bar z))]\<1>^\lambda(\bar z), 
	\]
	with $d_\eps(z',\bar z)\le T2^{-N}\le T$ on the
	support, and \eqref{e:KD} bound it by the first two terms of $\fR_{z,T}$.
\end{proof}

\begin{lem}\label{l:prodB}
	With $B\eqdef B(z,T)$,
	\begin{equation}\label{e:prodB}
		\begin{aligned}
			\Bigl|\bigl((v-v(z))\<2>^\lambda\bigr)_T(z)&+3b^\lambda\bigl(v_T(z)+\<1>^\lambda_T(z)\bigr)\Bigr|\\
			\ \lesssim\ &T^{\frac12-7\bar\kappa}\Bigl(\dbr{U}_{\alpha_\star;B}\dbr{\<2>^\lambda}_{-1-2\bar\kappa}
			+\dbr{v}_{\frac12-3\bar\kappa;B}\dbr{\<22>}_{-4\bar\kappa}
			+\dbr{\nu}_{\alpha_\star-1;B}\dbr{X\<2>}_{-2\bar\kappa}\Bigr)\\
			&+\dbr{\<32>}_{-\frac12-5\bar\kappa}T^{-\frac12-5\bar\kappa}
			+\|v\|_B\dbr{\<22>}_{-4\bar\kappa}T^{-4\bar\kappa}
			+\|\nu\|_B\dbr{X\<2>}_{-2\bar\kappa}T^{-2\bar\kappa}\\
			&+d(z,\d D)^{-1}\|v\|_B+\fR_{z,T}.
		\end{aligned}
	\end{equation}
\end{lem}

\begin{proof}
	Write $\fg_{\<22>}$, $\fg_{\<32>}$ for the integrands of the entries $\<22>$, $\<32>$ of \eqref{e:parmodel}, and
	\[\cU(z,\bar z)\eqdef U(z,\bar z)-\nu(z)\cdot(\bar x-x).\] Solving \eqref{e:Udef} for $v(\bar z)-v(z)$ and writing
	$3b^\lambda=3\beta^\lambda_s(\bar t)+\tfrac13\Theta^{(2)}_s(\bar t)$,
	\begin{equation*}
		\begin{aligned}
			&\bigl(v(\bar z)-v(z)\bigr)\<2>^\lambda(\bar z)+3b^\lambda\bigl(v(\bar z)+\<1>^\lambda(\bar z)\bigr)\\
			&\quad=\underbrace{\cU(z,\bar z)\<2>^\lambda(\bar z)+3\beta^\lambda_s(\bar t)\bigl(v(\bar z)-v(z)\bigr)}_{\eqdef\ F(z,\bar z)}
			+\nu(z)\cdot(\bar x-x)\,\<2>^\lambda(\bar z)\\
			&\qquad-\fg_{\<32>}(z,\bar z)-3v(z)\,\fg_{\<22>}(z,\bar z)+\tfrac13\Theta^{(2)}_s(\bar t)\,v(\bar z) .
		\end{aligned}
	\end{equation*}
	Tested at scale $T$, the last four terms give the terms with $\dbr{X\<2>}$, $\dbr{\<32>}$, $\|v\|\dbr{\<22>}$
	and, by \eqref{e:Sigmamoll}, $d(z,\d D)^{-1}\|v\|_B$: keeping the time-dependent $\beta^\lambda_s$ inside $F$ makes
	$\Theta^{(2)}_s$ appear only multiplied by $v$. The function $F$ vanishes on the diagonal. As in \cite[\S5.2.3]{MW20},
	\eqref{e:threepoint} writes $F(z_1,\bar z)-F(z_2,\bar z)$ as three products, whose tests are bounded by the three
	terms of the first line of \eqref{e:prodB}, so $F$ satisfies \eqref{e:reconass} with $\gamma_\beta=\tfrac12-7\bar\kappa$. In the
	product with $\<22>$, the term $-3\beta^\lambda_s(\bar t)(v(z_1)-v(z_2))$ of $F(z_1,\bar z)-F(z_2,\bar z)$ is the
	constant subtracted in $\fg_{\<22>}$. For the residue,
	$|F(z',\bar z)|\le C\mathsf K_D\dbr{U}(T2^{-N})^{\frac12-7\bar\kappa}+3b^\lambda\dbr{v}(T2^{-N})^{\frac12-3\bar\kappa}$ on the
	support, with $b^\lambda\le C\log\tfrac2\eps\le C(T2^{-N})^{-2\bar\kappa}$.
\end{proof}

The Schauder estimate rests on one lattice fact: a discrete caloric function is smooth at
scales above the mesh.

\begin{lem}\label{l:caloric}
	Let $\NL\ge8\eps$ and $(\d_t-\Delta_\eps)u=0$ at the points of $B(z,\NL)$. Then for $R\le\NL/2$, we have
	\[
		\inf_{l}\|u-l\|_{B(z,R)}\le C(R/\NL)^{2}\inf_{l}\|u-l\|_{B(z,\NL)},
	\]
	with infima over the affine functions $l(\bar t,\bar x)=a_0+b\cdot\bar x$.
\end{lem}

\begin{proof}
	As $\Delta_\eps$ kills affine functions we may assume $\|u\|_{B(z,\NL)}\le2\mathsf a$, $\mathsf a$ the right-hand infimum. Let
	$\chi$ be a cutoff equal to $1$ on $B(z,\frac34\NL)$ and to $0$ off $B(z,\frac78\NL)$, whose discrete derivatives are bounded
	as in the continuum since $\NL\ge8\eps$. Then $(\d_t-\Delta_\eps)(\chi u)$ is a sum of terms of size $C\NL^{-2}\mathsf a$ and
	of discrete divergences of terms of size $C\NL^{-1}\mathsf a$, supported away from $B(z,\frac34\NL)$. Duhamel's formula and
	the bounds on the derivatives of the discrete heat kernel which follow from \eqref{e:ptbound} give
	$|\nabla^j_\eps u|\le C\NL^{-j}\mathsf a$ on $B(z,\NL/2)$ for $j\le3$, hence $|\d_tu|+\NL|\d_t\nabla_\eps u|\le C\NL^{-2}\mathsf a$
	there, and the discrete Taylor formula with $l\eqdef u(z)+\nabla_\eps u(z)\cdot(\bar x-x)$ concludes.
\end{proof}

The Schauder estimate and the control of the coefficient are \cite[Lemma~2.11 and Corollary~2.12]{MW20},
with the scales restricted to the mesh and one more, unmollified, hypothesis at the mesh scale.

\begin{lem}\label{l:schauder4}
	There is $C_\flat\ge32$ with the following property. Let $A\subset(-\infty,\alpha_\star]$
	be finite, $\Dom\subseteq D$, $U$ bounded on $\Dom\times\Dom$ with $U(z,z)=0$, $d_1\ge C_\flat\bar\eps$, and
	assume, for every $d\in[C_\flat\bar\eps,d_1]$, $z\in\Dom_d$ and $\NL\in[\bar\eps,\tfrac d4]$:
	\begin{enumerate}[label=\textup{(\roman*)},leftmargin=2.4em,itemsep=1pt]
		\item\label{i:M1} $T^2\|(\d_t-\Delta_\eps)U(z,\cdot)_T\|_{B(z,\NL)}\le M^{(1)}_{\Dom_d,\NL}\sum_{\beta\in A}T^\beta\NL^{\alpha_\star-\beta}$
		for $T\in[\bar\eps,\NL]$, and, if $\NL\le C_\flat\bar\eps$, also
		$\NL^2\|(\d_t-\Delta_\eps)U(z,\cdot)\|_{B(z,\NL)}\le M^{(1)}_{\Dom_d,\NL}\NL^{\alpha_\star}$.
		\item\label{i:M2} For $\NL_1,\NL_2\le\tfrac d2$, $z_2\in B(z,\NL_1)$ and $z_3\in B(z_2,\NL_2)$,
		$|U(z,z_3)-U(z,z_2)-U(z_2,z_3)|\le M^{(2)}_{\Dom_d,\NL_1,\NL_2}\sum_{\beta\in A}d_\eps(z_2,z)^{\beta}d(z_3,z_2)^{\alpha_\star-\beta}$.
	\end{enumerate}
	With $M^{(1)}\eqdef\sup_dd^{\alpha_\star}\sup_{\NL\le d/4}M^{(1)}_{\Dom_d,\NL}$ and $M^{(2)}\eqdef\sup_dd^{\alpha_\star}M^{(2)}_{\Dom_d,d/2,d/4}$,
	the suprema over $d\in[C_\flat\bar\eps,d_1]$,
	\begin{equ}
		\sup_{C_\flat\bar\eps\le d\le d_1}d^{\alpha_\star}\dbr{U}_{\alpha_\star;\Dom_d}
		\ \lesssim\ M^{(1)}+M^{(2)}+\sup_{d\le d_1}\|U\|_{\Dom_d,d} .
	\end{equ}
	If moreover $\Dom=D_r$ with $r\le\tfrac12$, then for $d\in[C_\flat\bar\eps,\tfrac14]$ and $r'\in[\bar\eps,\tfrac d2]$
	\begin{equation}\label{e:nubounds}
		\begin{aligned}
		\|\nu\|_{\Dom_d}&\lesssim\dbr{U}_{\alpha_\star;\Dom_{d/2}}\,r'^{\,\alpha_\star-1}+\|U\|_{\Dom_{d/2},r'}\,r'^{-1},\\
		\dbr{\nu}_{\alpha_\star-1;\Dom_d}&\lesssim\dbr{U}_{\alpha_\star;\Dom_{d/2}}+M^{(2)}_{\Dom_{d/2},\frac d4,\frac d4}
		+r'^{-\alpha_\star}\|U\|_{\Dom_{d/2},r'} .
		\end{aligned}
	\end{equation}
\end{lem}

\begin{proof}
	We follow \cite[\S5.1]{MW20}. The local bound \cite[(5.1)--(5.2)]{MW20} holds for
	$B(z,\NL)\subseteq\Dom$, $R\le\NL/2$ and $T\in\{0\}\cup[\bar\eps,\NL]$, with $U_0\eqdef U$:
	\begin{equation}\label{e:step1}
		\inf_l\|U_T(z,\cdot)-l\|_{B(z,R)}\ \lesssim\ \frac{R^2}{\NL^2}\inf_l\|U_T(z,\cdot)-l\|_{B(z,\NL)}
		+\NL^2\bigl\|(\d_t-\Delta_\eps)U_T(z,\cdot)\bigr\|_{B(z,\NL)} .
	\end{equation}
	Indeed, $U_T(z,\cdot)=u_>+u_<$, where $u_>$ solves $(\d_t-\Delta_\eps)u_>=(\d_t-\Delta_\eps)U_T(z,\cdot)$ at the points
	of $B(z,\NL)$ and vanishes at the other sites and at the initial time, a finite linear system with the
	supersolution $(\bar t-t+\NL^2)\|(\d_t-\Delta_\eps)U_T(z,\cdot)\|_{B(z,\NL)}$, and $u_<$ is discrete caloric on
	$B(z,\NL)$, $\NL\ge\bar\eps\ge8\eps$, so Lemma~\ref{l:caloric} applies. The bound \cite[(5.3)]{MW20} holds for
	$T\ge\bar\eps$ with the same proof, since $d_\eps\le T$ on the support of $\Psi^\eps_T$. The conclusion of
	\cite[\S5.1]{MW20} takes $R=\epsilon_1\NL=\epsilon_1^{-1}T$ with $\epsilon_1=\epsilon_1(\kappa)$ small, absorbs
	$\epsilon_1^{2-\alpha_\star}\NL^{-\alpha_\star}\inf_l\|U(z,\cdot)-l\|_{B(z,\NL)}$ and the term $\epsilon_1^{\alpha_\star}\dbr{U}_{\alpha_\star}$
	coming from \cite[(5.3)]{MW20}, and exchanges the supremum over $R$ with the infimum over affine functions
	($\alpha_\star\in(1,2)$). By the truncation only $R\ge\bar\eps$ matters, and for $R\ge\bar\eps/\epsilon_1$ this applies
	without change. For $\bar\eps\le R<\bar\eps/\epsilon_1$, where $\epsilon_1R<\bar\eps$ and \cite[(5.3)]{MW20} gives no gain,
	we use \eqref{e:step1} with $T=0$, $\NL=R/\epsilon_1$, and the unmollified part of \ref{i:M1}.
	For \eqref{e:nubounds}, given $z\in\Dom_d$ and
	$\nu\in\RR^3$, choose $i$ with $|\nu_i|=|\nu|_\infty$, a lattice length $\rho\in[\tfrac{r'}2,r']$ and the sign
	with $|x_i\pm\rho-x_{0,i}|\le\max\{|x_i-x_{0,i}|,\rho\}$: then $\bar z\eqdef(t,x\pm\rho e_i)\in\Dom_{d/2}$,
	$d(z,\bar z)=\rho$ and $|\nu\cdot(\bar x-x)|=\rho|\nu|_\infty$. This is the interior cone condition of
	\cite[Corollary~2.12]{MW20} with constant $1$ at every radius $r'\ge\bar\eps$, and the bounds are the
	computations of \cite[\S5.1.1]{MW20}.
\end{proof}

\subsection{The local estimate and the proof of Theorem~\ref{t:cdiw}}\label{ss:cdilocal}

We now run the large-scale part of \cite[\S4]{MW20} on a cylinder. In the comparison principle the
supersolution is truncated at a value $\mathsf m$ already known to bound the solution, which the discrete
Laplacian tolerates as long as $\mathsf m\lesssim\eps^{-1}$.

\begin{lem}\label{l:maxprinlocal}
	Let $D'\eqdef\{(t,x):\ s_0<t\le t_1,\ x\in\Lat,\ |x-x'_0|<\rho'\}$ with $\rho'\in(0,2]$, and $\d_\ell D'$ the set
	of $(t,y)$, $s_0<t\le t_1$, with $|y-x'_0|\ge\rho'$ and $y$ a neighbour of a site of $D'$. Let $q\in(0,1]$,
	$G,\bar\ell\ge0$, $|g|\le qG$ and $0\le\ell\le q\bar\ell$ on $D'$, $0<\mathsf m\le4q^{-1/2}\eps^{-1}$, and let $u$ on
	$D'\cup\d_\ell D'$ be continuous in time on $[s_0,t_1]$, continuously differentiable on $(s_0,t_1]$ at the
	sites of $D'$, with $|u|\le\mathsf m$ on $D'\cup\d_\ell D'$ and
	\begin{equation}\label{e:maxass}
		\bigl(\d_t-\Delta_\eps\bigr)u\ \le\ -\,q\,u^3+g+\ell\,u\qquad\text{at the points of }D'\text{ where }u\ge0 .
	\end{equation}
	Then, with $\rho^\pm_i(x)\eqdef\rho'\mp(x_i-x'_{0,i})$ the distances to the six faces, for $z\in D'$
	\begin{equation}\label{e:maxconc}
		u(z)\ \le\ 2q^{-\frac12}\Bigl[(t-s_0)^{-\frac12}+4\sum_{i,\pm}\rho^\pm_i(x)^{-1}+G^{\frac13}+\bar\ell^{\frac12}\Bigr]
		\ \le\ 2q^{-\frac12}\Bigl[(t-s_0)^{-\frac12}+\frac{24}{\rho'-|x-x'_0|}+G^{\frac13}+\bar\ell^{\frac12}\Bigr] .
	\end{equation}
	If \eqref{e:maxass} also holds for $-u$, the bound holds for $|u|$.
\end{lem}

\begin{proof}
	Let $\phi(z)$ be the bracket in the first bound of \eqref{e:maxconc}, $h\eqdef2q^{-\frac12}\phi$ and
	\[
		\mathsf H\ \eqdef\ \begin{cases}\min\{\mathsf m,h\}&\text{on }D',\\ \mathsf m&\text{on }\d_\ell D'.\end{cases}
	\]
	At a site where all $\rho^\pm_i\ge2\eps$, all neighbours lie in $D'$, the
	second difference of $y\mapsto y^{-1}$ at $y\ge2\eps$ is at most $16y^{-3}$, so
	$-\Delta_\eps h\ge-128q^{-\frac12}\sum_{i,\pm}(\rho^\pm_i)^{-3}$, while
	\[
		\phi^3\ \ge\ (t-s_0)^{-\frac32}+64\sum_{i,\pm}\rho^\pm_i(x)^{-3}+G+\bar\ell^{\frac32} ,
	\]
	and the computation of the proof of Lemma~\ref{l:maxpringlobal} shows that $h$ is a supersolution there. If
	$u-\mathsf H>0$ somewhere on $D'$, its supremum over $D'$ is attained
	at some $z_*$ with $t_*>s_0$, since $h\to\infty$ as $t\downarrow s_0$. There $\mathsf H(z_*)<u(z_*)\le\mathsf m$, so
	$h(z_*)=\mathsf H(z_*)<\mathsf m\le4q^{-\frac12}\eps^{-1}$. As $h\ge8q^{-\frac12}(\rho^\pm_i)^{-1}$, this forces
	$\rho^\pm_i(x_*)>2\eps$ for every $i$ and sign, so $h$ is a supersolution at $z_*$. As $\mathsf H=h$ at $x_*$ near $t_*$ and $\mathsf H\le h$
	at the neighbours, $(\d_t-\Delta_\eps)(u-h)(z_*)\ge0$, while the differential inequalities give
	$(\d_t-\Delta_\eps)(u-h)(z_*)\le(u-h)(\ell-3qh^2)(z_*)<0$.
\end{proof}

For the rest of this subsection $D$ is a cylinder \eqref{e:cylinder} with $\rho_0=2$ and
$\tau_0\in(0,1]$, starting at time $s$. The trees are those of \eqref{e:resctrees} started at time $s$, on $\Lat$ or
lifted from $\LatL$. The field $v$ is continuously differentiable in time on $(s,s+\tau_0]\times\Lat$ and
solves \eqref{e:veq} at every point of $D$; nothing is assumed outside $D$. Moreover, $|\mathsf f|\le\mathsf F$ on $D$,
$\mathsf K_D\ge1$ satisfies \eqref{e:KD} and, for some $\mathsf A_0\ge1$, the crude bound
\begin{equation}\label{e:crudehyp}
	|v(z)|\ \le\ \mathsf A_0\Bigl((t-s)^{-\frac12}+\eps^{-\frac12-\bar\kappa}\Bigr)\qquad(z=(t,x)\in D)
\end{equation}
holds. In the application it is provided by Lemma~\ref{l:crudew}. The model seminorms are those of
Definition~\ref{d:parmodel} on $D$, and $\mathsf m_r\eqdef\|v\|_{D_r}$, finite at fixed mesh.

\begin{defn}\label{d:admissible}
	Let $\mathfrak c\in(0,1]$, $\Lambda_0\ge128\vee C_\flat$, with $C_\flat$ the constant of Lemma~\ref{l:schauder4}, $r\in[0,\tfrac12)$ and $\mathsf m\ge\mathsf m_r$. We say that
	$(D_r,\mathfrak c,\Lambda_0,\mathsf m)$ is admissible if, with $d_0\eqdef\mathsf m^{-1}$,
	\begin{equation}\label{e:ass}
		\dbr{\tau}_{\gamma_\tau;D}\le\mathfrak c\,\mathsf m^{\,n_\tau(\frac12-\bar\kappa)}\ \ (\tau\in\mathfrak L),
		\qquad
		\mathsf m\ \ge\ \Lambda_0\bigl(\mathsf K_D^{\,\mathsf p_1}\vee \mathsf F^{\frac13}\bigr),
		\qquad
		d_0\ \ge\ \Lambda_0\,\bar\eps .
	\end{equation}
\end{defn}

The first condition is \cite[(4.1)]{MW20}. The second dominates the new terms and the residue, through
\begin{equation}\label{e:KDsmall}
	\mathsf K_D\ \le\ \Lambda_0^{-1/\mathsf p_1}\,\mathsf m^{\frac12-\bar\kappa},
	\qquad
	\mathsf F\ \le\ \Lambda_0^{-3}\,\mathsf m^{3} .
\end{equation}
The third, the mesh condition, keeps the localisation above the mesh and gives
$\mathsf m\le(\Lambda_0C_0)^{-1}\eps^{-1}\le4\eps^{-1}$, as Lemma~\ref{l:maxprinlocal} needs. Since then
$\bar\eps^{-1}\ge\Lambda_0\mathsf m$, no negative power of the mesh is controlled by $\mathsf m$, which is why the residue
had to be a positive power of the mesh. The mesh condition is removed at the end by distinguishing two cases:
where $\|v\|$ is at most a small multiple of $\eps^{-1}$ the iteration applies, and where it is larger, $\eps^{-1}$
is controlled by $\|v\|$ and the crude bound \eqref{e:crudehyp} concludes (Proposition~\ref{p:iterate}).

\begin{lem}\label{l:Uinput}
	Let $(D_r,\mathfrak c,\Lambda_0,\mathsf m)$ be admissible with $\Lambda_0\ge\Lambda_1(\mathfrak c)$, $\Dom\eqdef D_r$. Then $U$
	satisfies \ref{i:M1} and \ref{i:M2} of Lemma~\ref{l:schauder4} with $d_1=d_0$,
	$A=\{-1-2\bar\kappa,-\tfrac12-\bar\kappa,-4\bar\kappa,-2\bar\kappa,0\}$ and
	$M^{(2)}_{\Dom_d,\NL_1,\NL_2}\le3\mathfrak c\,\dbr{v}_{\frac12-3\bar\kappa;\Dom_d,\NL_1}\mathsf m^{1-2\bar\kappa}$ ($\beta=\tfrac12-3\bar\kappa$
	only). More precisely, for $d\in[C_\flat\bar\eps,d_0]$, $\NL\le\tfrac d4$, $z\in\Dom_d$, with $\dbr{\cdot}$ the
	seminorms on $\Dom_{d/2}$ at scale $d$, and $T\in[\bar\eps,\NL]$,
	\begin{equation}\label{e:Ubound}
		\begin{aligned}
			\bigl\|(\d_t-\Delta_\eps)U(z,\cdot)_T\bigr\|_{B(z,\NL)}\ \lesssim\ &
			\mathsf m^3+\mathfrak c\,\NL^{\frac12-3\bar\kappa}T^{-1-2\bar\kappa}\dbr{v}_{\frac12-3\bar\kappa}\mathsf m^{1-2\bar\kappa}\\
			&+\mathfrak c\,\dbr{\zeta^\lambda}_{1-2\bar\kappa}T^{\frac12-3\bar\kappa}\mathsf m^{\frac32-\bar\kappa}
			+\mathfrak c\,\dbr{v}_{\frac12-3\bar\kappa}T^{\frac12-7\bar\kappa}\mathsf m^{2-4\bar\kappa}\\
			&+\mathfrak c\,T^{\frac12-7\bar\kappa}\bigl(\dbr{U}_{\alpha_\star}+\dbr{\nu}_{\alpha_\star-1}\bigr)\mathsf m^{1-2\bar\kappa}
			+\mathfrak c\,\|\nu\|_{\Dom_{d/2}}\mathsf m^{1-2\bar\kappa}T^{-2\bar\kappa}\\
			&+\mathfrak c\,T^{-\frac12-5\bar\kappa}\mathsf m^{\frac52-5\bar\kappa}+\mathfrak c\,T^{-4\bar\kappa}\mathsf m^{3-4\bar\kappa}
			+d^{-1}\bigl(\mathsf m+\mathfrak c\,\mathsf m^{\frac12-\bar\kappa}T^{-\frac12-\bar\kappa}\bigr),
		\end{aligned}
	\end{equation}
	while for $\NL\in[\bar\eps,C_\flat\bar\eps]$
	\begin{equation}\label{e:Ubound0}
		d^{\alpha_\star}\NL^{2-\alpha_\star}\bigl\|(\d_t-\Delta_\eps)U(z,\cdot)\bigr\|_{B(z,\NL)}
		\ \lesssim\ \mathsf m+\Lambda_0^{-1/\mathsf p_1}d^{\frac12-3\bar\kappa}\dbr{v}_{\frac12-3\bar\kappa}.
	\end{equation}
\end{lem}

\begin{proof}
	\ref{i:M2} is \eqref{e:threepointbd} with $\dbr{\<20>^\lambda}\le\mathfrak c\mathsf m^{1-2\bar\kappa}$. For \eqref{e:Ubound} we
	mollify \eqref{e:Uheat} at $\bar z\in B(z,\NL)$, so that $B(\bar z,T)\subseteq\Dom_{d/2}$ and $d(\bar z,\d D)\ge d/2$.
	The terms present in \cite{MW20} are bounded as in \cite[(4.4)--(4.6)]{MW20}, with Lemmas~\ref{l:prodA},
	\ref{l:prodB} and \eqref{e:ass} in place of \cite[Lemmas~2.9 and~2.10]{MW20} and \cite[(4.1)]{MW20}, and \ref{i:M1}
	follows by multiplying by $T^2$, as in \cite[\S4.2]{MW20}. Among the new terms, by \eqref{e:KDsmall} each term of the
	residue $\fR_{\bar z,T}$ is a term of \eqref{e:Ubound} times $C\Lambda_0^{-1/\mathsf p_1}\mathfrak c^{-1}$ or
	$C\mathsf m^{-2+4\bar\kappa}\mathfrak c^{-1}$, at most $1$ once $\Lambda_0\ge\Lambda_1(\mathfrak c)$. The initial layer gives the last
	term of \eqref{e:Ubound}, by \eqref{e:Sigmamoll} and the entry $\Theta\<1>$ of \eqref{e:parmodel}:
	\[
		d(\bar z,\d D)^{-1}\|v\|+\bigl|(\Theta^\lambda_sv)_T(\bar z)\bigr|\ \le\ Cd^{-1}\mathsf m,
		\qquad
		\bigl|(\Theta^\lambda_s\<1>^\lambda)_T(\bar z)\bigr|\ \le\ 2d^{-1}\mathfrak c\,\mathsf m^{\frac12-\bar\kappa}T^{-\frac12-\bar\kappa} .
	\]
	Finally $|(1-\mu)\<1>^\lambda_T|\le C\mathfrak c\mathsf m^{\frac12-\bar\kappa}T^{-\frac12-\bar\kappa}$ and
	$|\<30>^\lambda_T|+3|v(z)||\<20>^\lambda_T|+|\mu||v_T|+\lambda^{\frac12}|\mathsf f_T|\le C\mathsf m^3$.

	For \eqref{e:Ubound0} we bound \eqref{e:Uheat} pointwise on $B(z,\NL)$ with \eqref{e:KD}, \eqref{e:KDsmall},
	$|v-v(z)|\le C\dbr{v}\eps^{\frac12-3\bar\kappa}$, $b^\lambda\le C\log\frac2\eps$ and $\Theta^\lambda_s\le Cd^{-1}$, and multiply by
	$d^{\alpha_\star}\NL^{2-\alpha_\star}\le Cd^{\alpha_\star}\eps^{\frac12+5\bar\kappa}$. As $\NL\le C\eps\le d\le\mathsf m^{-1}$, the term
	$(v-v(z))\<2>^\lambda$ gives $C\mathsf K_Dd^{\alpha_\star}\dbr{v}\le C\Lambda_0^{-1/\mathsf p_1}d^{\frac12-3\bar\kappa}\dbr{v}$, and all the
	others give at most $C\mathsf m$; for instance the cubic gives $d^2\mathsf m^3\le\mathsf m$ and $\<1>^\lambda v^2$ gives
	$C\mathsf K_D\mathsf m^2d^{\frac32-\bar\kappa}\le C\mathsf m$.
\end{proof}

The next proposition is one step of the iteration of Proposition~\ref{p:iterate}, as in \cite[\S4]{MW20}. If the
model is small compared with a bound $\mathsf m$ on $v$ in $D_r$, then in the smaller domain $D_{r+R}$,
$R\ge2\mathsf m^{-1}$, either $|v|\le\tfrac12\mathsf m$ or $|v|\le C_{\mathrm{cd}}R^{-1}$, the bound sought. Iterating, the
bound halves while the domain shrinks by $4C_{\mathrm{cd}}\mathsf m^{-1}$ at each step, a geometric sum dominated by
its last term.

\begin{prop}\label{p:contract}
	There are $\mathfrak c_0\in(0,1]$, $\Lambda_0\ge128\vee C_\flat$ and $C_{\mathrm{cd}}\ge1$, depending only on
	$\theta$, $\lambda$ and $\mu$, such that if $(D_r,\mathfrak c_0,\Lambda_0,\mathsf m)$ is admissible, then, with
	$\Dom\eqdef D_r$, $d_0=\mathsf m^{-1}$ and the suprema over $d\in[C_\flat\bar\eps,d_0]$,
	\begin{equation}\label{e:allsemi}
		\sup_{d}\Bigl(d\,\|\nu\|_{\Dom_d}+d^{1-2\bar\kappa}\dbr{\zeta^\lambda}_{1-2\bar\kappa;\Dom_d,d}
		+d^{\frac12-3\bar\kappa}\dbr{v}_{\frac12-3\bar\kappa;\Dom_d,d}
		+d^{\alpha_\star}\bigl(\dbr{U}_{\alpha_\star;\Dom_d}+\dbr{\nu}_{\alpha_\star-1;\Dom_d}\bigr)\Bigr)\ \le\ C\mathsf m ,
	\end{equation}
	and $\|v\|_{D_{r+R}}\le\max\{C_{\mathrm{cd}}R^{-1},\tfrac12\mathsf m\}$ for every $R\ge2d_0$ with $r+R<\tfrac12$.
\end{prop}

\begin{proof}
	By Lemma~\ref{l:Uinput}, Lemma~\ref{l:schauder4} applies. A term $T^\beta$ of \eqref{e:Ubound} contributes $Cd^{2+\beta}$
	to $d^{\alpha_\star}M^{(1)}$, as in \cite[(4.8)]{MW20}, and with the elementary bounds and \eqref{e:nubounds} at $r'=d/2$ the
	argument of \cite[\S4.3, (4.9)--(4.24)]{MW20} applies unchanged: every term containing $\dbr{U}$ or $\dbr{\nu}$ carries a
	factor $\mathfrak c$ or $\Lambda_0^{-1/\mathsf p_1}$ and is absorbed for $\mathfrak c$ small and $\Lambda_0$ large, and the other terms
	are at most $C\mathsf m$. The last term of \eqref{e:Ubound}, which has no analogue in \cite{MW20}, contributes
	$d^2d^{-1}\mathsf m\le1$ and $d^{\frac32-\bar\kappa}d^{-1}\mathfrak c\mathsf m^{\frac12-\bar\kappa}\le\mathfrak c$. This gives \eqref{e:allsemi}.

	Let $k\ge2$, $R'\eqdef d_0$ and $T\eqdef d_0/k\ge\bar\eps$ ($\Lambda_0\ge k$). As
	in \cite[(4.27)]{MW20}, at the points of $D_{r+T}$ we have $(\d_t-\Delta_\eps)v_T=-(v_T)^3-\mu v_T+g$, where $g$
	collects the commutator $(v_T)^3-(v^3)_T$, the products $-3(v^2\<1>^\lambda)_T$, 
	$-3[(v\<2>^\lambda)_T+3b^\lambda(v_T+\<1>^\lambda_T)]$, and $-\<3>^\lambda_T+(1-\mu)\<1>^\lambda_T+3(\Theta^\lambda_s(v+\<1>^\lambda))_T+\lambda^{\frac12}\mathsf f_T$,
	where $\Theta^\lambda_s$ stays inside the mollification since it depends on time and so does not commute
	with $\Psi^\eps_T$. We apply Lemma~\ref{l:maxprinlocal} to $\pm v_T$ on
	$D'\eqdef D_{r+R'}$, with $s_0=s+(r+R')^2$, $\rho'=2-r-R'$, $q=1$, $\ell=|\mu|$, $G=\|g\|_{D'}$. The lateral
	layer $\d_\ell D'$ lies in $D_{r+R'-\eps}\subseteq D_{r+T}$, so $|v_T|\le\mathsf m$ on $D'\cup\d_\ell D'$, and
	$\mathsf m\le4\eps^{-1}$ by the mesh condition. For $z\in D_{r+R}$, $t-s_0\ge(R-R')^2$ and $\rho'-|x-x_0|>R-R'\ge R/2$,
	so Lemma~\ref{l:maxprinlocal} and \eqref{e:molerr} give, as \cite[(4.31)]{MW20},
	\begin{equation}\label{e:maxout}
		\|v\|_{D_{r+R}}\ \le\ C\max\bigl\{R^{-1},\ T^{\frac12-3\bar\kappa}\dbr{v}_{\frac12-3\bar\kappa;D_{r+R-T},2T},\
		\|g\|^{1/3}_{D'},\ 1\bigr\}.
	\end{equation}

	For the terms of $g$, the points involved are at distance at least $d_0/2$ from $\d D_r$, so
	by \eqref{e:allsemi} a seminorm of the unknown of exponent $\alpha$ is at most $C\mathsf m^{1+\alpha}$, and
	$T^{-1}=k\mathsf m$. As in \cite[(4.30)--(4.32)]{MW20}, the commutator and the second entry of \eqref{e:maxout}
	contribute $Ck^{-\frac16+\bar\kappa}\mathsf m$, and the products and $|\<3>^\lambda_T|\le\mathfrak c\mathsf m^{\frac32-3\bar\kappa}(k\mathsf m)^{\frac32+3\bar\kappa}$
	at most $C\mathsf m[\mathfrak ck^{\frac32+3\bar\kappa}]^{1/3}$, every term of \eqref{e:prodA} and \eqref{e:prodB} other than
	$d(z,\d D)^{-1}\|v\|$ and the residue containing a model seminorm and a power of $k$ at most $k^{\frac32+3\bar\kappa}$.
	The terms of $g$ absent in \cite{MW20} are $(\Theta^\lambda_sv)_T$ and the term $d(z,\d D)^{-1}\|v\|$ of \eqref{e:prodB},
	both at most $C\mathsf m^2$ by \eqref{e:Sigmamoll}, and $(\Theta^\lambda_s\<1>^\lambda)_T$, $(1-\mu)\<1>^\lambda_T$ and
	$\lambda^{\frac12}\mathsf f_T$, together at most $C\mathfrak ck\mathsf m^2+C\Lambda_0^{-3}\mathsf m^3$. Their contribution
	to $\|g\|^{1/3}_{D'}$ is at most $C(k)\mathsf m^{2/3}+C\Lambda_0^{-1}\mathsf m\le\tfrac1{16}\mathsf m$ for
	$\mathsf m\ge\Lambda_0$ large. By \eqref{e:residue}, \eqref{e:allsemi} and \eqref{e:KDsmall} the residues are at most
	$C\Lambda_0^{-1/\mathsf p_1}\mathsf m^3+C\mathsf m^{1+2\bar\kappa}$, whose cube root is at most $\tfrac1{16}\mathsf m$.

	Hence $\|v\|_{D_{r+R}}\le\max\{C_\dagger R^{-1},\tfrac3{16}\mathsf m,
	C_\dagger\mathsf mk^{-\frac16+\bar\kappa},C_\dagger\mathsf m[\mathfrak ck^{\frac32+3\bar\kappa}]^{1/3}\}$, and, as in \cite[\S4.5]{MW20}, we
	choose first $k$, then $\mathfrak c_0$, then $\Lambda_0$, so that the last two entries are at most $\tfrac18\mathsf m$ and
	$\mathfrak c$ is small and $\Lambda_0$ large as required above. We set $C_{\mathrm{cd}}\eqdef C_\dagger$.
\end{proof}

The iteration stops when the model ceases to be small relative to the solution, which is then bounded
by the model, or when the solution is too large for the localisation to fit above the mesh, and then
the crude bound takes over.

\begin{prop}\label{p:iterate}
	Set
	\begin{equation}\label{e:Ncdi}
		\mathscr N\ \eqdef\ C\Bigl(\max_{\tau\in\mathfrak L}\dbr{\tau}_{\gamma_\tau;D}^{\frac1{n_\tau(\frac12-\bar\kappa)}}
		\ \vee\ \mathsf K_D^{\,\mathsf p_1}\ \vee\ \mathsf A_0^{\,\mathsf p_1}\ \vee\ \mathsf F^{\frac13}\Bigr) ,
	\end{equation}
	where $C\ge\mathfrak c_0^{-3}\vee\Lambda_0$ is large enough. Then $\|v\|_{D_R}\le\mathscr N R^{-1}$ for every $R\in(0,\tfrac12]$.
\end{prop}

\begin{proof}
	Fix $\varrho\ge0$, let $R_0\eqdef\varrho$, $R_{n+1}\eqdef R_n+4C_{\mathrm{cd}}\mathsf m_{R_n}^{-1}$,
	and stop at the first $n$ with $R_{n+1}\ge\tfrac12$ or when $(D_{R_n},\mathfrak c_0,\Lambda_0,\mathsf m_{R_n})$ is not admissible. As in
	\cite[\S4.6]{MW20}, Proposition~\ref{p:contract} gives $\mathsf m_{R_n}\le\tfrac12\mathsf m_{R_{n-1}}$, so the steps
	$R_{n+1}-R_n$ double and the iteration stops after finitely many of them, and $\mathsf m_R\le8C_{\mathrm{cd}}(R-\varrho)^{-1}$ for
	every $R\in(\varrho,\tfrac12]$ reached while the domains are admissible.

	If the iteration stops at $D_{R_N}$ because
	the first condition of \eqref{e:ass} does not hold, then $\mathsf m_{R_N}<(\mathfrak c_0^{-1}\dbr{\tau})^{1/(n_\tau(\frac12-\bar\kappa))}\le\mathscr N$ for
	some $\tau$. If the second does not hold, $\mathsf m_{R_N}<\Lambda_0(\mathsf K_D^{\mathsf p_1}\vee\mathsf F^{\frac13})\le\mathscr N$. By monotonicity
	$\mathsf m_R\le\mathscr N\le\mathscr NR^{-1}$ for $R\ge R_N$.

	With $c_2\eqdef(\Lambda_0C_0)^{-1}$ the third condition of \eqref{e:ass}, the mesh condition, at $\mathsf m=\mathsf m_r$
	reads $\mathsf m_r\le c_2\eps^{-1}$. Let $R^\star\eqdef\inf\{r\in(0,\tfrac12]:\mathsf m_r\le c_2\eps^{-1}\}$ ($\tfrac12$ if the set
	is empty). For $R<R^\star$, $c_2\eps^{-1}<\mathsf m_R\le\mathsf A_0(R^{-1}+\eps^{-\frac12-\bar\kappa})$ by \eqref{e:crudehyp}: if
	$\mathsf A_0\ge\tfrac{c_2}2\eps^{-\frac12+\bar\kappa}$, then $\eps^{-\frac12-\bar\kappa}\le(2\mathsf A_0/c_2)^{\mathsf p_1-1}$ and
	$\mathsf m_R\le C\mathsf A_0^{\mathsf p_1}R^{-1}$. Otherwise $\mathsf A_0\eps^{-\frac12-\bar\kappa}<\tfrac12\mathsf m_R$ and $\mathsf m_R\le2\mathsf A_0R^{-1}$.
	For $R>R^\star$ and $\varrho\in(R^\star,R)$ the mesh condition holds at every $D_r$, with $r\ge\varrho$, so the iteration
	started at $\varrho$ and the two cases above, where the first or the second condition of \eqref{e:ass} does not hold, give $\mathsf m_R\le\mathscr NR^{-1}$ or $\mathsf m_R\le8C_{\mathrm{cd}}(R-\varrho)^{-1}$. As $\varrho\downarrow R^\star$, the latter is at most
	$16C_{\mathrm{cd}}R^{-1}$ if $R\ge2R^\star$, while if $R<2R^\star$, then $\mathsf m_R\le c_2\eps^{-1}<\mathsf m_{R''}\le\mathscr N(R'')^{-1}$
	for $R''<R^\star$, and $R''\uparrow R^\star$ gives $\mathsf m_R\le2\mathscr NR^{-1}$. The case $R=R^\star$ follows by
	monotonicity, after enlarging $C$.
\end{proof}

\begin{thm}\label{t:cdilocal}
	Let $D$, $v$, $\mathsf f$, $\mathsf K_D$ and $\mathsf A_0$ be as above, with $x_0\in\Lat$, $\rho_0=2$ and $\tau_0\in(0,1]$, and let
	$\mathscr N$ be as in \eqref{e:Ncdi}. Then for every $t\in(s,s+\tau_0]$ and all $x,y\in\Lat$ with
	$|x-x_0|\le1$, $|y-x_0|\le1$,
	\begin{equation}\label{e:cdiloc}
		|v(t,x)|\ \le\ C\,\mathscr N\,(t-s)^{-\frac12},
		\qquad
		\bigl|\zeta^\lambda(t,x)-\zeta^\lambda(t,y)\bigr|\ \le\ C\,\bigl(\mathscr N(t-s)^{-\frac12}\bigr)^{2-2\bar\kappa}\,|x-y|^{1-2\bar\kappa},
	\end{equation}
	where $\zeta^\lambda=v+\<30>^\lambda$, and $2-2\bar\kappa=2-4\kappa$, $1-2\bar\kappa=1-4\kappa$.
\end{thm}

\begin{proof}
	Let $|x-x_0|\le1$. The lateral distance of $(t,x)$ to $\d D$ is at least $1\ge\sqrt{t-s}$, so $(t,x)\in D_R$ for
	every $R<\sqrt{t-s}$, and Proposition~\ref{p:iterate} gives the first bound,
	$|v(t,x)|\le\mathscr N(\sqrt{t-s}\wedge\tfrac12)^{-1}\le2\mathscr N(t-s)^{-\frac12}$.

	For the second, let $A\eqdef\mathscr N(t-s)^{-\frac12}\ge1$ and $\varrho\eqdef\tfrac13\sqrt{t-s}$. By the first bound of \eqref{e:cdiloc} and
	$|\<30>^\lambda|\le\mathsf K_D\le\mathscr N$, we have $|\zeta^\lambda(t)|\le CA$ on $x_0+[-1,1]^3$, so it suffices to bound the
	increments over $|x-y|\le d$ for some $d\ge(CA)^{-1}$, the others being at most $CA(|x-y|/d)^{1-2\bar\kappa}$.
	Let $C_*\eqdef3(C_\flat C_0\vee c_2^{-1})$, $c_2$ as in the proof of Proposition~\ref{p:iterate}. If
	$\eps^{-1}\le C_*A$, distinct lattice points being at distance at least $\eps$,
	$|\zeta^\lambda(t,x)-\zeta^\lambda(t,y)|\le CA\eps^{-(1-2\bar\kappa)}|x-y|^{1-2\bar\kappa}\le CA^{2-2\bar\kappa}|x-y|^{1-2\bar\kappa}$. If
	$\eps^{-1}>C_*A$, then $\mathsf m^\ast\eqdef\mathsf m_\varrho\vee\mathscr N\le\mathscr N\varrho^{-1}=3A<c_2\eps^{-1}$, so, by the choice of
	$C$ in \eqref{e:Ncdi}, $(D_\varrho,\mathfrak c_0,\Lambda_0,\mathsf m^\ast)$ is admissible and \eqref{e:allsemi} holds with
	$\mathsf m^\ast$. Let $d\eqdef(\mathsf m^\ast)^{-1}\wedge\varrho\ge(3A)^{-1}>C_\flat\bar\eps$. As $\varrho+d<\sqrt{t-s}$, the slice
	$\{t\}\times(x_0+[-1,1]^3)$ lies in $D_{\varrho+d}\subseteq(D_\varrho)_d$, where
	$\dbr{\zeta^\lambda}_{1-2\bar\kappa;(D_\varrho)_d,d}\le C\mathsf m^\ast d^{-(1-2\bar\kappa)}\le CA^{2-2\bar\kappa}$. For $(t,x)$, $(t,y)$ on the
	slice the parabolic distance is $|x-y|\ge\eps$, so the truncated one is $|x-y|\vee C_0\eps\le C_0|x-y|$, which costs
	the factor $C_0^{1-2\bar\kappa}$.
\end{proof}

We apply the local estimate around every point of a region on which the equation and a crude bound are known,
with the model comparison as the third input, and multiply by the weight.

\begin{prop}\label{p:cdibox}
	Let $s\ge0$, $t\in(s,s+1]$, $c\in\RR^3$, $\varsigma\in(0,\kappa]$ and $\mathsf R\subseteq\Lat$. Let the trees be
	those of \eqref{e:resctrees} started at time $s$, on $\Lat$ or lifted from $\LatL$, and
	$\mathsf K\eqdef1\vee\fM^{L,c}_{s,t}$. Let $v$ be a function on $(s,t]$ times the sites within distance $3$ of
	$\mathsf R$, continuously differentiable in time, which at the sites within distance $2$ of $\mathsf R$ solves
	\eqref{e:veq} with a forcing $|\mathsf f|\le\mathsf F$ and satisfies, for some $\mathsf A\ge1$,
	\begin{equation}\label{e:crudeR}
		|v(r,x)|\ \le\ \mathsf A\,\mathsf w_c(x)^{-1}\Bigl[(r-s)^{-\frac12}+\eps^{-\frac12-\bar\kappa}\Bigr]
		\qquad(r\in(s,t]) .
	\end{equation}
	Then $\zeta\eqdef\lambda^{-\frac12}(v+\<30>^\lambda)$ satisfies, with
	$\mathsf K_{\mathsf A}\eqdef\mathsf K\vee\mathsf A\vee\mathsf F^{\frac13}$,
	\begin{equation}\label{e:cdibox}
		\sup_{x\in\mathsf R}\mathsf w_c(x)^{\mathsf p}\bigl|\zeta(t,x)\bigr|
		\ \le\ C\,\mathsf K_{\mathsf A}^{\mathsf p}\,(t-s)^{-\frac12},
		\qquad
		\bigl\|\chi\,\zeta(t)\bigr\|_{\cC^{\frac12+4\kappa}(\mathsf w_c^{\mathsf p})}
		\ \le\ C\,\mathsf K_{\mathsf A}^{\mathsf p}\,(t-s)^{-\frac34-4\kappa} ,
	\end{equation}
	for every $\chi$ on $\Lat$ supported in $\mathsf R$ with $|\chi|\le1$ and $|\chi(x)-\chi(y)|\le|x-y|$. 
\end{prop}

\begin{proof}
	Fix $x_0\in\mathsf R$ and let $D$ be the cylinder of Theorem~\ref{t:cdilocal} centred at $x_0$, with $\tau_0\eqdef t-s$.
	As $\mathsf w_c$ varies by at most a factor $2$ on $D$ and $\mathsf w_c\le1$, \eqref{e:treesize}, \eqref{e:crudeR} and
	Proposition~\ref{p:modelcompare} give the inputs of Theorem~\ref{t:cdilocal} with
	$\mathsf K_D,\mathsf A_0\le C\mathsf w_c(x_0)^{-1}\mathsf K_{\mathsf A}$ and the local model bounded by
	$C(\mathsf w_c(x_0)^{-1}\mathsf K)^{\mathsf p_1}$, so that $\mathscr N\le C\mathsf w_c(x_0)^{-\mathsf p_1}\mathsf K_{\mathsf A}^{\mathsf p_1}$.
	The first bound of \eqref{e:cdibox} follows from \eqref{e:cdiloc} at $x=x_0$, \eqref{e:treesize} and
	$\mathsf w_c(x_0)^{\mathsf p}\le\mathsf w_c(x_0)^{\mathsf p_1}$.

	For the second, let $A\eqdef\mathscr N(t-s)^{-1/2}\ge1$ and $\zeta^\lambda\eqdef\lambda^{\frac12}\zeta$. On
	$x_0+[-1,1]^3$, \eqref{e:cdiloc} and
	$\|\<30>^\lambda\|_D\le C\mathsf K_D$ give $|\zeta^\lambda(t)|\le CA$ and a H\"older bound of exponent $1-4\kappa$ with
	constant $CA^{2-4\kappa}$, and we interpolate: with
	$\mathsf i\eqdef\frac{1/2+8\kappa}{1-4\kappa}\in(0,1)$ and $1+(1-4\kappa)\mathsf i=\tfrac32+8\kappa$, for $|x-y|\le1$ in
	$x_0+[-1,1]^3$,
	\begin{equ}
		|\zeta^\lambda(t,x)-\zeta^\lambda(t,y)|\ \le\ \bigl(2\|\zeta^\lambda(t)\|_{L^\infty}\bigr)^{1-\mathsf i}
		\bigl(CA^{2-4\kappa}|x-y|^{1-4\kappa}\bigr)^{\mathsf i}
		\ \le\ C\,A^{\frac32+8\kappa}\,|x-y|^{\frac12+4\kappa}.
	\end{equ}
	Since $\mathsf p_1(\tfrac32+8\kappa)=\mathsf p$, we have $A^{\frac32+8\kappa}\le C\mathsf w_c(x_0)^{-\mathsf p}\mathsf K_{\mathsf A}^{\mathsf p}(t-s)^{-\frac34-4\kappa}$.
	Let $g\eqdef\chi\,\zeta(t)$. For $x,y$ within distance $1$,
	$g(x)-g(y)=\chi(x)(\zeta(x)-\zeta(y))+\zeta(y)(\chi(x)-\chi(y))$ if both lie in $\supp\chi$,
	$|g(x)-g(y)|=|\chi(x)-\chi(y)||\zeta(x)|$ if only $x$ does, and the increment vanishes otherwise. Since
	$\supp\chi\subseteq\mathsf R$, the bounds just obtained around the points of $\mathsf R$ show that
	the quantity $S$ of Lemma~\ref{l:localbesov} for $g$, with $k=\mathsf p\le4$ and $\beta=\tfrac12+4\kappa$, is at
	most $C\mathsf K_{\mathsf A}^{\mathsf p}(t-s)^{-\frac34-4\kappa}$, and Lemma~\ref{l:localbesov} gives the second bound.
\end{proof}

On the whole lattice the crude bound is Lemma~\ref{l:crudew}. For $\mathsf f=0$ the following is Theorem~\ref{t:cdiw}.

\begin{prop}\label{p:cdiforce}
	In the setting of Lemma~\ref{l:cdieq}, on $\LatL$ for every $L\in2\NN$ or on $\Lat$, for every
	$c\in\RR^3$, $\varsigma\in(0,\kappa]$, $s\ge0$, $t\in(s,s+1]$ and every initial condition,
	\begin{equation}\label{e:cdiforce}
		\begin{aligned}
			\bigl\|\zeta_s(t)\bigr\|_{L^\infty(\mathsf w^{\mathsf p}(\cdot-c))}&\le C\bigl(1\vee\fM^{L,c}_{s,t}\vee \mathsf F^{\frac13}\bigr)^{\mathsf p}(t-s)^{-\frac12},\\
			\bigl\|\zeta_s(t)\bigr\|_{\cC^{\frac12+4\kappa}(\mathsf w^{\mathsf p}(\cdot-c))}&\le C\bigl(1\vee\fM^{L,c}_{s,t}\vee \mathsf F^{\frac13}\bigr)^{\mathsf p}(t-s)^{-\frac34-4\kappa} ,
		\end{aligned}
	\end{equation}
	
\end{prop}

\begin{proof}
	On $\LatL$ we work with the periodic lifts. By Lemma~\ref{l:crudew}, $v$ satisfies \eqref{e:crudeR} at every site of
	$\Lat$ with $\mathsf A=C(1\vee\fM^{L,c}_{s,t}\vee\mathsf F^{1/3})$, and $\zeta_s=\lambda^{-1/2}(v+\<30>^\lambda)$ by
	\eqref{e:vdef}. So \eqref{e:cdiforce} is \eqref{e:cdibox} with $\mathsf R=\Lat$ and $\chi\equiv1$.
\end{proof}

\begin{proof}[Proof of Theorem~\ref{t:cdiw}]
	This is Proposition~\ref{p:cdiforce} with $\mathsf f=0$.
\end{proof}

\bibliographystyle{Martin}
\bibliography{Refs}

\end{document}